\documentclass[11pt,a4paper]{article}
\usepackage[top=26mm,bottom=26mm,left=27.5mm,right=27.5mm,headheight=15pt,headsep=13pt,footskip=27pt]{geometry}
\usepackage{amsmath,amsthm,fontspec,unicode-math,booktabs,enumitem}
\usepackage{graphicx,xcolor}
\usepackage{fancyhdr,hyperref}
\definecolor{royalblue}{RGB}{65,105,225}
\hypersetup{colorlinks=true,linkcolor=royalblue,citecolor=royalblue,urlcolor=royalblue,
  pdftitle={Rigidity and Infinitesimal Rigidity of Spherical Codes},
  pdfsubject={Spherical codes, infinitesimal rigidity, universality, and computational complexity},
  pdfauthor={Chengdong Ma, Pengyu Li, Théo TAO Zhaowei, Yuan Qi and Yaodong Yang}}
\let\originalheadrule\headrule
\renewcommand{\headrule}{{\color{black!55}\originalheadrule}}
\setlist[enumerate]{label=\textup{(\roman*)},leftmargin=2.05em,itemsep=.2em,topsep=.35em}
\setlist[itemize]{leftmargin=1.6em,itemsep=.2em,topsep=.3em}
\allowdisplaybreaks[1]
\numberwithin{equation}{section}
\newtheorem{theorem}{Theorem}[section]
\newtheorem{proposition}[theorem]{Proposition}
\newtheorem{lemma}[theorem]{Lemma}
\newtheorem*{auxlemma}{Lemma}
\newtheorem*{auxprop}{Proposition}
\newtheorem{corollary}[theorem]{Corollary}
\theoremstyle{definition}

\newtheorem{example}[theorem]{Example}
\newtheorem{remark}[theorem]{Remark}
\newcommand{\R}{\mathbb R}
\newcommand{\Q}{\mathbb Q}
\newcommand{\F}{\mathbb F}
\newcommand{\Z}{\mathbb Z}
\newcommand{\ER}{\exists\mathbb R}
\newcommand{\AR}{\forall\mathbb R}
\newcommand{\cF}{\mathcal F}
\newcommand{\cR}{\mathcal R}
\newcommand{\cM}{\mathcal M}

\newcommand{\cS}{\mathcal S}

\newcommand{\cB}{\mathcal B}
\newcommand{\ip}[2]{\langle #1,#2\rangle}
\newcommand{\norm}[1]{\lVert #1\rVert}
\newcommand{\one}{\mathbf 1}
\newcommand{\transpose}{\mathsf T}
\newcommand{\e}{\mathbf e}
\newcommand{\supp}{\operatorname{supp}}
\newcommand{\cone}{\operatorname{cone}}
\newcommand{\spn}{\operatorname{span}}
\newcommand{\Sym}{\operatorname{Sym}}
\newcommand{\tr}{\operatorname{tr}}
\newcommand{\so}{\mathfrak{so}}
\newcommand{\EE}{\mathbb E}

\newcommand{\orderSet}{\mathcal H}
\newcommand{\optSet}{\mathcal H^{\rm opt}}
\newcommand{\capbound}{a\,n^{1/26}(4/3)^{n/2}}
\newcommand{\Prob}{\mathbb P}
\newcommand{\NN}{\mathbb N}

\newcommand{\dist}{\operatorname{dist}}
\newcommand{\arxiv}[1]{\href{https://arxiv.org/abs/#1}{arXiv:#1}}
\newcommand{\doi}[1]{\href{https://doi.org/#1}{doi:\nolinkurl{#1}}}

\newcommand{\authors}{%
  Chengdong Ma\textsuperscript{1,2,\textdagger}\hspace{.86em}%
  Pengyu Li\textsuperscript{1,2}\hspace{.86em}%
  Théo TAO Zhaowei\textsuperscript{1,2}\hspace{.86em}%
  Yuan Qi\textsuperscript{2,3}\hspace{.86em}%
  Yaodong Yang\textsuperscript{1,\textdagger}}
\newcommand{\affiliations}{%
  \textsuperscript{1}Institute for Artificial Intelligence, Peking University\\
  \textsuperscript{2}Shanghai Academy of AI for Science\\
  \textsuperscript{3}Artificial Intelligence Innovation and Incubation Institute, Fudan University}
\newcommand{\maemail}{chengdong.ma@stu.pku.edu.cn}

\newcommand{\yangemail}{yaodong.yang@pku.edu.cn}
\begin{document}
\setlength{\abovedisplayskip}{9pt plus 3pt minus 5pt}
\setlength{\belowdisplayskip}{9pt plus 3pt minus 5pt}
\renewcommand{\setminus}{\mathbin{\backslash}}
\thispagestyle{plain}
\enlargethispage{.55\baselineskip}
\begin{center}
\vspace*{-3.55em}
{\fontsize{20}{25}\selectfont\bfseries Rigidity and Infinitesimal Rigidity\\[2pt] of Spherical Codes\par}
\vspace{0.95em}
{\normalsize\mbox{\authors}\par}
\vspace{.55em}
{\footnotesize\affiliations\par}
\vspace{.15em}
{\footnotesize\textsuperscript{\textdagger}Corresponding authors\quad
 \href{mailto:\maemail}{\maemail}\quad
 \href{mailto:\yangemail}{\yangemail}\par}
\end{center}
\vspace{-1.3em}
\begin{abstract}
We prove that a rigid spherical code can have arbitrarily many nontrivial infinitesimal degrees of freedom, even when it spans its ambient space.
This gives an affirmative answer to what Cohn, Jiao, Kumar and Torquato identified as the most basic open problem in their 2011 paper on the rigidity of spherical codes. They asked whether such a code could have even one.
Our study of this problem began with PackingStar’s discovery of an 81-point spherical code in \(\mathbb R^{12}\). This code is rigid, yet its infinitesimal motions modulo rotations form a six-dimensional vector space.
In fact, for a spanning rigid spherical code, this quotient can be any rational polyhedral cone.
For general codes, we can prescribe which infinitesimal motions extend to actual deformations.
Moreover, rigid configurations can be exponentially large in the kissing number problem.
\end{abstract}

\section{Introduction}\label{sec:intro}

A spherical code is rigid if every sufficiently small perturbation that preserves or increases the minimum angular separation is induced by an orthogonal transformation. A sufficient condition for rigidity is that the linearized constraints admit only infinitesimal rotations~\cite[Theorem~2.2]{CJKT}. In 2011, Cohn, Jiao, Kumar and Torquato~\cite[Section~8]{CJKT} asked whether a rigid code spanning its ambient space could admit even one nontrivial infinitesimal motion. If a code lies in a proper subspace, arbitrary velocities perpendicular to that subspace leave all inner products stationary to first order.

Our study began with eight pairwise nonisometric $81$-point spherical
codes in $\R^{12}$ released by the PackingStar team in January
2026~\mbox{\cite{PS,PS81}}. All eight have maximum inner product
$1/4$ and the same inner product distribution at every point.
We found that seven are infinitesimally rigid. The sole exception,
which has the largest symmetry group, is isometric to the tensor
product of the $27$-point Schläfli code and a regular triangle
(Appendix~\ref{app:verification}). Its infinitesimal motions modulo
rotations form a six-dimensional vector space. Every such motion
preserves all contacts to first order. We exhibit a single equilibrium
stress whose quadratic form is positive definite on this space.
It follows that no nonzero class extends to second order and that
the code is rigid. Two successive lifts preserve this six-dimensional space, first at maximum inner product $1/3$ in $\R^{13}$ and then at $1/2$ in $\R^{14}$. The second lift is a kissing configuration. In November 2026, Canli~\cite{Canli,CanliData} gave a rigid $116$-point code in $\R^{22}$ whose infinitesimal motions modulo rotations form a one-dimensional vector space.

As the dimension varies, a spanning rigid code can have any prescribed number of infinitesimal degrees of freedom. More generally, at each of the three maximum inner products $1/4$, $1/3$ and $1/2$, every rational polyhedral cone occurs as the cone of infinitesimal motions modulo rotations of a spanning rigid code. Given rational inequalities defining the cone, we construct the code in deterministic polynomial time. For codes that need not be rigid, we can prescribe which motion classes arise as velocities of one-sided analytic deformations. Within any of the prescribed cones, these classes can form the solution set of any finite system of rational homogeneous quadratic inequalities. In our realizations this set coincides both with the secant cone and with the classes extending to second order. For general codes we distinguish the three sets below.

Cohn et al.~\cite[Section~8]{CJKT} also asked how to decide rigidity efficiently. The realization of quadratic inequalities gives a reduction from real polynomial feasibility to nonrigidity. For rational input in variable dimension, rigidity and second-order rigidity are both $\AR$-complete (Theorem~\ref{thm:complexity} and Corollary~\ref{cor:second-complexity}). This holds at each of the three maximum inner products, even for spanning codes with coordinates in a fixed finite set. In particular, real polynomial feasibility and nonrigidity of rational kissing configurations with maximum inner product $1/2$ are polynomial-time equivalent. We specify the treatment of invalid inputs in Section~\ref{sec:complexity}.

Let $X=(x_i)_{i=1}^N$ consist of $N\ge2$ distinct labelled points of $S^{n-1}\subset\R^n$. Write

\[
  s(X)=\max_{i<j}\ip{x_i}{x_j},\qquad
  E(X)=\bigl\{\{i,j\}:i<j,\ \ip{x_i}{x_j}=s(X)\bigr\}.
\]
The pairs in $E(X)$ are the \emph{contacts} of $X$, and their angular separation is $\arccos s(X)$. Thus $X$ is \emph{rigid}, or \emph{jammed}, if every sufficiently close spherical code $Y$ with $s(Y)\le s(X)$ belongs to $O(n)X$. Equivalently, there is no continuous motion out of this orbit with $s(Y)\le s(X)$. Indeed, if feasible configurations outside the orbit accumulate at $X$, semialgebraic curve selection gives such a motion \cite{BPR}. A code is \emph{spanning} if its points span $\R^n$.

Differentiating the unit norm equations and the contact inequalities from the right gives the cone of \emph{infinitesimal motions}
\begin{equation}\label{eq:flex}
 \cF(X)=\left\{v\in(\R^n)^N:
 \begin{array}{ll}
 \ip{x_i}{v_i}=0 & (1\le i\le N),\\
 L_{ij}(v):=\ip{v_i}{x_j}+\ip{x_i}{v_j}\le0 & (\{i,j\}\in E(X))
 \end{array}\right\}.
\end{equation}

The space of infinitesimal rotations $\cR(X)=\{(Kx_i)_i:K\in\so(n)\}$ lies in $\cF(X)\cap(-\cF(X))$. We write $\cM(X)=\cF(X)/\cR(X)$ and call $X$ \emph{infinitesimally rigid} if $\cM(X)=\{0\}$. The quotient cone need not be a vector space. For instance, if $L_{ij}(v)<0$ at a contact, then $-v$ is infeasible.

\begin{figure}[!htbp]
\centering
\includegraphics[width=.97\linewidth]{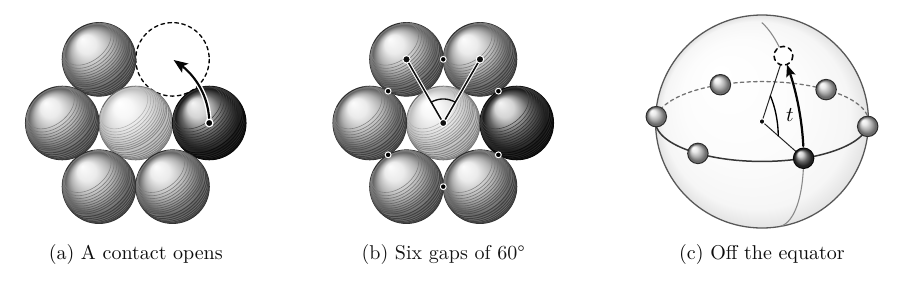}
\caption{In (a) and (b) the centres of the outer balls of radius $r$ lie on a circle of radius $2r$. In (a) one ball can move into the gap. In (b) each of the six angular gaps is at least $\pi/3$, so only a common rotation is possible. In (c) moving one point north by an angle $t$ reduces both of its contact inner products to $\tfrac12\cos t$. Their first derivatives vanish at $t=0$.}\label{fig:jamming}
\end{figure}

Figure~\ref{fig:jamming} illustrates how the ambient dimension affects rigidity. Six equally spaced points are jammed on a circle but can move on the sphere when the circle is its equator.

When $s=1/2$, the unit balls centred at $2x_i$ touch the unit ball at the origin and have disjoint interiors, since $\norm{2x_i-2x_j}^2=8(1-\ip{x_i}{x_j})\ge4$ for $i\ne j$. Jamming is understood with the contacts to the central ball maintained and does not imply maximal cardinality.

\subsection{First-order universality}

For a spanning code with rational Gram matrix there is a natural rational structure on the velocity space. Choose a basis of codewords with column matrix $B$ and put $G=B^\transpose B$. The coordinates of $x_i$ are $G^{-1}B^\transpose x_i\in\Q^n$, and the inner product in this basis has matrix $G$. The system \eqref{eq:flex} and the rotation equations $K^\transpose G+GK=0$ therefore have rational coefficients. Passing to a rational complement of the rotations gives a rational polyhedral model of $\cM(X)$. Any other basis of codewords is related to this one by a rational change of coordinates. This gives the span of the quotient cone its rational structure. Rationality of the Gram matrix suffices here. For the decision problems in Section~\ref{sec:complexity} the input instead specifies rational coordinates in an orthonormal basis.

Throughout, $\cong_{\Q}$ denotes an isomorphism of cones induced by a linear isomorphism of their real spans that is rational in both directions. Every rational polyhedral cone arises in this way from a rigid code.

\begin{theorem}[Constructive universality]\label{thm:main}
Let $A\in\Q^{m\times d}$ and $C=\{x\in\R^d:Ax\le0\}$. For each $s\in\{1/4,1/3,1/2\}$ there is a spanning jammed spherical code $X$ with rational Gram matrix such that
\[
            s(X)=s,\qquad \cM(X)\cong_{\Q} C .
\]
The construction takes deterministic polynomial time in the size of $A$ as defined in Corollary~\ref{cor:size}. Every point has exactly $q$ nonzero entries, all $\pm1/\sqrt q$, where $q=16,6,8$ at $s=1/4,1/3,1/2$, respectively.

The code admits a nonnegative equilibrium stress whose quadratic form is positive definite on $\spn\cM(X)$. In particular, no nonzero class extends to second order. There exist $\gamma,\epsilon>0$ such that
\begin{equation}\label{eq:growth}
 s(Y)\ \ge\ s(X)+\gamma\,\dist(Y,O(n)X)^2
 \quad\text{if }\dist(Y,O(n)X)<\epsilon
\end{equation}
for spherical $Y$, where distance is measured in the product Euclidean norm. The constants may depend on the code.
\end{theorem}

For a finite list of cones we can choose the same coordinate supports for all the codes. Here the \emph{support} of a point is the set of positions of its nonzero coordinates.

\begin{theorem}[Common supports]\label{thm:family}
Fix $s\in\{1/4,1/3,1/2\}$. For any finite nonempty list of rational polyhedral cones, the codes in Theorem~\ref{thm:main} can be chosen with the same $n$, the same $N$, and the same support for each labelled point. Only selected coordinate signs change. The construction takes deterministic polynomial time in the total input length.
\end{theorem}

The contact graphs may differ. For each nonzero row of the original system, a single sign change removes the contact that imposes the final comparison for that row. The equalities defining the auxiliary variables remain in force.

Taking $C=\R^d$ removes all constraints on the parameters and gives the following consequence.

\begin{corollary}\label{cor:dimensions}
For every $d\ge1$ and each $s\in\{1/4,1/3,1/2\}$ there is a spanning jammed code $X$ with $s(X)=s$ for which $\cM(X)$ is a vector space of dimension exactly $d$. For each of these three values of $s$, the quotient cone can also be a ray or a pointed nonsimplicial cone.
\end{corollary}
\begin{proof}
Apply Theorem~\ref{thm:main} to $\R^d$, $\R_{\ge0}$ and $\{(x,y,z): |x|,|y|\le z\}$, respectively. The section of the last cone at $z=1$ is a square, giving four extreme rays in dimension three.
\end{proof}

\subsection{The Schläfli product and its two lifts}
The two lifts of the Schläfli product increase the ambient dimension by one at each step.
\[
 \underbrace{X\subset S^{11}}_{81\ \mathrm{points},\ s=1/4}
 \ \xrightarrow{\ \mathrm{antipodal\ lift}\ }\
 \underbrace{Z\subset S^{12}}_{162\ \mathrm{points},\ s=1/3}
 \ \xrightarrow{\ \mathrm{hexagonal\ lift}\ }\
 \underbrace{Y\subset S^{13}}_{486\ \mathrm{points},\ s=1/2}.
\]
The antipodal lift places a scaled copy of $X$ on the upper latitude and adjoins its antipodes. The hexagonal lift replaces each point of $Z$ by a triple, one point on each of two latitudes and one on the equator. Projecting the upper latitude onto the equatorial hyperplane and rescaling by $3/\sqrt8$ for $Z$ and $2/\sqrt3$ for $Y$ recovers $X$ and $Z$, respectively. Appendix~\ref{app:verification} gives the coordinate conventions for \href{https://github.com/CDM1619/Rigidity-Spherical-Codes/tree/main/constructive/configurations/12D81}{$X$}, \href{https://github.com/CDM1619/Rigidity-Spherical-Codes/tree/main/constructive/configurations/13D162}{$Z$} and \href{https://github.com/CDM1619/Rigidity-Spherical-Codes/tree/main/constructive/configurations/14D486}{$Y$}.

For a code $P$, define the root mean square speed modulo rotations by
\begin{equation}\label{eq:rms}
  \norm{[v]}_P^2=\frac{1}{|P|}\min_{K\in\so(n)}\sum_{p\in P}\norm{v_p-Kp}^2 .
\end{equation}

\begin{theorem}[The same six degrees of freedom at three angles]\label{thm:81}
Let $X$ be the Schläfli product in \eqref{eq:chainX}, $Z$ its antipodal lift \eqref{eq:chainZ}, and $Y$ the hexagonal lift \eqref{eq:chainY} of $Z$. All three codes span their ambient spaces and are jammed. Their parameters are
\[
\renewcommand{\arraystretch}{1.13}
\begin{array}{c|rcrrc}
  \text{Code}& n & s & N & |E| & \text{Motions modulo rotations}\\ \hline
  X &12&1/4&81&1\,458&\R^6\\
  Z &13&1/3&162&3\,888&\R^6\\
  Y &14&1/2&486&15\,066&\R^6
\end{array}
\]
Both $Z$ and $Y$ are antipodal. Restriction to the upper latitude, followed by projection and centring of the velocities, induces linear isometries for \eqref{eq:rms}
\[
                \cM(Y)\ \longrightarrow\ \cM(Z)\ \longrightarrow\ \cM(X).
\]
For each code a strictly positive equilibrium stress obstructs every nonzero class at second order.
\end{theorem}

The last code thus has a $97$-dimensional velocity space, of which $91$ dimensions come from rotations. The two lifts preserve the root mean square speed in \eqref{eq:rms}, so they multiply the product Euclidean norm of a minimizing representative by $\sqrt{2}$ and $\sqrt{3}$, respectively.

The inequalities in \eqref{eq:flex} are the spherical analogues of strut constraints in tensegrity theory \cite{RW,CJKT}. We use the relation between second-order rigidity and prestress stability developed by Connelly and Whiteley \cite{CW}. As in Canli's criterion \cite[Theorem~2.9]{Canli}, strict positivity of the stress on all contacts in Theorem~\ref{thm:81} forces every feasible velocity to preserve them to first order. If the cone in Theorem~\ref{thm:main} is not a vector space, some feasible velocity must strictly decrease the inner product at a contact. Otherwise \eqref{eq:flex} would define a linear space. Every contact that opens in this way has weight zero in every nonnegative equilibrium stress.

\subsection{Second-order extensions and actual motions}

For the rigid codes of Theorem~\ref{thm:main}, a local slice transverse to the rotation orbit meets the feasible set in a single point. We prescribe the cone obtained by linearizing the constraints at this isolated realization. Related universality theorems describe realization spaces of planar and spherical linkages~\cite{KM,Kourganoff}, inscribed polytopes and Delaunay triangulations~\cite{APT}, and planar configurations with prescribed stress signs~\cite{Panina}.

For a general spherical code, let $\mathcal A$ denote the classes of initial velocities of feasible one-sided analytic arcs, $\mathcal T$ the classes of limits of rescaled feasible secants, and $\cM_2$ the classes admitting a formal second-order extension. Lemma~\ref{lem:alt} gives $\mathcal A\subseteq\mathcal T\subseteq\cM_2\subseteq\cM$. Eliminating the second-order coefficients yields homogeneous quadratic inequalities on $\cM$.

Given a rational polyhedral cone $C$ and rational homogeneous quadratic forms $q_1,\ldots,q_m$, Theorem~\ref{thm:joint} constructs, at each of the three maximum inner products $1/4$, $1/3$ and $1/2$, a spanning code with rational Gram matrix for which $\cM$ and $\mathcal A=\mathcal T=\cM_2$ are identified in the same coordinates with
\[
                 C\quad\text{and}\quad
                 C\cap\bigcap_j\{x:q_j(x)\le0\}
\]
respectively. For spanning codes with rational Gram matrix this gives a classification of the pairs $(\cM,\cM_2)$ up to rational linear isomorphism (Corollary~\ref{cor:class}).

In particular, $\cM_2=\{0\}$ need not imply the existence of a stress form positive definite on the whole motion space, even when each proper subspace admits such a form (Theorem~\ref{thm:gap}). The space of nonzero classes in $\mathcal A$, up to positive rescaling, can be homeomorphic to any nonempty finite simplicial complex (Theorem~\ref{thm:topology}). For codes with rational coordinates, deciding whether $\mathcal A$ contains a nonzero rational class is equivalent to Hilbert's tenth problem over $\Q$ (Corollary~\ref{cor:rational-velocities}).

\subsection{Size and higher orders of motion}

Cohn et al.~\cite[Section~8, p.~2269]{CJKT} asked whether jammed kissing configurations can have superquadratic or even exponential size in the dimension. With the eight equal-magnitude entries of Theorem~\ref{thm:main} in a single coordinate frame, the largest possible order of growth is $n^5$. Section~\ref{sec:construction} gives $n^5/256+O_C(1)$ points for $n=8p$ with $p$ a sufficiently large prime. Appendix~\ref{app:design} also allows the coordinate roots and attains the optimal leading coefficient $2/105$ for this enlarged alphabet along the admissible dimensions for $S(5,8,n)$.

To obtain exponential growth we use many orthonormal bases. Contacts between successive copies of the root system $D_n$ force the copies to rotate together. The number of bases can be made exponentially large while leaving room for the points that prescribe the motion cone.

\begin{theorem}[Exponentially large jammed kissing configurations]\label{thm:exponential}
There is an absolute constant $a>0$ such that, for every rational polyhedral cone $C\subseteq\R^d$ and all sufficiently large integers $n$, there is a spanning jammed kissing configuration $X$ in $\R^n$ with
\begin{equation}\label{eq:cap-size}
              |X|\ \ge\ \capbound,\qquad \cM(X)\cong C.
\end{equation}
More precisely, there is an injective linear map $L\colon\R^d\to(\R^n)^{|X|}$ with rational entries such that every infinitesimal motion has a unique representation $KX+Lx$ with $K\in\so(n)$ and $x\in C$, and every such field is feasible to first order.
\end{theorem}

Taking $C=\{0\}$ answers the exponential size question of Cohn et al.~\cite[p.~2269]{CJKT} even under the stronger requirement of infinitesimal rigidity. The exponential term in \eqref{eq:cap-size} is the reciprocal of the exponential term in the measure of a spherical cap of angular radius $\pi/3$. For lower bounds without the rigidity requirement see Jenssen, Joos and Perkins~\cite{JJP}. The dimension threshold in Theorem~\ref{thm:exponential} may depend on $C$. Theorem~\ref{thm:exponential} is an existence result. The polynomial running time in Theorem~\ref{thm:main} applies to the construction in a single frame.

For the Schl\"afli product the six independent infinitesimal motions are obstructed at second order. How late can the first obstruction occur? A motion through order $k$ specifies the first $k$ Taylor coefficients of each point. The squared norms must be constant through this order. At each contact the first nonzero coefficient of the inner product, if any, must be negative. We call the motion nontrivial if its first coefficient is not an infinitesimal rotation.

\begin{theorem}[Obstructions at arbitrary orders]\label{thm:delayed}
For each integer $k\ge1$ and every sufficiently large $n$, there is a spanning jammed kissing configuration in $\R^n$ admitting a nontrivial motion through order $k$ but none through order $k+1$. It can be chosen to satisfy the size bound in \eqref{eq:cap-size}.
\end{theorem}

For a jammed kissing configuration with maximum inner product $1/2$,
let $d$ denote the least order at which no motion with nonrotational first coefficient exists. This order is finite and places a restriction on how fast the least possible increase in the maximum inner product tends to zero with the distance $r$ to the orbit. This increase is asymptotic to a positive constant times $r^\alpha$. For $d=1,2$ one has $\alpha=d$. For $d\ge3$ every rational $\alpha\ge d$ occurs (Theorem~\ref{thm:growth-pairs}).

Knowing exactly which orders admit a motion with nonrotational first coefficient does not decide rigidity. In Theorem~\ref{thm:delete-one}, $Q$ is obtained by deleting a single point from $P$. The first two rows below concern the existence of a nonrotational first coefficient. The next two allow the first change in the labelled Gram matrix to occur at order two.
\[
\begin{array}{@{}l@{\qquad}c@{\qquad}c@{}}
\toprule
 &P&Q\\ \midrule
 \text{Nonrotational first coefficient through order }k=1,2
     &\text{yes}&\text{yes}\\
 \text{Nonrotational first coefficient through order }k\ge3
     &\text{no}&\text{no}\\
 \text{First Gram change at order two, feasible through order five}
     &\text{yes}&\text{yes}\\
 \text{First Gram change at order two, feasible through order six}
     &\text{no}&\text{yes}\\ \midrule
 \text{Actual deformation changing the Gram matrix}
     &\text{no}&\text{yes}\\ \bottomrule
\end{array}
\]
Every feasible analytic arc through $Q$ has rotational first derivative, although its secant cone modulo rotations contains a nonzero direction. Recording both the first order of Gram change and the order through which the constraints hold gives a finite test for rigidity (Theorem~\ref{thm:test}).

\paragraph{Realization of motions.}
Section~\ref{sec:stress} gives the stress criterion used both for the explicit codes of Section~\ref{sec:product} and for the general construction. Polynomial interpolation gives a rigid background whose contacts confine the other velocities to prescribed subspaces (Section~\ref{sec:sign}). Contacts among the remaining points impose linear inequalities at first order and quadratic inequalities at second order (Sections~\ref{sec:construction} and~\ref{sec:classification}). Sections~\ref{sec:consequences} and~\ref{sec:complexity} give the geometric, arithmetic and computational consequences. Appendices~\ref{app:seed}--\ref{app:first-jets} contain the alternative construction, the finite computations, the sharper counts and the details of the reductions.

\paragraph{Size of a jammed configuration.}
The exponential bound depends on a different choice of background. Appendix~\ref{app:cap} constructs it and provides the contacts used in the proof of Theorem~\ref{thm:exponential} in Section~\ref{sec:large}. The same background can be used in the higher-order examples.

\paragraph{Higher orders and actual motions.}
Section~\ref{sec:higher} relates finite-order obstructions to the local growth of the maximum inner product. Section~\ref{sec:actual} asks which formal motions extend to analytic arcs. Appendix~\ref{app:local} gives the contact estimates for the examples, and Appendix~\ref{app:lift} gives the elimination and lifting arguments for the general bounds.

\section{Equilibrium stresses and quadratic growth}\label{sec:stress}

For a configuration $P=(p_i)$ on a sphere of radius $\rho$ centred at the origin, we retain the notation $s(P)$ and $L_{ij}$, with $p_i$ in place of the unit vectors $x_i$. Passing from the unit sphere to this convention multiplies positions and velocities by $\rho$ and inner products by $\rho^2$.

A \emph{formal second-order extension} of $v\in\cF(P)$ is a field $w$ for which $p_i+t v_i+t^2 w_i$ is feasible through order two for $t\ge0$. Comparing coefficients gives
\begin{align}
  2\ip{p_i}{w_i}+\norm{v_i}^2&=0 &&\text{for every }i,\label{eq:jet1}\\
  L_{ij}(w)+\ip{v_i}{v_j}&\le0 &&\text{for contacts with }L_{ij}(v)=0 .
  \label{eq:jet2}
\end{align}
Contacts with $L_{ij}(v)<0$ impose no condition on $w$, since the linear term dominates for small positive $t$. Extendibility depends only on $[v]$. Indeed, multiplication by $\exp(tK)$ for $K\in\so(n)$ replaces $v_i$ by $v_i+Kp_i$ and $w_i$ by $w_i+Kv_i+K^2p_i/2$.

More generally, write $v_{0,i}=p_i$ and put
\begin{equation}\label{eq:jet-coeff}
 p_i(t)=\sum_{a=0}^k t^a v_{a,i},\qquad
 g_{ij}^{(b)}=\sum_{a=0}^b\ip{v_{a,i}}{v_{b-a,j}}\quad(1\le b\le k).
\end{equation}
A \emph{one-sided $k$-jet} at $P$ satisfies $g_{ii}^{(b)}=0$ for every $i,b$. For $\{i,j\}\in E(P)$ the list $(g_{ij}^{(1)},\ldots,g_{ij}^{(k)})$ is either zero or has negative first nonzero entry. Define
\[
 \cM_k(P)=\{[v_1]: (v_1,\ldots,v_k)\text{ is a one-sided $k$-jet at }P\}.
\]
Multiplying by $\exp(tK)$ and truncating proves invariance under a change of representative at every order. In particular $\cM_1=\cM$, and at $k=2$ the conditions are precisely \eqref{eq:flex}, \eqref{eq:jet1} and \eqref{eq:jet2}. A jet with $[v_1]\ne0$ will be called nontrivial. We call $P$ \emph{second-order rigid} if $\cM_2(P)=\{0\}$.

An \emph{equilibrium stress} is a system of weights $\omega_{ij}=\omega_{ji}\ge0$ supported on the contacts, with zero diagonal, satisfying
\begin{equation}\label{eq:equil}
       \sum_j\omega_{ij}p_j=\lambda_i p_i
       \qquad\text{for each }i.
\end{equation}
The associated quadratic form, with each edge counted once, is
\begin{equation}\label{eq:stress}
 Q_\omega(z)=\sum_{i<j}\omega_{ij}\ip{z_i}{z_j}
                   -\frac12\sum_i\lambda_i\norm{z_i}^2 .
\end{equation}
The \href{https://github.com/CDM1619/Rigidity-Spherical-Codes/blob/main/constructive/formal/AnyStress.lean}{directed sum} over ordered pairs with the same weights and the full diagonal term equals $2Q_\omega$. Thus numerical values in that convention must be halved for \eqref{eq:stress}. A change of scale $p_i\mapsto c p_i$ also sends $z_i$ to $c z_i$, multiplying both the contact derivatives and the stress value by $c^2$ for fixed weights.

By \eqref{eq:equil} the bilinear form of $Q_\omega$ annihilates each field $(Dp_i)_i$ induced by a common linear map $D$. In particular, the value of $Q_\omega$ is independent of the rotation we subtract.

\begin{lemma}[Stress criterion]\label{lem:stress}
If $Q_\omega(v)>0$ for every $v\in\cF(P)\setminus\cR(P)$, then every first-order motion admitting a formal second-order extension is a rotation. The configuration satisfies the growth bound \eqref{eq:growth} at its own scale.
\end{lemma}
\begin{proof}
For any tangent $v$, equilibrium gives
$\sum_{i<j}\omega_{ij} L_{ij}(v)=\sum_i\lambda_i\ip{p_i}{v_i}=0$.
When $v$ is feasible, every summand on the left is nonpositive. Hence every contact with positive weight has zero derivative. Summing \eqref{eq:jet2} over those contacts and eliminating the second coefficients by \eqref{eq:jet1} gives $Q_\omega(v)\le0$.

For a displacement $z$ preserving the lengths, the sphere equations give $2\ip{p_i}{z_i}=-\norm{z_i}^2$. Substitution in \eqref{eq:equil} yields the identity
\begin{equation}\label{eq:exact}
 \sum_{i<j}\omega_{ij}\bigl(\ip{p_i+z_i}{p_j+z_j}-\ip{p_i}{p_j}\bigr)
       = Q_\omega(z).
\end{equation}
Suppose the growth bound fails. Choose $Y_k$ at distance $0<d_k<1/k$ from the orbit with $s(Y_k)-s(P)<d_k^2/k$. Compactness of the orthogonal group lets us rotate each $Y_k$ so that $z_k=Y_k-P$ has norm $d_k$. At this closest representative, the squared distance from $Y_k$ to $\exp(tK)P$ is stationary at $t=0$. Hence $z_k\perp\cR(P)$.

Pass to a subsequence with $z_k/d_k\to v$, where the limit is a unit vector perpendicular to rotations. Divide the length equations and the contact bounds by $d_k$ to obtain $v\in\cF(P)$. Dividing \eqref{eq:exact} by $d_k^2$ and passing to the limit gives $Q_\omega(v)\le0$, a contradiction. The argument includes the case $\cF(P)=\cR(P)$.
\end{proof}

Many of our codes contain a spanning, infinitesimally rigid subcode $B$. After subtracting a rotation we may set the velocities on $B$ equal to zero. In constructing a stress it then suffices to impose equilibrium at the points outside $B$.

\begin{lemma}[Completing a stress]\label{lem:completion}
Let $P$ contain a spanning infinitesimally rigid subcode $B$ with the same maximum inner product. Suppose nonnegative weights on contacts with at least one endpoint outside $B$ satisfy \eqref{eq:equil} at each point outside $B$. Then weights on contacts of $B$ can be chosen nonnegative so that \eqref{eq:equil} holds everywhere. The form on fields vanishing on $B$ is unchanged by the completion.
\end{lemma}
\begin{proof}
Let $\ell$ be the sum of the prescribed weighted contact derivatives evaluated on a tangent field on $B$, extended by zero outside $B$. Then $\ell$ vanishes on rotations of $B$. Indeed, rotating the whole configuration preserves every inner product, and the terms from velocities outside $B$ sum to zero by equilibrium there.

Let $D$ map a tangent field on $B$ to its vector of contact derivatives within $B$. By hypothesis $\{u:Du\le0\}=\cR(B)$. On the tangent space of $B$, Farkas’ lemma identifies the polar of this cone (with nonpositive pairings) with the cone generated by the rows of $D$. Since $-\ell$ vanishes on $\cR(B)$, it is a nonnegative combination of those rows. Take the coefficients as weights. The resulting load at every background point annihilates its tangent space, so it is radial. The terms added to \eqref{eq:stress} vanish on fields zero on $B$.
\end{proof}

The restriction of a feasible field to $B$ is an infinitesimal rotation. Since $B$ spans, this rotation is unique. Subtracting it gives the unique representative that vanishes on $B$. The choice is linear on the span of the feasible cone and rational for rational positions. Indeed, if the columns of $P_0$ are a basis of background positions and those of $V_0$ their velocities, the matrix to subtract is $V_0 P_0^{-1}$.

\begin{remark}\label{rem:spanning}
If $L_{ij}(v)<0$ for even one feasible velocity $v$, then $\omega_{ij}=0$ for every equilibrium stress. This follows from the nonnegativity of the weights in the proof of Lemma~\ref{lem:stress}.
\end{remark}
\section[Three explicit codes]{The Schläfli product and its lifts}\label{sec:product}

Two features of the Schläfli product account for the persistence of the motion space under lifting. First, each of the three codes admits a strictly positive equilibrium stress, so every contact is stationary to first order. Second, the product contains triples of points whose sum is zero. Each triple gives six contacts between adjacent copies of the product. The equations for these contacts force the six motion parameters of the copies to agree.

\subsection{Product structure and contact relations}\label{sec:examples}
Let $T=\{t_0,t_1,t_2\}\subset\R^2$ be a regular triangle inscribed in the unit circle, with vertices in counterclockwise order. In $W=(\R^2)^3$ form the $27$ vectors $u_i$ by taking the three cyclic block shifts of
\[
                \frac1{\sqrt2}(t_p,-t_q,0),\qquad 0\le p,q\le2 .
\]
The Schläfli code $U=\{u_i\}$ and the triangle $T$ give the product code in $H=W\otimes\R^2$
\begin{equation}\label{eq:chainX}
 X=\{x_{ia}=u_i\otimes t_a:0\le i<27,\ 0\le a<3\}\subset H.
\end{equation}
The antipodal lift consists of a homothetic copy of $X$ at height $1/3$ and its antipode,
\begin{equation}\label{eq:chainZ}
 Z=\left\{\pm\left(\frac{\sqrt8}{3}x,\frac13\right):x\in X\right\}\subset H\oplus\R .
\end{equation}
For the hexagonal lift write $z=(u,t)\in Z$ with $u\in H$ and $t=\pm1/3$. We replace $z$ by the three points of $H\oplus\R^2$ given by
\begin{equation}\label{eq:chainY}
 \left(\frac{\sqrt3}{2}u,\frac{\sqrt3}{2}t,\frac12\right),\quad
 \left(\frac{\sqrt3}{2}u,\frac{\sqrt3}{2}t,-\frac12\right),\quad
 \left(\frac{\sqrt3}{2}u,-\sqrt3\,t,0\right).
\end{equation}
Denote the new code by $Y$. The first two points have squared norm $3/4+1/4=1$. For the third, $(3/4)(1-t^2)+3t^2=1$ since $t^2=1/9$.

The third point of each triple lies in an equatorial layer of size $162$. Without the equatorial layer, the two latitudes admit independent rotations. Indeed, for $z,z'\in Z$ and any $R\in SO(13)$, the inner product across the latitudes would still satisfy $\frac34\ip z{Rz'}-\frac14\le\frac12$. Since $Z$ spans, a nonidentity rotation changes some cross inner product.

\begin{figure}[!htbp]
\centering
\includegraphics[width=1\linewidth]{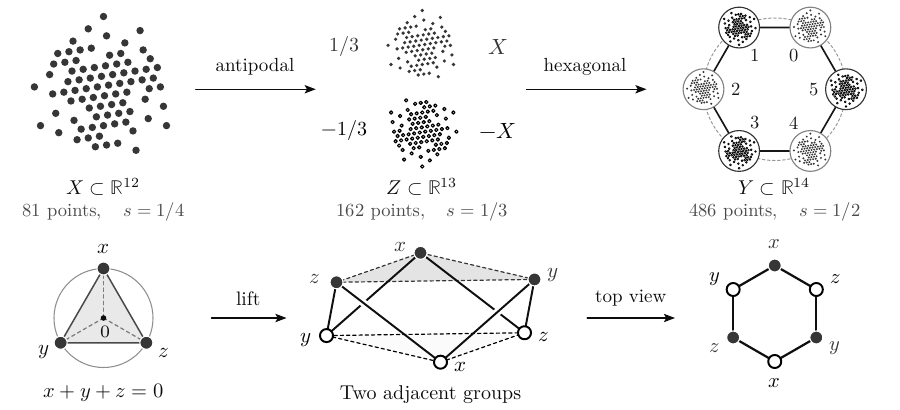}
\caption{The clusters show a common planar projection of $X$ (filled dots) and $-X$ (open dots), rescaled for each code. In $Y$, groups $0,1$ lie on the upper latitude, groups $3,4$ on the lower latitude and groups $2,5$ on the equator. Below, the six solid segments between adjacent groups arise from the three edges of a triangle in $\Gamma$, each taken in both orientations. The letters refer to the original points of $X$.}\label{fig:hexlift}\label{fig:cross}
\end{figure}

The projection onto the last two coordinates is the hexagon at the upper right of Figure~\ref{fig:hexlift}. To index the six copies of $X$ in $Y$, define
\[
 w_j=\bigl(\cos((j+1)\pi/3),\sin((j+1)\pi/3)\bigr),\qquad
 \epsilon_j=(-1)^j \qquad (j\in\Z/6\Z).
\]
Then
\begin{equation}\label{eq:hexpoints}
      Y=\{p_{j,x}=(r\epsilon_j x,\sigma w_j):x\in X,\ j\in\Z/6\Z\},
      \qquad r=\sqrt{2/3},\quad \sigma=1/\sqrt3 .
\end{equation}
The points with a fixed $j$ form a \emph{group}. We can use the same notation for $Z$, taking two groups with $w_0=1$, $w_1=-1$, signs $+,-$ and $(r,\sigma)=(\sqrt8/3,1/3)$. The two groups in $Z$ are adjacent. In $Y$ two groups are adjacent when their indices are consecutive on the hexagon.

Since $X$ is centred and spans $H$, each group spans $H\oplus\R w_j$. Thus $Z$ and $Y$ span their ambient spaces. Both are antipodal. In $Y$ the antipode of $p_{j,x}$ is $p_{j+3,x}$.

The contact counts and equilibrium equations use three moments of the Schläfli code. From the triangle identities we obtain
\begin{equation}\label{eq:frame}
        \sum_i u_i=0,\qquad \sum_i u_i u_i^\transpose=\frac92 I_W,\qquad \sum_i u_i^{\otimes3}=0 .
\end{equation}
Indeed, $\sum_a t_a=0$ cancels the mixed blocks. Each block occurs in two shifts, and $\sum_a t_at_a^\transpose=(3/2)I_2$. In the cubic sum each single block occurs once with each sign, so these terms cancel as well.

Write $i\sim k$ when $\ip{u_i}{u_k}=-1/2$ and $i\approx k$ when $\ip{u_i}{u_k}=1/4$. These are the only possibilities for distinct points. To count the ten neighbours under $\sim$, take the four choices in the same shift with both indices different, then the three in each of the two other shifts agreeing on the common block index.

Every pair $i\sim k$ lies in a unique triple $\{i,k,l\}$ with $u_i+u_k+u_l=0$. For vectors in the same cyclic shift this follows from the triangle identity in both blocks. In distinct shifts the common block cancels. Uniqueness follows from $u_l=-u_i-u_k$, which is also forced by the three pairwise inner products $-1/2$.

The ten neighbours of $i$ under $\sim$ span $W$. Indeed, the triples through $i$ partition them into five pairs. Between different pairs the inner product must be $1/4$, by uniqueness of the third vertex. The five differences within pairs are nonzero, mutually orthogonal and perpendicular to $u_i$. Together with the common pair sum $-u_i$ they form a basis. Summing the pairs gives $\sum_{k\sim i}u_k=-5u_i$, and centring gives $\sum_{k\approx i}u_k=4u_i$.

The graph of $\sim$ is connected. Within one shift, a common neighbour can be chosen by avoiding both given indices in each position. Edges between shifts then connect the whole graph.

In the product $X$ the distinct off-diagonal inner products are $1/4,-1/8,-1/2$. The largest gives the two contact types $A,B$ of Table~\ref{tab:chain}. Let $\Gamma$ be the graph on $X$ whose edges are the pairs of types $C$ and $D$, with inner product $-1/2$. It is connected because its three copies of the graph of $\sim$ are joined by a triangle at each fixed $i$. Every edge lies in a triangle $x+y+z=0$ of its own type.

In the positive group of $Z$ the inner products are $(8\ip xy+1)/9$, with signs reversed on taking one antipode. In $Y$ the inner product is
\[
       \tfrac23\epsilon_j\epsilon_\ell\ip xy+\tfrac13\cos((j-\ell)\pi/3).
\]
The maxima are therefore $1/3$ and $1/2$, respectively. Within one group, contacts in both lifts have types $A,B$. Between adjacent groups they have types $C,D$, as illustrated in the lower row of Figure~\ref{fig:cross}. In $Y$ two groups at cyclic distance two touch exactly at equal $x$, while opposite groups never touch.

\begin{table}[htbp]
\centering
\begin{tabular}{@{}clccc@{}}
\toprule
Type & Condition on $x_{ia},x_{kb}$ & $X$ & $Z$ & $Y$\\
\midrule
$A$ & $a=b,\ i\approx k$ & $(16,4)$ & $(16,4,16)$ & $(16,4,16)$\\
$B$ & $a\ne b,\ i\sim k$ & $(20,5)$ & $(20,5,20)$ & $(20,5,20)$\\
$C$ & $a=b,\ i\sim k$ & --- & $(10,5,-10)$ & $(20,10,10)$\\
$D$ & $a\ne b,\ i=k$ & --- & $(2,1,-2)$ & $(4,2,2)$\\
$E$ & $a=b,\ i=k$ & --- & --- & $(2,2,-1)$\\
\midrule
& Weights in order & $(6,1)$ & $(11,1,1,44)$ & $(16,1,1,1,69)$\\
& Multiplier $\lambda$ & $29$ & $98$ & $219$\\
\bottomrule
\end{tabular}
\caption{The entries for a contact type give its degree followed by the multipliers of the horizontal and, when present, vertical components in the sum of the neighbours. Type $E$ occurs between groups at cyclic distance two.}\label{tab:chain}
\end{table}

For example, consider class $C$ in $Y$. Each adjacent group contributes ten neighbours. After the sign reversal, the horizontal components from the two groups together sum to ten times the original horizontal component. The last two coordinates give the same factor because $w_{j-1}+w_{j+1}=w_j$. Applying the two neighbour sums and the triangle identities in this way gives all the entries of Table~\ref{tab:chain}.

The weights in Table~\ref{tab:chain} give the same horizontal and vertical multipliers and hence satisfy \eqref{eq:equil}. Since every weight is positive, the proof of Lemma~\ref{lem:stress} shows that every feasible velocity preserves all contacts to first order.

\subsection{The motion space of a single copy}\label{sec:singlecopy}
The projection onto $H$ of a velocity tangent to the larger sphere need not be tangent to the sphere in $H$. We therefore solve the Euclidean distance equations on the $81$ points first, allowing translations. Let $J$ be the positive quarter-turn in the triangle plane and define
\begin{equation}\label{eq:reflect}
 H_i=I_W-2u_i u_i^\transpose,\qquad
 F_h(x_{ia})=H_i h\otimes Jt_a\qquad(h\in W).
\end{equation}

\begin{lemma}\label{lem:onecopy}
A field $z:X\to H$ satisfies
\[
 \ip{z_x-z_y}{x-y}=0\qquad(\ip xy=1/4)
\]
if and only if it has the unique form
\begin{equation}\label{eq:onecopy}
                   z_x=d+Kx+F_h(x),\qquad d\in H,\ K\in\so(H),\ h\in W.
\end{equation}
\end{lemma}
\begin{proof}
\emph{Distances within a copy of the Schläfli code.} Fix $a$. Project $z_{x_{ia}}$ onto $W\otimes t_a$ and identify the projection with $q_i\in W$. Write $D_{ik}=\ip{q_i-q_k}{u_i-u_k}$ for the first variation of half the squared distance. It vanishes on $\approx$. We show that it vanishes also on the other pairs. For a triple $L$ through $i$ put $S_{iL}=\sum_{k\in L}D_{ik}$ and $T_L=\sum_{k\in L}\ip{q_k}{u_k}$. For distinct triples $L,M$ through $i$ we have
\[
 S_{iL}+S_{iM}=\sum_{k\in L,\,l\in M}D_{kl}=3T_L+3T_M .
\]
The first equality uses the $\approx$ relation between the two opposite pairs. The second uses the zero sums of the triples. Comparing three of the five triples through $i$ gives $S_{iL}=3T_L$. Now sum over $i\in L$. Since $\sum_{i,k\in L}D_{ik}=6T_L$, we obtain $6T_L=9T_L$, whence $S_{iL}=0$. The three edge values in a triple have pairwise sums zero, so every $D_{ik}$ vanishes.

Thus $q_i=K_a u_i+d_a$ with $K_a$ skew. To see this directly, choose an affine basis among the $u_i$, possible by \eqref{eq:frame}. Polarizing the distance equations on its differences shows that the linear part of the affine interpolant is skew. At any remaining point the interpolation error is orthogonal to all those differences and hence zero.

\emph{Removing the Euclidean motions.} We can realize all three projected rotations by a single rotation of the product space. Indeed, the three matrices $t_at_a^\transpose$ form a basis of $\Sym(2)$, since their trace Gram matrix has diagonal $1$ and off-diagonal $1/4$. Using the trace-dual basis $P_a$, the skew map $\sum_a K_a\otimes P_a$ has precisely the required projections. After subtracting it we can write
\[
 z_{x_{ia}}=d_a\otimes t_a+b_{ia}\otimes Jt_a .
\]
For $i\sim k$ and $a\ne b$ the type $B$ equation becomes, with $\theta_{ab}=\ip{Jt_a}{t_b}$,
\[
 \theta_{ab}\bigl(\ip{b_{ia}}{u_k}-\ip{b_{kb}}{u_i}\bigr)
 =\ip{d_a+\tfrac12d_b}{u_i}+\ip{d_b+\tfrac12d_a}{u_k}.
\]
Take $b=a+1$ modulo three and sum over $a$. The left side changes sign on interchanging $i,k$, whereas the right side is $\tfrac32\ip{\sum_a d_a}{u_i+u_k}$. Since every $-u_l$ occurs as $u_i+u_k$, we have $\sum_a d_a=0$. The translation $d=\tfrac23\sum_a d_a\otimes t_a$ now has the required projections.

\emph{The transverse equations.} Subtract $d$ and denote the remaining transverse coefficients by $b_{ia}$. They satisfy $\ip{b_{ia}}{u_k}=\ip{b_{kb}}{u_i}$ for $i\sim k$, $a\ne b$. Compare two choices of $a$ with the third index $b$ fixed. Since the neighbours of $i$ span $W$, the vector $b_{ia}$ is independent of $a$. Thus
\begin{equation}\label{eq:transverse}
               \ip{b_i}{u_k}=\ip{b_k}{u_i} \qquad (i\sim k).
\end{equation}
These $135$ equations are independent. A dependence would give coefficients $c_{ik}=-c_{ki}$ with $\sum_{k\sim i}c_{ik}u_k=0$ for each $i$. Pairing with $u_k-u_l$ for a triple $\{i,k,l\}$ gives $c_{ik}=c_{il}$. Cycling around the triple yields $c_{ik}=0$.

The solution space therefore has dimension $27\cdot6-135=27$. Symmetric endomorphisms of $W$ account for twenty-one dimensions. The other six arise by reflecting a common vector in the hyperplanes perpendicular to the $u_i$. More precisely, the solutions are
\begin{equation}\label{eq:generalb}
 b_i=Su_i+H_i h,\qquad S\in\Sym(W),\quad h\in W .
\end{equation}
The symmetric terms give rotations $S\otimes J$. The reflections solve \eqref{eq:transverse} since $H_i u_k=u_i+u_k$ for $i\sim k$. The families are independent because $\sum_i H_i=18I_W$ whereas $\sum_i Su_i=0$. Together these two families account for all 27 dimensions of the solution space.

To see uniqueness, suppose the field in \eqref{eq:onecopy} vanishes. Summing over $X$ gives $d=0$, since $X$ is centred and $\sum_x F_h(x)=0$. Summing over $i$ at fixed $a$ then gives $18h\otimes Jt_a=0$, so $h=0$. Finally, $X$ spans $H$, hence $K=0$.
\end{proof}

For $X$ itself, each $F_h(x)$ is perpendicular to $x$. Tangency in \eqref{eq:onecopy} therefore eliminates the translation, leaving precisely the six parameters $h$ modulo rotations. In a lift the corresponding parameters are initially defined separately on each group.

\subsection{Compatibility between adjacent copies}\label{sec:triangle_sync}
The compatibility equations are determined by the triangles in Figure~\ref{fig:cross}. Write $G(x)=Kx+F_h(x)$ with $K\in\so(H)$. On every edge of $\Gamma$,
\begin{equation}\label{eq:triangleanti}
               \ip{G(x)}y=-\ip{G(y)}x .
\end{equation}
For $F_h$ both sides vanish in type $C$. In type $D$ use $H_i u_i=-u_i$ and $\theta_{ab}=-\theta_{ba}$.

\begin{lemma}\label{lem:synchronise}
Suppose $\mu,\nu:X\to\R$ satisfy
\begin{equation}\label{eq:sync}
              \mu_x-\nu_y=\ip{G(x)}y
            \qquad\text{whenever }\ip xy=-1/2 .
\end{equation}
Then $K=0$, $h=0$ and $\mu,\nu$ are the same constant.
\end{lemma}
\begin{proof}
Adding the equations for the two orientations of an edge gives $\mu_x-\nu_x=-(\mu_y-\nu_y)$. Since each vertex lies on a triangle, $\mu_x=\nu_x$ for all $x$.

Now sum \eqref{eq:sync} around $x+y+z=0$. The left side telescopes. On the right the three contributions from $K$ agree by skew symmetry and the zero sum. Those from $F_h$ vanish in type $C$. They are the same multiple of $\theta_{ab}$ around a type $D$ triangle with a consistent cyclic orientation. Thus three equal terms sum to zero, and each right side vanishes. Connectivity of $\Gamma$ gives constancy.

For fixed $a$, the type $C$ equations and the spanning property of the neighbours of $u_i$ show that $K$ has zero compression to $W\otimes t_a$. Thus $K=S\otimes J$ for some symmetric $S$. Indeed, the three matrices $t_at_a^\transpose$ span $\Sym(2)$, so the two diagonal blocks of $K$ vanish and its two off-diagonal blocks sum to zero. Skew symmetry gives the assertion.

Put $b_i=Su_i+H_i h$. The type $D$ equations now give $\ip{b_i}{u_i}=0$. On any triple of $U$ the three edge values $\ip{b_i}{u_k}=\ip{b_k}{u_i}$ have pairwise sums zero. They therefore all vanish. The neighbours of each $i$ span $W$, so $b_i=0$. Summing yields $18h=0$, and then $S=0$.
\end{proof}

We apply the preceding lemma to the difference between the parameters of adjacent groups. First project the velocities onto $H$. The endpoints of a contact within a group have identical last coordinates, so only their horizontal velocities enter the derivative of their squared distance. By Lemma~\ref{lem:onecopy} these velocities are
\begin{equation}\label{eq:horizontal}
        v^H_{j,x}=d_j+\epsilon_j G_j(x),\qquad
        G_j(x)=K_jx+F_{h_j}(x).
\end{equation}
We shall show that $K_j$ and $h_j$ are independent of $j$. Conversely, for any common parameter $h$, the field
\begin{equation}\label{eq:liftmotion}
            v_{j,x}(h)=(\epsilon_j F_h(x),0)
\end{equation}
is tangent and preserves all contacts to first order. For $A,B$ this follows from Lemma~\ref{lem:onecopy}, for $C,D$ from \eqref{eq:triangleanti}, and for $E$ from $\ip{F_h(x)}x=0$.

\emph{The antipodal lift.}
Use subscripts $+$ and $-$ for the two signs in \eqref{eq:chainZ}. Tangency at $\pm(rx,\sigma)$ makes the last velocity coordinate $-(r/\sigma)\ip{d_\pm}x$. Substitution in a contact between $(rx,\sigma)$ and $(-ry,-\sigma)$ gives
\[
    \ip{d_++d_-}{x-y}=\ip{G_+(x)-G_-(x)}y .
\]
Lemma~\ref{lem:synchronise}, with $\mu_x=\nu_x=\ip{d_++d_-}x$, gives $K_+=K_-$ and $h_+=h_-$. Since $\ip{d_++d_-}x$ is constant on the affinely spanning set $X$, we get $d_++d_-=0$. These translations and the corresponding last coordinates are the rotation
\[
      (u,t)\longmapsto \bigl(t d_+/\sigma,-\ip{d_+}u/\sigma\bigr).
\]
The common $K_j$ contributes the horizontal rotation $K_j/r$. This proves that \eqref{eq:liftmotion} gives all classes for $Z$.

\emph{The hexagonal lift.}
Fix two adjacent groups $j,k=j+1$. Since $w_j,w_k$ are independent there is a linear map $L:\R^2\to H$ with $L(\sigma w_j)=d_j$ and $L(\sigma w_k)=d_k$. For this pair of groups subtract the rotation
\[
                 (u,t)\longmapsto (Lt,-L^\transpose u).
\]
The remaining horizontal velocities are orthogonal to $x$. Tangency makes the remaining planar components $\mu_x Jw_j$ and $\nu_y Jw_k$, where $J$ also denotes the positive quarter-turn in the last plane. The cross contacts give
\[
 \sigma\sin(\pi/3)(\mu_x-\nu_y)
       =r\ip{G_j(x)-G_k(x)}y\qquad (\ip xy=-1/2).
\]
Multiplying $\mu_x$ and $\nu_y$ by $\sigma\sin(\pi/3)/r$ puts this equation in the form \eqref{eq:sync} for $G=G_j-G_k$. Lemma~\ref{lem:synchronise} gives $K_j=K_k$ and $h_j=h_k$. The planar coefficients have a common constant value and thus give a planar rotation.

Connectivity of the hexagon makes $K_j$ and $h_j$ independent of $j$. After subtracting the common horizontal rotation and the field \eqref{eq:liftmotion}, the remainder agrees with an ambient rotation on each adjacent pair. Consecutive pairs share a group spanning a hyperplane. The difference of their skew maps vanishes on this hyperplane, so its rank is at most one. A skew map has even rank, and hence the two rotations agree. This gives a single rotation on $Y$.

\subsection{Restriction to a latitude and the quotient norm}
For either lift write the upper latitude as $(a q,b)$, indexed by $q$ in the preceding code $P$. Here $P=X$ and $(a,b)=(\sqrt8/3,1/3)$ for $Z$, while $P=Z$ and $(a,b)=(\sqrt3/2,1/2)$ for $Y$. Let $\pi$ drop the last coordinate. For a velocity field $v$ define
\begin{equation}\label{eq:descent}
    (\mathcal D v)_q=\pi v_{(a q,b)}-
                 \frac1{|P|}\sum_{q'\in P}\pi v_{(a q',b)} .
\end{equation}
We recover positions by dividing their projections by $a$. For velocities the centred projection \eqref{eq:descent} alone preserves the quotient norm \eqref{eq:rms}.

A rotation projects to $aKq+bc$ with $K$ skew and $c$ constant. Since $P$ is centred, \eqref{eq:descent} removes $bc$ and leaves a rotation. The representatives in \eqref{eq:liftmotion} already have mean-zero projections. They therefore descend to the preceding representatives with the same $h$. The maps on classes are well defined and onto. The classification above and uniqueness in Lemma~\ref{lem:onecopy} give injectivity.

These representatives attain the minimum in \eqref{eq:rms} because they are orthogonal to all infinitesimal rotations. The first and third moments in \eqref{eq:frame} give
\[
 \sum_i (H_i h)u_i^\transpose
 =h\Bigl(\sum_i u_i\Bigr)^\transpose
     -2\sum_i\ip{u_i}h u_i u_i^\transpose=0 .
\]
Tensoring with $(Jt_a)t_a^\transpose$ and summing over $a$ gives $\sum_{x\in X}F_h(x)x^\transpose=0$. In each group of either lift the horizontal block of the corresponding sum is a scalar multiple of this matrix. The remaining blocks vanish since $\sum_x F_h(x)=0$ and the final velocity coordinates are zero. Thus $\sum_{p\in P}v_p(h)p^\transpose=0$ for all three codes $P$. Every point has speed $\norm h$, since the $H_i$ are reflections. Hence the minimum in \eqref{eq:rms} is attained at $K=0$ and
\begin{equation}\label{eq:chainmetric}
           \norm{[v(h)]}_P=\norm h \qquad(P=X,Z,Y).
\end{equation}
As \eqref{eq:descent} preserves $h$, the two maps are isometries.

\subsection{Stress forms and quantitative rigidity}
We evaluate the quadratic form of the stress in Table~\ref{tab:chain} on the motion spaces just determined. Write $v(h)$ for $F_h$ on $X$ and for \eqref{eq:liftmotion} on either lift. Put $m=\norm h^2$. For $\alpha_i=\langle u_i,h\rangle$, take the uniform average over ordered pairs $(i,k)$ with $\langle u_i,u_k\rangle=c$, for either choice of $c$. The means of $\alpha_i^2,\alpha_k^2$ are $m/6$, and the mean of $\alpha_i\alpha_k$ is $cm/6$, by \eqref{eq:frame} and the neighbour sums. Consequently
\[
 \ip{H_i h}{H_k h}=m-2\alpha_i^2-2\alpha_k^2+4c\alpha_i\alpha_k
 \quad\text{has mean}\quad \tfrac{1+2c^2}{3}m.
\]
The triangle factors and the signs of the groups give the following mean velocity inner products for the five contact types.
\[
       A:\ \tfrac38m,\quad B:\ -\tfrac14m,\quad C:\ -\tfrac12m,
       \quad D:\ \tfrac12m,\quad E:\ m.
\]
For later use, let $Q_A,Q_B$ denote \eqref{eq:stress} for unit weight on the indicated contact type in $X$ and zero on the other. With $\norm v^2=\sum_p\norm{v_p}^2$, the respective multipliers $4,5$ give
\begin{equation}\label{eq:productstress}
 Q_A(v(h))=\norm{v(h)}^2,\qquad Q_B(v(h))=-5\norm{v(h)}^2 .
\end{equation}

\begin{figure}[!htbp]
\centering
\includegraphics[width=1\linewidth]{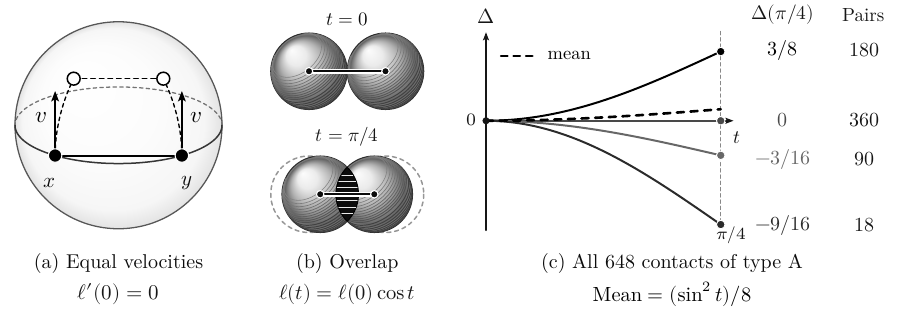}
\caption{In (a) and (b), $u_i,u_k\perp h$ give equal initial velocities. For $0\le t\le\pi/4$ the distance between the centres is \mbox{$\ell(t)=\|x(t)-y(t)\|=\ell(0)\cos t$}. Thus balls of radius $\ell(0)/2$ overlap for $0<t\le\pi/4$. In (c) the dashed curve is the mean over all type $A$ contacts. For the counts, put $\alpha_i=\ip{u_i}h$. The block formula gives six vertices of each sign with $\alpha_i=\pm\sqrt{3/8}$ and fifteen with $\alpha_i=0$. Each set of six forms a clique under $\approx$. Since $\sum_{k\approx i}\alpha_k=4\alpha_i$, each vertex with $\alpha_i\ne0$ has one neighbour of opposite sign and ten with $\alpha_k=0$. Apply \eqref{eq:reflect} for each of the three triangle indices.}\label{fig:trial}
\end{figure}

In Figure~\ref{fig:trial}, $t_0=(1,0)$ and $h=e_6\in W$. Along $x(t)=x\cos t+F_h(x)\sin t$, first-order stationarity gives the change at each type $A$ contact as
\[
 \Delta_{xy}(t)=\ip{x(t)}{y(t)}-\tfrac14
 =\bigl(\ip{F_h(x)}{F_h(y)}-\tfrac14\bigr)\sin^2 t .
\]
The mean change is $\tfrac18\sin^2 t$. A different second-order correction on the sphere may alter the individual changes, but by \eqref{eq:exact} and \eqref{eq:productstress} the quadratic coefficient of the mean remains $Q_A(F_h)/648=81/648$.

For $h\ne0$, the contributions to $2Q_{\omega_P}(v(h))/(|P|m)$ from the contact types in Table~\ref{tab:chain} and the multiplier term are as follows.
\[
 \begin{array}{ll}
 X:&6\cdot6-5-29=2,\\
 Z:&11\cdot6-5-5+44-98=2,\\
 Y:&16\cdot6-5-10+2+69\cdot2-219=2.
 \end{array}
\]
In particular,
\begin{equation}\label{eq:chainstress}
        Q_{\omega_P}(v(h))=\norm{v(h)}^2=|P|\norm h^2
           \qquad(P=X,Z,Y).
\end{equation}
It follows that $Q_{\omega_P}(v)=|P|\norm{[v]}_P^2$ for every feasible $v$. Lemma~\ref{lem:stress} now gives jamming, \eqref{eq:growth} and the obstruction to every nontrivial second-order extension. This proves Theorem~\ref{thm:81}.

For $P=X,Z,Y$ let $U$ be a labelled configuration of the same size on the same unit sphere and put $d=\dist(U,O(n)P)$ in the product Euclidean norm. We obtain explicit lower bounds by choosing a stress of smaller total weight. In the notation of Table~\ref{tab:chain}, write $A$ for unit weight on type $A$ and zero elsewhere, and similarly for $D,E$. Let $W$ be the total weight, counting each edge once.
\[
\begin{array}{c|ccrrc}
P & \text{stress }\eta & \lambda & \text{weighted degree} & W & 1/(2W)\\ \hline
 X & A     &4  &16&648   &1/1296\\
 Z & A+4D  &8  &24&1944  &1/3888\\
 Y & A+4E  &12 &24&5832  &1/11664
\end{array}
\]
On $Z$ the horizontal and vertical multipliers are $4+4\cdot1$ and $16-4\cdot2$. On $Y$ they are $4+4\cdot2$ and $16-4\cdot1$. Thus the stresses are in equilibrium. Using the means above, the three values of $2Q_\eta(v(h))/(|P|m)$ for $m>0$ are
\[
               6-4,\qquad 6+4-8,\qquad 6+8-12 .
\]
Each expression equals two. Hence $Q_\eta(v)=\norm v^2$ for every feasible $v$ perpendicular to rotations. The description of the feasible fields here relies on the strictly positive stress of Table~\ref{tab:chain}. The stress $\eta$ alone does not force all contacts to be stationary.

We claim that
\[
   \liminf_{d\to0^+}\frac{s(U)-s(P)}{d^2}\ \ge\ \frac1W .
\]
Otherwise take a sequence with $d\to0^+$ and ratio bounded above by some $c<1/W$. As in Lemma~\ref{lem:stress}, align each $U$ with $P$ to minimize the distance and pass to a subsequence along which $(U-P)/d$ tends to a unit feasible velocity perpendicular to rotations. But \eqref{eq:exact} gives
\[
 Q_\eta\bigl((U-P)/d\bigr)\le W\,\frac{s(U)-s(P)}{d^2}\le Wc<1 ,
\]
contradicting continuity. Consequently \eqref{eq:growth} holds locally for every $0<\gamma<1/W$. Taking $\gamma=1/(2W)$ as in the last column, we obtain for sufficiently small $d$
\[
 s(U)\ \ge\
 \begin{cases}
  1/4+d^2/1296  & (P=X),\\
  1/3+d^2/3888  & (P=Z),\\
  1/2+d^2/11664 & (P=Y).
 \end{cases}
\]
The argument gives no explicit radius for the neighbourhood, which may depend on $\gamma$. In each case the exponent is sharp. Normalize $P+tv$ pointwise for a nonrotational velocity $v$ from Theorem~\ref{thm:81}. The contact inner products change by $O(t^2)$, whereas the distance to the orbit is of order $t$. Thus in the notation of Section~\ref{sec:higher} all three codes have first forbidden order and growth exponent equal to two.

For the two lifts we can also add points while preserving the motion space modulo rotations.

\begin{corollary}[Adding poles]\label{cor:liftpoles}
One may add either or both poles $\pm\e_{13}$ to $Z$. To $Y$ one may add any subset of the six points
\[
                  n_j=\bigl(0,(w_j+w_{j+1})/\sqrt3\bigr),
                  \qquad j\in\Z/6\Z .
\]
Each enlarged code is jammed and has the original maximum inner product. Restriction to the original points induces a linear isomorphism of the motion spaces modulo rotations. In particular there are such kissing configurations in $\R^{14}$ of every size from $486$ through $492$.
\end{corollary}
\begin{proof}
The new points for $Y$ form a regular hexagon. Each $n_j$ touches precisely groups $j,j+1$ of the old code. Projecting these neighbours onto $n_j^\perp$ and normalizing gives $Z$, first for $n_0=\e_{14}$ and then for all $j$ by cycling the groups and negating the horizontal component. For a pole of $Z$ the corresponding projection gives a copy of $X$. In both cases the projections sum to zero and span the tangent space of the pole.

Extend \eqref{eq:liftmotion} by zero at the new points. Conversely, after subtracting a rotation, the velocities of the old points have this form. The velocity of each pole has nonpositive inner product with all its projected neighbours. It must therefore vanish. A nearby feasible configuration can first be aligned on the jammed old code. If a pole could then move, a limit of normalized displacements would give a nonzero tangent vector satisfying the same inequalities. Finally any second-order extension restricts to one on the old code.
\end{proof}

\section[Polynomial blocks and rigidity]{A rigid background from polynomial interpolation}\label{sec:sign}

In the derivative $L_{ij}(v)$, only the components of $v_i$ on the support of $x_j$ contribute to $\ip{v_i}{x_j}$. We use this fact to restrict the velocities of certain points, called \emph{local points}, to prescribed coordinate subspaces. The other points form a spanning, infinitesimally rigid subcode, the \emph{background}. Subtracting its unique infinitesimal rotation leaves a field that vanishes on the background. The remaining contact inequalities restrict the velocities of the local points, and their coefficients also enter the equilibrium equations.

\subsection{The required properties}\label{sec:pin}

The supports of the background points are graphs of polynomials of degree at most $k$. Interpolation gives contacts on prescribed sets of $k$ sites, but no graph contains two sites of the same colour. To prove rigidity we first show that the rotations on individual supports agree on pairs of sites of different colours. Contacts between supports then determine the missing entries of the skew matrix. We need both conclusions after removing all blocks that would constrain the prescribed free coordinates.

Before normalization each point has $q$ entries equal to $\pm1$ and all other entries zero. The contact inner product is $k$, so the normalized maximum is $s=k/q$. A block consists of $q$ coordinates. Write $a$ for the number of sign patterns on a block. We extend each pattern by zero outside the block. The parameters are
\begin{equation}\label{eq:param}
\begin{array}{c|ccc}
s&q&k&a\\ \hline
1/4&16&4&256\\
1/3&6&2&32\\
1/2&8&4&128 .
\end{array}
\end{equation}
Let $R$ be the set of $r$ \emph{reserved} coordinates. It contains the support $S_P$ and the set $F_P$ of free coordinates of each local point $P$, with $F_P\cap S_P=\varnothing$. Assign each element of $R$ one of $q$ colours. A set is \emph{transversal} if its elements have distinct colours. We call a set $B$ of coordinates \emph{compatible} if, for every local point $P$,
\begin{equation}\label{eq:field-filter}
 |B\cap S_P|\le k,\qquad |B\cap S_P|=k\ \Longrightarrow\ B\cap F_P=\varnothing .
\end{equation}

\begin{proposition}[Polynomial background]\label{prop:field-frame}
Assume each local point has $q$ signed entries on a transversal support and the following condition holds. For every $P$ and every $u\in R\setminus(S_P\cup F_P)$ there exists a $k$-set $T\subset S_P$ missing the colour of $u$ for which $T\cup\{u\}$ is compatible. In deterministic polynomial time one can embed the reserved coordinates into $n=qp$ coordinates, for a prime $p=O((r+1)^{k+2})$, and construct on compatible blocks a spanning infinitesimally rigid background with at most $ap^{k+1}$ points. It has maximum inner product $k$ and the following properties.
\begin{enumerate}
\item For each $P$, tangency and the contact inequalities with the fixed background are equivalent to $\supp v_P\subseteq F_P$.
\item For every $k$-set $T\subset S_P$, the restriction $P|_T$ extended by zero is the mean of matching contact neighbours on a single block.
\item Every contact of a background word with $P$ meets $S_P$ in exactly $k$ positions with matching signs and misses $F_P$.
\end{enumerate}
The blocks are independent of the local signs. For fixed local data any sufficiently large prime can be used, and the background then has $ap^{k+1}+O_R(1)$ points.
\end{proposition}

Part~\textup{(i)} restricts each velocity to its prescribed coordinates. The averages in part~\textup{(ii)} supply the forces needed for equilibrium. By part~\textup{(iii)}, the free coordinates make no contribution to inner products with contacting background points along the arcs of Section~\ref{sec:classification}.

To meet the hypothesis of Proposition~\ref{prop:field-frame}, it suffices to choose $T$ so that $T\not\subseteq S_Q\cup F_Q$ whenever $(S_Q,F_Q)\ne(S_P,F_P)$. Indeed, a violation of \eqref{eq:field-filter} on a $(k+1)$-set requires the entire set to lie in $S_Q\cup F_Q$. Alternatively, it suffices that $|T\cap S_Q|\le k-2$ for every $Q$ with different data. We call such sets $T$ guards.

\subsection{The sign words on a block}
For $q=6,8$ use all words with product of signs $+1$. Distinct words disagree in at least two signs. Contact occurs at distance two in the Hamming metric. After prescribing $k=q-4$ signs, the four remaining signs have fixed product, zero mean and identity second moment. In particular the tails span their four coordinates.

\begin{lemma}\label{lem:evenblock}
On either even sign code, all infinitesimal motions within the coordinate space of the block are rotations.
\end{lemma}
\begin{proof}
The sum of the neighbours at each word is radial by symmetry, so summing the contact inequalities gives equality on every edge. Write $a_i(\sigma)=\sigma_i v_\sigma(i)$. Tangency gives $\sum_i a_i=0$, and $a_i+a_j$ changes sign under the flip of $i,j$ by the contact equation. Expand in the characters $\chi_A=\prod_{i\in A}\sigma_i$, with one representative per complementary pair. These characters form a basis by orthogonality and counting. For any fixed character its coefficients $c_i$ satisfy $\sum_i c_i=0$ and $c_i+c_j=0$ whenever $i,j$ are both in $A$ or both outside. The coefficients in a class of size at least three all vanish. Since the sum of the coefficients is zero, a singleton also contributes nothing. The only remaining possibility is a pair of opposite coefficients in a class of size two, which gives a coordinate rotation.
\end{proof}

\emph{Sixteen positions.} We use the $256$ sign vectors of the binary Nordstrom--Robinson code \cite{NR}. Adjoining the thirty-two signed coordinate vectors to its normalized sign representation gives the $288$-point Nordstrom--Robinson spherical code in the terminology of \cite[Section~1.2]{CDL}. For the sign vectors alone we need both infinitesimal rigidity and a description of the fibres obtained by fixing four signs.

Index the sixteen coordinates by $z\in\F_2^4$. List the quadratic monomials $q(z)=(z_i z_j)_{i<j}$ in lexicographic order and take $\mathcal C$ to consist of
\[
 \texttt{000000},\ \texttt{001100},\ \texttt{010110},\ \texttt{011011},\
 \texttt{100111},\ \texttt{101001},\ \texttt{110101},\ \texttt{111010}.
\]
The unnormalized sign code $\cS$ consists of the words
\begin{equation}\label{eq:sign}
     \sigma(z)=(-1)^{c\cdot q(z)+b\cdot z+a},
     \qquad c\in\mathcal C,\quad b\in\F_2^4,\quad a\in\F_2 .
\end{equation}

When two blocks meet in four positions, matching the signs on their intersection prescribes four entries of a word. We therefore need the mean and span of the remaining coordinates conditional on those signs.
\begin{lemma}\label{lem:oa}
The sign code $\cS$ has the following properties.
\begin{enumerate}
\item After division by four, $\cS$ consists of eight orthonormal bases and their negatives. Between different bases all inner products have absolute value $1/4$.
\item Every specification of five signs is attained exactly eight times.
\item After four signs are specified, the sixteen tails on the other twelve coordinates have mean zero and span $\R^{12}$.
\end{enumerate}
\end{lemma}
\begin{proof}
\emph{Angles.} For a fixed $c$ take $a=0$. Character orthogonality gives one orthonormal basis after normalization. To compare two bases, for $w\in\F_2^6$ set $P(w)=w_1w_6+w_2w_5+w_3w_4$. Substituting the seven nonzero displayed words gives $P=1$ on each and the matrix $J_7+I_7$ for the pairings $P(c+c')+P(c)+P(c')$, where $J_7$ is the all-ones matrix over $\F_2$. Thus $P(c+c')=1$ for distinct words.

The polar form of $w\cdot q$ has alternating matrix with upper triangular entries $w$ and determinant $P(w)^2$. It is therefore nonsingular for $w=c+c'$. Given a linear form $l$, write $g(z)=w\cdot q(z)+l(z)$. Squaring the character sum gives
\[
 \left(\sum_z(-1)^{g(z)}\right)^2
       =\sum_h\sum_z(-1)^{g(z+h)+g(z)}=16 ,
\]
since only $h=0$ gives a constant exponent in $z$. This proves (i).

\emph{Five prescribed signs.} Start with the $128$ unnormalized representatives with $a=0$. Form a matrix $Z$ with one column for each of the $120$ pairwise coordinate products. The entry of $ZZ^\transpose$ at $\sigma,\tau$ is $(\ip{\sigma}{\tau}^2-16)/2$. Thus we have eight diagonal blocks $128I_{16}-8J_{16}$ and zero off the blocks. The rank is $120$ and every nonzero eigenvalue is $128$, so $Z^\transpose Z=128I_{120}$.

Orthogonality of these columns makes the sum of any product of four distinct signs zero. For two signs use column orthogonality within each basis. Including the negative words cancels every odd product. For a five-set $D$ it follows that the sum over $\sigma$ of $2^{-5}\prod_{i\in D}(1+t_i\sigma_i)$ is eight for every pattern $t$. This proves (ii).

\emph{Twelve remaining coordinates.} Part (ii) gives sixteen tails of mean zero. To prove the additional spanning assertion, consider their Gram matrix. Its diagonal is $12$ and its row sums vanish. Two distinct matching words cannot be opposite. Subtracting the contribution of the fixed signs leaves an off-diagonal inner product in $\{0,-4,-8\}$.

After division by four this is the Laplacian of a weighted graph of degree three, with nonzero edge weights one or two. The degree sum forces each component to have even order. A component of order two would require an edge of weight three. Thus there are at most four components, giving rank at least twelve as required in (iii).
\end{proof}

\begin{lemma}\label{lem:block}
The normalized sign code is infinitesimally rigid in $\R^{16}$.
\end{lemma}
\begin{proof}
Fix a word $x$ of the normalized sign code. In each of the other signed bases, orthogonal expansion shows that the contact neighbours of $x$ sum to $4x$. Hence unit weights give equilibrium and every contact derivative vanishes. The resulting equations, including tangency, are invariant under $v_x\mapsto v_{-x}$. We can therefore treat the odd and even parts separately.

\emph{Odd fields.} Define $K_A$ by $K_Ax=v_x$ on the representatives of basis $A$. Any two lines from different bases admit a choice of signs forming a contact. Oddness gives $K_A^\transpose+K_B=0$ for $A\ne B$. Comparing three bases makes all the maps equal and skew.

\emph{Even fields.} Keep just one representative of each line. For $x\in A$, $y\in B$, $A\ne B$, the contacting sign gives
\begin{equation}\label{eq:even}
       4\ip{x}{y}\ip{v_x}{y}+\ip{v_y}{x}=0 .
\end{equation}
Summing over $y\in B$ and using tangency gives $\ip{\sum_{y\in B}v_y}{x}=0$. Varying $x$ gives $\sum_{y\in B}v_y=0$ for every basis $B$.

To rule out cancellation within a basis, form the Euclidean tensor $U=\sum_x x\otimes x\otimes v_x$ and form $U'$ by interchanging the last two factors. Then
\[
   \norm{U}^2=\sum_{x,y}\ip{x}{y}^2\ip{v_x}{v_y}=\sum_x\norm{v_x}^2 ,
\]
since cross-basis contributions vanish by the zero sums. On the other hand,
\[
 \ip{U}{U'}=\sum_{x,y}\ip{x}{y}\ip{v_x}{y}\ip{v_y}{x}
             =-\frac74\sum_x\norm{v_x}^2 .
\]
The terms within a basis vanish. By \eqref{eq:even} each remaining term equals $-\ip{v_x}{y}^2/4$. Summing over the seven other bases gives the stated factor. Since $\norm{U'}=\norm U$, this is compatible with Cauchy--Schwarz only if $v=0$ in the even part.
\end{proof}

\subsection{Polynomial blocks and reserved coordinates}\label{sec:field-place}
Take $p$ prime with $p>q$ and let $I$ consist of $q$ distinct elements of $\F_p$, one for each colour. Coordinates, also called sites, are the elements of $I\times\F_p$. The group indexed by $i$ is $\{i\}\times\F_p$. Use the graphs
\[
 B_f=\{(i,f(i)):i\in I\},\qquad \deg f\le k ,
\]
including $f=0$. Every transversal $(k+1)$-set belongs to a unique graph by interpolation. Distinct blocks therefore have at most $k$ common sites. For a centre $B_f$, a target $(i,y)$ outside it and $T\in\binom{I\setminus\{i\}}k$, put
\[
 h_{i,T}(t)=\prod_{j\in T}\frac{t-j}{i-j},\qquad
 f_{i,y,T}=f+(y-f(i))h_{i,T}.
\]
The graph of $f_{i,y,T}$ is the neighbour containing the target and meeting $B_f$ precisely in the groups of $T$. Write $U(f,i,y)$ for the union of the centre and all these neighbours at a common target.

\begin{lemma}[Placement]\label{lem:field-local}
For any given colouring we can place the $r$ reserved sites injectively in their prescribed groups so that
\begin{equation}\label{eq:field-local}
 |B_f\cap R|\le k+1,\qquad |U(f,i,y)\cap R|\le k+2 .
\end{equation}
For any $q$ distinct nodes in $\F_p$ the placement exists for every sufficiently large prime $p$. For a given colouring we can choose the prime $p=O((r+1)^{k+2})$, the nodes and the placement in deterministic polynomial time.
\end{lemma}
\begin{proof}
Each ordinate in group $j$ in the union is a linear form in the $k+1$ coefficients of $f$ and the increment $y-f(i)$, with row
\[
       (1,j,\ldots,j^k,\theta),\qquad \theta=0\ \text{or}\ h_{i,T}(j).
\]
The list of rows for each group, over all $i,T$, has length at most $A=1+q^{k+1}$. Use any prime greater than
\[
       10(r+q+1)+(k+3)A(1+rA)^{k+2}.
\]
The first such prime has the required order by Bertrand's postulate and can be found by trial division.

Add one site at a time, maintaining the following condition. Whenever distinct chosen sites are simultaneously realized with one row per site applied to a common parameter vector, those rows are linearly independent. Exclude repeats in the new group. For $0\le j\le k+2$ choose $j$ distinct old sites of ordinates $v_l$ and independent rows $u_l$ from their lists. For every new row $u$ in their span, write $u=\sum_l\lambda_l u_l$ and forbid the ordinate $\sum_l\lambda_l v_l$. The number of excluded ordinates is at most
\[
             r+\sum_{j=0}^{k+2}A(rA)^j<p .
\]
Choose the first available ordinate. In a first dependence the old rows would be independent and the new ordinate would have been forbidden. This proves the condition. The bounds follow by dimension, since centre rows have last entry zero. Only bounded-length tuples and bounded-order linear systems occur.
\end{proof}

Retain precisely the compatible blocks. Each deleted block uses at least $k+1$ reserved sites, so at most $\binom r{k+1}$ blocks are deleted.

\begin{lemma}[Lost neighbours]\label{lem:field-loss}
For a fixed centre and target at most $k+1$ neighbours are deleted, even when the centre is deleted.
\end{lemma}
\begin{proof}
If the target is reserved, omit it from the count. Otherwise omit one reserved site if necessary. By \eqref{eq:field-local} at most $k+1$ reserved sites remain, and each deleted neighbour contains at least $k$ of them. Two neighbours containing the same $k$ would agree there and at the target, so interpolation would make them identical. The number of deleted neighbours is therefore at most $\binom{k+1}k$.
\end{proof}

\subsection{Connectivity after deletions}\label{sec:field-connected}

Fix two sites $(i,x),(i,y)$ in one group with $x\ne y$. Take as the two sides all polynomials with value $x$ and $y$, respectively, at $i$. We may also prescribe a common value in one further group. Let $A$ consist of the extra group if present and be empty otherwise. For each $k$-set $T$ of groups containing $A$ and missing $i$, set $d_T=(y-x)h_{i,T}$. Join $f$ on the first side to $f+d_T$ on the second.

\begin{lemma}\label{lem:field-connected}
Work over the prime field $\mathbb F_p$ with polynomials of degree at most $k$ and $q\ge k+2$ evaluation sites. For every such centre, including those on neither side of the graph, suppose that at most $b$ neighbours are lost for each external target. In particular the bound applies to both signs of the increment $y-x$. If $\binom{q-1-|A|}{k-|A|}>3b$, the graph induced by the retained vertices is connected.
\end{lemma}
\begin{proof}
First ignore the deletions. Fix a $k$-set $J$ containing $A$ and missing $i$. On the first side the values on $J$ determine the polynomial. To change just the value at $j\in J\setminus A$ among these values, replace $j$ in $J$ by a group outside $J\cup\{i\}$ to obtain $T$. The walk
\[
                f\longrightarrow f+d_T\longrightarrow f+d_T-d_J
\]
adds $d_T(j)\ne0$ at $j$ and preserves the other values on $J$. Since the field is prime, iteration realizes every change at $j$. This connects the first side, and every vertex on the second side has a neighbour.

Label the retained vertices by their connected components. Every vertex, deleted or retained, has a retained neighbour. Let $a=f+d_T$ be a retained neighbour of $f$, and let $c=f+d_J$ be any neighbour of $f$. Some $L$ containing $A$ and missing $i$ gives a retained path
\[
 a\longrightarrow a-d_L\longrightarrow f+d_T+d_J-d_L\longrightarrow c-d_L .
\]
Indeed for the first and last new vertices apply the loss bound at $a,c$ with target $(i,x)$. For the middle one apply it at $f+d_T+d_J$ with target $(i,y)$. This centre has value $2y-x$ at $i$ and need not lie on either side. At most $3b$ choices fail. The same proof works with the sides interchanged.

If $c$ is retained, append the edge to $c$. Thus all retained neighbours of each vertex have the same label. Give a deleted vertex this common label. For an edge with both ends deleted the displayed path connects a retained neighbour of one end to a retained neighbour of the other. Hence the extended labels agree on every edge, proving connectivity.
\end{proof}

\subsection{Overlap identities and missing coordinates}\label{sec:field-sign}

On each retained block $B$ place the appropriate set $\cS_B$ of sign words, extended by zero. At $q=16$ identify the groups with $\F_2^4$ by a fixed bijection. On distinct blocks the inner product is at most $k$. The top row of Figure~\ref{fig:overlap} illustrates equality for $q=16$. The following identities also apply to any other family of blocks with pairwise intersection size at most $k$.

In an infinitesimal motion $v$, projection onto each block gives $v_\sigma|_B=K_B\sigma$ for a skew matrix $K_B$, by Lemmas~\ref{lem:evenblock} and~\ref{lem:block}. Let $B,C$ meet in a $k$-set $T$. Average over words $\sigma,\tau$ on $B,C$ independently and uniformly subject to the same prescribed signs $t$ on $T$. Both means are $t$ extended by zero, so the mean contact derivative is $\ip{K_Bt}t+\ip{t}{K_Ct}=0$. Each such derivative therefore vanishes.

Call a distribution on $\cS_B$ \emph{balanced on $T$} if its words agree there and its mean vanishes off $T$. Keeping $\tau$ fixed and averaging in $\sigma$ under any such distribution with pattern $t$ gives
\[
       \ip{\EE[v_\sigma|_C]-K_Ct}{\tau}=0 .
\]
The contribution from $T$ is zero by skew symmetry. The tails of $\tau$ span all complementary coordinates, so for $u\in C\setminus B$,
\begin{equation}\label{eq:cond}
       \EE[v_\sigma(u)]=(K_Ct)_u,\qquad
       (K_C)_{us}=\EE_{\sigma\in\cS_B}[v_\sigma(u)\sigma(s)]\quad(s\in T).
\end{equation}
For the second identity use the uniform fibre, multiply by $t_s$ and average over all patterns. Pairwise orthogonality of the signs leaves just the coefficient of $t_s$. The required patterns are equiprobable by the sign properties above.

The external component at $u$ is special because $B$ has a site $j$ in the same group. A block through $u$ cannot also contain $j$. The following lemma describes exactly what the remaining averages determine.

\begin{lemma}\label{lem:field-recover}
Fix $j\in B$. Suppose $H:\cS_B\to\R$ has mean zero under every distribution balanced on an available $k$-subset of $B\setminus\{j\}$. If at most $k+1$ such subsets are unavailable, then $H(\sigma)=c\,\sigma(j)$. For $q=16$ the conclusion holds if at most $20$ four-sets avoiding $j$ are unavailable.
\end{lemma}
\begin{proof}
For $q=6,8$ use the characters $\chi_A$ with $A\subseteq B\setminus\{j\}$. Negating all signs outside an available $T$ preserves the even code and changes the sign of $H$, since the two words with equal weights form a balanced distribution. This flip involves $j$ and three other sites. For $b=|A|\le q-2$, the number of choices preserving $\chi_A$ is
\[
            \binom{q-1-b}3+\binom b2(q-1-b).
\]
The minima at $q=6,8$ are respectively $4,15$, both greater than $k+1$. Thus a surviving flip forces each of these coefficients to vanish. Only $\chi_{B\setminus\{j\}}=\sigma(j)$ remains.

For $q=16$ the first bound implies the second, since $k+1=5\le20$. We prove the assertion under the second bound. Identify $B$ with $\F_2^4$. First work on a single signed basis in \eqref{eq:sign}, keeping its quadratic part fixed. For an available affine plane $T=z+W$, multiply a word by the four characters
\[
              i\longmapsto(-1)^{s\cdot(i+z)}\qquad(s\in W^\perp).
\]
The resulting words stay in the same signed basis, agree on $T$, and have mean zero elsewhere. Consequently $H$ is orthogonal on this basis to every weight invariant under these four permutations. Indeed, average the weighted sum over the permutations and use the hypothesis on each orbit.

For $i\ne j$ the weight $\sigma(i)$ is invariant for planes containing $i$. Of the $35$ planes through $i$, seven also contain $j$, leaving $28$. The weight $\sigma(i)\sigma(j)$ is invariant when $W$ contains $i+j$. There are seven such direction spaces and each has three cosets avoiding $j$, giving $21$ planes. Indeed a fixed nonzero vector can be completed to a basis of a plane in fourteen ways with two choices per plane. For $i=j$ the product is constant. Thus suitable planes exist to give orthogonality to $\sigma(i)$ for $i\ne j$ and to $\sigma(i)\sigma(j)$ for every $i$.

The sixteen functions $\sigma(i)$ on the signed basis form an orthogonal basis for the odd functions by Lemma~\ref{lem:oa}(i). Multiplication by $\sigma(j)$ gives a basis for the even functions. The orthogonality just proved therefore gives $H(\sigma)=c_L\sigma(j)$ on each signed basis $L$.

Let $\bar c$ be the mean of the eight constants and put $H_0=H-\bar c\,\sigma(j)$. This odd function is orthogonal on the full code to every coordinate by orthogonality on each basis. It is orthogonal to every cubic character containing $j$ by cancellation of $\sigma(j)^2$. For any other triple extending to an available four-set the cubic is constant on each fibre and $H_0$ has zero mean there. Each triple avoiding $j$ has twelve four-set extensions avoiding $j$. Two distinct triples share at most one such extension. If neither triple extended to an available four-set, at least $2\cdot12-1=23$ four-sets would be unavailable. Thus at most one cubic exception remains. With $s=\ip{\sigma}{\tau}$ we have
\begin{equation}\label{eq:cubic}
 \sum_{|J|=3}\chi_J(\sigma)\chi_J(\tau)+5s=\frac{s^3-16s}{6},
\end{equation}
by expansion. Acting on $H_0$ by summation over $\tau$, the right side gives $1280H_0$ since it vanishes at $0,\pm4$ and equals $\pm640$ at $\pm16$. On the left at most one rank-one operator $\chi_J\chi_J^\transpose$ contributes. Its norm is $256$. Hence $H_0=0$.
\end{proof}

\subsection{A common rotation}\label{sec:rotation}

\emph{Pairs in different groups.}
Fix sites $u,s$ from different groups occurring together in a retained block. When $q=8,16$ choose a second site in the group of $u$ and prescribe $s$ in Lemma~\ref{lem:field-connected}. The number $\binom{q-2}{k-1}$ of increments is $20$ for $q=8$ and $364$ for $q=16$. Both exceed $3(k+1)$. Label each retained first-side block $C$ through $u,s$ by $(K_C)_{us}$. The expectation on the right of \eqref{eq:cond} gives each opposite block a label agreeing with those of all its retained neighbours. Thus the first-side entry is independent of $C$.

For $q=6$ we use quadratic interpolation, since prescribing $s$ leaves only four increments and Lemma~\ref{lem:field-connected} does not apply. Take two retained quadratics $C_1,C_2$ through $u,s$. Choose two further distinct groups $a,b$. Vary a quadratic $C_*$ through $u,s$ by a multiple of the product of the linear factors vanishing at the groups of $u$ and $s$. For $\nu=1,2$ interpolate $B_\nu$ through $s$, the site of $C_\nu$ in group $a$ and that of $C_*$ in group $b$. In each of $C_*,B_1,B_2$, outside its two fixed groups every ordinate varies affinely with nonzero slope. Thus at most $3r+2$ values of the parameter must be avoided to have no further reserved site and to make both $B_\nu$ miss $u$. All three blocks survive, and each $B_\nu$ meets both $C_\nu$ and $C_*$ in exactly two sites. Equation~\eqref{eq:cond} identifies the entries as required.

Use these common entries on pairs of sites that occur together, and put zero elsewhere. The resulting matrix is skew-symmetric since both orders of each pair can be read in the same block. Subtract this rotation. The residual field vanishes on each word's support.

\emph{Pairs in the same group.}
Write $s_B(i)$ for the site of $B$ in group $i$. For $u$ in this group outside $B$, a $k$-set of $B$ missing $s_B(i)$ is available if its neighbour through $u$ survives. By \eqref{eq:cond} the function $v_\sigma(u)$ has zero mean under every distribution balanced on any available set. Lemmas~\ref{lem:field-loss} and~\ref{lem:field-recover} give
\begin{equation}\label{eq:field-scalar}
            v_\sigma(u)=\alpha_B(u)\sigma(s_B(i)).
\end{equation}
Set $\alpha_B=0$ on $B$. For blocks $B,C$ meeting in $k$ sites and matching words the contact inequality becomes
\[
  \sum_{i\in I}\bigl(\alpha_B(s_C(i))+\alpha_C(s_B(i))\bigr)
         \sigma(s_B(i))\tau(s_C(i))\le0 .
\]
The common sites give zero. Fixing $\sigma$ and varying the zero-mean spanning tails of $\tau$ gives
\[
                 \alpha_B(s_C(i))=-\alpha_C(s_B(i))\qquad(i\in I).
\]
For distinct sites $s,u$ in one group label blocks through $s$ by $\alpha_B(u)$ and those through $u$ by $-\alpha_C(s)$. Without the extra prescription the increment counts for $q=6,8,16$ are $10$, $35$ and $1365$, respectively, each exceeding $3(k+1)$. Lemma~\ref{lem:field-connected} makes these labels constant. Their common value defines $K'_{us}$. Interchanging the sites changes its sign. Put zero between groups and on the diagonal. Then \eqref{eq:field-scalar} gives $v_\sigma=K'\sigma$, proving infinitesimal rigidity.

\subsection{Coverage and pinning}\label{sec:coverage}
\begin{proof}[Completion of the proof of Proposition~\ref{prop:field-frame}]
Write $\pi$ for projection onto the groups. Any transversal set $T$ of at most $k$ sites lies in a graph avoiding any given set of fewer than $p$ forbidden sites disjoint from $T$. For an interpolant $f_0$ through $T$ use
\[
           f_0(t)+c\prod_{i\in\pi(T)}(t-i),\qquad c\in\F_p .
\]
Each forbidden site rules out at most one value of $c$. Take a singleton and forbid all remaining reserved sites. The resulting block survives. Its sign words span its coordinate space, so the background spans. Its internal contacts attain $k$. In the same way each $k$-set of $S_P$ is realized with no further reserved sites, giving (ii). The filter gives (iii).

For each $u\notin S_P\cup F_P$ we need a retained block through $u$ meeting $S_P$ in $k$ sites. For reserved $u$ use the hypothesis and interpolate on $T\cup\{u\}$. There are no other reserved sites by \eqref{eq:field-local}. For unreserved $u$ take any $k$-set $T\subset S_P$ missing its colour and interpolate through $T\cup\{u\}$. If the resulting block $B$ has only $k$ reserved sites we are done. Otherwise it has $k+1$. Choose a site $v$ of $S_P$ outside $B$ and outside the group of $u$, possible since $q\ge k+4$. Interpolate through $v,u$ and $k-1$ sites of $T$. This gives a neighbour of $B$ with target $v$. The two blocks together contain at most $k+2$ reserved sites and share just $k-1$ reserved sites. Thus the new one has exactly $k$ and survives.

Fix the background by subtracting its rotation. Averaging the mixed contact inequalities in (ii) gives
\begin{equation}\label{eq:four}
             \sum_{j\in T}P(j)v_P(j)\le0 .
\end{equation}
Summing over $T$ gives zero by tangency, so every sum vanishes. Comparing two sets differing in one site proves $v_P|_{S_P}=0$. The covering block through each external $u$ has matching tails of mean zero spanning the tail space. Their inequalities force $v_P(u)=0$. Conversely, by (iii) every velocity supported on $F_P$ gives zero derivative at each mixed contact. This proves (i). By Lemma~\ref{lem:field-local} there are only polynomially many graphs, and compatibility can be tested in polynomial time for each.
\end{proof}

\paragraph{Six sites with a repeated colour.}
We will also need the following variant when $q=6$. It suffices that each support uses at least five colours, provided the pairs $T$ in the hypothesis are transversal. In (ii) use only transversal pairs. The block construction and the compatibility filter are unchanged. In the argument for an unreserved target $u$, there are at least two colours on $S_P$ outside the colours of $T$ and $u$. Since $B$ has at most one reserved site besides $T$, we may choose $v$ of one of these colours outside $B$.

To see why \eqref{eq:four} still forces the velocity to vanish on the support, let $M$ be the largest of the numbers $P(j)v_P(j)$. If $M>0$, at least four other sites have a colour different from that of a maximizing site. Their entries are at most $-M$ by the pair inequalities. The sum of the six entries is then at most $-2M$, contrary to tangency. Thus all are nonpositive and their sum is zero. This proves the variant.

\section[First-order universality]{First-order universality at three contact angles}\label{sec:construction}

Each variable will occur as a velocity component at several points. A directed cycle of contact inequalities forces all occurrences of the same variable to agree. One further contact per row then imposes the required linear inequality. To obstruct second-order extensions we use a five-point star for each variable at $s=1/4$ and a cube of sign vectors at $s=1/3$ and $1/2$.

\subsection{Linear inequalities at maximum inner product \texorpdfstring{$1/4$}{1/4}}\label{sec:short}

We first consider $b\ge1$ real variables and $M$ homogeneous inequalities of the form
\begin{equation}\label{eq:short}
                \sum_{j=1}^a \epsilon_j x_{i_j}\le0,
       \qquad 1\le a\le3,\quad \epsilon_j\in\{-1,1\}.
\end{equation}
Let $K$ count the occurrences of variables, with repetitions. Only the velocities depend on the values of the variables. In specifying the positions we take all coordinates to be distinct unless explicitly identified.

For each variable take a disjoint sixteen-set $S$, partitioned into eight pairs $A_i,B_i$ indexed by $i\in\Z/4\Z$. The centre $c$ is all positive on $S$. The leaf $l_i$ reverses its signs on
\[
                       M_i=A_i\cup B_{i-1}\cup B_i .
\]
A centre and leaf disagree in six positions, so their inner product is four. Distinct leaves disagree in at least eight, since $|M_i\cap M_j|\le2$ for $i\ne j$. Choose one position from each $A_i$ to form $T_0$. The signs on $T_0$ distinguish the five points. All five points have the same free coordinate \(f\). At this stage the five velocity components in that coordinate are independent.

To each row associate a point $H$ with one free coordinate $f_j$ for each of its $a$ terms. Write its velocity as $\sum_j t_j\e_{f_j}$. Give $H$ positive entries on $D=\{d_1,d_2,d_3,d_4\}$ and at one further position $z$. A fixed point $Z$ has positive entries on $d_1,d_2,d_3,z$ and sign $\epsilon_j$ at $f_j$. The supports of $H$ and $Z$ intersect exactly in $\{d_1,d_2,d_3,z\}$.

The four matching entries make the pair a contact. The signs in the free coordinates make its derivative $\sum_j\epsilon_j t_j$, exactly the left side of the row. Changing $Z(z)$ to $-1$ lowers the inner product to two and removes this row inequality without affecting any other local test.

A \emph{slot} is a pair $(P,h)$ consisting of a point and one of its free coordinates. Its contribution to the velocity is $s_{P,h}t_{P,h}\e_h$, where $s_{P,h}=1$ except at certain relays defined below. In a comparison of $(P,h)$ with $(Q,k)$, we abbreviate the slot subscripts to $P$ and $Q$, respectively. The slots remain distinct even if $P=Q$.

For each variable, list its five star slots in the order $c,l_0,l_1,l_2,l_3$ and then all its row slots in any order. Regard this list as cyclic, even when it consists only of the five star slots. Requiring each value to be at most its successor forces equality throughout.

\begin{figure}[!htbp]
\centering
\includegraphics[width=.99\linewidth]{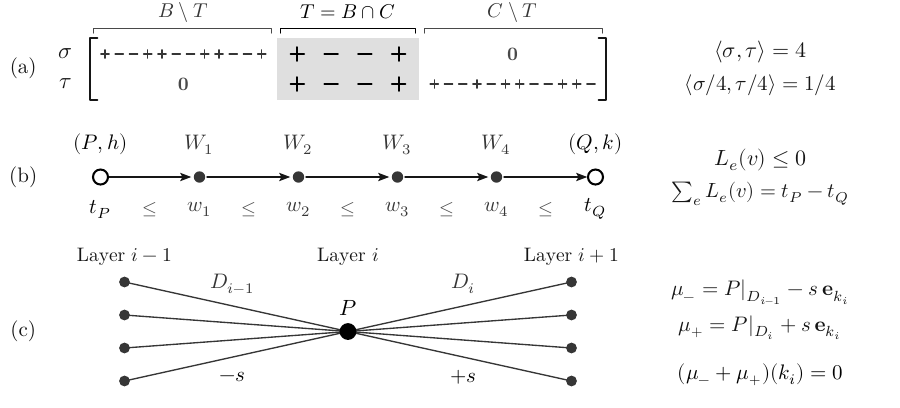}
\caption{Contacts at maximum inner product $1/4$. (a) Only the four matching signs on $T$ contribute to the inner product. (b) By \eqref{eq:compare} the five contact derivatives sum to $t_P-t_Q$, even if $P=Q$ and $h\ne k$. (c) In the construction of Section~\ref{sec:rings}, at $P=P_i(a,b,l,s,r)$ with $i\ne0$, the means $\mu_-$ and $\mu_+$ over the four neighbours on each side have opposite $k_i$ components by \eqref{eq:layerload}.}\label{fig:overlap}\label{fig:path}\label{fig:layer}
\end{figure}

Insert four new one-slot points $W_1,\ldots,W_4$, called \emph{relays}, between consecutive slots (middle row of Figure~\ref{fig:path}). For every directed edge $(P,h)\to(Q,k)$ give its endpoints four matching entries. For two relays use a fresh positive four-set. At $H$ use $D$, and at a star point copy its signs on $T_0$. To produce the desired derivative, also require
\begin{equation}\label{eq:compare}
                        Q(h)=s_P,\qquad P(k)=-s_Q .
\end{equation}
Relay slots use fresh coordinates except at a star. For the ten incidences of one star assign ten distinct $g\in S\setminus T_0$ to the adjacent relays as free coordinates. For an edge leaving a star point $p$ take the relay sign to be $-p(g)$, and for an edge entering $p$ take it to be $p(g)$. Thus \eqref{eq:compare} is consistent without changing any star support.

Complete each auxiliary support to sixteen sites by adding positive entries on coordinates used only by that point. We call these coordinates \emph{private}. Each relay has eight matched entries and two neighbour entries, leaving six private positions. The points $H,Z$ have $5+2a,4+a$ assigned positions respectively, leaving between five and eleven private positions.

Call the relays adjacent to endpoints outer relays and the remaining two inner relays. We colour the positions so that Proposition~\ref{prop:field-frame} applies.
At each star colour $T_0$ by $0,\ldots,3$ and the remaining twelve positions by $4,\ldots,15$. Choose the ten outer relay slots in the star in colours $4,\ldots,13$. Give the common star slot colour $5$. At a row colour $D$ by $0,\ldots,3$, its marker $z$ by $4$, its slots by distinct colours from $5,6,7$ and the outer relay slots by distinct colours from $5,\ldots,10$.

For each four-relay segment give the two inner relay slots colours $14,15$ and their common four-set colours $0,\ldots,3$. At each end choose the outer--inner matching set in four distinct colours from $4,\ldots,13$ avoiding the endpoint and outer slot colours. The assigned positions in each support have distinct colours. Fill the private positions with the remaining colours. Four of the twelve non-$T_0$ positions at a star give a guard avoiding any colour since every nonstar support or its enlargement by the free positions uses at most one of them. For every auxiliary point four of its at least five private positions give a guard.

Any further contact must have zero derivative on the prescribed fields. We distinguish three cases.

\begin{enumerate}
\item \emph{At a star.} A relay next to a star matches exactly one star point on $T_0$ and has inner product at most two with the others. Two relays next to the same star share $T_0$ and $f$. If their endpoints differ, $T_0$ contributes at most two. If their endpoints agree, the signs at $f$ are opposite. Either way the total is at most three. All other auxiliary points meet the star support at most once.
\item \emph{At a row.} A relay next to $H$ shares precisely $D$ with $H$ and meets just one of the free coordinates of $H$, the one used in the comparison. Two relays next to the same $H$ share $D$. When using the same slot they have opposite entries at its free coordinate. Otherwise their inner product is four, but neither contains the other's free coordinate. Each relay here meets $Z$ at inner product $3\pm1$, and its own free coordinate is absent from $Z$. Thus the extra contacts have zero derivative. The supports of the pair $H,Z$ for one row are disjoint from those for any other row.
\item \emph{Inside a path.} Consecutive relays share exactly their matching four-set, which occurs nowhere else. The two end relays have different interior neighbours and cannot share an interior neighbour coordinate, even when the endpoint slots belong to the same point. Apart from the star and row incidences just considered, nonconsecutive relays can share only neighbour entries, at most two. A relay away from an endpoint shares no matching four-set with that endpoint and meets its support at most twice.
\end{enumerate}
To account for repeated variables, index the endpoint slots by $s$ and let $\pi$ be the permutation sending each slot to its successor. Index the two ends of the segment from $s$ to $\pi(s)$ by $(s,+)$ and $(\pi(s),-)$.

Each end has one outer relay adjacent to its endpoint and one inner relay. The matching four-set shared by these two relays is unique to this end. The four-set shared by the two inner relays is unique to the segment.

Outside these sets, an outer relay uses its endpoint pattern, the endpoint slot coordinate and its inner neighbour's slot coordinate. An inner relay uses only the slot coordinates of its two neighbours. These coordinates are disjoint from every matching four-set. In particular, two occurrences at the same row point still have different slot coordinates. Apart from the matching four-sets, the only star coordinates used by relays are $f$ and the ten distinct choices of $g$.

Fix the background by Proposition~\ref{prop:field-frame}. The signed components in the free coordinates uniquely determine the slot values. The centre--leaf derivatives vanish. Along each edge, \eqref{eq:compare} gives derivative $s_P^2t_P-s_Q^2t_Q=t_P-t_Q$. Thus every segment imposes $t_s\le t_{\pi(s)}$ with its four relay values in nondecreasing order between the endpoints. Summing over $s$ gives equality because $\pi$ is a permutation. All intermediate inequalities are therefore equalities.

Each cycle of $\pi$ corresponds to one variable. All slots for the same variable have value $x_i$. Each remaining contact between a row point and its test point imposes \eqref{eq:short}, counting repeated terms with their multiplicities. Conversely, these assignments satisfy every contact inequality for each feasible tuple. Evaluation of the centre velocities in their free coordinates gives the inverse. Both maps are rational and linear on the spans.

The stress assigns weight zero to the row tests and comparisons, and weight one to each of the four centre--leaf contacts in a star. We complete it using contacts with the background. By Proposition~\ref{prop:field-frame}, for each star point $p$ and four-set $U\subset S$ the vector $p|_U$ extended by zero is the mean of fixed contact neighbours. A weight on this mean is divided equally among the corresponding contacts.

Put $B_*=\bigcup_i B_i$. At the centre assign weight $2/35$ to each average for $U\in\binom{B_*}4$. At leaf $l_i$ assign weight $1/5$ to each average for $U\in\binom{M_i}4$. Each coordinate occurs $\binom73=35$ or $\binom53=10$ times, respectively. The loads are
\[
             \sum_i l_i+2c|_{B_*}=2c,\qquad
             c+2l_i|_{M_i}=l_i .
\]
Indeed a coordinate of $A_i$ is reversed by one leaf and a coordinate of $B_i$ by two. Give weight zero to all remaining contacts involving local points. By Lemma~\ref{lem:completion} we obtain an equilibrium stress on the whole code.

For the representative that vanishes on the background, all five points of the star have velocity $x\e_f$. Their contribution to \eqref{eq:stress} is
\[
                  4x^2-\tfrac12(2+4)x^2=x^2.
\]
The calculation used only equality of the slots, so it holds on the entire space of fields encoded by $x\in\R^b$, even when $x$ violates a row. Each field vanishes on the spanning background. A rotation with this property vanishes everywhere, and the centre velocities then give $x=0$. Rotation invariance therefore makes the sum over the stars positive definite on the quotient span.

\begin{proposition}\label{prop:short}
At $s=1/4$, every system \eqref{eq:short} has a realization as in Theorem~\ref{thm:main}. It uses
\begin{equation}\label{eq:counts}
      N_{\rm loc}=25b+4K+2M,\qquad r=207b+38K+28M
\end{equation}
local points and reserved coordinates, respectively. Changing a single sign removes the inequality for any given row while preserving all supports and the background.
\end{proposition}
\begin{proof}
The stress gives the assertions by Lemma~\ref{lem:stress}, after division of all positions and velocities by four. For the counts, the $5b+K$ segments have four relays each. The stars use $17b$ coordinates. Each segment uses twelve internal matching positions, twenty-four private positions and four relay slots, with ten slots per star already counted. A row and its test add $5+a$ coordinates before private padding, besides the relay slots already counted. With padding this is $28-2a$. Thus
$r=17b+40(5b+K)-10b+28M-2K$, as asserted.
\end{proof}

\begin{example}\label{ex:quarter-square}
For the cone on a square, take the rows $x-z,-x-z,y-z,-y-z\le0$. Then $(b,M,K)=(3,4,8)$, giving $115$ local points on $1037$ reserved coordinates. The four rays through $(\pm1,\pm1,1)$ are feasible first-order directions. Before normalization the obstruction on the quotient is $x^2+y^2+z^2$. The counts here exclude the rigid background.
\end{example}

\subsection{Reduction of rational systems}\label{sec:proof}

To preserve the motion cone up to rational linear isomorphism, we choose auxiliary variables that are uniquely determined by the original variables. We reduce to \eqref{eq:short} by a sequence of additions. For signed copies $u,v$ of existing variables, introduce $w=u+v$ by the two rows
\[
                    u+v-w\le0,\qquad -u-v+w\le0.
\]
Taking $u=v$ gives a doubling. Successive doublings and additions along the binary expansion of $m$ give $m u$ in $O(1+\log m)$ rows and variables for any positive integer $m$.

For each nonzero coefficient $p/q$, $q>0$, acting on $x_i$, introduce a variable $y$. Form $|p|x_i$ and $q y$ by the preceding rule and impose $q y=\operatorname{sgn}(p)|p|x_i$ by two opposite rows. For a fixed $x_i$, this determines $y$ and every intermediate value uniquely.

In each original row add the resulting terms until at most three remain and impose their sum to be nonpositive. Omit rows with no terms. If $d=0$, introduce a variable constrained to vanish by the two signs of a one-term test.

The defining equations determine all auxiliary variables uniquely and linearly over $\Q$. Projection onto the original variables is therefore a rational isomorphism of the two cones. Proposition~\ref{prop:short} proves the assertion at $s=1/4$. We use the same reduced system for the other two values of $s$.

\subsection{Paired signs at the other two angles}\label{sec:local}
For $q=6,8$ we use the even sign background of Proposition~\ref{prop:field-frame} with $k=q-4$. The variables are represented by cubes whose edges alone carry the stress. All entries on a support are signs, and a point has no free positions except those explicitly assigned.

At $q=8$ we omit the roots $\pm2\e_i\pm2\e_j$. Indeed, a rotation within a single colour group gives a transversal word zero velocity on its support. A root in contact with the word meets it at both root sites. If we adjoined the roots and held them fixed, such a rotation of the words would preserve these contacts to first order. In Appendix~\ref{app:design} the blocks need not be transversal, and the roots can be included.

\begin{lemma}\label{lem:check}
For each $s\in\{1/3,1/2\}$, a system \eqref{eq:short} can be realized using $O(b+M+K)$ local points and reserved positions. With the background fixed, the feasible fields correspond bijectively to solutions of the system. Changing one sign per omitted row realizes any subsystem on the same supports. In unnormalized coordinates a nonnegative equilibrium stress has form $\sum_i x_i^2$ on the linear lift of all assignments.
\end{lemma}
\begin{proof}
\emph{Variable cubes at $q=6,8$.}
Use fresh positions $D=(d_1,\ldots,d_k)$ and $G=(g_1,\ldots,g_4)$ and one free position $f$ per variable. Pair $d_j$ with $g_j$ for $1\le j\le k$. At $q=6$ also pair $g_3$ with $g_4$. Take all $2^\ell$ independent sign choices on the $\ell=q/2$ pairs, repeating each sign on both positions. Each cube vertex has its own scalar velocity along $\e_f$. Contacts join vertices differing on one pair. The neighbour sum is $(\ell-2)P$ at every $P$.

Group vertices by their pattern on $D$. Each group will be a single occurrence in the comparisons. At $q=6$ it contains two vertices with the same sign at $g_1$. Give every cube edge weight one, and all other edges weight zero. Once comparison has forced the common value $x$, the unnormalized stress on this cube is
\[
 \ell 2^{\ell-1}x^2-\tfrac12(\ell-2)2^\ell x^2=2^\ell x^2 .
\]
This is an equilibrium stress on the entire code. Summing over variables is positive definite on the span of their assignments, including assignments for which some rows fail.

\emph{Rows.}
For $\sum_{j=1}^a\epsilon_j x_{i_j}\le0$, $1\le a\le3$, take an all-positive $H$ on fresh $D,G$ with distinct free positions $f_j$ for its slots. Its fixed test $Z$ has $+1$ on $d_1,\ldots,d_{k-1},g_2$, signs $\epsilon_j$ on the $f_j$ and $4-a$ fresh positive entries. The support overlap is $k$, and the derivative is the row sum. Reversing the sign at $g_2$ lowers the inner product to $k-2$, removing this contact.

Give $D,G$ all $q$ colours in order. Colour $f$ by the colour of $g_1$ and each $f_j$ by a distinct colour from those of $g_1,g_3,g_4$. Complete $Z$ using the missing colours. For a row slot let its associated position be the $g$ of the same colour. For a cube group always use $g_1$.

\emph{Comparison cycles.}
For each variable order all its cube groups and row slots in a cycle. Between consecutive occurrences insert a directed path of relays. At a grouped occurrence each incident inequality is imposed on every member. Choosing any one member at each group gives a closed chain of weak inequalities, hence equalities. Varying those choices forces all members and all relays to have the common value. We specify the relays below.

\emph{Separation of occurrences.}
Distinct variables have disjoint cube supports. The core and slot coordinates of each row are disjoint from those of the cubes and of all other rows. Even two occurrences of a variable in the same row have distinct slots. Within a cube, contacts occur only along edges and have zero derivative for every choice of the slot values, since the velocity axis is perpendicular to the support.

\emph{Relays.} Let the endpoint slot colours be $a,b$. Choose $m=6$ relays if $a\ne b$, and otherwise $m=8$ at $q=6$ or $m=12$ at $q=8$. Put $c=b$ if $a\ne b$ and otherwise choose any other $G$ colour. Use $h_0,h_{m+1}$ for the endpoint slot coordinates and $h_1,h_m$ for their associated $g$ positions. The intermediate $h_j$ are fresh. Assign colours in the repeated sequence $a,a,c,c$ starting with $h_0$.

Put $w=k/2$. Take pairs $U_0,\ldots,U_{m+w-1}$. The first $w$ pairs partition the left $D$ in order and the last $w$ the right $D$, with signs copied from the endpoints. All other pairs are fresh positive positions. Repeat the $w$ colour pairs of $D$ followed by the pair of $G$ colours outside $\{a,c\}$. The period $w+1$ divides $m$. Write $t_0,t_{m+1}$ for the endpoint slot values. Use signs $s_0=s_{m+1}=1$, $s_1=-P(h_1)$ and $s_m=Q(h_m)$ for endpoints $P,Q$, with other $s_i=1$. The specified signs agree throughout a grouped occurrence. Relay $i$ has velocity $s_i t_i\e_{h_i}$ and support
\[
 U_{i-1},\ldots,U_{i+w-1},\qquad h_{i-1}\text{ with sign }s_{i-1},
 \qquad h_{i+1}\text{ with sign }-s_{i+1}.
\]
A window of $w+1$ pairs uses all colours except $a,c$, and the positions $h_{i-1},h_{i+1}$ have these two colours in some order. This proves transversality. The final two slot colours are $b,b$ since $m\equiv2\pmod4$ when $a\ne b$ and $4\mid m$ otherwise.

Each path edge shares $k$ matching signs and has derivative $t_i-t_{i+1}$, including at both ends. Indeed the two successive windows share $w$ pairs. The signs on the two cross entries give $s_i^2t_i-s_{i+1}^2t_{i+1}$. At the ends the same identity follows from the choices of $s_1,s_m$, taking the endpoint sign multiplier to be one. At a row only the specified slot occurs in its neighbour.

\emph{Other contacts.}
At either end number the relays by distance from that endpoint. The nearest one shares $D$ with the endpoint. At a cube a different pattern loses at least two units of signed overlap. Two nearest relays at the same group may also share the endpoint slot. Different patterns give at most $k-1$ even then. Equal patterns with the same slot are the incoming and outgoing incidences and their signs there are opposite. Distinct slots can give only a stationary contact since the free $g$ positions are absent from both supports. A fixed $Z$ may contact a nearest relay on $k-1$ positions of $D$ and one slot, but omits the associated $g$.

A second relay uses at most $k-2$ endpoint positions from $D$ and one $g$. It thus shares at most $k-1$ positions with either of the first two relays at another incidence, including the opposite end of a path returning to the same parent. A second relay misses every slot of $Z$ and its $g_2$. Away from these endpoint identifications, nonconsecutive windows share at most $w-1$ pairs and one neighbour entry, hence at most $k-1$ positions. The internal pairs and internal slots are fresh. This exhausts the local pairs, including repeated occurrences in a row.

\emph{Reserved targets.}
A sufficient choice of $T$ is one missing the target colour and contained in no other support enlarged by its free positions, except for identical support and free set. For a cube or $H$ take two $G$ entries and complete to $k$. Every other enlarged support with different data uses at most one of those four $G$ sites. For a relay take one position from each extreme pair of its window and complete to $k$. No other window contains both, since at least one extreme pair is fresh to the path and the two are $w$ indices apart.

For $Z$ take a private position avoiding the target colour and complete to $k$. If the unique private position is excluded, the row has three slots. Use two slots and complete to $k$ avoiding that colour. Only $H$ among other enlarged supports can contain both slots. Since $H$ misses the two slots in its actual support, even adjoining the target produces overlap at most $k-1$ with $H$. This proves compatibility.

Apply Proposition~\ref{prop:field-frame}. Once the background is fixed, the cycles identify all occurrences of each scalar. Reading the velocity at any chosen cube vertex for each variable recovers the assignment. Rescale the cube weights by $2^{-\ell}$ to obtain the stated form. Each path has bounded length, proving the size assertion.
\end{proof}

\paragraph{Paths of fixed length.}
In the proof of Lemma~\ref{lem:check}, the path length depends on whether the endpoint slots have the same colour. For a uniform count of relays one can instead use eight at $q=6$ and eighteen at $q=8$, independently of the endpoint colours. Pad short rows to three terms with a variable $z$, retaining both inequalities $\pm(z+z+z)\le0$ throughout. As before, each test omits the site associated with every slot, and the relay adjacent to a parent agrees with that parent on the signed core.

At $q=6$ use eight relays. Retain only the all-positive vertex $P$ and its three neighbours in each variable cube. Two of the four vertices have the same signs on $D$ and the same sign at $g_1$, so there are three groups. Give $D$ colours $0,1$ and $G$ colours $4,2,3,5$ in order. Associate $g_1$ to every slot. Use colour $4$ for the cube slot, colours $4,5,4$ for the row slots and colour $1$ for the padding of $Z$. The pairs $U_j$ alternate between colours $0,1$ and $2,3$, and the new $h_j$ have colour $4$. Each support uses at least five colours. For a parent choose two of $g_2,g_3,g_4$ avoiding the target colour. For a test choose its padding and one of $g_2$ and the first slot, or the first two slots if the padding colour is excluded. For a relay the extreme pairs suffice as before. The variant of Proposition~\ref{prop:field-frame} at the end of Section~\ref{sec:coverage} therefore applies.

Give each edge from $P$ to a neighbour $Q$ weight one. The three neighbours sum to $P$. At $Q$, add twice the mean load on the pair reversed from $P$, using part~\textup{(ii)} of the proposition. The pair has distinct colours, and the resulting load is $Q$. Complete the stress on the background by Lemma~\ref{lem:completion}. On the fixed slice its contribution is $(3-4/2)x^2=x^2$.

At $q=8$ keep the full cube and use eighteen relays. Give $D$ colours $0,1,2,3$ and $G$ colours $5,4,6,7$. The three row slots have colours $5,6,7$ and associated sites $g_3,g_1,g_1$, respectively. The cube slot has colour $6$ and associated site $g_1$. The test padding has colour $3$. The remaining colours are determined by the following recurrence. Let $A_j$ be the unordered pair of colours on $U_j$ and $b_j$ the colour of $h_j$. Write $a,b$ for the two endpoint slot colours. Starting from
\[
     (A_0,A_1,b_0,b_1)=(\{0,1\},\{2,3\},a,\phi(a)),
 \qquad \phi(5)=6,\quad\phi(6)=\phi(7)=5,
\]
we allow a transition from $(A,B,u,v)$ to $(B,C,v,w)$ precisely when $A,B,C,\{u\},\{w\}$ partition the eight colours. This is the transversality condition for one relay. There are no successors if $u\in A\cup B$. Otherwise each of the three choices of $w$ outside $A\cup B\cup\{u\}$ determines $C$ as the remaining pair. Iterating this recurrence eighteen times gives a set containing $(\{0,1\},\{2,3\},\phi(b),b)$ for every $a,b\in\{5,6,7\}$. For a parent, choose $g_2$ or $g_4$ and a second $G$ site of a different colour, avoiding the target colour. Complete these to four sites, still avoiding that colour. No relay uses $g_2$ or $g_4$ as its associated site. The guards for tests and relays are unchanged.

\subsection{Proof of the universality and common support theorems}
\begin{proof}[Proof of Theorem~\ref{thm:main}]

Proposition~\ref{prop:short}, Lemma~\ref{lem:check} and the binary reduction identify the prescribed cone with the feasible fields vanishing on the background. The background spans. The sum of squares over all variables, including the original ones, is positive definite on the lifted span. Lemma~\ref{lem:stress} gives the second-order obstruction and \eqref{eq:growth}.

To check rationality on the quotient, first work with the unnormalized positions. The linear equations for the skew matrix that agrees with the field on the background have rational coefficients and at most one solution, since the background spans. On the span of feasible fields a solution always exists. Solving a full-rank subsystem and subtracting this rotation therefore gives a rational linear choice of representative.

Put $r=\sqrt q$. The entries of $rX$ lie in $\{0,\pm1\}$, so the Gram entries of $X$ lie in $\frac1q\Z$. For a basis $B$ of unnormalized codewords we have $(B/r)^{-1}(v/r)=B^{-1}v$. Thus dividing positions and velocities by $r$ preserves the velocity coordinates in the corresponding bases and divides the stress form by $q$. The identity $K(p/r)=(Kp)/r$ makes this identification well defined on the quotient even when $r$ is irrational. The size and running time follow from the count in Corollary~\ref{cor:size} below.
\end{proof}

\begin{proof}[Proof of Theorem~\ref{thm:family}]
Take disjoint sets of variables for the reduced systems and impose all their inequalities. Add the two rows $x_i\le0,-x_i\le0$ for each variable, including every intermediate variable. For the chosen system omit both new comparisons on each of its variables and retain them on every other variable. All other systems are then forced to zero, which is feasible by homogeneity. One colouring and the same polynomial blocks serve the entire list.

At $1/4$ use the entry $Z(z)$ of Section~\ref{sec:short}. At $1/3$ and $1/2$ the corresponding sign is $Z(g_2)$. In each construction reversing the chosen sign decreases the unnormalized inner product with $H$ by $2$. Among the other local points only the corresponding $H$ uses this coordinate in its support, and none uses it as a slot. The background blocks depend only on supports and allowed coordinates. Their matching sign patterns remain available for either choice, and $Z$ is fixed in both cases. The star or cube weights and the loads to be completed on the background are unchanged.
\end{proof}

\begin{example}\label{ex:square}
Use the full cubes and the shorter paths of Lemma~\ref{lem:check}. For the four rows in Example~\ref{ex:quarter-square}, take the cube groups first in lexicographic order, followed by the row slots in row order. Within each row use the colours of $g_1,g_3$ in that order. Of the $20$ paths at $q=6$, two use six relays and eighteen use eight. At $q=8$ two paths use six relays each and fifty-four use twelve each. Adding the three cubes and eight row points gives $188$ and $716$ local points, respectively.
\end{example}

\subsection{Dimension and cardinality}
\begin{corollary}[Size bounds]\label{cor:size}
For an $m\times d$ rational matrix, let $L$ be $1+d+m$ plus the total binary length of its entries. For each reduced entry $p/q$ with $q>0$, count one sign bit and the binary digits of $|p|$ and $q$, with no magnitude digits for zero. For a finite nonempty list use the sum of the lengths. For Theorems~\ref{thm:main} and~\ref{thm:family} we may take
\[
\begin{array}{c|cc}
s & n & N\\\hline
1/4,\ 1/2 & O(L^6)&O(L^{30})\\
1/3 & O(L^4)& O(L^{12}).
\end{array}
\]
\end{corollary}
\begin{proof}
Each binary digit costs at most one doubling and one addition. Two rows suffice for an equality and two further rows per variable suffice for the common supports. Thus $b+M+K=O(L)$, and the number of local points and reserved positions is $O(L)$ by \eqref{eq:counts} and Lemma~\ref{lem:check}. Proposition~\ref{prop:field-frame} gives $n=qp$ and $N\le ap^{k+1}+O(L)$ with $p=O(L^{k+2})$. The construction requires polynomially many operations on integers of polynomial bit length. The full coordinate matrices also have polynomial size, even for the entire list of systems in Theorem~\ref{thm:family}.
\end{proof}

In fact the additive term in the count is independent of the prime once the local data and colouring are fixed. Put
\begin{equation}\label{eq:forbidden}
 \cB=\bigcup_P\left[\binom{S_P}{k+1}\ \cup\
       \left\{T\cup\{f\}: T\in\binom{S_P}{k},\ f\in F_P\right\}\right],
\end{equation}
and let $\cB_{\rm tr}$ consist of its transversal members. A graph fails \eqref{eq:field-filter} exactly when it contains a member of $\cB_{\rm tr}$. Each such member determines a unique graph, and no two give the same graph by \eqref{eq:field-local}. Thus
\[
                  N=a p^{k+1}+N_{\rm loc}-a|\cB_{\rm tr}|.
\]
In particular, for each fixed $C$ at the kissing angle and all sufficiently large primes $p$, there is an integer $c'_C$ independent of $p$ such that
\[
                 n=8p,\qquad |X|=n^5/256+c'_C.
\]
Thus jammed kissing configurations can have superquadratic size even with a prescribed motion cone. A different family of blocks gives a larger leading coefficient. We give its proof in Appendix~\ref{app:design}.

\begin{corollary}[Large jammed kissing configurations]\label{cor:large}
For every rational polyhedral cone $C$ there is an integer $c_C$ such that, for every sufficiently large $n$ admissible for $S(5,8,n)$, there is a spanning jammed kissing configuration $X$ in $\R^n$ with $\cM(X)\cong_{\Q} C$ and
\[
  |X|=128\,\frac{\binom n5}{\binom85}+2n(n-1)+c_C
      =\left(\frac{2}{105}+o(1)\right)n^5 .
\]

\end{corollary}

\subsection{Exponentially large jammed kissing configurations}\label{sec:large}

The coefficient in Corollary~\ref{cor:large} has a simple explanation. Suppose that in a fixed orthonormal basis every word of $Y$ has eight nonzero entries $\pm1/\sqrt8$ and $s(Y)\le1/2$. Fix five positions and their signs. After deleting these entries and multiplying by $\sqrt8$, the residual words have squared norm three and pairwise inner products at most $-1$. If there are $m$ of them, the squared norm of their sum is at most $3m-m(m-1)$. Thus $m\le4$. Counting signed five-subsets gives
\begin{equation}\label{eq:five-upper}
             \binom85|Y|\le 4\cdot2^5\binom n5.
\end{equation}
The additional $2n(n-1)$ roots in Appendix~\ref{app:design} do not affect the leading term. 

More generally, let $w$ be a positive integer and $c>0$. If every point has $2w$ entries of magnitude $c$ and all other entries zero, and the inner product bound is $wc^2$, the same argument gives
\[
          \binom{2w}{w+1}|Y|\le w\,2^{w+1}\binom n{w+1}.
\]
Indeed the residuals after fixing $w+1$ signed entries have squared norm $(w-1)c^2$ and pairwise inner products at most $-c^2$.

Allowing unequal magnitudes on at most $2w$ coordinates still gives $O_w(n^{w+1})$ points. Scale to squared norm two and inner product bound one. Retain the $\min(w+1,n)$ largest coordinates in absolute value and record their locations and the integers $\lfloor(w+1)(x_i+2)\rfloor$. The retained squared mass is at least $(w+1)/w$, and within a class the squared distance between retained parts is at most $1/(w+1)$. Thus the residuals have squared norm at most $(w-1)/w$ and pairwise inner products at most $-1/(2w)$. At most $2w$ points have the same record. Consequently
\[
           |Y|\le2w(4w+5)^{w+1}\binom n{\min(w+1,n)} .
\]

To obtain exponential size we place sparse words in different frames. We continue to work at squared norm two, with inner product bound one. The roots
\[
       D_n=\{\,\pm\e_i\pm\e_j:1\le i<j\le n\,\}
\]
fix the original coordinate frame.

There is also a local reason to use contacts between the added words. In a jammed kissing configuration a point whose removal leaves a spanning set must have at least $n$ contacts. Otherwise the projected contact normals on its tangent space admit a nonzero common direction of nonpositive inner product. Moving in that direction along a great circle is feasible since the contact value is positive, and the remaining points exclude a rotation. For an eight-entry word of magnitude $1/2$ at squared norm two, root contacts involve only its eight positions. Applying the same argument on the orthogonal complement of these positions shows that at least $n-7$ nonroot contacts are needed when $n\ge9$.

In fact, in the presence of $D_n$ no other point can be held in place by root contacts alone for $n\ge9$. If the largest absolute entry is at most $1/2$, only positions of magnitude $1/2$ occur in root contacts, and there are at most eight such positions. If it exceeds $1/2$, it is unique, since the two largest magnitudes sum to at most one. Its magnitude is strictly less than one by the norm condition. Every root contact must use this position, with at most one choice of signs for each other position. Thus there are at most $n-1$ contacts in this case.

The following lemma specifies just which contacts with the large rigid subcode will be needed. Its proof is given in Appendix~\ref{app:cap}.

\begin{lemma}[Reserved coordinates]\label{lem:reserve}
Consider a fixed finite list of words $p_i$ with entries $\pm1/2$ on eight-element supports $S_i$, and zero elsewhere, satisfying the kissing inequalities. Take all supports and all sets of free coordinates $F_i$ in one fixed finite coordinate set, with $F_i\cap S_i=\varnothing$. Suppose that each support has two distinct four-subsets, called its keys, with the following properties.
\begin{enumerate}
\item If a key of $i$ lies in $S_j\cup F_j$, then $(S_j,F_j)=(S_i,F_i)$.
\item Distinct keys intersect in at most two positions.
\item On each key of $i$, no two words with support $S_i$ have opposite restrictions.
\end{enumerate}
For all sufficiently large $n$, the coordinates can be embedded in $[n]$ and the words adjoined to a spanning infinitesimally rigid kissing set $B$ containing $D_n$, with $|B|\ge\capbound$. On fixing $B$, the tangency equation and all contact inequalities from $p_i$ to $B$ are equivalent to $\supp v_i\subseteq F_i$. Every neighbour of $p_i$ in $B$ vanishes on $F_i$.
\end{lemma}

\begin{proof}[Proof of Theorem~\ref{thm:exponential}]
Use the reduction of Section~\ref{sec:proof} with three signed occurrences per row. For rows requiring padding, introduce an auxiliary variable $z_0$ and impose $3z_0\le0$ and $-3z_0\le0$. The following version of Section~\ref{sec:local} uses no colouring. We give the details because the two keys in Lemma~\ref{lem:reserve} impose an additional restriction on the signs.

Give each variable the centre $P$ of signs all positive on $D=(d_1,\ldots,d_4)$ and $G=(g_1,\ldots,g_4)$ and the four neighbours $P_j$ obtained by reversing the pair $d_j,g_j$. Each of these five words has the same free coordinate $f$. Each row has an all-positive word on its own $D,G$ with three free coordinates, and a fixed test on $d_1,d_2,g_1,g_2$, the three signed slots and a private padding coordinate $z$. Use the following keys, suppressing braces in the entries.
\[
\begin{array}{c|cc}
 &\text{first key}&\text{second key}\\\hline
 \text{centre, neighbour or row}&g_1,g_2,g_3,g_4&d_1,d_2,g_3,g_4\\
 \text{test}& f_1,f_2,f_3,z&z,g_1,g_2,d_2
\end{array}
\]
For each variable compare its five words and its row occurrences in cyclic order. The path between successive occurrences has eight relays. Write $U_0,U_1$ for the two consecutive pairs in the initial $D$, and $U_8,U_9$ for the two in the final $D$. Let $h_0,h_1$ be the initial slot and $g_1$, and $h_8,h_9$ the final $g_1$ and slot. All other pairs and sites are private to the path. For $0\le i\le7$, relay $i$ uses
\[
 U_i,\ U_{i+1},\ U_{i+2},\ h_i,\ h_{i+2}
 \quad\text{and has free position }h_{i+1}.
\]
Its keys are $U_i\cup U_{i+2}$ and the two first members of these pairs together with $h_i,h_{i+2}$. At the ends copy the signs of the parent pairs. Internal pairs are positive. Put $\sigma_1$ equal to minus the initial sign at $g_1$, $\sigma_8$ equal to the final sign at $g_1$, and $\sigma_j=1$ otherwise. The last two signs of relay $i$ are $\sigma_i,-\sigma_{i+2}$ and its velocity is $\sigma_{i+1}t_{i+1}\e_{h_{i+1}}$.

The common two pairs of consecutive windows give an inner product of one. The derivative is $(t_{i+1}-t_{i+2})/2$, with the same formula at the ends when the parent values are included. As in Section~\ref{sec:local}, nonconsecutive internal windows have at most a pair and one slot in common. At any occurrence, the last incoming relay and the first outgoing relay have opposite signs on its slot. This also applies when the path returns to the same parent, since the slot distinguishes the occurrence. Different variable words differ on $D$, and different slots of a row give only stationary contacts. A test meets an end relay in at most two $D$ sites and one slot, and a second relay in at most one pair and $g_1$. Thus the only remaining inequalities on the parameters come from the row tests.

To check the keys, the two outer pairs distinguish a window even if the two ends return to the same parent. At least one such pair is private to the path. An adjacent window misses one outer pair, and windows at distance two can share just one outer pair and one of the two displayed slots. In the second key only one member of this pair occurs. At a parent at most one outer pair and one end slot recur on another path. The entries $g_3,g_4$ distinguish the parent keys, and $z$ distinguishes the test keys. On either parent key the five patterns are all positive or have just one negative entry. These observations give the three conditions of Lemma~\ref{lem:reserve}.

After subtraction of the background rotation, the cycles force all occurrences to agree. The reduction gives a rational linear lift, and each original variable can be read at its centre. To prove rigidity, put weight one on the four edges from $P$ to its neighbours and on the edges from $P_j$ to the roots $P_j-P$. Indeed,
\[
       \sum_j P_j=2P,\qquad P+(P_j-P)=P_j .
\]
Lemma~\ref{lem:completion} completes the stress on $B$. On the five equal velocities $x\e_f$ this star contributes $(4-1-4/2)x^2=x^2$. The sum over variables is positive on every nonzero class, so Lemma~\ref{lem:stress} applies. Dividing positions by $\sqrt2$ leaves the same cone of velocities and the same rational formulas for their representatives. The size follows from the background alone.
\end{proof}

The common-support assertion also has an exponential version. For a finite list of cones use disjoint variable blocks and activate the equations forcing all variables in every unselected block to zero. These equations may be written with three occurrences per row. Deactivate a row by reversing $g_2$ on its test. A simultaneous reversal at the private padding position keeps the sign product unchanged. Neither change affects a relay inequality. Each test is alone on its support, so the same keys work for every choice. In the proof of Lemma~\ref{lem:reserve} the restrictions on a key can be imposed simultaneously whenever their union contains no opposite pair. Here each test has only two patterns and they are not opposite on either key. Thus the background can be kept fixed. Adding a redundant zero variable to each block if necessary distinguishes the choices by their labelled Gram matrices. Only a bounded number of labels, independent of $n$, vary.

\section[Simultaneous realization]{Simultaneous realization at first and second order}\label{sec:classification}

For the rigid codes in Section~\ref{sec:construction}, a single stress obstructs every nonzero motion class at second order. For a general code the obstructing stress may depend on the class. The reason is that, once the velocity is fixed, the constraints on the second coefficient are linear. Their dual inequalities are quadratic in the velocity.

At each of the three angles we shall realize any prescribed finite family of rational homogeneous quadratic inequalities on a rational polyhedral motion cone. In these realizations every class that extends to second order is represented by the initial velocity of a feasible analytic arc.

\subsection{Second-order extensions and the stress alternative}
Recall that $[v]\in\cM_2(X)$ if $[v]\in\cM(X)$ and \eqref{eq:jet1}--\eqref{eq:jet2} admit a solution $w$. Thus $X$ is second-order rigid precisely when every such $v$ is an infinitesimal rotation.
The feasible secant cone modulo rotations, denoted by $\mathcal T(X)$, consists of the classes of limits
\[
  \lim_{\nu\to\infty}\frac{Y_\nu-X}{t_\nu},
  \qquad t_\nu\downarrow0,\qquad s(Y_\nu)\le s(X),
\]
with $Y_\nu$ on the same product of spheres.

Let $\mathcal A(X)$ consist of the velocity classes of real analytic arcs through $X$ satisfying the same bound for all sufficiently small $t\ge0$. Each arc extends analytically to an open interval about zero. We require feasibility only on the right. Multiplication by $\exp(tK)$ adds a rotation in all three definitions.

\begin{lemma}[Second-order alternative]\label{lem:alt}
For every spherical code,
\begin{equation}\label{eq:alt}
 \mathcal A(X)\subseteq\mathcal T(X)\subseteq\cM_2(X)
   =\{[v]\in\cM(X):Q_\omega(v)\le0\ \text{for every equilibrium stress }\omega\}.
\end{equation}
If $X$ has rational coordinates, or if $X$ is spanning with rational Gram matrix, finitely many rational quadratic forms suffice in a rational basis of the quotient span.
\end{lemma}
\begin{proof}
\emph{Formal extensions and stress inequalities.} We give the spherical version of the second-order stress alternative in \cite[Section~5.2]{CW}. Fix $v$ and retain just the contacts with $L_{ij}(v)=0$. Equations \eqref{eq:jet1} and inequalities \eqref{eq:jet2} are linear in $w$. By Farkas' lemma they are feasible precisely when every combination cancelling the coefficients of $w$ has constant term at most zero, provided the multipliers on inequalities are nonnegative.

The coefficient of $w_i$ is $\sum_j\omega_{ij}x_j+2\eta_i x_i$, with unrestricted multipliers $\eta_i$ on the length equations. Cancellation therefore means $\eta_i=-\lambda_i/2$, and the constant term is $Q_\omega(v)$. Every nonnegative equilibrium stress is supported on the retained contacts, by the first paragraph of the proof of Lemma~\ref{lem:stress}. This proves the equality.

\emph{Secants and arcs.} An arc supplies secants, and a limit of feasible secants satisfies the first-order constraints. Dividing \eqref{eq:exact} by $t_\nu^2$ shows that the limit also satisfies every stress inequality. The argument requires no bound on the second derivatives.

\emph{Rationality.} If $X$ has rational coordinates, use the given orthonormal basis and let $G=I$. For a spanning code with rational Gram matrix, one may instead choose independent codewords as a basis and let $G$ be their Gram matrix. As in Section~\ref{sec:intro}, all position vectors have rational coordinates in this basis. The equilibrium equations \eqref{eq:equil} are vector equations in those coordinates. Together with the sign constraints on the weights they define a rational polyhedral cone in the weights and radial multipliers. Choose finitely many rational generators of this cone.

For each generator, \eqref{eq:stress} has rational coefficients because every inner product of velocities is $v_i^\transpose Gv_j$. The form depends linearly on the stress, so the generators suffice. The cone \eqref{eq:flex} is rational polyhedral, so its span is rational. Its rotation subspace is the image of the rational solution space of $K^\transpose G+GK=0$ under $K\mapsto(Kx_i)_i$. Restriction to a rational complement of the rotations in the span therefore gives the asserted finite family on the quotient.
\end{proof}

\subsection{Simultaneous realization and classification}
Let $E:\R^d\to(\R^n)^N$ be a linear choice of representatives, injective modulo rotations. Write $B_\omega$ for the symmetric matrix satisfying
\[
                         Q_\omega(Ex)=x^\transpose B_\omega x.
\]
Subtracting rotations does not change this matrix. We collect the tests from all stresses in the set
\begin{equation}\label{eq:psd}
  \mathcal K(X,E)=
    \{G\in\Sym(d):G\succeq0,\ \tr(B_\omega G)\le0
                              \ \text{for every equilibrium stress }\omega\}.
\end{equation}
For $G=\sum_i x_i x_i^\transpose$, the inequality for $\omega$ is $\sum_i Q_\omega(Ex_i)\le0$. In particular, Lemma~\ref{lem:alt} gives
\[
 [Ex]\in\cM_2(X)\quad\Longleftrightarrow\quad
 [Ex]\in\cM(X)\ \text{ and }\ xx^\transpose\in\mathcal K(X,E).
\]
The matrix $xx^\transpose$ alone cannot distinguish $x$ from $-x$, although only one of the two velocities may be feasible. For matrices of higher rank the inequality concerns a sum of values of the same stress, a distinction used in Section~\ref{sec:consequences}. If $E$ and the positions are rational in either basis of Lemma~\ref{lem:alt}, then $\mathcal K(X,E)$ in \eqref{eq:psd} is the intersection of the positive semidefinite cone with finitely many rational homogeneous half-spaces.

In Theorem~\ref{thm:joint} the first-order condition is $x\in C$. The prescribed matrices determine membership in $\mathcal K(X,E)$ for positive semidefinite matrices of every rank.

\begin{theorem}[Simultaneous realization]\label{thm:joint}
Let $A\in\Q^{\ell\times d}$ and $C=\{x\in\R^d:Ax\le0\}$. Let $B_1,\ldots,B_m$ be rational symmetric $d\times d$ matrices. Put $q_j(x)=x^\transpose B_jx$. For each
\[
               (s,q)\in\{(1/4,16),(1/3,6),(1/2,8)\}
\]
there is a spanning spherical code $X$ with $s(X)=s$ and a linear map $E$ injective modulo rotations with the following properties. Each point of $X$ has exactly $q$ nonzero entries, each equal to $1/\sqrt q$ or $-1/\sqrt q$. The Gram matrix is rational and $E$ is rational in a basis of codewords. At $1/4$ both $X$ and $E$ have rational entries in the given orthonormal basis.
\begin{enumerate}
\item The map $x\mapsto[Ex]$ identifies $C$ with $\cM(X)$, with rational inverse.
\item In these coordinates,
\begin{equation}\label{eq:joint}
    \mathcal A(X)=\mathcal T(X)=\cM_2(X)
                 =\{x\in C:q_j(x)\le0\ (1\le j\le m)\}.
\end{equation}
\item There is a stress giving $B_j$ for each $j$. For every nonnegative equilibrium stress $\omega$ there are $\mu_j\ge0$ with
\begin{equation}\label{eq:dominate}
                       B_\omega\preceq\sum_{j=1}^m\mu_j B_j .
\end{equation}
Thus $\mathcal K(X,E)=\{G\succeq0:\tr(B_jG)\le0\ (1\le j\le m)\}$.
\end{enumerate}
The code is jammed exactly when the set on the right of \eqref{eq:joint} is $\{0\}$. In that case it satisfies \eqref{eq:growth}.
The construction of $X$ and $E$ takes deterministic polynomial time in the total size of the matrices, counting dimensions as in Corollary~\ref{cor:size}. The signs and supports specify $X$ exactly. At $1/3$ and $1/2$ we specify $E$ by the rational matrices $\sqrt6 E$ and $\sqrt2 E$, respectively.
\end{theorem}

\begin{figure}[!htbp]
\centering
\includegraphics[width=.98\linewidth]{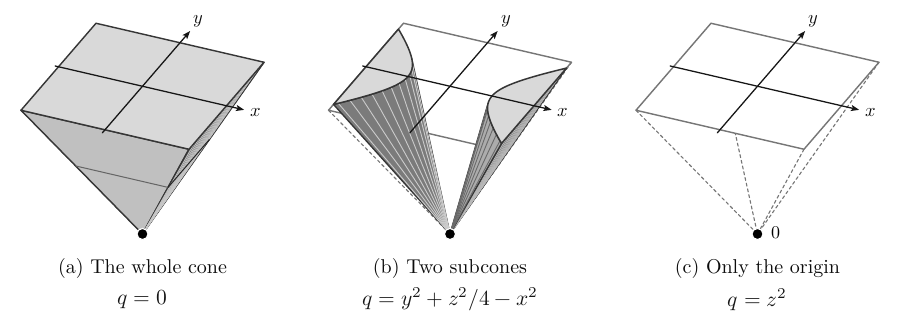}
\caption{Three realizations of $C=\{(x,y,z):|x|,|y|\le z\}$. The square in each panel is the section $z=1$. The shaded regions and the vertex represent $C\cap\{q\le0\}$. In (b) the section consists of the two regions $|x|\ge\sqrt{y^2+1/4}$ in the square. In (c) only the origin remains, so the code is jammed.}\label{fig:cones}
\end{figure}

Figure~\ref{fig:cones} shows how the choice of a single quadratic form in \eqref{eq:joint} changes the extendible motions while leaving the first-order cone fixed.

The map $E$ identifies $\spn C$ with the quotient span. When $\spn C\ne\R^d$, its values outside $\spn C$ extend the velocity formula linearly. The dominance in \eqref{eq:dominate} is for unnormalized stresses and leaves open the range of matrices attainable at fixed total weight.

For any spherical code, $\cM_2(X)=\{0\}$ implies the quadratic growth estimate \eqref{eq:growth}. Indeed, if the estimate failed, the normalized secants in the proof of Lemma~\ref{lem:stress} would have a subsequence converging to a unit velocity perpendicular to the rotations. By \eqref{eq:exact} this limit satisfies every stress inequality, since the error bound tends to zero for each fixed stress along the same subsequence. Lemma~\ref{lem:alt} then gives a nonzero class in $\cM_2(X)$. A nonzero class in $\mathcal A(X)$ precludes jamming, since the velocity of an arc in the orbit is tangent to the orbit. Thus the jamming assertion of Theorem~\ref{thm:joint} follows from \eqref{eq:joint}.

Lemma~\ref{lem:alt} and Theorem~\ref{thm:joint} together give a classification of the first two orders of motion.

\begin{corollary}[Classification for spherical codes with rational Gram matrices]\label{cor:class}
For spanning spherical codes with rational Gram matrix, the pairs $(\cM,\cM_2)$, up to rational linear isomorphism of the quotient span, are precisely the pairs
\[
 \left(C,\ C\cap\bigcap_{j=1}^{m}\{x:q_j(x)\le0\}\right),
\]
where $C$ is a rational polyhedral cone spanning the coordinate space and the $q_j$ are rational homogeneous quadratic forms on that space. The same classification holds for codes with rational coordinates in an orthonormal basis, without a spanning hypothesis. At each of the three maximum inner products $1/4$, $1/3$ and $1/2$, every pair has a spanning realization with rational Gram matrix and $\mathcal A=\mathcal T=\cM_2$.
\end{corollary}
\begin{proof}
In either case the rational complement in Lemma~\ref{lem:alt} identifies the quotient span with a space of representatives. Projection along the rotations and the inverse identification are rational, since the decomposition is a direct sum of rational spaces. Thus \eqref{eq:flex} gives a rational polyhedral cone in these coordinates, and \eqref{eq:alt} cuts out the second set by the rational forms in the lemma. For a spanning code with rational Gram matrix, this rational structure is intrinsic. Indeed, under these hypotheses a vector $v$ is a $\Q$-linear combination of codewords if and only if every $\ip{v}{x_i}$ is rational. The forward implication follows by bilinearity, and the reverse follows by solving the system with matrix $G$ in Section~\ref{sec:intro}. In particular, when the spanning code has rational coordinates in an orthonormal basis the two rational structures agree.

Conversely, apply Theorem~\ref{thm:joint} in the span of $C$. All three constructions give rational Gram matrices, and the construction at $1/4$ gives rational coordinates in the original orthonormal basis. The rational inverse in part~\textup{(i)} identifies the entire quotient span with the prescribed space, and part~\textup{(ii)} gives the stated equalities.
\end{proof}

At all three angles we may also choose $X$ and $E$ rational in an orthonormal basis, provided we allow the support sizes to change. Indeed, the changes of basis in the proof of Proposition~\ref{prop:efficient} use only the dimension and the coordinate scales in Theorem~\ref{thm:joint}. At $1/2$ the dimension $8p$ is even. At $1/3$ the construction in Appendix~\ref{app:punctured-six} gives dimension $6p-2$, divisible by four, for arbitrary local data of Section~\ref{sec:cube-tests}. An orthogonal map applied to both positions and velocities conjugates the infinitesimal rotations and preserves all inner products. It therefore induces an isomorphism of the quotient cones and leaves each stress form in $x$ unchanged.
For every spherical code and every $k\ge2$, Taylor expansion and truncation give
\begin{equation}\label{eq:jet-sandwich}
 \mathcal A(X)\subseteq\cM_{k+1}(X)\subseteq\cM_k(X)\subseteq\cM_2(X).
\end{equation}
Consequently every realization in Theorem~\ref{thm:joint} has $\cM_k(X)=\mathcal A(X)$ for all $k\ge2$. This is a property of the realizations. Section~\ref{sec:higher} gives jammed examples in which the middle inclusion is strict at any prescribed $k$.

\subsection{Quadratic forms on cycles of layers}\label{sec:rings}

We begin with $s=1/4$. In the proof of Theorem~\ref{thm:main} the stress on each star contributes a positive square. A general quadratic form also requires mixed terms of either sign. We replace the star by a cycle of layers. Contacts between consecutive layers contribute products $u_i u_{i+1}$, and the length equations contribute $-u_i^2/2$ per layer.

Extension requires a nonpositive sum around the cycle. An individual edge, however, may still have positive second variation. We therefore introduce a coordinate in each layer whose first derivative vanishes. Its second-order coefficient redistributes the quadratic terms so that every edge has the same second-order change. The background remains the one constructed in Section~\ref{sec:sign}.

For a cyclic list of linear forms $u_0,\ldots,u_{n-1}$ set
\begin{equation}\label{eq:cyclicform}
       q=2\sum_{i=0}^{n-1} u_i u_{i+1}-\sum_{i=0}^{n-1}u_i^2 .
\end{equation}
In cyclic indices $n$ denotes the number of layers. We take $n\ge6$ and $u_0=0$. To express an arbitrary rational quadratic form in this way, it suffices to realize one monomial and to separate successive monomials by zeros. The list
\begin{equation}\label{eq:run}
        (0,p,p,p,0,m,0,0),\qquad
        p=(x_a+c x_b)/2,\qquad m=(x_a-c x_b)/2
\end{equation}
contributes $p^2-m^2=c x_a x_b$. Indeed, the repeated entry gives two adjacent products, while the isolated entry gives none. The zeros at the ends ensure that concatenation adds the contributions. For a zero form we may use a list of zeros. If we omit its test, the zero stress realizes the zero matrix in part~\textup{(iii)} of Theorem~\ref{thm:joint}.

For each $B_j$ use a separate cycle with one run for each ordered pair $(a,b)$, with $c$ the corresponding matrix entry, and one all-zero run. This gives $n=8(d^2+1)$ even for $d=0$.

Give each layer its own scalar variable and impose the equation setting that variable equal to $u_i(x)$, including the zero forms. Use both signs of each equation and reduce these rows and $Ax\le0$ as in Section~\ref{sec:proof}. Include a variable set to zero if necessary to have at least one variable. The defining equations give a unique rational linear lift on all of $\R^d$ before imposing $Ax\le0$. Until the final normalization the position vectors have norm four, and we use velocities at that scale.

We choose supports to restrict contacts between layers and signs to cancel the extra coordinates in the equilibrium equations. For each layer choose a four-set $D_i$, a six-set $R_i$ and a coordinate $k_i$ indexed by $i$. Choose one coordinate $h$ common to the cycle. These positions are mutually distinct and disjoint from those of other cycles. The points in layer $i$ have common support
\[
 S_i=D_{i-1}\cup D_i\cup\{k_{i-1},k_{i+1}\}\cup R_i .
\]
The coordinate $h$ is free in every layer and will carry the value of its linear form. Reserve $k_i$ as a second free coordinate precisely when $i\ne0$. Since $k_0$ is not a free coordinate in layer zero, the comparisons between successive layers start and end at zero. The condition $u_0=0$ will also force the velocity component along $h$ to vanish in that layer.

Let $H(l,s)=(1,l,s,ls)$. For each $(a,b,l,s,r)\in\{1,-1\}^5$ place a point $P_i(a,b,l,s,r)$ with the following entries, in a fixed order on each coordinate set.
\begin{center}
\begin{tabular}{@{}ccccc@{}}
\toprule
$D_{i-1}$ & $D_i$ & $k_{i-1}$ & $k_{i+1}$ & $R_i$\\
\midrule
$aH(l,s)$ & $bH(s,r)$ & $l$ & $-r$ &
$(lr,lrs,ab,absr,ablr,abls)$\\
\bottomrule
\end{tabular}
\end{center}
Write $T_i$ for the first four positions of $R_i$ and $g_i^+,g_i^-$ for the remaining two. We will use these two parts separately to identify a pattern and to compare velocities.

\begin{lemma}\label{lem:layers}
Within a layer there are no contacts. Between consecutive layers there is contact just when the signs on their common four-set agree. Each point has four such neighbours in either direction and no other contacts among the layer points. At $P=P_i(a,b,l,s,r)$ the two neighbour means, forward and backward respectively, are
\begin{equation}\label{eq:layerload}
                   P|_{D_i}+s\e_{k_i},\qquad P|_{D_{i-1}}-s\e_{k_i}.
\end{equation}
The signs on $T_i$ determine those on all of $R_i$. Each of the sixteen patterns on $T_i$ occurs twice.
\end{lemma}
\begin{proof}
For two points in one layer, take componentwise ratios of their five labels and denote these again by $a,b,l,s,r$. All sign differences depend only on this ratio. Let $[z]$ be one if $z=-1$ and zero otherwise. Put $d(a,l,s)=4[a]$ if $l=s=1$ and $d(a,l,s)=2$ otherwise. The Hamming distance between the two sign patterns is
\[
 d(a,l,s)+d(b,r,s)+[l]+[r]+[lr]+[lrs]+[ab]+[absr]+[ablr]+[abls].
\]
Here the ordering of the middle two coordinates of $H$ does not affect $d$. Summing $z^{\rm distance}$ over the two signs of each of the five labels gives
$1+10z^7+15z^8+6z^{11}$. Thus distinct points have inner product at most two.

Consecutive supports meet precisely in $D_i$. For the next point the left sign and the two labels in its left $H$ are forced to be $b,s,r$, since the first entry of $H$ is one. The two other labels are independent uniform signs. Every entry outside the common four-set has mean zero except at $k_i$, where it is $s$. The preceding layer gives the other mean in \eqref{eq:layerload}. The bottom row of Figure~\ref{fig:layer} illustrates the cancellation at $k_i$.

Nonadjacent layers share at most one position. From $(lr,lrs,ab,absr)$ one recovers $s$, then $r$, $l$ and $ab$. The remaining choice of $a$ gives the two points, with the same last two signs.
\end{proof}

\subsection{The motion space and the prescribed stresses}\label{sec:layerpins}
We retain the row points $H,Z$ and the four-relay comparisons of Section~\ref{sec:short}, dropping the stars. For each scalar $y$ include a row $y-y\le0$ with two distinct slots. This row records the value of $y$ even if no other row uses it. Only row slots belong to the comparison cycles.

Each of the sixteen sign patterns on $T_i$ singles out two points in layer $i$. Two comparisons in opposite directions will impose the same prescribed velocity on both points.

Fix a layer $i$ and a sign pattern $\alpha$ on $T_i$. By Lemma~\ref{lem:layers} the two points $P$ with this pattern agree on $g_i^+$ and $g_i^-$. For each $\delta\in\{+1,-1\}$ let $\sigma=P(g_i^\delta)$. Introduce a one-term row with coefficient $-\delta$ for the variable representing $u_i$. Retain the contact between $H$ and $Z$ and modify the two points as follows.
\begin{itemize}
\item Give $H$ the additional entry $-\sigma$ at $g_i^\delta$. Include its slot in the comparison cycle of the indicated variable.
\item Give $Z$ the pattern $\alpha$ on $T_i$ and the entry $\delta$ at $h$. Give it the single free position $g_i^\delta$. Write its velocity as $-\delta\sigma t_\delta\e_{g_i^\delta}$, with a separate parameter for this layer, pattern and sign.
\end{itemize}
All row and relay coordinates other than these specified additions lie outside the cycles of layers. Each modified $H$ has eight assigned positions and each modified $Z$ has ten, counting the neighbour entries at $H$. Pad the non-layer points, called auxiliary points, to size sixteen with private positive entries.

The new entries at the endpoints of each modified $H,Z$ contact are disjoint, so that contact persists. Between distinct modified rows the old supports are disjoint. The added entries at two row points $H$ contribute at most one, and those at an $H$ and a $Z$ contribute zero.

In one layer two modified tests with different patterns have inner product at most $2+1=3$. For equal patterns their signs at $h$ are opposite, giving $4-1=3$. In different layers they can share only $h$. No relay uses any of the coordinates just added to $H$ or $Z$. Thus Section~\ref{sec:short} accounts for all auxiliary contacts. In particular a contact between $Z$ and a relay still has derivative zero, since the relay avoids the new free position of $Z$.

A modified $H$ meets each layer support in at most one position. A modified $Z$ contacts precisely the two layer points with its pattern in the specified layer. Indeed, the layer points vanish at $h$, and on $T_i$ four agreements are necessary and sufficient. No auxiliary uses $D_i$ or $k_i$ in its support or as a free position.

\emph{Colouring the layers and comparisons.}
Colour the four positions of $D_i$ by $0,\ldots,3$ for even $i$ and $4,\ldots,7$ for odd $i$. Colour $k_i$ by $8+(\lfloor i/2\rfloor\bmod 2)$ and the six positions of $R_i$ by $10,\ldots,15$ in order. Give $h$ colour $8$. The cycle length $8(d^2+1)$ is a multiple of four, so $k_{i-1}$ and $k_{i+1}$ have different colours even across the end of the cycle. Each layer support is transversal. Its guard can use two positions of $D_{i-1}$ and two of $R_i$, avoiding any one prescribed colour. A different layer misses $R_i$, and an auxiliary support misses $D_{i-1}$. All points of one layer have the same support and free set.

For each row pair $H,Z$ give the four entries of $D$ colours $0,\ldots,3$ and the marker $z$ colour $4$. Number its slots by $j=0,\ldots,a'-1$, where $a'\le3$, and give the slot coordinate colour $5+j$. At each slot there are two incidences, outgoing and incoming, numbered $\beta=0,1$, respectively. Call the relay next to $H$ at an incidence the outer relay, and the next one the inner relay. Assign the free coordinates of these two relays colours $5+2j+\beta$ and $11+\beta$, respectively. Give the four entries shared by these two relays colours $13,14,15,4$, and those shared by the two inner relays of a segment colours $0,\ldots,3$.

Indeed, $H$ uses the two outer free coordinates for each of its slots, and $Z$ uses the slot coordinates. An outer relay uses $D$, its endpoint slot coordinate, its matching four-set with the inner relay and that inner relay's free coordinate. An inner relay uses its two matching four-sets, the free coordinate of its outer neighbour and that of the opposite inner relay. These lists have no repeated colour. For a modified one-term row the extra entry of $H$ has colour $14$ or $15$, while the extra entries of $Z$ have colours $10,\ldots,13$ and $8$. They introduce no repetition. Complete every auxiliary support using private positions in the remaining colours. At least five such positions are available on each auxiliary point, so four of them give the required guard.

Proposition~\ref{prop:field-frame} now applies. In particular the background supplies the four-position averages used in the \hyperlink{cycle-stress}{stress construction} just before \eqref{eq:exactq}, and every background contact avoids the free positions of its local endpoint.

For $P=P_i(a,b,l,s,r)$ set $z_P=s\,v_P(k_i)$, with value zero when $i=0$. A contact from $P$ to $P'$ in layer $i+1$ has derivative $z_P-z_{P'}$, by the matching labels of Lemma~\ref{lem:layers}. Every point lies on a forward path beginning and ending in layer zero. The inequalities along this path give $0\le z_P\le0$. Thus every velocity in the $k_i$ coordinates vanishes.

Summing around each scalar comparison cycle gives equality throughout. Thus all occurrences of a scalar have one value, and the ordinary tests impose exactly the reduced system. For a modified row write $y$ for the value in the slot of $H$. Its contact with $Z$ and the contact of $Z$ with either matching $P$ give, respectively,
\[
       \delta(t_\delta-y)\le0,\qquad
       \delta\bigl(v_P(h)-t_\delta\bigr)\le0 .
\]
The first inequality uses $(-\sigma)(-\delta\sigma t_\delta)=\delta t_\delta$, and the second uses $P(g_i^\delta)=\sigma$. Hence
\[
       y\le t_-\le v_P(h)\le t_+\le y .
\]
Once $x$ is given, these equalities determine both test velocities and the velocities of both layer points. In particular all $32$ points of layer $i$ have velocity $u_i(x)\e_h$, including when $u_i(x)=0$.

Conversely these assignments satisfy all contact inequalities for every $x\in C$. Fixing the spanning background gives a unique representative modulo rotations. The formulas define a rational linear velocity map on all of $\R^d$, and the rows $y-y\le0$ recover $x$ even outside $C$. To recover $x$ from any representative of the class, first determine the skew map on the background and subtract the corresponding infinitesimal rotation. This uses a rational linear system of full column rank. Dividing positions and velocities by four gives $X$ and $E$ in Theorem~\ref{thm:joint}.

\leavevmode\hypertarget{cycle-stress}{\emph{The stress on a cycle.}} On a fixed cycle, give each contact between consecutive layers weight $1/4$. The two neighbour means in \eqref{eq:layerload} cancel in the extra coordinate and give the point $P$ the load $P|_{D_{i-1}\cup D_i}$. To supply the remaining entries, for each four-subset of the other eight positions of $S_i$ assign weight $1/35$ to the matching background average. Each position occurs $\binom{7}{3}=35$ times. This gives weight $1/(35\cdot16)$ to each of the sixteen contacts in an average, adding weights in case of repetition.

The total load is $P$, hence $\lambda_P=1$. No other local points need weight. Complete the stress on the background by Lemma~\ref{lem:completion}.

Between consecutive layers the total weight is $32$, and each layer has $32$ points. Before normalization, the stress form is therefore
\begin{equation}\label{eq:exactq}
          32\sum_i u_i u_{i+1}-16\sum_i u_i^2=16q(x).
\end{equation}
Dividing velocities by four gives precisely $q(x)$ without changing any stress weights. Lemma~\ref{lem:alt} therefore makes each prescribed quadratic inequality necessary for a second-order extension.

\subsection{Analytic motions and domination of stresses}\label{sec:paths}
Fix $x\in C$ such that $q_j(x)\leq 0$ for every $j$. The second-order changes on individual edges may have either sign. To make them equal to their common average we take partial sums of the deviations from that average. For each cycle put
\begin{equation}\label{eq:potential}
   d_i=u_i u_{i+1}-\tfrac12 u_i^2,\qquad
   \bar d=\frac{q(x)}{2n},\qquad
   b_0=0,\qquad b_{i+1}=b_i+d_i-\bar d .
\end{equation}
The differences sum to zero, so the recursion closes with $b_n=0$. For $P=P_i(a,b,l,s,r)$ add $t u_i$ at $h$, add $t^2s b_i$ at $k_i$ and multiply the entries on $D_i$ by
\begin{equation}\label{eq:factor}
                \rho_i(t)=\sqrt{1-\bigl(t^2u_i^2+t^4b_i^2\bigr)/4}.
\end{equation}
Keep all other entries unchanged. These corrections respect the free positions since $b_0=0$. At each auxiliary point $P$ add $t v_P$ in its free positions and replace one private $+1$ by $\sqrt{1-t^2\norm{v_P}^2}$. The background stays fixed. Each path \(P(t)\) is analytic and satisfies \(\lVert P(t)\rVert=4\) for all \(t\) sufficiently close to zero.

Suppose a local point $P$ is in contact with a background point $B$. By the block choices in Section~\ref{sec:layerpins}, the support of $B$ is disjoint from the entire set $F_P$ of free coordinates of $P$. Thus the new entries on $F_P$ contribute nothing to the inner product. Only the four matching entries contribute, and each stays fixed or decreases in absolute value. Hence $\ip{P(t)}{B}\le4$.

For a local contact outside the edges between consecutive layers, the corrections on private positions, on $D_i$ and at $k_i$ make no contribution to the inner product. The first-order increments at the two endpoints have disjoint supports. Indeed, the row slots and relay slots are all distinct.

Among auxiliary points only modified tests can share a free position, and no two such tests are in contact. A test meeting a layer moves at $g_i^\delta$, whereas the layer velocity is at $h$. The change is therefore exactly $t$ times the first derivative. It is nonpositive for $x\in C$ and $t\ge0$.

It remains to check the contacts between consecutive layers. On an edge from layer $i$ to layer $i+1$, only the point in layer $i$ scales the entries on the common four-set $D_i$. The exact change is
\begin{align}
  4(\rho_i(t)-1)+t^2(b_i-b_{i+1}+u_i u_{i+1})
    &= t^2\bar d-2(1-\rho_i(t))^2-\tfrac12 t^4 b_i^2 .\label{eq:remainder}
\end{align}
This identity follows from \eqref{eq:factor} and \eqref{eq:potential}. Both remainder terms are nonpositive, including when $q(x)=0$. By finiteness all noncontacts remain slack for sufficiently small $t$. Thus for $x\in C$ satisfying every test $q_j(x)\le0$ we have an actual analytic motion with the prescribed velocity. This proves \eqref{eq:joint}.

To prove \eqref{eq:dominate} on the whole parameter space, take any $x\in\R^d$. Even outside $C$ the same curves preserve the norms. Thus \eqref{eq:exact} applies at unit scale, and we may compare the coefficients of $t^2$ for any equilibrium stress $\omega$ without assuming feasibility.

Edges within the background contribute zero. At a mixed contact the second-order coefficient is nonpositive, since every matching entry is constant or decreases in absolute value. Other local contacts off the cycles have zero second-order coefficient. For an edge between consecutive layers of cycle $j$, \eqref{eq:remainder} gives the coefficient $q_j(x)/(32n_j)$, where $n_j$ is the layer count. Therefore
\[
   Q_\omega(Ex)\le\sum_j\mu_j q_j(x),\qquad
   \mu_j=\frac{1}{32n_j}\sum_{e\text{ between consecutive layers of cycle }j}\omega_e .
\]
The coefficients do not depend on $x$, so this is \eqref{eq:dominate} on all of $\R^d$. For $G\succeq0$ write $G=\sum_k x_k x_k^\transpose$. Summing the bound at the $x_k$ gives
\[
    \tr(B_\omega G)\le\sum_j\mu_j\tr(B_j G).
\]
Thus the prescribed tests imply every stress test, including on sums where some $x_k$ lie outside $C$. Conversely the stresses in \eqref{eq:exactq} give the prescribed tests individually. This proves the geometric assertions of Theorem~\ref{thm:joint} at $1/4$.

\emph{Running time.}
For each matrix the $8(d^2+1)$ layers use a bounded number of points and comparisons per layer before the scalar equations are imposed. The coefficients in \eqref{eq:run} are obtained by signs and division by two, with repeated terms allowed. The binary reduction of Section~\ref{sec:proof} therefore uses polynomially many rows and variables. All local supports and free positions can be listed in polynomial time, so the same is true of $X$ by Proposition~\ref{prop:field-frame}. The defining equations alone determine the auxiliary scalars on every standard basis vector of $\R^d$, including those outside $C$. Clearing denominators gives an integer system of polynomial bit length. The determinant bound for a nonsingular subsystem gives the same bound for its solution. Rational elimination followed by the velocity formulas and division by four therefore gives $E$ in polynomial time.

\subsection{Quadratic tests at the other two angles}\label{sec:cube-tests}

At $s=1/3$ and $1/2$ a single cube replaces the cycle of layers for each quadratic form. Some velocity components are constant on the cube. Others change sign across selected edges, in such a way that every edge imposes the same quadratic inequality. We must compare these components at different corners without imposing any further conditions on an analytic extension.

In this subsection $r=q/2$ denotes the cube dimension, either $3$ or $4$, and $k=q-4$. Dividing the indicated positions by $\sqrt q$ gives unit vectors $p_i$. We first define a velocity map $V$ at the unit vectors and then rescale it to obtain $E$.

\paragraph{The cube of a quadratic form.}
Fix a matrix $B=B_j$. For $z=(i,h)$, $1\le i,h\le d$, introduce the linear forms
\[
 P_z=\tfrac12(x_i+B_{ih}x_h),\qquad
 N_z=\tfrac12(x_i-B_{ih}x_h).
\]
Then $\sum_z(P_z^2-N_z^2)=x^\transpose Bx$. At a corner $a\in\{-1,1\}^r$ put the sign $a_l$ on both $D_l$ and $G_l$, where $l\in\Z/r\Z$. Distinct corners at Hamming distance $b$ have unnormalized inner product $q-4b$. For each $z,l$ use two free coordinates common to all corners of this cube. Prescribe on them the velocity components
\begin{equation}\label{eq:cube-components}
                 P_z,\qquad a_l a_{l+1}N_z .
\end{equation}
All coordinates used by different cubes are distinct.

The squared speed is $H=r\sum_z(P_z^2+N_z^2)$ at each corner. A single sign flip reverses exactly two of the $r$ products $a_la_{l+1}$. Hence, for an edge $aa'$ and $v=Vx$,
\begin{equation}\label{eq:cube-edge}
 \ip{v_a}{v_{a'}}-sH
 =r\sum_z P_z^2+(r-4)\sum_z N_z^2-(r-2)\sum_z(P_z^2+N_z^2)
 =2q_j(x).
\end{equation}
Each corner has $r$ neighbours whose sum is $(r-2)p_a$. Uniform weights on the $r2^{r-1}$ unordered edges, extended by zero elsewhere, therefore give equilibrium. By \eqref{eq:cube-edge}, assigning each edge weight $1/(2r2^{r-1})$ gives precisely $q_j$ on $V$. This forces $q_j(x)\le0$ for any second-order extension of $Vx$.

\paragraph{Linear conditions.}
Use the binary reduction of Section~\ref{sec:proof} on $Ax\le0$ and the equations defining $P_z,N_z$ for all the matrices. Each inequality can be written as a signed sum of three terms, allowing repetitions. To complete shorter rows we use a padding variable $z_0$, fixed at zero by the two inequalities $\pm3z_0\le0$. In addition, retain a two-term identity $u-u\le0$ for each scalar $u$, so that the original variables can always be recovered. The auxiliary values are uniquely determined linear functions of $x$ even if we leave the inequalities $Ax\le0$ untested.

Each row has a point with positive signs on new sites $H_0,\ldots,H_{q-1}$ and a distinct free coordinate, called a slot, for each term. The fixed test point has the indicated row coefficients on these slots and positive signs on
\[
  H_3,H_4\quad(q=6),\qquad H_0,H_1,H_2,H_7\quad(q=8).
\]
Fill the remaining places of the test with private positive signs. Its contact with the row point gives the row inequality. We call the row points and cube corners the parents.

An occurrence of a scalar $u$ at a parent has a slot $h$ and sign $\eta$ specifying the component $\eta u$. Each occurrence in a row forms a group of its own and has $\eta=1$. At a cube corner the sign is given by \eqref{eq:cube-components}. To each occurrence associate a signed part $T$ of the parent of size $k$, and a further parent site $g$ of sign $\gamma$, as follows.
\begin{itemize}
\item At a row take the first $k$ sites for $T$. At $q=6$ take $g=H_2$.
\item At a cube corner for $q=6$, each component indexed by $z,l$ uses the signed sites $D_l,D_{l+1}$ for $T$ and $G_l$ for $g$. For each slot we group the two corners with the same signs on $T$. The value of $\eta$ and the sign $\gamma$ agree within the group.
\item At a cube corner for $q=8$, take all four signed $D$ sites for $T$. Each occurrence forms a singleton group. At this angle $g$ is specified separately at each end of a comparison.
\end{itemize}
Here the comparison paths must also accommodate the quadratic terms. We give separate constructions with five intermediate points at $q=6$ and six at $q=8$.

Order the groups for each scalar cyclically. For successive groups $L,R$ we insert a path of new points. At each end, $U_L$ or $U_R$ is in contact with every parent in its group. The intervening points transmit the comparison from left to right. Write $\tau_L=1$, $\tau_R=-1$. A pair of new sites in a position formula denotes the sum of their two unit vectors. All intermediate sites are private to the path, except for the specified incidences with the parents.

\paragraph{Five intermediate points at $q=6$.}
For $u=L,R$ take pairs $A_u,B_u$ and a site $b_u$. Use one further site $w$. In both tables the last column gives the velocity axis. Multiplying it by the scalar at that point gives its velocity.
\[
\begin{array}{clc}
\toprule
 &\text{Position before normalization}&\text{Velocity axis}\\ \midrule
 U_u & T_u+\tau_u\eta_u\e_{h_u}+A_u-\tau_u\e_{b_u}
     & -\tau_u\gamma_u\e_{g_u}\\
 V_u & A_u+B_u-\gamma_u\e_{g_u}-\tau_u\e_w & \e_{b_u}\\
 W   & B_L+B_R+\e_{b_L}-\e_{b_R} & \e_w\\
\bottomrule
\end{array}
\]
The path runs from the parents in $L$ through $U_L,V_L,W,V_R,U_R$ to those in $R$. The contacts use respectively $T_L,A_L,B_L,B_R,A_R,T_R$.

\paragraph{Six intermediate points at $q=8$.}
Give $D_l,G_l$ colours $l,4+l$ for $0\le l<4$ and the row sites $H_i$ colour $i$. Give the cube slots colour $4$ and the row slots successive colours starting at $4$. Complete each test with the missing colours. If the slot colours on the current and opposite sides are $a,c$, let $a^+$ denote the successor of $a$ in the cycle $(4,5,6)$. Choose the parent site $g_u$ and two new sites $b_u,w_u$ by their colours as follows.
\[
\begin{array}{c|ccc}
 &g_u& b_u&w_u\\ \midrule
 a\ne c & a & c & c\\
 a=c & a^+ & a^+ & c
\end{array}
\]
Here $g_u$ is the unique site of the indicated colour in the parent support. Give $A_u$ the two colours in $\{4,5,6,7\}$ other than $a$ and the colour of $b_u$. The pairs $B_L,B_R$ have colours $0,1$ and $2,3$, respectively. Let $T'_u$ be the two sites of $T_u$ complementary in colour to $B_u$, with their signs. With $\bar u$ denoting the opposite side, take
\[
\begin{array}{clc}
\toprule
 &\text{Position before normalization}&\text{Velocity axis}\\ \midrule
 U_u & T_u+\tau_u\eta_u\e_{h_u}+A_u-\tau_u\e_{b_u}
     & -\tau_u\gamma_u\e_{g_u}\\
 V_u & T'_u+A_u+B_u-\gamma_u\e_{g_u}-\tau_u\e_{w_u} & \e_{b_u}\\
 W_u & A_u+B_L+B_R+\tau_u\e_{b_u}-\tau_u\e_{w_{\bar u}} & \e_{w_u}\\
\bottomrule
\end{array}
\]
Each support uses all eight colours. In the order $L,U_L,V_L,W_L,W_R,V_R,U_R,R$ the first four contacts use $T_L$, $T'_L$ with $A_L$, $A_L$ with $B_L$, and $B_L$ with $B_R$. The last three follow by interchanging the sides.

\paragraph{Contacts outside the comparison paths.}
In either table the derivative along a listed edge, in path order, is $(z_i-z_{i+1})/\sqrt q$ for the two scalar values. For example, at an end the parent contributes $\tau_u z_{\rm parent}$ and $U_u$ contributes $-\tau_u z_{U_u}$ before division by $\sqrt q$. The same calculation uses the two free axes at each internal edge. The two ends may lie on the same parent, so the following additional contacts must be considered.

A parent meets a point $U$ at inner product $k$ before normalization precisely when the signed core agrees. This gives the stated group. The parent meets a point $V_u$ in at most one site at $q=6$ and three at $q=8$, and misses the support of every middle point $W$ or $W_u$. At $q=6$ a fixed test meets a relay in at most one site. At $q=8$ it can contact $U_u$ on $H_0,H_1,H_2$ and one slot. The derivative is then zero since the pivot $g_u$ does not occur in the test. A test overlaps $V_u$ in at most two sites and misses both middle points.

In distinct paths only parent sites and slots can coincide. Only a pair of $U$ points can therefore be in contact across two paths. This also holds within a path for nonconsecutive relays. Indeed, at $q=6$ the two $V$ points have opposite signs at $w$ and can share at most one further site. A nonconsecutive pair involving $W$ shares at most one site, as does a pair $U_u,V_{\bar u}$. At $q=8$ a nonconsecutive pair $U_u,W_u$ shares the two sites of $A_u$ and $b_u$. The pairs $V_u,W_{\bar u}$ share $B_u$ and $w_u$. All other such pairs, apart from $U_L,U_R$, have no common private sites and at most three common external sites.

Two $U$ points with different slots contact exactly when their signed cores agree. The derivative vanishes since neither position uses a pivot of the other. If the two $U$ points use the same slot, their core sites coincide. Different signs on them give contribution at most $k-2$ from the core, and the common slot adds at most one. Equal signs identify the same group, whose two incidences have opposite signs at the slot. When two $U$ points are in contact, their velocities can have a common axis. We will account for the resulting quadratic term when constructing the arc.

\paragraph{Fixing the remaining coordinates.}
We verify the hypotheses needed for the polynomial background. Write $S_i^+=S_i\cup F_i$ for a support enlarged by its free sites. To treat a target of colour $c$ it suffices to choose $k$ sites of $S_i$ of distinct colours avoiding $c$ so that any $S_j^+$ containing all of them either has the same support and free set as $i$, or contains at most $k-2$ of them in $S_j$. Indeed a violation of \eqref{eq:field-filter} after adjoining the target requires all $k+1$ sites to lie in $S_j^+$ and at least $k$ of them in $S_j$.

At $q=8$ take three sites of parent colours $4$ through $7$ and one of the first four colours, avoiding $c$. No other enlarged support contains those three parent sites except at the same cube or row. For a test use a private site and complete the choice arbitrarily, always avoiding $c$. If the only private site has colour $c$, take two slots and two of $H_0,H_1,H_2,H_7$. Only the test and its parent can contain both slots, and the parent contains neither slot in its support.

For a relay choose a site from each of the two indicated pairs and complete to four sites, always avoiding $c$.
\[
\begin{array}{c|cc}
 U_u & T_u\setminus T'_u & A_u\\
 V_u & T'_u & B_u\\
 W_u & A_u & B_{\bar u}
\end{array}
\]
Here we use the underlying sites of the signed vectors. In each row the second pair is private to the path. At $U_u$ the other relays that use $A_u$ miss $T_u\setminus T'_u$. At $V_u$ the other relays using $B_u$ are the two middle points, which contain no core site. At $W_u$ the two other relays using $A_u$ miss $B_{\bar u}$. These assertions hold for the enlarged supports.

At $q=6$ we use the five-colour version of the background proved at the end of Section~\ref{sec:coverage}. Give the sites $(D_0,D_1,D_2,G_0,G_1,G_2)$ colours $(0,1,2,3,4,5)$. For each $l$, assign both slots in \eqref{eq:cube-components} the colour $\kappa_l$, where $(\kappa_0,\kappa_1,\kappa_2)=(2,3,1)$. Give $(H_0,\ldots,H_5)$ colours $(1,2,4,5,0,3)$ and the row slots successive colours from $(0,3,4)$. A test has one padding site of colour $2$ and, for a two-term row, a second one of colour $4$. Give $B_L,B_R$ colours $(0,1),(2,3)$, and $b_L,b_R,w$ colours $4,5,0$. The two colours on $A_u$ depend on the occurrence at that end. In the table $ij$ denotes the pair of colours $i,j$.
\[
\begin{array}{c|ccc|ccc}
 &\multicolumn{3}{c|}{\text{cube index }l}&\multicolumn{3}{c}{\text{row slot}}\\
 &0&1&2&1&2&3\\ \midrule
 u=L &25&25&23&23&25&35\\
 u=R &14&01&04&13&01&01
\end{array}
\]
Each support thus meets at least five colour classes. At a corner two $G$ sites of colours different from $c$ suffice. At a row use $H_5$ and one of $H_0,H_1$ unless $c=3$, when $H_3,H_2$ suffice. At a test use the padding site of colour $2$ and one of $H_3,H_4$ unless $c=2$, when the first two slots suffice. In this last case the parent contains both slots only as free sites. At $U_u$ use one site each from $A_u,T_u$, at $V_u$ one each from $A_u,B_u$, and at $W$ one each from $B_L,B_R$. The table gives distinct colours avoiding $c$ in every case. Inspection of the positions and axes shows that no other enlarged support contains both sites of any of these relay pairs.

We can now fix the spanning background by a unique rotation at first order. Each remaining velocity is supported on its prescribed set of free coordinates. Following a comparison cycle gives weak inequalities in cyclic order and hence equalities. At a group with two corners we may choose either corner independently in this argument. Thus each scalar has a single value, and the row contacts impose exactly the reduced linear system. Conversely these assignments satisfy all the contact inequalities when $x\in C$. The identity rows recover the original parameters, so $x\mapsto[Vx]$ is injective even on $\R^d$.

\paragraph{Analytic extension.}
Let $x\in C$ satisfy all the inequalities $q_j(x)\le0$, and put $v=Vx$. For two $U$ points in contact, we control the mixed term by shortening only their common core. At $U_u$ put $d_i=T_u/\sqrt q$ and elsewhere put $d_i=p_i$. Set
\[
 y_i(t)=p_i-\alpha_i(t)d_i+t v_i,\qquad
 \alpha_i(t)=1-\sqrt{1-t^2\norm{v_i}^2/\norm{d_i}^2}.
\]
The identities $\ip{p_i}{d_i}=\norm{d_i}^2>0$ and $v_i\perp p_i,d_i$ give unit length. On a cube edge the inner product is exactly $s+2t^2q_j(x)$ by \eqref{eq:cube-edge}. Background points remain fixed. At a mixed contact no free site contributes, and every matching entry is unchanged or reduced in absolute value.

At a contact between two $U$ points, $d_i=d_j=d$. Subtracting the original inner product gives
\[
 tL_{ij}(v)-\tfrac12\norm{(\alpha_i-\alpha_j)d-t(v_i-v_j)}^2 .
\]
At every local contact other than a cube edge or a contact between two $U$ points, the free sets are disjoint. Write
$a=\ip{d_i}{p_j}$, $b=\ip{d_j}{p_i}$ and $f=\ip{d_i}{d_j}$. Then $a,b\ge0$, $f\le\min(a,b)$, and $a=0$ implies $\ip{d_i}{v_j}=0$, with the analogous implication for $b$. Indeed, with two full corrections $a=b=f=s$. If $i$ is a point $U_u$, the only possibilities for $j$ are a parent, $V_u$ or a test. Accordingly $qa$ is $k$, $k-2$ or $3$, the last case occurring only at $q=8$. Here $b=s$, $f=a$, and in the zero case the axis at $V_u$ misses $T_u$. For all sufficiently small $t>0$ the change of inner product is therefore at most
\[
 tL_{ij}(v)-\tfrac12(\alpha_i a+\alpha_j b)+\alpha_i\alpha_j f
 \ \le\ tL_{ij}(v).
\]
Indeed the two mixed terms involving $t\alpha_i,t\alpha_j$ are bounded by half the corresponding linear terms in $\alpha_i,\alpha_j$, and $0\le\alpha_i,\alpha_j\le1$. The finitely many noncontacts stay strict. This proves sufficiency, including when some quadratic inequalities hold with equality. The cube stresses and Lemma~\ref{lem:alt} now give \eqref{eq:joint}.

For arbitrary $x\in\R^d$, the same estimates show that the second coefficient is nonpositive off the cubes, regardless of the sign of the first coefficient. Summing the second coefficients against an equilibrium stress $\omega$ gives $Q_\omega(Vx)$ as in Section~\ref{sec:paths}. Thus \eqref{eq:dominate} holds on $V$ with $\mu_j$ twice the total edge weight on cube $j$. The argument with sums of rank-one matrices applies without change.

\paragraph{Normalization and construction time.}
Take $E=V/\sqrt6$ when $q=6$ and $E=V/\sqrt2$ when $q=8$. A positive rescaling amounts to a change of time in an arc. Its square can be absorbed into the stress weights, so both the exact realizations and the domination assertion persist. The matrices $\sqrt q\,X$ and $\sqrt q\,E$ have integral and rational entries, respectively. This proves rationality in a codeword basis. The linear equations removing a rotation on the background have rational coefficients in the same basis. Reading the identity rows then gives the rational inverse.

The cubes have bounded size. There are $2rd^2$ free sites per cube and at most $2^r$ occurrences per site. The binary reduction gives a polynomial number of rows and scalar occurrences, and each comparison requires only a bounded number of points and coordinates. Section~\ref{sec:sign} gives a polynomial bound for constructing the background. As at $1/4$, the defining equations on the standard basis vectors determine the columns of the scaled velocity matrix by rational elimination with polynomial bit length. This proves Theorem~\ref{thm:joint}.

\section[Consequences and restrictions]{Consequences and arithmetic restrictions}\label{sec:consequences}

By choosing different codes in Theorem~\ref{thm:joint}, we can vary the set of second-order extensions while keeping the first-order cone fixed.

\subsection{Second-order rigidity and positive definite stresses}
For a second-order rigid code, Lemma~\ref{lem:alt} gives an obstructing stress for each nonzero motion class. In Section~\ref{sec:product} one stress suffices for all nonzero classes. Connelly and Whiteley~\cite[Example~5.3.1]{CW} separated second-order rigidity from prestress stability for a bar framework with a two-dimensional flex space modulo rigid motions. For spherical codes the separation occurs in every motion dimension $d\ge2$. In Theorems~\ref{thm:gap} and~\ref{thm:topology} and Corollary~\ref{cor:rank} we state the construction at $1/4$. The same conclusions hold at $1/3$ and $1/2$ by the corresponding cases of Theorem~\ref{thm:joint}.

\begin{theorem}\label{thm:gap}
For each $d\ge2$ there is a spanning jammed spherical code $X$ with $s(X)=1/4$ and $\cM(X)\cong_{\Q}\R^d$ such that
\begin{enumerate}
\item every nonzero first-order class is obstructed at second order, and \eqref{eq:growth} holds,
\item for every proper linear subspace $U$ of $\cM(X)$, there is an equilibrium stress whose quadratic form is positive definite on $U$,
\item no equilibrium stress has a quadratic form positive definite on $\cM(X)$.
\end{enumerate}
In suitable coordinates $\mathcal K(X,E)=\R_{\ge0}I_d$.
\end{theorem}
\begin{proof}
We prescribe a family of trace-zero matrices spanning the trace-zero subspace of $\Sym(d)$. Apply Theorem~\ref{thm:joint} at $s=1/4$ with $C=\R^d$ and both signs of
\begin{equation}\label{eq:traceless}
                x_i^2-x_d^2\quad (i<d),\qquad
                2x_i x_j\quad (i<j).
\end{equation}
The matrices before adjoining their negatives form a basis of this subspace. Applied to $G$, the tests force all diagonal entries to agree and every off-diagonal entry to vanish. Theorem~\ref{thm:joint} therefore gives $\mathcal K(X,E)=\R_{\ge0}I_d$.

The ray contains no nonzero rank-one matrix, which proves (i) by \eqref{eq:joint}. Since $I_d\in\mathcal K(X,E)$, every stress matrix on the quotient has nonpositive trace, proving (iii).

Nonnegative combinations of the prescribed stresses realize every trace-zero symmetric form, since each sign is available. For a subspace $U$ of dimension $0<k<d$ take
\[
                      P_U-\frac{k}{d-k}P_{U^\perp}
\]
where the projections are orthogonal in the chosen coordinates on $\R^d$. The restriction to $U$ is the identity. For $U=\{0\}$ the assertion is vacuous, proving (ii).
\end{proof}

\begin{figure}[!htbp]
\centering
\includegraphics[width=.97\linewidth]{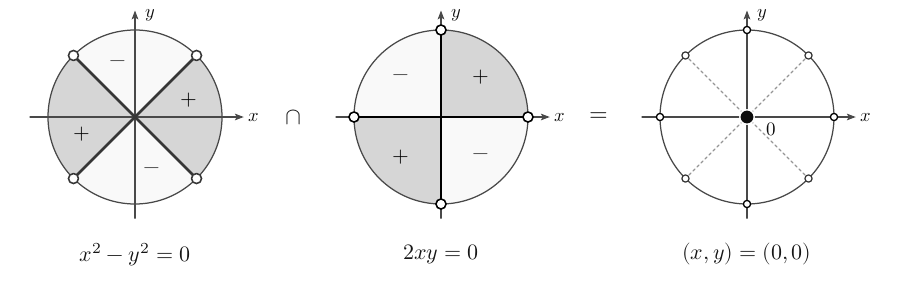}
\caption{The darker sectors show where each quadratic form is positive. Requiring $q\le0$ and $-q\le0$ for each form $q$ leaves its zero set. The diagonals and the coordinate axes meet only at the origin, so no unit direction satisfies all four tests.}\label{fig:gap}
\end{figure}

For $d=2$, Figure~\ref{fig:gap} illustrates the four tests $\pm(x^2-y^2)$ and $\pm 2xy$. Every nonzero vector makes some test strictly positive. Yet for \emph{any} stress form the sum of its values at $(1,0)$ and $(0,1)$ is nonpositive. This last conclusion uses \eqref{eq:dominate}. The four tests alone do not exclude the possibility that some other equilibrium stress has a positive definite form.

\begin{corollary}\label{cor:rank}
For every $1\le r\le d$ there is a spanning code $X$ with $s(X)=1/4$ and $\cM(X)\cong_{\Q}\R^d$ for which $\mathcal K(X,E)$ is the ray through $\operatorname{diag}(I_r,0)$. These codes are jammed exactly when $r\ge2$.
\end{corollary}
\begin{proof}
The specified ray is the intersection of the positive semidefinite cone with a rational linear subspace. Apply Theorem~\ref{thm:joint} to both signs of a rational basis of the annihilator of that subspace. For $r\ge2$ the ray contains no nonzero rank-one matrix. For $r=1$, the matrix $\e_1\e_1^\transpose$ generates the ray, so $\e_1$ satisfies every prescribed quadratic test. By \eqref{eq:joint} this nonzero direction is realized by an analytic arc, ruling out jamming.
\end{proof}

The constructions in Theorem~\ref{thm:gap} and Corollary~\ref{cor:rank} work equally well with $s(X)=1/3$ or $1/2$ in place of $1/4$. In each case Theorem~\ref{thm:joint} realizes the prescribed forms, and the domination inequality \eqref{eq:dominate} ensures that no other stress restricts $\mathcal K(X,E)$ further.

Thus the least rank of a nonzero matrix in $\mathcal K(X,E)$ can be arbitrarily large for jammed codes. For the codes in Theorem~\ref{thm:gap}, any collection of fewer than $d$ nonzero elements of $\cM(X)$ admits a common obstructing stress. No stress obstructs every vector of an orthonormal basis in the prescribed coordinates.

\subsection{Topology of the space of motion directions}
For a set invariant under positive scaling, its \emph{link} is the space of nonzero rays, equivalently its intersection with a unit sphere in the quotient span. We use the word cone here without requiring convexity.

\begin{theorem}\label{thm:topology}
The geometric realization of any finite simplicial complex is homeomorphic to the link of $\mathcal A(X)=\mathcal T(X)=\cM_2(X)$ for a spanning rational spherical code $X$ with $s(X)=1/4$. One can take $\cM(X)$ rationally isomorphic to an orthant.
\end{theorem}
\begin{proof}
Use one coordinate for each nonempty face. Let $P$ be the set of these faces ordered by inclusion. Take $C=\R_{\ge0}^{P}$ and impose
\[
                    x_F x_G\le0 \qquad(F,G\in P\text{ incomparable}).
\]
Nonnegativity now forbids two incomparable faces from both having positive coordinates. Thus the allowed supports are exactly the chains. Each nonzero ray meets $\sum_F x_F=1$ once. This section is the order complex of $P$, hence the barycentric subdivision of the original complex.

The homeomorphism sends the vertex labelled by $F$ to the barycentre of $F$ and is affine on each chain. Theorem~\ref{thm:joint} at $1/4$ supplies the code. If there are no nonempty faces, the link is empty.
\end{proof}
The same orthant and quadratic inequalities realize this link at $1/3$ and $1/2$, with rational coordinates by the observation following Corollary~\ref{cor:class}. Each ray in this link is represented by the initial velocity of an analytic motion leaving the orbit. For the jammed codes of Theorem~\ref{thm:gap} the link is empty.

\subsection{Deletion of constraints}

In Theorem~\ref{thm:family} we changed signs on fixed supports. Here we fix the code itself and realize all subsystems of the inequalities in Theorem~\ref{thm:joint} by deleting points.

\begin{proposition}\label{prop:deletion}
Fix $s\in\{1/4,1/3,1/2\}$ and a finite family of inequalities $f_j(x)\le0$ on $\R^d$, where each $f_j$ is a rational linear or quadratic form. There is a spanning code $X$ with $s(X)=s$ and pairwise disjoint subsets $D_j\subset X$ such that, for every set $J$ of retained indices, including $J=\varnothing$,
\[
                   X_J=X\setminus\bigcup_{j\notin J}D_j
\]
spans the same space and has $s(X_J)=s$. Modulo rotations, its first-order motion cone is given by the retained linear inequalities, and \eqref{eq:joint} holds for the retained system. In every subsystem the same velocity components recover $x$ from the unique representative vanishing on the common spanning background. For each linear inequality, $D_j$ consists of a single point.

One may also impose $\sum_i x_i^2\le0$ permanently. Then \eqref{eq:joint} holds for each augmented subsystem, the first-order cones are unchanged and every $X_J$ is jammed.
\end{proposition}
\begin{proof}
Keep all equations defining the auxiliary scalars, even those used only in tests that may be deleted. Give each scalar $u$ a permanent identity row $u-u\le0$. For a linear form of value $z$, use a separate row $z+z-z\le0$. Mark only its fixed test point for deletion, leaving the row point and its three slots in place.

At $1/4$ mark all points in the layers of each quadratic test, together with its modified test points $Z$ from Section~\ref{sec:layerpins}. Keep the corresponding row points $H$. Only row slots occur in the comparison cycles, so these cycles remain intact. Each surviving layer retains both comparisons for every sign pattern.

At $1/3$ and $1/2$ the corners of the cubes in Section~\ref{sec:cube-tests} themselves occur in the comparison cycles. To keep these cycles closed after deletion, use a distinct scalar for each form $P_z$ or $N_z$ on each cube, even when two such forms coincide. Write $a,b$ for the values of the two slots of its identity row, in that order. The fixed test point imposes $a\le b$ independently of the comparison path between the two slots.

In the cycle for this scalar, place all its groups of corners between $a$ and $b$ in the direction from $a$ to $b$, with all other row slots on the return path. For a quadratic test $j$, let $D_j$ consist of all corners of its cube and, for each scalar on the cube, all intermediate points along the chain from $a$ through its groups to $b$. Both endpoint slots and their test remain. Each such scalar belongs to just one cube, and distinct paths have distinct intermediate points. Thus the marked sets are disjoint.

When a cube is deleted, the permanent comparison $a\le b$ replaces the entire chain from $a$ to $b$. The remaining inequalities around each cycle force equality throughout, including at every surviving intermediate point. At $1/3$ either corner of a two-corner group can be used in the chain, so both values are determined.

At all three angles choose the background once for the full code. It still spans and attains $s$ after any deletion. Each surviving point retains all its background contacts. With the background fixed, its velocity is therefore supported on the same free coordinates as before. Thus the comparison equalities and defining rows determine every velocity from $x$. Conversely, the prescribed velocities satisfy all remaining first-order contact inequalities precisely when $x$ satisfies the retained linear inequalities. The identity rows for the original variables recover $x$.

The stress for each retained quadratic test is supported on its own layer cycle or cube and the background. Lemma~\ref{lem:alt} therefore gives necessity of that test. For sufficiency apply the analytic formulas of Sections~\ref{sec:paths} and~\ref{sec:cube-tests} directly to the surviving points. On a layer cycle or cube the estimates use only its own quadratic inequality. All other contacts require only the surviving first-order inequalities. This proves \eqref{eq:joint}. A permanent sum of squares reduces the right-hand side to $\{0\}$ without restricting first-order motions, so the jamming criterion following Theorem~\ref{thm:joint} applies.
\end{proof}

\paragraph{Deleting a single point.}\label{sec:optional-point}
At the kissing angle a single point can control a whole system of linear equations. More precisely, for any finite list $C_i$ of rational polyhedral cones one can choose a common spanning set of size at least $\capbound$ in every sufficiently large dimension and mutually orthogonal optional points $u_i$. Keeping the points indexed by $I$ gives a jammed code with motion cone $\prod_{i\notin I}C_i$. The configuration with all optional points is infinitesimally rigid.

To see this, use the construction of Section~\ref{sec:large} on the direct product. For every original variable of block $i$ introduce two distinct copies with values $x$ and $-x$ by permanent equations. Requiring both values to be nonpositive forces $x=0$. One point $u_i$ imposes these inequalities on all the copies in block $i$. At squared norm two let $u_i$ be positive on eight new positions $H_0,\ldots,H_7$ private to block $i$, with no free position. For each copy, with variable positions $D,G,f$, use a fresh $z$ and three more words as follows. All displayed signs represent entries of magnitude $1/2$.
\[
\begin{array}{c|l|c}
 &\text{signed positions}&\text{free position}\\\hline
 B_0&g_2,g_3,-d_2,z,H_0,H_1,H_2,H_3&H_4\\
 B_1&g_2,g_3,d_1,d_4,f,H_0,H_1,-H_4&d_2\\
 B_2&g_2,g_3,d_1,d_4,-f,H_0,H_1,H_4&d_2
\end{array}
\]
The two keys for $B_0$ are $\{d_2,z,H_0,H_1\}$ and $\{g_2,g_3,H_2,H_3\}$. For $B_1,B_2$ take $\{d_4,f,H_4,H_0\}$ and $\{d_1,g_2,H_4,H_1\}$. For $u_i$ split the eight sites into $\{H_0,H_2,H_5,H_6\}$ and its complement. These keys satisfy Lemma~\ref{lem:reserve}. The only shared support among the new words of one copy is that of $B_1,B_2$, whose signs agree away from $f,H_4$.

Let $w_j$ denote the scalar velocity of $B_j$ on its free axis. The contacts of the variable centre with $B_1,B_2$ and of $B_0$ with $B_1,B_2$ give, respectively,
\[
 x+w_1\le0,\qquad -x+w_2\le0,\qquad
 -w_0-w_1\le0,\qquad w_0-w_2\le0.
\]
Summing forces equality throughout, hence $(w_0,w_1,w_2)=(x,-x,x)$. The contact between $B_1$ and $B_2$ is stationary. Other copies meet in at most three sites except for the common four $H$ sites of two $B_0$ words, again a stationary contact. A variable neighbour loses one of the four matching signs of the centre, and relays meet the new supports in at most three sites. Finally $u_i$ touches precisely the $B_0$ words of its block among these new words, imposing $w_0\le0$ on all of them. The permanent stars still exclude every nonzero class at second order. Deletion can also change actual rigidity without affecting the existence of nontrivial jets at any ordinary order, as we shall see in Theorem~\ref{thm:delete-one}.

\subsection{Algebraic models of jammed codes}\label{sec:scope}

Even for codes with arbitrary real coordinates, jamming imposes an arithmetic condition on the motion cone. To state it, let $\mathbb A$ be the field of real algebraic numbers. A cone has an \emph{algebraic model} if it is linearly isomorphic over $\R$ to a cone given by finitely many homogeneous linear inequalities with coefficients in $\mathbb A$. Thus algebraicity is required in some basis of the span, which need not be the given one.

\begin{proposition}\label{prop:alg}
For fixed $n,N$ there are only finitely many labelled jammed codes up to orthogonal transformations. Each has an algebraic Gram matrix, and its first-order motion cone modulo rotations has an algebraic model.
\end{proposition}
\begin{proof}
\emph{Removing the orthogonal group.} Write $G(P)=(\ip{p_i}{p_j})_{ij}$ for the Gram matrix of a labelled tuple $P$. This matrix determines the tuple up to an orthogonal transformation. Indeed, equality of Gram matrices gives equality of the squared norms of all corresponding linear combinations. The induced isometry of the spans extends to an orthogonal map of $\R^n$.

\emph{Expressing jamming.} Let $F(P,t)$ mean that $G(P)_{ii}=1$ for all $i$ and $G(P)_{ij}\le t$ for $i\ne j$. A matrix $G$ represents a jammed code precisely when there exist $P$, $t<1$ and $r>0$ such that $G=G(P)$, the condition $F(P,t)$ holds with equality on some off-diagonal pair, and
\[
  \forall Y\quad
  \bigl(F(Y,t)\ \text{and}\ \norm{y_i-p_i}^2<r^2\ \text{for every }i\bigr)
      \ \Longrightarrow\ G(Y)=G(P).
\]
The condition $t<1$ ensures distinctness.

\emph{Countability.} Choose a member of a countable basis of $(\R^n)^N$ containing $P$ and contained in the displayed neighbourhood. If the same basic open set is chosen for two tuples, label them $P_1,P_2$ so that $t_1\leq t_2$. Then $P_1$ is feasible at threshold $t_2$ and lies in the chosen neighbourhood of $P_2$. Hence $G(P_1)=G(P_2)$.

\emph{From countability to finiteness.} The conditions on the witnesses are polynomial equalities and inequalities with rational coefficients and real quantifiers. By quantifier elimination \cite[Theorem~2.77]{BPR}, each coordinate projection of the set of jammed Gram matrices is semialgebraic over $\Q$. It is also countable. Away from the finitely many roots of the nonzero polynomials in a description, membership is locally constant. Since a countable set contains no interval, the projection consists of finitely many algebraic numbers. There are only finitely many entries in $G$, proving both claims about the Gram matrices.

\emph{Choosing algebraic coordinates.} Fix an ordering of the $nN$ coordinates. Each nonempty compact fibre $G(P)=G$ has a unique lexicographically least tuple, since successive minimization of the coordinates leaves a nonempty compact set at each stage.

As $G$ ranges over the jammed Gram matrices, the selected tuples form a finite set definable over $\Q$. Indeed, each minimization only compares one entry with the corresponding entries of tuples in the same fibre satisfying the earlier minimum conditions. The preceding one-variable argument now applies to every selected coordinate.

Finally, choose standard coordinate vectors in velocity space whose images form a basis modulo rotations. On their span \eqref{eq:flex} has algebraic coefficients. The quotient map restricts to an isomorphism there, and adding a rotation preserves all the constraints. This gives an algebraic model.
\end{proof}

The coordinates of a ray depend on the basis and on the choice of generator. A cross-ratio gives an obstruction invariant under both choices.

\begin{example}\label{ex:pi}
No jammed spherical code realizes the three-dimensional cone
\[
                \cone\{(1,t,t^2):t\in\{0,1,2,3,\pi\}\}.
\]
Put $v_s=(1,s,s^2)$. The functional $z-2sy+s^2x$ takes the value $(t-s)^2$ at $v_t$, so each displayed ray is exposed. Suppose a linear injection $L$ maps this cone onto an algebraic model. At $Lv_s$ the common kernel of the active rows is a line. Indeed, every vector in this kernel permits small displacements of both signs, and extremality forces both displaced points onto the ray. Solving the active equations over $\mathbb A$ therefore gives an algebraic vector $w_s=c_s Lv_s$ with $c_s>0$.

In the basis $w_0,w_1,w_2$ of their span, write $w_s=A_sw_0+B_sw_1+C_sw_2$. These coefficients are algebraic by solving a nonsingular three-row subsystem. Modulo the first basis vector, the identity
\[
 v_s\equiv s(2-s)v_1+\tfrac12s(s-1)v_2 \pmod{\R v_0}
\]
gives $B_s=c_s s(2-s)/c_1$ and $C_s=c_s s(s-1)/(2c_2)$. Thus the ordered cross-ratio is
\[
    \frac{B_\pi/C_\pi}{B_3/C_3}=\frac{2(\pi-2)}{\pi-1}.
\]
All scale factors cancel. If this value were algebraic, solving for $\pi$ would contradict Lindemann's theorem \cite{Lindemann}. Proposition~\ref{prop:alg} now excludes a jammed realization.
\end{example}

\subsection{Rational initial velocities}\label{sec:rational-velocities}

For a code with rational coordinates, a class in $\mathcal A(X)$ is \emph{rational} if it has a rational representative. The higher Taylor coefficients of the arc need not be rational. By Theorem~\ref{thm:joint}, $\mathcal A(X)$ can consist of the two lines $u^2=2v^2$ in $\cM(X)\cong_{\Q}\R^2$. The only rational class is then zero.

\begin{corollary}\label{cor:rational-velocities}
For spherical codes with rational coordinates, deciding whether $\mathcal A(X)$ contains a nonzero rational class is equivalent under computable many-one reductions to Hilbert's tenth problem over $\Q$.
\end{corollary}

\begin{proof}
A nonzero analytic germ nonnegative to the right of zero is a power of $t$ times the square of an analytic unit. Thus a real analytic spherical arc $y$ through $X$ is feasible if and only if each slack $s(X)-\langle y_i(t),y_j(t)\rangle$, $i\ne j$, has the form $A_{ij}^2+tB_{ij}^2$ with $A_{ij},B_{ij}$ analytic. For an identically zero slack, take $A_{ij}=B_{ij}=0$. Including the constraints $\|y_i\|^2=1$, the system has total degree at most three.

Taking one pair of slack variables for each unordered pair of points gives $m=nN+2\binom N2$ scalar unknowns. We need only the first jet of a solution, that is, its constant and linear terms. By Lemma~\ref{lem:first-jets} we can compute an integer $L=L(m)\ge2$ such that a prescribed first jet extends to a real analytic solution if and only if it extends to a solution modulo $t^L$. Equating coefficients through degree $L-1$ gives a finite system of polynomial equations over $\Q$ for the truncated series.

Since $X$ is rational, the annihilator of $\cR(X)$ has a rational basis $\ell_1,\ldots,\ell_r$. In addition to the truncated equations and $y(0)=X$, impose
\[
 v=y'(0)+KX,\qquad K^\transpose=-K,\qquad
 \sum_{\nu=1}^r\ell_\nu(v)^2>0 .
\]
The last inequality excludes exactly the rotations. Real quantifier elimination~\cite{BPR} over all variables except $v$ gives a formula over $\Q$ for the representatives of nonzero classes in $\mathcal A(X)$. We may write it using only conjunctions and disjunctions of polynomial equalities and strict inequalities.

For rational $v$, a strict inequality $P>0$ is equivalent to $Pw=1$ and $P=\sum_{i=1}^4 z_i^2$ for some rational $w,z_i$. Indeed, if $P=m/n>0$ with $m,n$ positive integers, write $mn$ as a sum of four integer squares by Lagrange's theorem and divide by $n^2$. With distinct auxiliary variables, sums of squares give conjunctions and products give disjunctions. Clearing denominators yields one integer polynomial.

For the reverse reduction, let $F$ be an integer polynomial. Introduce a coordinate $z_G$ for each distinct subexpression $G$ of $F$, including variables, constants and $F$ itself. With a homogenizing variable $h$, the equations for a constant, sum and product are $hy=ch^2$, $hy=h(u+v)$ and $hy=uv$, respectively. Let $D$ be the real solution set of these equations together with
\[
 hz_F=0,\qquad a^2-2b^2=h^2,\qquad z_G^2\le a^2\quad\text{for every subexpression }G.
\]
For rational solutions, $h=0$ forces $a=b=0$ and hence $z=0$. If $h\ne0$, $z/h$ gives the values of the subexpressions at a rational zero of $F$. Conversely, at any rational zero we may take $h=1$ and choose $a$ large enough to bound the absolute values of all subexpressions, since iterating $(a,b)\mapsto(3a+4b,2a+3b)$ from $(1,0)$ preserves $a^2-2b^2=1$.

Apply Theorem~\ref{thm:joint} on the full space with both signs of each equation. At $1/4$ we obtain a spanning rational code with $\mathcal A(X)=\{[Ex]:x\in D\}$ and $E$ rational. At $1/3$ and $1/2$ the same holds by the effective changes of basis following Corollary~\ref{cor:class}. Now $[Ex]$ is rational exactly when $x$ is rational. Indeed, for a rational representative $v$, the system $v=Ex+KX$, $K^\transpose=-K$, has rational coefficients and determines $x$ uniquely. This proves the reverse reduction at each angle, even for spanning codes.
\end{proof}

\begin{remark}[Fixed motion dimension]\label{rem:fixed-motion}
Bhargava and Burungale~\cite[Corollary~1.2(3)]{BB} state that rational solvability of quartics in some fixed $k$ variables is undecidable. Under this assumption the problem in Corollary~\ref{cor:rational-velocities} is undecidable even for $\cM(X)\cong_{\Q}\R^d$ and $d=\binom{k+2}{2}+2$. The ambient dimension and number of points may vary.

Pairing factors in the homogenization of a quartic $F$ gives a quadratic form $Q_F$ with $Q_F(uu^\transpose)=F(u_1,\ldots,u_k)$ for $u_0=1$. For a symmetric matrix $Z=(z_{ij})_{0\le i,j\le k}$ and scalars $a,b$, let $D$ be defined by
\[
 Q_F(Z)=0,\quad \operatorname{rank} Z\le1,\quad a^2-2b^2=z_{00}^2,\quad \sum_{i,j}z_{ij}^2\le a^2.
\]
Again $h=z_{00}\ne0$ at a nonzero rational solution. The vanishing $2\times2$ minors give $Z=h uu^\transpose$ with $u_i=z_{0i}/h$, so $0=Q_F(Z)=h^2 F(u_1,\ldots,u_k)$. Conversely, a rational zero $x$ gives $Z=uu^\transpose$ with $u=(1,x)$ and $a,b$ as above. The real solution $Z=0$, $(a,b)=(\sqrt2,1)$ always gives a nonzero direction.

At $1/4$, Theorem~\ref{thm:joint} gives a spanning $X$ with sixteen nonzero entries $\pm1/4$ per point. The map $x\mapsto[Ex]$ identifies $\R^d$ with $\cM(X)$ and gives $\mathcal A(X)=\mathcal T(X)=\cM_2(X)=\{[Ex]:x\in D\}$. In particular the real solution above gives a nonzero class. The rational realizations at $1/3$ and $1/2$ give the same identifications with the same $d$, so the conditional conclusion holds at both angles as well.
\end{remark}

\paragraph{Open questions.}
Theorem~\ref{thm:main} and Proposition~\ref{prop:alg} leave open whether every cone with an algebraic model occurs for a jammed code.

A second problem is to bound the minimum dimension and cardinality needed to realize a given rational cone. The exponents in Corollary~\ref{cor:size} reflect the choice of polynomial blocks and give no corresponding lower bounds.

\section[The complexity of rigidity]{The complexity of deciding rigidity}\label{sec:complexity}

Cohn et al.~\cite[Section~8]{CJKT} asked how to decide rigidity efficiently and suggested higher-order analogues of the infinitesimal rigidity test. We prove $\AR$-hardness even on a family for which rigidity and second-order rigidity coincide.

\subsection{The decision problem}\label{sec:decision}

Section~\ref{sec:rational-velocities} concerns rational initial velocities. Here only the given code $X$ must have rational coordinates. We allow arbitrary real deformations.

The input consists of $N\ge2$ distinct labelled rational unit vectors in $\R^n$. Both $N$ and $n$ may vary. We use a dense binary encoding. More precisely, unary headers give $N,n$ and a field width $w$. The common positive denominator occupies $w$ bits. The $Nn$ numerators follow in row order, each with a sign bit and $w$ bits for its magnitude, including zeros. This convention is polynomially equivalent to listing the coordinates as binary fractions with individual denominators. In one direction use their product, whose bit length is at most the sum of their bit lengths. The required width and both dimensions are then bounded by a polynomial in the original input length. In the other direction repeat the common denominator. Deformations take place in $\R^n$ at the bound $s(X)$.

Write $\ER$ for the class of problems reducible in polynomial time to deciding the truth of existential sentences over $\R$ in the language of ordered rings, and $\AR$ for the complement class. Reductions are deterministic many-one reductions on binary strings. For each decision problem we reject invalid encodings and check the stated restrictions as part of validity. Complements are taken in the set of all binary strings, so an invalid string belongs to the complement. On valid inputs the complement of rigidity is nonrigidity. Rational arithmetic determines validity and all contacts in polynomial time.

\begin{theorem}\label{thm:complexity}
Deciding rigidity of a spherical code with rational coordinates is
$\AR$-complete. This remains true under each of the following restrictions, both for general codes and for codes required to span their ambient space.
\[
\begin{array}{c@{\qquad}l}
 s(X) & \text{allowed coordinates}\\[2pt]
 1/4 & 0,\ \pm 1/4\\
 1/3 & 0,\ \pm 1/6,\ \pm 1/3,\ \pm 1/2,\ \pm 2/3\\
 1/2 & 0,\ \pm 1/4,\ \pm 1/2
\end{array}
\]
In the first row the unit norm forces every point to have exactly sixteen nonzero coordinates. The last row applies to kissing configurations.
\end{theorem}

The finite alphabets in Theorem~\ref{thm:complexity} admit equivalent fixed-width encodings. For example, in the first row we test $4x_{ij}\in\{0,\pm1\}$ by cross multiplication and use two bits for each resulting symbol. Conversely, dividing the decoded integers by four recovers the coordinates. The other rows use denominators six and four, respectively. These tests do not require reduced fractions.

Infinitesimal rigidity can be decided by linear programming. Applying the elementary skew matrices to $X$ gives a rational matrix whose columns span $\cR(X)$. Gaussian elimination yields a basis of its left kernel of polynomial bit length, by the determinant bounds for minors after clearing denominators. For each $\ell$ in a rational basis of the annihilator of $\cR(X)$, solve \eqref{eq:flex} with $\ell(v)=1$ and with $\ell(v)=-1$ separately. By positive rescaling, a nonrotational motion exists exactly when one of these polynomially many systems is feasible.

Rigidity of linkages with prescribed bar lengths is also $\AR$-complete~\cite[entry~CG66]{SCM}. For spherical codes the constraints are one-sided, the bound is the same for all pairs and the positions determine the contacts.

\emph{Membership.}
For $Y=(y_i)_{i=1}^N$ write $G(Y)=(\ip{y_i}{y_j})_{ij}$. Consider the set of displacements
\[
 \mathcal D_X=\{Y-X:\ \norm{y_i}=1\ (1\le i\le N),\
             s(Y)\le s(X),\ G(Y)\ne G(X)\}.
\]
Equality of Gram matrices characterizes the orthogonal orbit even for nonspanning codes (proof of Proposition~\ref{prop:alg}). Thus $X$ is nonrigid precisely when the origin lies in the closure of $\mathcal D_X$. Substituting $y_i=x_i+z_i$ gives a quantifier-free description of polynomial bit length, with one norm equation per point, one inequality per pair and a disjunction over unequal Gram entries. Deciding whether the origin lies in the closure of a semialgebraic set belongs to $\ER$~\cite[entry~A37]{SCM}. Thus rigidity belongs to $\AR$. When spanning is required, the complement includes the additional disjunct
\[
              \exists u\in\R^n\quad
              \sum_k u_k^2>0,\qquad \ip{u}{x_i}=0\quad(1\le i\le N).
\]
Invalid encodings and violations of the prescribed coordinate or inner product restrictions give true instances of the complement.

\subsection{From real feasibility to quadratic tests}\label{sec:bounded-tests}

We use the $\ER$-complete problem \textup{ETR-INV} of Abrahamsen, Adamaszek and Miltzow~\cite[Theorem~7]{AAM}. An instance consists of $b$ variables $x_i\in[1/2,2]$ and a list of $a$ equations of the forms
\[
                   x_i=1,\qquad x_i+x_j=x_k,\qquad x_i x_j=1 .
\]
After removing unused variables and renumbering, $b$ is bounded by the input length. Introduce a homogenizing variable $z_0$ and put $y=(z_0,z_1,\ldots,z_b)$. For $1\le i\le b$ impose
\begin{equation}\label{eq:box-hom}
                 (2z_i-z_0)(z_i-2z_0)\le0 .
\end{equation}
For an equation of the first or second type impose, respectively,
\[
                 (z_i-z_0)^2\le0,\qquad (z_i+z_j-z_k)^2\le0 .
\]
For an equation of the third type impose both $z_i z_j-z_0^2\le0$ and $z_0^2-z_i z_j\le0$. Denote the resulting forms by $q_1,\ldots,q_m$ and put
\[
                D=\{y\in\R^{b+1}:q_j(y)\le0\ (1\le j\le m)\}.
\]
If $z_0=0$, \eqref{eq:box-hom} forces every $z_i$ to vanish. If $z_0\ne0$, division by $z_0^2>0$ shows, for either sign of $z_0$, that $x_i=z_i/z_0$ solves the instance. Every solution arises with $z_0=1$. Consequently
\begin{equation}\label{eq:inv-feasible}
     \text{the instance is satisfiable}\quad\Longleftrightarrow\quad D\ne\{0\}.
\end{equation}

\subsection{A polynomial-time realization}\label{sec:efficient}

\begin{proposition}\label{prop:efficient}
For each row of Theorem~\ref{thm:complexity}, the tests in Section~\ref{sec:bounded-tests}
can be converted in deterministic polynomial time into a spanning
code $X$ of the indicated type and a rational linear map $E$ such that
$y\mapsto[Ey]$ induces the identifications
\begin{equation}\label{eq:efficient}
 \cM(X)\cong_{\Q}\R^{b+1},\qquad
 \mathcal A(X)=\mathcal T(X)=\cM_2(X)
      =\{[Ey]:y\in D\}.
\end{equation}
The code is rigid if and only if $D=\{0\}$.
\end{proposition}

\begin{proof}
Represent each test by a symmetric matrix, splitting the coefficient
of each mixed term equally between its two entries. There are at most
$b+2a$ matrices of order $b+1$ with bounded coefficients. Their dense
encodings have polynomial length. Apply Theorem~\ref{thm:joint} with
$C=\R^{b+1}$. At $1/4$ use the sixteen-site construction of Section~\ref{sec:classification} directly. Every row already has exactly sixteen nonzero coordinates, all $\pm1/4$, and the velocity matrix is rational. No change of basis is needed.

For the other two rows, denote the velocity map before the change of basis by $E_0$. At $1/2$ the points have the form $u/\sqrt8$ with $u\in \{0,\pm1\}^{8p}$. The construction also gives the rational
matrix $\sqrt2 E_0$. On each pair of coordinates use the orthogonal transformation
\[
 U=\frac{1}{\sqrt2}H,\qquad
 H=\begin{pmatrix}1&1\\1&-1\end{pmatrix}.
\]
Suppressing the block indices, the transformed point and the corresponding rows of $E$ are
$Hu/4$ and $H(\sqrt2 E_0)/2$, respectively. Thus the point coordinates
are $0,\pm1/4,\pm1/2$ and the velocity map is rational.

At $1/3$ use the modification of Section~\ref{sec:cube-tests} proved in
Appendix~\ref{app:punctured-six}. It gives points $u/\sqrt6$
with $u\in\{0,\pm1\}^{6p-2}$ and a rational matrix $\sqrt6 E_0$.
Since $p$ is odd, $4$ divides $6p-2$. On each group of four
coordinates use
\[
 V=\frac{1}{\sqrt6}K,\qquad
 K=\begin{pmatrix}
  2&1&1&0\\
  1&-2&0&1\\
  1&0&-2&-1\\
  0&1&-1&2
 \end{pmatrix}.
\]
Here $K^{\mathsf T}K=6I_4$. The new entries are given blockwise
by $Ku/6$ and $K(\sqrt6 E_0)/6$. Each row of $K$ has absolute row
sum four, giving precisely the claimed bound on the numerators.

A common orthogonal transformation preserves the full Gram matrix,
conjugates rotations to rotations and carries feasible arcs,
velocities and second-order extensions bijectively to their
counterparts. It also preserves spanning. Thus
\eqref{eq:efficient} and the rigidity criterion follow from
Theorem~\ref{thm:joint}. In the new coordinates both $X$ and $E$ are rational. For a rational feasible representative $v$, the system $v=Ey+\Omega X$, $\Omega^\transpose=-\Omega$, has rational coefficients. Injectivity modulo rotations gives uniqueness of $y$, so elimination gives a rational inverse on the quotient. Each entry of the transformed matrices is a fixed rational linear combination of at most four entries of the corresponding rational array. The product of their denominators has bit length at most the sum of the individual bit lengths. Thus both matrices can be written in polynomial time.
\end{proof}

\begin{proof}[Conclusion of the proof of Theorem~\ref{thm:complexity}]
For each maximum inner product, \eqref{eq:inv-feasible} and Proposition~\ref{prop:efficient} identify satisfiable instances with nonrigid codes. We map malformed \textup{ETR-INV} instances to the rigid code obtained from the inconsistent equation $x_1+x_1=x_1$ on $[1/2,2]$. All outputs, including this default code, are valid and span. Thus the same map sends the complement of \textup{ETR-INV}, including malformed strings, to the rigidity language and sends satisfiable instances outside it. This proves $\AR$-hardness. To pass from the complement of rigidity to the language of valid nonrigid codes, keep valid inputs and replace any invalid input by the image of a fixed satisfiable instance, for example $x_1=1$. For the reverse reduction use the fixed rigid image above. Both substitutions preserve the imposed alphabet and spanning condition.
\end{proof}

\begin{corollary}\label{cor:second-complexity}
Deciding whether $\cM_2(X)=\{0\}$ is $\AR$-complete
under the same input restrictions as in Theorem~\ref{thm:complexity}.
Hardness holds even when $\cM(X)$ is a nonzero vector space
and every class admitting a second-order extension is the velocity
class of a feasible analytic arc.
\end{corollary}

\begin{proof}
For a valid input satisfying the restrictions, the complement is
witnessed by $v,w$ satisfying \eqref{eq:flex}, \eqref{eq:jet1} and \eqref{eq:jet2} with
$v\notin\cR(X)$. The conditional inequalities in \eqref{eq:jet2} are disjunctions. A rational basis of the annihilator of
$\cR(X)$ gives a polynomial-size test for nonmembership.
This yields an existential formula over $\R$. The remaining cases, including invalid inputs and failure to span when spanning is required, are handled as in Section~\ref{sec:decision}.

For hardness use the same reduction. By \eqref{eq:efficient}
the associated code satisfies $\cM_2(X)=\{0\}$ exactly when $D=\{0\}$,
and $\cM_2(X)=\mathcal A(X)$. Its first-order motion space
has dimension $b+1\geq 1$.
\end{proof}
\begin{corollary}[Rigidity at a fixed order]\label{cor:fixed-order}
For each fixed integer $k\ge2$, deciding whether $\cM_k(X)=\{0\}$ is $\AR$-complete under the input restrictions of Theorem~\ref{thm:complexity}, including each of its three fixed maximum inner products.
\end{corollary}
\begin{proof}
On the output of Proposition~\ref{prop:efficient}, \eqref{eq:efficient} and \eqref{eq:jet-sandwich} give $\cM_k(X)=\cM_2(X)$. Thus the same reduction proves hardness. For membership, quantify the $k$ real coefficient arrays in \eqref{eq:jet-coeff} and require the diagonal equations and the nonrotation condition on $v_1$ from Corollary~\ref{cor:second-complexity}. For each contact impose
\[
 \left(\bigwedge_{b=1}^k g_{ij}^{(b)}=0\right)
 \ \lor\
 \bigvee_{b=1}^k\left(\bigwedge_{a=1}^{b-1} g_{ij}^{(a)}=0
                       \ \land\ g_{ij}^{(b)}<0\right).
\]
There are $k$ equations per point and at most $k(k+1)$ atomic tests per contact. Each coefficient is a sum of at most $(k+1)n$ products. With $k$ fixed these formulas can be written in polynomial time and express the complement on valid inputs. The input checks are the same as in Corollary~\ref{cor:second-complexity}.
\end{proof}

\section[Higher-order rigidity]{Higher-order rigidity and contact growth}\label{sec:higher}

For the codes in Proposition~\ref{prop:efficient}, every velocity class that extends to second order is realized by an analytic arc. How late can the first obstruction occur in a jammed kissing configuration?

For a code $X$ let $d(X)$ be the least $d\ge1$ for which $\cM_d(X)=\{0\}$, with $d(X)=\infty$ if there is no such $d$. We call a finite $d(X)$ the \emph{first forbidden order}. We compare it with a quantity defined entirely in terms of nearby configurations. Write
\begin{equation}\label{eq:radius-growth}
 r_X(Y)=N^{-1/2}\dist(Y,O(n)X),\qquad
 \delta_X(r)=\min_{r_X(Y)=r}\max\{0,s(Y)-s(X)\},
\end{equation}
where $Y$ consists of $N$ unit vectors. The factor $N^{-1/2}$ converts the distance of Section~\ref{sec:stress} to root-mean-square distance and has no effect on exponents. For $-1<s(X)<1$ all small radii occur, by moving one end of a contact along a great circle. The minimum is attained by compactness. For a jammed code it is positive at every sufficiently small positive radius.

Unless stated otherwise, in Sections~\ref{sec:higher} and~\ref{sec:actual} and Appendix~\ref{app:lift} we consider finite kissing configurations satisfying $s(X)=1/2$. A jammed configuration of this kind spans. Otherwise moving one point of a contact towards a unit normal to the span decreases the inner products at all its contacts, and changes the Gram matrix.

Similar difficulties arise for bar frameworks. Connelly and Servatius~\cite{CS} exhibited a flexible framework for which every third-order flex has trivial first derivative. Tachi~\cite{Tachi} compares changes in bar lengths with arclength along a path. Gortler, Holmes-Cerfon and Theran~\cite[Theorems 3.7 and 3.13]{GHT} relate the growth of an analytic energy to the ratio of two orders of vanishing. Here the displacement is the distance to the orthogonal orbit and the error is the largest positive increase in a contact inner product. This one-sided maximum need not be analytic. Squaring the error would double its growth exponent. Our question is which pairs of obstruction order and growth exponent occur for kissing configurations at the fixed angle $\pi/3$.

\subsection{From a jet to an upper estimate}

Let $G(Y)$ be the labelled Gram matrix. Write $R_X(h,k)$, $1\le h\le k$, if some one-sided $k$-jet has its first change of Gram matrix at order $h$. Thus in \eqref{eq:jet-coeff} all $g_{ij}^{(b)}$ with $b<h$ vanish and at least one $g_{ij}^{(h)}$ is nonzero. We include the noncontacts in this test. A change of coordinates depending on time can introduce terms of low order in individual positions without changing any entry of $G$.

\begin{lemma}\label{lem:gram-orders}
The assertion $R_X(h,k)$ is equivalent to the existence of an analytic arc of unit vectors $Y(t)$ through $X$ satisfying, as $t\downarrow0$,
\[
 \|G(Y(t))-G(X)\|_\infty=\Theta(t^h),\qquad
 s(Y(t))\le s(X)+O(t^{k+1}).
\]
Here the norm is the maximum absolute entry. If $X$ spans, then $R_X(1,k)$ is equivalent to $\cM_k(X)\ne\{0\}$.
\end{lemma}
\begin{proof}
Normalize the polynomial representing a jet pointwise. Each squared norm is $1+O(t^{k+1})$, so the first $k$ coefficients are unchanged. At an opening contact the first nonzero term dominates, and all other contacts have error $O(t^{k+1})$. Noncontacts have strict slack. Conversely, truncating the Taylor series of such an arc gives the stipulated coefficients.

For the final assertion use columns for points and velocities. If $X^\transpose V+V^\transpose X=0$ and $Xa=0$, then $X^\transpose Va=0$ and hence $Va=0$. Thus $V=KX$, and $X^\transpose(K+K^\transpose)X=0$ implies that $K$ is skew. The converse is immediate.
\end{proof}

For a spanning $X$, in a neighbourhood of its orbit we have
\begin{equation}\label{eq:gram-distance}
             \|G(Y)-G(X)\|_\infty\asymp_X r_X(Y).
\end{equation}
The upper bound follows by aligning $Y$ and expanding the entries. If the lower bound failed, a limit of normalized aligned differences would be a unit field perpendicular to all rotations with zero Gram derivative. This contradicts the preceding proof. In particular an arc in Lemma~\ref{lem:gram-orders} has radius comparable to $t^h$ and meets every sufficiently small positive radius. If $\delta_X(r)\asymp r^\alpha$, we obtain
\begin{equation}\label{eq:order-bound}
                    R_X(h,k)\quad\Longrightarrow\quad k+1\le\alpha h.
\end{equation}

It is convenient to record the order $L$ of the permitted error. For nonnegative integers $h,L$ put
\[
 T_X(h,L)\ \Longleftrightarrow\
 h>0\ \text{ and }\ \bigl(L\le h\ \text{ or }\ (L>h\text{ and }R_X(h,L-1))\bigr).
\]

\begin{proposition}[The first two orders]\label{prop:small-orders}
A quadratic lower bound $\delta_X(r)\ge c r^2$ for some $c>0$ and all sufficiently small $r>0$ is equivalent to second-order rigidity. The sharp growth laws $\delta_X(r)\asymp r$ and $\delta_X(r)\asymp r^2$ hold precisely for $d(X)=1$ and $d(X)=2$, respectively.
\end{proposition}
\begin{proof}
A quadratic lower bound implies jamming and hence spanning. A nontrivial two-jet would give an upper bound $O(r^3)$ by Lemma~\ref{lem:gram-orders}. Conversely, if the quadratic bound fails, take aligned configurations $Y_j$ at distances $r_j\downarrow0$ with $s(Y_j)\le s(X)+o(r_j^2)$. After passage to a subsequence, $(Y_j-X)/r_j$ converges to a nonzero feasible field $v$ orthogonal to rotations. For every equilibrium stress, \eqref{eq:exact} gives $Q_\omega(v)\le0$. By Lemma~\ref{lem:alt}, $[v]\in\cM_2(X)$.

The same compactness argument with $o(r_j)$ in place of $o(r_j^2)$ excludes failure of a linear lower bound when $d(X)=1$. The matching upper bound follows from local Lipschitz continuity. When $d(X)=2$ normalize a nontrivial one-jet to obtain the quadratic upper bound. Conversely a linear or quadratic two-sided estimate implies spanning, and the preceding arguments distinguish the two cases.
\end{proof}

\subsection{Finite obstruction for a fixed configuration}

Put
\begin{equation}\label{eq:orders-bounds}
    b=1+\max\{0,nN-n(n-1)/2\},\qquad B=12\cdot5^b,\qquad \sigma=(B+1)! .
\end{equation}

\begin{theorem}\label{thm:leading}
If $X$ is jammed, there are positive integers $D\le M\le B$ and a constant $c_X>0$ such that
\[
                 \delta_X(r)\sim c_X r^{M/D}.
\]
In particular, $d(X)$ is finite and $d(X)\le M/D$.
\end{theorem}
\begin{proof}
The function in \eqref{eq:radius-growth} is semialgebraic, so it has a positive leading Puiseux term on a sufficiently small right neighbourhood of zero. Its exponent is at least one by the linear upper bound. To bound the numerator and denominator, Lemma~\ref{lem:eliminate-size} of Appendix~\ref{app:lift} supplies a finite family of nonzero polynomials in $r,y$ of degree at most $B$ in each variable covering its graph. One polynomial vanishes along a sequence approaching zero. At least two monomials $r^iy^j$ of this polynomial must have the same least weight $i+\alpha j$, where $\alpha$ is the exponent. Their exponent differences give the assertion. If jets with nonrotational first coefficient existed to arbitrarily high order, \eqref{eq:order-bound} with $h=1$ would fail. When $d(X)>1$, apply that bound to the last admissible order $d(X)-1$. For $d(X)=1$ use $\alpha\ge1$.
\end{proof}

For a jammed $X$ the two invariants satisfy
\[
 d(X)=\max\{L:T_X(1,L)\},\qquad
 \alpha=\max\{L/h:T_X(h,L)\}.
\]
The first identity follows by truncation and the equivalence between a nonrotational first coefficient and a nonzero Gram derivative for spanning codes. The upper bound in the second follows from \eqref{eq:order-bound}. To see attainment, use the minimizing arc of Lemma~\ref{lem:eliminate-size}. Its first Gram change has order $\sigma$ by \eqref{eq:gram-distance} and its error has order $L=\alpha\sigma$, an integer since $D\mid\sigma$. If $L>\sigma$, truncation at $L-1$ gives $R_X(\sigma,L-1)$. If $L=\sigma$, the entry is included by definition.

\subsection{Obstructions at prescribed orders}\label{sec:integer}

Theorem~\ref{thm:leading} bounds the first forbidden order for each jammed configuration. To make it large we arrange for a displacement of size $u$ to force successive displacements on smaller scales, down to a scale on which a fixed part of the configuration prevents further motion. We need bounds valid for every nearby configuration. An upper estimate obtained by moving the points along a prescribed arc would alone give no such obstruction.

Here and below $A\lesssim B'$ means $A\le c B'$ with a constant depending on the fixed construction. We use the first two inequalities in \eqref{eq:compare-list} of Appendix~\ref{app:local}. Its positions have squared norm two until the final rescaling. Denote by $e$ the nonnegative excess of the largest inner product over one. On each successive collection of levels let $U_i$ be the largest displacement at level $i$ or above, after alignment. The background moves by $O(e)$ and the largest displacement is $O(e+U_1)$. A terminal level $d$ is fixed to within $O(e)$. We can impose the bounds
\begin{equation}\label{eq:product-levels}
       U_i^2\lesssim e+U_{2i},\qquad
       U_i U_{i+1}\lesssim e+U_{2i+1}
\end{equation}
whenever the output index is at most $d$. For a mixed product include the square at the lower input. It suffices here to use all the indicated levels. These bounds and the trial arc below are obtained on the same configuration.

\begin{proof}[Proof of Theorem~\ref{thm:delayed}]
Take $d=k+1$. Induction gives $U_1^j\lesssim e+U_j$ for every $1\le j\le d$. The case $j=1$ is immediate. For $j>1$, split $j$ into its two nearest halves. Multiply the preceding estimates at these indices, absorb terms containing $e$ into $O(e)$, and use \eqref{eq:product-levels}. At $j=d$ this gives $r_X(Y)^d\lesssim e$. In particular $X$ is jammed and has no nontrivial $d$-jet.

In the opposite direction give level $i<d$ amplitude $t^i/4$ and the terminal level amplitude zero. The unit-length correction in Appendix~\ref{app:local} yields an analytic arc with excess $O(t^d)$. The first level moves relative to a fixed spanning set, so the Gram derivative is nonzero. Lemma~\ref{lem:gram-orders} gives a nontrivial $(d-1)$-jet and $\delta_X(r)\lesssim r^d$. The local coordinates are fixed before choosing the dimension. Lemma~\ref{lem:reserve} supplies the size bound in every sufficiently large dimension.
\end{proof}

The order can also grow with the dimension. Repeated halving, rounding down and up, suffices to generate the indices needed from $d$. For the explicit constants below we use the slightly larger \href{https://github.com/CDM1619/Rigidity-Spherical-Codes/blob/main/orders/Exploration/PowerActive.lean}{index sets}
\[
 I_b=\Bigl(\{b\}\cup\bigcup_{j=1}^{\lfloor\log_2 b\rfloor}
 \{\lfloor b/2^j\rfloor,\lfloor b/2^j\rfloor+1\}\Bigr)\cap[1,b]
 \qquad (b\ge1).
\]
For example, $I_8=\{1,2,3,4,5,8\}$ includes $3$ and $5$ even though exact halving skips them. Both rounded halves of each index greater than one are retained. In particular consecutive indices $i<j$ satisfy $j\le2i$.

For $d\ge2$ put $u=\lfloor\log_2 d\rfloor$. There are at most $2u$ members of $I_d$ other than $1$. At each such index put a clamp and a square comparison from its predecessor, and one comparison from its rounded halves, a square for even indices and a product for odd indices. The first square supplies the covering comparison between the inputs of any mixed product. By the row descriptions in Appendix~\ref{app:local} these three comparisons use at most $2+20+22=44$ parent rows. Each parent has six relays and twelve private sites, and each comparison uses at most $32$ further sites. The \href{https://github.com/CDM1619/Rigidity-Spherical-Codes/blob/main/orders/Exploration/PowerIndexCount.lean}{totals} are therefore
\[
 j\le2u\cdot44\cdot7=616u,\qquad
 s\le2u(3\cdot32+44\cdot12)=1248u.
\]
The uniform placement lemma in Appendix~\ref{app:uniform-placement} gives
\[
 R(s,j)\le1\,230\,751\,967u,\qquad
 D_*(s,j)\le290\,300\,804\,129\,886\,939u .
\]
Thus $n\ge1\,232\,000\,000u$ suffices for the smaller background, with $17n^3+j\le18n^3$ points after adjoining the local rows. For the larger one it suffices that $n\ge292\cdot10^{15}u$ and $n\ge n_0(22)$. For $d=1$ take $C=\{0\}$ in Theorem~\ref{thm:exponential}. We obtain the following ranges in all sufficiently large dimensions.
\[
 \begin{array}{ll}
 1\le d<2^{\lfloor n/(292\cdot10^{15})\rfloor+1}
       &\text{with the size bound in \eqref{eq:cap-size}},\\
 2\le d<2^{\lfloor n/1232000000\rfloor+1}
       &\text{with at most $18n^3$ points}.
 \end{array}
\]

\subsection{Classification of the two exponents}

\begin{theorem}\label{thm:growth-pairs}
The possible pairs of first forbidden order $d$ and growth exponent $\alpha$ of a jammed kissing configuration are
\begin{equation}\label{eq:allowed}
 \begin{array}{c|c}
 d&\alpha\\ \hline
 1&1\\
 2&2\\
 d\ge3&\text{all rational numbers at least }d .
 \end{array}
\end{equation}
Each pair occurs in every sufficiently large dimension. One can require the lower bound in \eqref{eq:cap-size}, or, in a separate realization, an upper bound of $18n^3$ points.
\end{theorem}
\begin{proof}
Necessity follows from Proposition~\ref{prop:small-orders} and Theorem~\ref{thm:leading}. The preceding construction gives the diagonal, with the rigid background alone for $d=1$. We first construct an example of order three for every rational $\alpha>3$.

Choose positive integral weights $a_0,\ldots,a_{m+1},y$ with
\[
 a_{i+1}=\tfrac32 a_i,\qquad a_m\le y<a_{m+1},
 \qquad 3y/a_0=\alpha .
\]
Indeed choose $m$ by bracketing $\alpha/3$ between successive powers of $3/2$ and clear denominators. Use all integer levels from $a_0$ through $3y$, indexed by their weights. In addition to square and product comparisons use the transverse term of Appendix~\ref{app:local}. The resulting inequalities are
\begin{align}
 U_{a_i}^2&\lesssim e+U_{2a_i},&
 U_{a_i}U_{2a_i}&\lesssim e+U_{a_{i+1}}^2 &&(0\le i\le m),\label{eq:thirds}\\
 U_{j-1}U_{j+1}&\lesssim e+U_j^2 &&& (a_m<j<a_{m+1}),\label{eq:interp-orders}\\
 U_y^2&\lesssim e+U_{2y},&
 U_y U_{2y}&\lesssim e &&&\label{eq:last-weight}
\end{align}
with a stationary terminal level. In particular $U_{a_i}^3\lesssim e+U_{a_{i+1}}^2$ and $U_y^3\lesssim e$.

We give the interpolation argument explicitly. Write $u=U_{a_0}$ and suppose along a sequence that $e=o(u^\alpha)$ with $u>0$ tending to zero. Repeated use of \eqref{eq:thirds} gives $U_{a_i}\gtrsim u^{a_i/a_0}$ through $i=m+1$ when $y>a_m$. If $y=a_m$, stop at $m$ and apply \eqref{eq:last-weight} directly. In the remaining case $2a_{m+1}=3a_m<3y$, so monotonicity gives $e=o(U_j^2)$ on the interpolation interval. Taking logarithms in \eqref{eq:interp-orders} shows that $\log U_j$ is bounded below by the chord between the endpoint values up to an additive constant. Indeed adding a fixed multiple of $(j-a_m)(a_{m+1}-j)$ makes this sequence concave. Thus $U_y\gtrsim u^{y/a_0}$, contrary to \eqref{eq:last-weight}. The same inequalities with $e=0$ force $u=0$. This proves the lower growth estimate.

The analytic assignment of Appendix~\ref{app:local} has initial order $a_0$ and error $O(t^{3y})$, giving the reverse bound. Hence the first forbidden order is at least three by Proposition~\ref{prop:small-orders}. A nontrivial three-jet would give an analytic trial with $u\asymp t$ and $e=O(t^4)$. To align the background, take the orthogonal polar factor of the linear map carrying a fixed basis of background points to the corresponding trial points. This factor is analytic near the identity. Each nonzero component of the aligned displacement has integral order. The maximum over a suffix has the least of these finitely many orders. By \eqref{eq:thirds}, $U_{a_i}\asymp t$ forces $U_{a_{i+1}}\gtrsim t^{3/2}$ and hence $U_{a_{i+1}}\asymp t$. This forces $U_y\asymp t$, contradicting \eqref{eq:last-weight}.

Finally place this construction and the order-$d$ construction on disjoint local coordinates with the same background. Cross inner products are initially zero. A nontrivial jet restricts nontrivially to at least one part after the common rotation is removed. The integer construction supplies the $(d-1)$-jet, and both parts exclude a nontrivial $d$-jet. As $\alpha\ge d$, the two lower estimates give the lower estimate with exponent $\alpha$ for the union. The trial on the rational part gives the upper estimate. The two choices of size follow from Appendix~\ref{app:cap}.
\end{proof}

For example, when $d=3$ and $\alpha=9/2$, the least increase has order $r^{9/2}$, although no nontrivial three-jet exists. An analytic trial arc attaining this growth must have vanishing Gram derivative. This distinction motivates keeping both indices in $R_X(h,k)$. In fact $9h/2$ must be an integer for an analytic arc attaining the exponent, so $h$ is even. Theorem~\ref{thm:opt-orders} below even allows the set of attaining orders to be $\{4,6,8,\ldots\}$.

\section[Formal and actual motions]{Formal motions and actual deformations}\label{sec:actual}

\subsection{A change of rigidity invisible to the first velocity}

We call a configuration \emph{mobile} if it is not jammed. A rigid configuration may admit nontrivial jets of high order. There is a converse difficulty. A configuration may move even though all sufficiently long jets have rotational first coefficient. The two phenomena can occur on either side of a single deletion.

\begin{theorem}\label{thm:delete-one}
For every sufficiently large $n$ there are spanning kissing configurations $P,Q$ in $\R^n$, with $Q$ obtained by removing one point of $P$, for which $P$ is jammed, $Q$ is mobile and
\[
       \cM_k(P)\ne\{0\}\quad\Longleftrightarrow\quad
       \cM_k(Q)\ne\{0\}\quad\Longleftrightarrow\quad k<3 .
\]
For $2\le k\le5$, both $R_P(2,k)$ and $R_Q(2,k)$ hold. At order six, $R_Q(2,6)$ holds and $R_P(2,6)$ fails.
\end{theorem}

We prove the theorem below as the case $d=3$ and $S=\{2,4,6,\ldots\}$ of Theorem~\ref{thm:orders-real}. The example also separates the inclusions of Lemma~\ref{lem:alt}. For $P$ one has $\mathcal A(P)=\mathcal T(P)=\{0\}\subsetneq\cM_2(P)$. For $Q$, a nonzero class in $\mathcal A(Q)$ would give nontrivial jets of every order. Yet $\mathcal T(Q)$ contains a nonzero class, obtained by normalizing aligned secants along a motion. Thus
\[
                  \mathcal A(Q)=\{0\}\subsetneq\mathcal T(Q)
                                    \subseteq\cM_2(Q).
\]
Only the existence of nonzero classes at each order is asserted to agree. Restriction between the two sets of jets is a different question.

\phantomsection\label{sec:sign-change}
\begin{auxprop}[Eight sign reversals]
For each $j\ge0$ and every sufficiently large $n$ there are two spanning kissing configurations of the same size, both satisfying the size bound in \eqref{eq:cap-size}. They differ only in the sign of a single coordinate at eight points. The first is jammed with first forbidden order $2^{j+1}$. The second admits a motion with nonrotational initial velocity.
\end{auxprop}
\begin{proof}
Use squared norm two until the final rescaling. At levels $0,\ldots,j+1$ put copies of the \href{https://github.com/CDM1619/Rigidity-Spherical-Codes/blob/main/orders/Exploration/JetData.lean}{140 signed rows}, shifting the coordinate indices by $263$ per level. Rows and sites here start at zero. Each level consists of twenty parents joined in a cycle by six relays per edge. Fix the last level. In the second code reverse the sign at site $285$ in rows
\[
 27,\ 29,\ 34,\ 36,\ 41,\ 43,\ 48,\ 50
\]
of level zero. In rows $28,35,42,49$ reverse only the orientation of the primary axis used for velocities. These four points do not change. The \href{https://github.com/CDM1619/Rigidity-Spherical-Codes/blob/main/orders/Exploration/TwinCert.lean}{signed table} preserves the supports, free sites and both keys with their signs. Thus the same background works for both lists, with the same omissions at every key. The \href{https://github.com/CDM1619/Rigidity-Spherical-Codes/blob/main/orders/Exploration/PeakTwins.lean}{simultaneous placement} gives the required size. Only adjacent levels can overlap, since each copy uses sites $0$ through $287$ before translation.

For the first code, suppose the next level is fixed through degree $2r$. The present level is then fixed through degree $r$. Indeed, pin the background and take the first nonzero coefficient at degree $s\le r$. The cycle equates the primary scalars. The two contacts bounding each transverse scalar give zero when the next level is fixed. The three inner layers $P,Q,R$ of Appendix~\ref{app:local} lie in the present copy, and the outer layers $S,T$ lie in the next. On $P,Q,R$ the coefficient has a common scalar $x\ne0$ along the same axis. The left side of \eqref{eq:energy-five} at degree $2s$ is $2x^2$, whereas the balancing contact inequalities give a nonpositive coefficient. In taking this sum all earlier linear terms cancel by equilibrium, so each earlier contact coefficient in its support vanishes. This is the \href{https://github.com/CDM1619/Rigidity-Spherical-Codes/blob/main/orders/Exploration/JetBarrier.lean}{successive vanishing argument}. Starting at the fixed last level excludes a nonrotational first coefficient at order $2^{j+1}$. The same calculation on normalized displacements, with the next level fixed, gives local isolation at each step by compactness. Descending through the levels proves jamming.

For sharpness let $x_0=t$, $x_{i+1}=2x_i^2/5$ for $i<j$, and $x_{j+1}=0$. Put $z=3x_i^2/5$ on the parents in layers $P$ and $R$ at levels $i<j$, and $z=0$ elsewhere. With the signed axes $a,b$ of the table, the trial row is
\[
 \sqrt{1-(x_i^2+z^2)/8}\,p+(x_i a+zb)/2 .
\]
For $i<j$ the two scalar bounds for the inner contacts and the contacts to the next level follow by substituting $3x_i^2/5$ and $2x_i^2/5$ in the \href{https://github.com/CDM1619/Rigidity-Spherical-Codes/blob/main/orders/Exploration/HigherSignal.lean}{five-layer inequalities}. Only the last moving level incurs a \href{https://github.com/CDM1619/Rigidity-Spherical-Codes/blob/main/orders/Exploration/ArcPath.lean}{contact excess} bounded by $O(x_j^2)=O(t^{2^{j+1}})$. In particular the trial gives all smaller orders, with nonzero velocity on level zero.

For the second code move only level zero, replacing each row $p$ by
$\sqrt{2/(2+t^2)}(p+ta)$ for small $t\ge0$. The linear terms cancel on the cycle, and the primary axes have inner product zero there and $-1$ at the other internal contacts. At a contact with level one or the fixed background the free primary direction pairs to zero. Thus no contact inner product increases, and noncontacts remain strict. A moving row has derivative $a\ne0$, which pairs nontrivially with some member of the fixed spanning background. Hence the Gram derivative is nonzero.
\end{proof}

\subsection{A single finite test}

The order at which the entire Gram matrix first changes resolves this ambiguity. The following bound is intended to make the finiteness assertion explicit.

\begin{theorem}\label{thm:test}
Let $H=2\sigma$ and $K=BH$ with $B,\sigma$ as in \eqref{eq:orders-bounds}. The following are equivalent for a kissing configuration $X$, whether or not it spans.
\begin{enumerate}
\item $X$ is not jammed.
\item A feasible real analytic arc through $X$ changes its Gram matrix.
\item $R_X(H,K)$ holds.
\end{enumerate}
\end{theorem}
\begin{proof}
Suppose first that $X$ spans. Lemma~\ref{lem:eliminate-size} gives a minimizing analytic arc with radius $t^\sigma$. If $X$ is mobile, zero slack occurs at arbitrarily small positive radii. The analytic slack variable on this arc must then vanish identically near zero. By \eqref{eq:gram-distance} the Gram change has order $\sigma$. Substitute $t^2$ for $t$ and take the Taylor polynomial through degree $K$. If $X$ does not span, rotate one end of a contact towards a unit normal to the span through angle $t^\sigma$, leaving the other points fixed. This is feasible for small positive $t$, with first Gram change of order $2\sigma$. Thus (i) implies both (ii) and (iii). Clearly (ii) implies (i). If $X$ were jammed, \eqref{eq:order-bound} and Theorem~\ref{thm:leading} would give $K+1\le BH$, a contradiction.
\end{proof}

The test uses orders depending on the input size. In particular it gives no polynomial-time bound in variable dimension. Corollary~\ref{cor:fixed-order} concerns a fixed depth and a nonzero first velocity class. The completeness result of Section~\ref{sec:complexity} would force $\mathrm P=\ER$ if rigidity were decidable in polynomial time. Whether these classes coincide is open.

\subsection{Prescribing initial coefficients}

The next assertion retains the point coefficients themselves. In particular it keeps the rotation of the chosen representative. Call an analytic germ algebraic if it satisfies a nonzero polynomial equation over $\R[t]$.

\begin{theorem}\label{thm:prefix}
For each $n$ there exist positive integers $C,E$ with the following property. Given a kissing configuration in $\R^n$, $h\ge1$ and $k\ge Ch$, a prescribed list of coefficients $v_1,\ldots,v_h$ extends to a one-sided $k$-jet if and only if it is the beginning of a feasible analytic arc. The coordinates $y(t)$ of the arc may be chosen to satisfy equations $P(t,y(t))=0$ with $P\ne0$, $\deg_Y P\le E$ and $\deg_t P\le Eh$.
\end{theorem}

\begin{theorem}\label{thm:finitely-many}
In fixed dimension there are only finitely many different tables $R_X$. Each table is semilinear, that is, a finite union of translates of finitely generated submonoids of $\NN^2$. Write $\orderSet(X)$ for the positive integers occurring as the first order of change of $G$ along a feasible analytic arc. Then for $k\ge Ch$,
\begin{equation}\label{eq:row-criterion}
 h\in\orderSet(X)
 \quad\Longleftrightarrow\quad R_X(h,\ell)\text{ for all }\ell\ge h
 \quad\Longleftrightarrow\quad R_X(h,k).
\end{equation}
A finite square of entries of side depending only on $n$ determines the whole table.
\end{theorem}

\begin{proof}[Proof of Theorems~\ref{thm:prefix} and~\ref{thm:finitely-many}]
Use the polynomials $\|y_i\|^2-1$ and $\ip{y_i}{y_j}-1/2$. On a jet the first family vanishes through degree $k$. For each polynomial in the second family, either its first nonzero
coefficient through degree $k$ is negative or all its coefficients
through degree $k$ vanish. The lifting argument of
Appendix~\ref{app:lift} gives an exact feasible arc with the prescribed
point coefficients through order $h$. Conversely one truncates the series. The constants are uniform in the positions for each label set. The open balls of radius $1/2$ about the code points are disjoint in the ball of radius $3/2$ about the origin, so $N\le3^n$. Taking a maximum over the possible cardinalities proves the uniform assertion.

A lift through $h$ preserves the first Gram change at $h$, giving \eqref{eq:row-criterion}. Apply the leading-term elimination of Appendix~\ref{app:lift} to the same polynomials and all Gram differences. The integer conditions assert vanishing through $k$, a sign or vanishing through $k$, and least order $h$, respectively. They yield a finite list of semilinear tables with the choice made by conditions on real parameters. For each pair of distinct tables choose an entry that separates them. A square containing these finitely many entries suffices.
\end{proof}

For a jammed configuration the best linear bound has a simple geometric meaning. Suppose $\delta_X(r)\asymp r^\alpha$. For an integer $C\ge1$, every jet of depth $k\ge Ch$ has a feasible algebraic analytic lift through $h$ for all $h\ge1$ if and only if $C\ge\alpha$. Indeed, \eqref{eq:order-bound} excludes any Gram change through $h$ at those depths when $C\ge\alpha$. Choose a basis of codewords and write the matrix taking this basis to the corresponding trial columns as $A(t)$. Then $A^\transpose A=I+O(t^{h+1})$. Its polar factor $A(A^\transpose A)^{-1/2}$ is algebraic analytic and agrees through $h$ on every column, since the pairings with the basis agree. Conversely, suppose $1\le C<\alpha$. By a power substitution in the minimizing arc of Lemma~\ref{lem:eliminate-size}, choose a first order of Gram change $h$ so large that $\alpha h$ is integral and $(\alpha-C)h\ge1$. The jet of depth $k=\alpha h-1\ge Ch\ge h$ retains that change and hence has no feasible lift through $h$, by jamming. When $\alpha=1$, necessity follows directly from $C\ge1$.

There is also a uniform statement about the least sufficient depth. Let $K_n(h)$ be the least $k\ge h$ that suffices for all configurations in dimension $n$. For some integers $P,N>0$ and $u,b_0,\ldots,b_{P-1}\ge0$,
\[
        K_n(PN+r+Pt)=b_r+ut
           \qquad(0\le r<P,\ t=0,1,\ldots).
\]
Indeed, the set of pairs for which some jet fails to lift through $h$ is semilinear by Appendix~\ref{app:lift}. The same holds for the graph of the least sufficient depth, by integer quantifier elimination. A single-valued semilinear graph is eventually affine on arithmetic progressions. To see this, the periods of each infinite linear component must be collinear by uniqueness, and their projections on the first coordinate eventually fill a progression. Take a common period. The function $K_n$ is nondecreasing since lifting through $h+1$ implies lifting through $h$. Comparing successive residue classes therefore gives a common increment.

\subsection{Orders of genuine motions}

A set $S$ of positive integers is \emph{ultimately periodic} if, for some $p>0$, $h\in S$ is equivalent to $h+p\in S$ for all sufficiently large $h$. It is \emph{closed under multiples} if $h\in S$ implies $mh\in S$ for every positive integer $m$.

\begin{theorem}\label{thm:orders-real}
For a finite first forbidden order $d$, the possible sets $\orderSet(X)$ are the empty set and, when $d\ge3$, all nonempty ultimately periodic subsets of $\{2,3,\ldots\}$ closed under multiples. Each such set $S$ has a spanning realization $Q$ in every sufficiently large dimension with
\begin{equation}\label{eq:fulltable}
 R_Q(h,k)\quad\Longleftrightarrow\quad h\in S\ \text{ or }\ k<dh
 \qquad(1\le h\le k).
\end{equation}
For $S\ne\varnothing$ one may adjoin a single point to obtain a jammed configuration $P$ with exponent $d$ and $R_P(h,k)$ equivalent to $k<dh$.
\end{theorem}
\begin{proof}
Order one would supply nontrivial jets at every depth. A configuration with $d=1,2$ is jammed by Proposition~\ref{prop:small-orders}. Power substitutions give closure under multiples. By \eqref{eq:row-criterion}, membership of $h$ can be read on the line $k=Ch$ in a semilinear set and is therefore ultimately periodic.

For the converse use the elementary decomposition of such sets into finitely many progressions
\begin{equation}\label{eq:tails}
                       S_{g,T}=\{ga:a\ge T,\ a\in\NN\},\qquad g,T\ge1 .
\end{equation}
Indeed, if a residue class modulo a period $p$ occurs in the periodic tail then so does every multiple of that class. These residues are exactly the multiples of its greatest common divisor with $p$. Each smaller exceptional member contributes its full set of multiples.

The integer construction of Section~\ref{sec:integer} with exponent $d$ gives every test $k<dh$ by substituting $t^h$ in its trial arc. The reverse bound is \eqref{eq:order-bound}. For $d=1$ use an infinitesimally rigid code. This handles $S=\varnothing$. Otherwise add the families for \eqref{eq:tails} of Appendix~\ref{app:local} with the common extra point there. With the point present the new part has a quadratic lower bound. With it removed each family has genuine orders $S_{g,T}$ and admits no test at depth $3h$ outside those orders.

The families use a common rigid background. Their local coordinates are disjoint outside the eight sites of the extra point. At error $O(t^{k+1})$ the linear lower bound aligns the background to within $O(t^{k+1})$. Pairings with a basis in the background detect the first nonzero displacement. Hence for $k\ge dh$ a first Gram change at order $h$ is detected on some component together with the background. Restriction preserves that component's inequalities. The integer component cannot contribute, and $k\ge3h$, so $h\in S$ is necessary.

For sufficiency, deleting the extra point leaves contacts between families. As shown in Appendix~\ref{app:local}, only the designated level-two relays can meet across families. Move one family along its feasible arc and keep all others fixed. At a surviving contact the moving relay's free direction is orthogonal to the stationary row. The inner product is therefore its initial value times the radial factor, which is at most one. Strict inequalities persist for small time. The integer component, on separate sites, likewise supplies its trials of depth $k<dh$. This proves \eqref{eq:fulltable} and the assertion about $P$. Since $1\notin S$, both configurations have first forbidden order $d$. Taking $S=S_{2,1}=\{2,4,6,\ldots\}$ and $d=3$ proves Theorem~\ref{thm:delete-one}. In particular, at $h=2$ the condition $k<dh$ becomes $k<6$. Thus the row for $P$ ends at $k=5$, while the row for $Q$ continues at every depth because $2\in S$.
\end{proof}

For $S\ne\varnothing$, put $H_0=\min S$. The two tables agree whenever $h<H_0$ or $k<dH_0$ and differ at $(H_0,dH_0)$. The first distinguishing entry can thus be delayed on both axes. The \href{https://github.com/CDM1619/Rigidity-Spherical-Codes/blob/main/orders/Exploration/PeakComplete.lean}{size estimates} permit
\[
        H_0=2^{\lfloor n/(42\cdot10^{17})\rfloor},\qquad
        3\le d\le H_0,\qquad S=S_{H_0,1}
\]
in every sufficiently large dimension. To check uniformity, put $v=\lfloor n/(42\cdot10^{17})\rfloor$. In addition to the integer construction for $d$, we need just one family for the multiples of $2^v$. Its padded list has at most $2v+1$ indices. Including the extra level gives width $w\le2v+2$, and two comparisons per index suffice, so their number $B$ is at most $4v+2$.

Here is the \href{https://github.com/CDM1619/Rigidity-Spherical-Codes/blob/main/orders/Exploration/DuplexBudget.lean}{count} for this additional family. In Appendix~\ref{app:local} the $32$ parent rows of each two-product comparison and the six terminal attachments require $q=32B+6$ distinct positions in the cycles. Insert $q$ levels above the first $w$ levels and a final stationary level. There are $w+q$ successive clamps, $q$ further clamps for the attachments and a square from level $1$ to level $w$, hence at most $M=w+2q+1=w+64B+13$ comparisons. The two copies use at most $4M+36$ parents, since only one clamp per copy is replaced by a square, adding $18$ parents. Each two-product comparison adds $160$ rows. Of its $416$ sites, $32\cdot12=384$ are already counted on the cycles, twelve at each attachment. We reserve $36$ further sites per comparison, $32$ for the new coordinates and four unused. Allowing $969$ sites and $20$ rows for the terminal part gives at most
\[
\begin{aligned}
 64M+12(4M+36)+36B+969&\le29\,040v+17\,489 &&\text{sites},\\
 7(4M+36)+160B+20&\le7\,864v+4\,596 &&\text{rows}.
\end{aligned}
\]
Substituting for $M$ gives the site bound $112w+7204B+2857$. Since $\lfloor\log_2d\rfloor\le v$, the two families together satisfy
\[
 s\le30\,288v+39\,213,\qquad j\le8480v+10\,480 .
\]
Consequently $R(s,j)\le(17v+21)10^9$ and $D_*(s,j)\le(4v+5)10^{18}$. Both are at most $n$ for all sufficiently large $n$, independently of $d$. Finally $2n<9\cdot10^{18}v$ for large $n$, and hence
\[
 |P|\le3^n<2^{2n}<H_0^{9\cdot10^{18}} .
\]
Thus $h^{9\cdot10^{18}}\le |P|$ forces $h<H_0$, so the tables agree at every depth for this $h$.

\phantomsection\label{sec:release}
\begin{auxprop}[Restriction of first coefficients]
For each $d\ge2$ and all sufficiently large dimensions there are spanning kissing configurations $P,Q$, with $Q$ obtained by deleting one point of $P$, such that $P$ is jammed with $d(P)=d$ and $Q$ is mobile. For every $k\ge1$, restriction from $P$ to $Q$ on the sets of first coefficients of $k$-jets is injective. It is surjective exactly for $k<d$. The same assertions hold for first Gram derivatives. Both configurations may be chosen with the size bound in \eqref{eq:cap-size}.
\end{auxprop}
\begin{proof}
Use the \href{https://github.com/CDM1619/Rigidity-Spherical-Codes/blob/main/orders/Exploration/PortScheduleGrid.lean}{ordered levels} with ranks in $I_d$. For each rank above $2$ compare its rounded halves to that rank. Use successive clamps and the covering squares starting at rank $2$. The comparison from $1$ to $2$ uses the \href{https://github.com/CDM1619/Rigidity-Spherical-Codes/blob/main/orders/Exploration/PortOutcome.lean}{deletion construction} with a central point $c$ and a ring of $28$ rows.

We prove the \href{https://github.com/CDM1619/Rigidity-Spherical-Codes/blob/main/orders/Exploration/PortLower.lean}{initial estimate} $U_1^2\lesssim e+U_2$ with $c$ present. As in Section~\ref{sec:integer}, align the background and absorb its $O(e)$ displacement into the error. Number the ring from zero. The ring points $P_i$ at positions $7i$, $0\le i\le3$, are joined to $c$ and to the first points $E_i$ of four side paths ending at level two. Their \href{https://github.com/CDM1619/Rigidity-Spherical-Codes/blob/main/orders/Exploration/PortSpec.lean}{base positions} satisfy
\[
 P_i=c+E_i,\qquad \sum_{i=0}^3 P_i=2c .
\]
Write $b_i$ for the transverse rate at $P_i$, $s_{i,j}$ for the primary rates along its path, and $\alpha_j$ for the primary rate at level $j$. The contacts along each path and with the two points that fix the signs give, to first order,
\[
 0\le b_i\le s_{i,0}\le\cdots\le s_{i,6}\le\alpha_2 .
\]
Let $m$ be the largest displacement among the path points and the points imposing the signs. Then $m=O(e+U_2)$. Otherwise we could take a sequence with $e+U_2=o(m)$. Divide these displacements by $m$ and pass to a limit. The points imposing the signs have no free axes, so pinning gives zero limiting velocity there. The endpoints at level two also have zero limiting velocity. The inequalities from $0\le s_{i,0}$ onwards are independent of the ring. They force each path rate to vanish. As each path point has only its primary axis free, this contradicts the normalization.

Let $v_i,v_c$ denote the displacements of $P_i,c$. Add the two contact inequalities at $P_i$ with $c$ and $E_i$, using the bound on the motion of $E_i$. Since $2\ip{v_i}{P_i}=-\norm{v_i}^2$, summing over $i$ and using $2\ip{v_c}{c}=-\norm{v_c}^2$ gives the \href{https://github.com/CDM1619/Rigidity-Spherical-Codes/blob/main/orders/Exploration/PortLowerStress.lean}{quadratic bound}
\[
 \sum_{i=0}^3\left(\ip{v_i}{v_c}-\tfrac12\norm{v_i}^2\right)-\norm{v_c}^2
 \le C(e+U_2).
\]
Here $C$ is independent of the perturbation. Write $\lambda_j$ for the primary rate at ring position $j$ and $\lambda_c$ for that at the centre. The ring cycle makes all $\lambda_j$ equal. The two links to level one give $\lambda_3\le\alpha_1\le\lambda_{10}$, and the contacts through $c$ give
\[
 \lambda_c\le\lambda_1\le\cdots\le\lambda_{27}\le\lambda_c .
\]
If the initial estimate failed, we could take a sequence with $e+U_2=o(\rho^2)$, where $\rho$ is the largest displacement of any local point. Divide all displacements by $\rho$ and pass to a limit. Only level one, the ring and $c$ can move. All transverse rates vanish, since they are bounded by rates on the paths or at higher levels. If $\lambda_c=0$, the ring rates and $\alpha_1$ would therefore vanish as well, contrary to normalization. Each $P_i$ has the same primary axis as $c$ and hence the same limiting velocity. Denote this common velocity by $v\ne0$. Dividing the quadratic bound by $\rho^2$ and passing to the limit gives $4(\norm{v}^2-\tfrac12\norm{v}^2)-\norm{v}^2\le0$, a contradiction.

The induction of Section~\ref{sec:integer} gives the lower bound of order $d$, hence jamming and the obstruction at $d$. The \href{https://github.com/CDM1619/Rigidity-Spherical-Codes/blob/main/orders/Exploration/PeakComplete.lean}{size estimate} applies to the surviving background. We give the matching trial below.

For injectivity, pin the common background. The only free axis at $c$ is its primary axis, so \href{https://github.com/CDM1619/Rigidity-Spherical-Codes/blob/main/orders/Exploration/PortUnique.lean}{its entire velocity} is determined by row $1$. Two first coefficients agreeing on the survivors require the same rotation to pin the background. If only their Gram derivatives agree there, first remove their relative infinitesimal rotation on the spanning survivors. This proves both injectivity assertions.

Let $k<d$ and take a surviving $k$-jet. After pinning, the \href{https://github.com/CDM1619/Rigidity-Spherical-Codes/blob/main/orders/Exploration/PortRead.lean}{linear comparisons} give nonincreasing primary rates $\alpha_i\ge0$, indexed here by rank, with $\alpha_d=0$. Each auxiliary rate $b$ is between zero and the primary rate of its controlling rank. The side paths retain their order inequalities. Set $h$ equal to the largest rank with nonzero primary rate, taking $h=1$ if all vanish. Define
\[
 L(i)=1\quad(i\le h),\qquad
 L(i)=L(\lfloor i/2\rfloor)+L(\lceil i/2\rceil)\quad(i>h).
\]
Then $k<L(d)$. For $h=1$ this is $k<d$. For $h\ge2$ the displacement on the suffix from $h$ is at least a constant times $t$, while the entire displacement is $O(t)$. Applying the surviving square and product estimates up the halving tree gives $t^{L(d)}\lesssim e=O(t^{k+1})$. At the leaves all suffixes through $h$ contain that displacement. The missing square from $1$ to $2$, if needed to cover a mixed input, follows along this jet from $U_1=O(t)$ and $U_2\gtrsim t$. This proves the \href{https://github.com/CDM1619/Rigidity-Spherical-Codes/blob/main/orders/Exploration/PortEligibility.lean}{claimed strict inequality}.

To recover the first coefficient on $P$, put $\gamma=1/(32(1+\alpha_1))$. For a primary or auxiliary rate $b$ controlled by rank $i<d$ use the amplitude
\[
             \gamma b t+\tfrac1{32}t^{\max\{2,L(i)\}},
\]
and keep rank $d$ fixed. At $c$ use the level-one amplitude. The common correction preserves the comparisons at each rank. Since $L$ is nondecreasing, it preserves the ordered inequalities as well. For $i>h$ the linear term is zero, while for $i\le h$ we have $L(i)=1$ and $\gamma b\le1/32$. Thus a primary amplitude at $i$ is at most $t^{L(i)}/16$ for $0\le t\le1$. Thus for inputs $i,j$ and output $l$ the product is bounded by $t^{L(i)+L(j)}/256$. The recursion and monotonicity give $L(l)\le L(i)+L(j)$, also for a covering square since then $l\le2i$. The product is therefore at most a quarter of the output amplitude if $l<d$, and at most $t^{k+1}$ otherwise. The \href{https://github.com/CDM1619/Rigidity-Spherical-Codes/blob/main/orders/Exploration/PortTrajectory.lean}{normalized rows} therefore have excess $O(t^{k+1})$. Replacing $t$ by $t/\gamma$ and restoring the common rotation gives a parent jet with the prescribed first coefficient. The first rate can be positive with all others zero by the motion below. With $h=1$ and $k=d-1$ this gives the matching trial.

Finally, with $c$ removed, set the first primary amplitude to $t/16$ and all other amplitudes to zero. The \href{https://github.com/CDM1619/Rigidity-Spherical-Codes/blob/main/orders/Exploration/PortLift.lean}{surviving contact inequalities} hold exactly. Row $1$ has a nonzero velocity relative to the fixed spanning background, hence a nonzero Gram derivative at every jet order. For $k\ge d$ every parent first coefficient is rotational, so neither restriction is surjective. These statements concern first coefficients alone.
\end{proof}

\subsection{Orders attaining the growth exponent}

For jammed $X$ with exponent $\alpha=M/D$ let $\optSet(X)$ consist of those $h\ge1$ for which an analytic arc of unit vectors with first Gram change at order $h$ has $s(Y(t))-s(X)=O(t^{\alpha h})$. The leading constant need not be minimal. Here the trial arc need not satisfy the contact inequalities exactly. Theorem~\ref{thm:orders-real} concerns exact feasibility. In a jammed code no feasible arc has a first nonzero Gram change, although a trial arc can attain the optimal error exponent.

\begin{theorem}\label{thm:opt-orders}
For an allowed pair $(d,\alpha)$ in \eqref{eq:allowed}, the possible $\optSet(X)$ are exactly the nonempty ultimately periodic sets $S$ closed under multiples with
\[
            D\mid Mh\quad(h\in S),\qquad 1\in S\ \Longleftrightarrow\ \alpha=d .
\]
\end{theorem}
\begin{proof}
An exact minimizing arc gives nonemptiness. The largest positive excess along an analytic arc has integral order, since one of finitely many analytic germs attains it for all sufficiently small positive $t$. The lower bound and \eqref{eq:gram-distance} force that order to be $\alpha h$. For $\alpha>1$ the condition is precisely $R_X(h,\lceil\alpha h\rceil-1)$ by Lemma~\ref{lem:gram-orders}, so it is ultimately periodic. At $\alpha=1$ move one point and substitute powers. Power substitutions always give closure under multiples. At $h=1$ the criterion and $d\le\alpha$ give the last equivalence.

When $\alpha=d$, the integer example realizes all positive orders. Otherwise decompose $S$ as in \eqref{eq:tails}. For every tail, $m=\alpha g$ is integral by applying the divisibility condition at $gT$ and $g(T+1)$. Use the optimal-order construction of Appendix~\ref{app:local} with weights $g,m$ and threshold $T$. Take their union on separate coordinate sets together with the degree-$d$ example. The latter sets the first forbidden order and cannot be optimal since $d<\alpha$. The argument with the common background in Theorem~\ref{thm:orders-real} shows that some component must attain the initial order, and conversely one can use a trial on just that component. This gives exactly the union of the specified tails.
\end{proof}

For fixed data the realizations in Theorems~\ref{thm:orders-real} and~\ref{thm:opt-orders} can be made in every sufficiently large dimension. The two choices of background in Appendix~\ref{app:cap} give the size bound in \eqref{eq:cap-size} or a separate realization with at most $18n^3$ points.

\subsection{Which tables can occur?}\label{sec:tables}

We return to the table $T_X(h,L)$ of Section~\ref{sec:higher}, where $L$ records the order of the permitted error.
For spanning $X$ with $d(X)=1$ or $2$ this is exactly $h>0$, $L\le d(X)h$, by Proposition~\ref{prop:small-orders}, \eqref{eq:order-bound} and power substitutions in a one-jet when $d(X)=2$. In all other spanning cases the following rules hold.
\begin{enumerate}
\item Only positive rows $h$ occur. Each row is downward closed in $L$, and $(h,L)$ implies $(bh,bL)$ for every positive integer $b$.
\item The table is semilinear and contains $(h,3h)$ for all $h>0$.
\item There is a row $H>0$, independent of $(h,L)$, such that for each
accepted $(h,L)$ some accepted $(H,U)$ satisfies $LH\le Uh$.
\end{enumerate}
Indeed the first two rules follow from truncation, power substitutions, Theorem~\ref{thm:finitely-many} and the existence of a nontrivial two-jet. For a mobile code take the order of an actual Gram change for $H$. For a jammed code take an optimal order, using \eqref{eq:order-bound} and Theorem~\ref{thm:opt-orders}.

These rules have a useful arithmetic description. They are equivalent to the presence of $(1,0)$ and a representation of the table as a finite union of sets
\begin{equation}\label{eq:branches}
 h=rb+sc>0,\qquad b,c\in\NN,\qquad L\le 3h+ub+vc,
\end{equation}
where $r,s$ are positive integers, $u,v$ are nonnegative integers and $us\le vr$. A set in the union may also have no restriction on $L$. Here $\NN$ includes zero. In one direction the rules follow immediately, taking for $H$ a row with no upper bound or a generator attaining the largest ratio $v/s$.

Conversely, subtract $3h$ from the row maximum and call the result $f(h)$, allowing $+\infty$. By semilinearity, beyond a fixed threshold this function is either infinite or affine on each residue class modulo a common period $s$. Enlarge $s$ to a multiple of the row $H$ in the third rule. On an affine progression write $f(h)=\lambda h-\delta$. Nonnegativity gives $\lambda\ge0$, and scaling by $1+s$ gives $\delta\ge0$. Take a starting value $r$ on the progression beyond the threshold, and set $u=f(r)$ and $v=s\lambda$. These are integers and $us\le vr$.

For $b\ge1$, scaling gives $f(br)\ge bu$. Applying the same inequality to $r+js$ as $j$ tends to infinity shows that the progression starting at $br$ consists of infinite rows or has slope at least $\lambda$. Thus $f(br+cs)\ge bu+cv$. For $b=0$ use the third rule and scaling from $H$. An infinite progression gives the unrestricted version by the same argument. These sets cover the tail. Each earlier row $r$ contributes its multiples, by taking both generators equal to $r$ with the same excess $f(r)$, or with no upper bound. This proves the description.

Does every table satisfying the three rules arise from a spanning kissing configuration? Theorem~\ref{thm:orders-real} realizes the tables in \eqref{eq:fulltable}. The general problem requires control of the intermediate finite entries as well as the rows with no upper bound.

\appendix

\section[The Schläfli product construction]{An alternative construction using the Schläfli product}\label{app:seed}

At $s=1/4$ a copy of the $81$-point product can replace each five-point star. We use \href{https://github.com/CDM1619/Rigidity-Spherical-Codes/tree/main/constructive/data}{two tables of integer vectors} to restrict its six-dimensional motion space to a line and then couple the remaining parameter to the row constraints. The construction of Section~\ref{sec:construction} is independent of these tables.

\begin{proposition}\label{prop:seed}
Every system \eqref{eq:short} admits a realization with the motion, stress and sign-switching properties of Proposition~\ref{prop:short} and the counts given below. The $b$ copies of the $81$-point code $X$ of Theorem~\ref{thm:81} lie in mutually orthogonal subspaces. After the background is fixed, the restriction of the field to copy $i$ is $x_i$ times a specified nontrivial intrinsic motion of that copy. The copies alone carry the obstructing stress. The counts are
\[
   N_{\rm loc}=5141b+4(b+K)+2M,\qquad r=48762b+38K+28M .
\]
\end{proposition}

\subsection{Integral coordinates for the product}
We use integral coordinates and number the indices from zero. In $\one^\perp\subset\R^3$ take
\[
  r_0=(1,-1,0),\quad r_1=(0,1,-1),\quad r_2=(-1,0,1),\qquad
  t_a=r_a/\sqrt2 .
\]
Choose $J$ so that $j_a=\sqrt6 Jt_a$ is the right cyclic shift of $(1,1,-2)$ by $a$. Now $W=(\one^\perp)^3\subset\R^9$. Let $U_i$ be the right cyclic shift by $s$ blocks of $(r_p,-r_q,0)$ in lexicographic order of $(s,p,q)\in\{0,1,2\}^3$. Thus $u_i=U_i/2$.

Each copy uses a separate set of $54$ coordinates called its core. The position vectors of norm four are
\begin{equation}\label{eq:seedX}
       X_{ia}=U_i\otimes r_a\otimes (1,1),\qquad 0\le i<27,\quad 0\le a<3 .
\end{equation}
After normalization the extra tensor factor is the fixed unit vector $(1,1)/\sqrt2$. The index of a coordinate with row $j$, column $c$ and duplicate $h$ is $6j+2c+h$. The four rows with $U_i(j)\ne0$ are active. The two active columns are $p=a,q=a+1$ modulo three, with remaining column $r=a+2$.

There is also freedom to choose a convenient representative of each velocity class. We change \eqref{eq:reflect} by a rotation. For $h\in W$ put
\begin{align}
 b_i(h)&=H_i h+2(hu_0^\transpose+u_0h^\transpose)u_i
       =(1+2\ip{u_i}{u_0})h-2(u_i-u_0)\ip{u_i}{h},\label{eq:choose}\\
 V_{ia}(h)&=2b_i(h)\otimes j_a\otimes(1,1).\label{eq:seedV}
\end{align}
In particular $b_0(h)=3h$. The second term added to $H_i h$ comes from a symmetric map as in \eqref{eq:generalb}. The factor in squared norms relative to the corresponding unit-triangle field is $48$. If $h$ is integral, $2b_i(h)=(2+U_i^\transpose U_0)h-(U_i-U_0)U_i^\transpose h$ is integral.

\subsection{Restrictions imposed by the background}
The restriction of an auxiliary point to the core is its \emph{mask}. Entries outside the core complete each support to sixteen sites. The first table, \href{https://github.com/CDM1619/Rigidity-Spherical-Codes/blob/main/constructive/data/masks.txt}{\texttt{masks.txt}}, lists the masks of $5048$ fixed points. With the background fixed, their contacts with the copy and its internal constraints leave a six-dimensional space of velocity fields. The twelve masks $T_0,\ldots,T_{11}$ in \href{https://github.com/CDM1619/Rigidity-Spherical-Codes/blob/main/constructive/data/trim.txt}{\texttt{trim.txt}} select a line in this space.

Ten of the twelve points are fixed. The point $Y^+=T_1$ has free position $2$, and $Y^-=T_0$ has free position $0$ in the same core. Equality with a mask always refers to the restriction to the core. Give each of $Y^\pm$ a fresh positive four-set and one neighbour position for its single comparison edge. All its other entries outside the core, and all entries outside the core of fixed mask points, are private padding.

Keep the points $H,Z$ and four-relay segments of Section~\ref{sec:short}. Arrange them in a path from $Y^+$ through all occurrences to $Y^-$. Take all slot signs equal to one and all relay free positions fresh. Even a path with no occurrences uses four relays.

Each fixed mask point has eight to eleven private positions, and each of $Y^\pm$ has six. A relay uses at most one core position, namely the free coordinate of a neighbouring endpoint. The points $H,Z$ use none. In particular, among the mask points of one copy, each outside coordinate belongs to at most one support. Their free positions, if any, lie within that copy's core.

The supports of the seed points $X_{ia}$ need not be transversal. We give the changes to Section~\ref{sec:sign} that allow these repeated colours. We still use $q=16$, $k=4$ and place the reserved coordinates by Lemma~\ref{lem:field-local}.

\emph{An initial rigid family.}
Choose the evaluation set $I$ so that for distinct $i,j\in I$ the values $h_{i,T}(j)$ are distinct as $T$ ranges over the four-sets avoiding $i,j$. To see that this is possible, first treat the sixteen group labels as indeterminates. For different sets the two rational functions differ since one depends on an indeterminate in the symmetric difference and the other does not. Multiply all cleared differences and the Vandermonde determinant. This nonzero integral polynomial has a nonvanishing integer specialization, which we fix once and for all. Reduction modulo all sufficiently large primes works. The choice is independent of the prescribed cone. In particular, outside the centre and target a site occurs in at most one neighbour with that target.

We first determine a common rotation using only the blocks with at most three reserved sites, which we call ordinary blocks. The additional blocks will impose the required restrictions on the local points. For any centre $B$ and external target $u$, write $b'=|B\cap R|\le5$ and $\delta=\mathbf1_{\{u\in R\}}$. The number of lost neighbours is at most
\[
            6-b'-\delta+
            \binom{b'}{4-\delta}\binom{15-(4-\delta)}{\delta}.
\]
The first term counts possible extra reserved sites outside $B\cup\{u\}$ by \eqref{eq:field-local}. Each accounts for at most one loss. Without such a site the intersection must contain at least $4-\delta$ reserved sites, giving the second term. This bound is at most $120$, and at most $14$ for ordinary centres. The connectivity argument applies even with a prescribed site since $\binom{14}3=364>3\cdot120$.

At an ordinary centre the loss bound $14$ is below the threshold $20$ in Lemma~\ref{lem:field-recover}. The proof of Section~\ref{sec:rotation} gives infinitesimal rigidity of the ordinary blocks, which span by the singleton argument of Section~\ref{sec:coverage}.

Every further block $B$ with $b'=4$ or $5$ reserved sites is fixed once the ordinary blocks are fixed. For each four-set $T\subset B$ containing at most two reserved sites, interpolate through $T$ avoiding all remaining reserved sites and $B\setminus T$. An ordinary block therefore gives \eqref{eq:four} for each word on $B$. Choose $J=0,1,2$ with positive probabilities and mean $b'/4$, then a uniform such $T$ with $J$ reserved sites. Each site has marginal $1/4$, so tangency forces equality in every test. Comparing two four-sets with three common unreserved sites and arbitrary distinct fourth sites shows that all signed components on $B$ are equal, hence zero. For $u\notin B$ interpolate through $u$ and four unreserved sites of $B$ avoiding its group. By \eqref{eq:field-local} this neighbour has at most $6-b'$ reserved sites. Its matching tails eliminate the component at $u$.

\emph{Colouring.}
Let $D_j$ be the first nine two-subsets of $\{0,1,2,3,4\}$ in lexicographic order, indexed by $0\le j<9$. Give core position $6j+2c+h$ colour $5c$ plus entry $h$ of the increasing list $D_j$. In the first mask table the maximum multiplicity of a colour on the support is $1,2,3$ for $2273,2637,138$ rows, respectively. In the second table the corresponding counts are $5,7,0$. Here multiplicities refer to the colours on the support of each row.

Give the four positions of each row set $D$ distinct colours first. Now colour the remaining nonprivate positions outside the cores greedily, keeping multiplicities at most three in each auxiliary support. Each such position occurs in at most three auxiliary supports. A slot can occur at the two neighbouring relays and a row test. Among the positions still to be coloured, each matching or marker position occurs at most twice. Each support has at most eleven nonprivate positions, so it forbids at most three colours. Finally assign the private positions of each point distinct colours unused in its support.

\emph{Auxiliary contacts.}
For every auxiliary $P$ include all blocks meeting $R$ exactly in a transversal four-set $T\subset S_P$ containing at least one private site. For each reserved $u\notin S_P\cup F_P$ include the block through $u$ and four private sites of $P$ avoiding its colour. These sites exist since there are at least five private sites. The latter block has exactly the five specified reserved sites. Neither rule gives a contact with a seed or an unintended constraint on any other auxiliary point.

The first rule gives \eqref{eq:four} for each indicated $T$. The convex hull of their indicator vectors consists of the nonnegative weights on $S_P$ with sum four, sum at most one per colour and sum at most three on the nonprivate sites. Indeed, aggregate weights by colour. The private colours are disjoint from the remaining colours. A fractional vertex of the resulting unit box slice would allow a perturbation between two fractional entries when the last bound is slack. When tight, each of the two parts has integral sum, so the perturbation is possible within a part. Hence the vertices are integral. Splitting each selected colour among its sites in proportion to the given weights proves the assertion. The constant weight $1/4$ satisfies every inequality strictly, by the multiplicity bound and the eleven-site bound. The linear functional in \eqref{eq:four} vanishes there by tangency. It is therefore zero throughout the slice, so all signed components agree and vanish.

To reach an unreserved $u$, interpolate through it and four private sites avoiding its colour. If the block has a fifth reserved site, choose a site of $S_P$ outside the block and outside the group of $u$. The block contains at most five reserved sites and that group at most three sites of $S_P$, so such a choice exists. Each of the four private colours occurs only once on $S_P$, so the new site avoids all four colours. Replace any one of the four private sites. As in Section~\ref{sec:coverage} the new block has just four reserved sites. It still uses three private sites. Together with the second rule this eliminates every external component outside $F_P$ by the matching tails. Hence the background imposes precisely $\supp v_P\subseteq F_P$ on each auxiliary point.

\emph{Seed contacts.}
For a seed point call $T$ allowed if it is transversal and uses two active rows, both active columns in each row and one duplicate in each of these four cells. Use the following two rules.
\begin{enumerate}
\item For each allowed $T$ include all blocks meeting $R$ exactly in $T$.
\item For each $k\in R$ outside this copy's core, include the block through $k$ and an allowed $T$ avoiding its colour. For every mask point $P$ of this copy with $k\in S_P$, require
\begin{equation}\label{eq:avoid}
                        T\not\subseteq S_P\cup F_P .
\end{equation}
\end{enumerate}
To justify the choice, even after excluding one colour the allowed sets cover at least twelve active sites. Indeed any active site of a remaining colour can be prescribed. In its column at most one of the three other active rows has just the two forbidden symbols, by distinctness of the sets $D_j$. Choose another row and an admissible symbol there. In the other column the two distinct pairs admit distinct representatives even after removal of one symbol. At most four active sites have the excluded colour. The mask in \eqref{eq:avoid} is unique if present, and its support and free set together use at most nine core sites.

By \eqref{eq:field-local} a block of the second kind contains exactly the five specified reserved sites. A mask of this copy using $k$ has at most three support positions in $T$. Contact requires exactly three, and \eqref{eq:avoid} puts the missing coordinate outside the free set. A mask avoiding $k$ must contain all of $T$ for contact, and $k$ cannot be its free position. Other copies and non-mask auxiliaries meet the block in at most two positions. For either rule, every seed meeting all of $T$ has the same active columns and the indicated two active rows.

Each allowed $T$ gives \eqref{eq:four} for the seed by the first rule. Choose two active rows uniformly. In each active column match the two duplicate choices in one row bijectively to those in the other so that matched colours differ. This is possible since at most one of the four pairs is forbidden. Choose a matched pair uniformly and independently in each column. Every active site has marginal $1/4$. Tangency forces equality on every set sampled, and any allowed set arising from any such matchings can be used.

Some two active rows have disjoint $D_j$. Four distinct pairwise intersecting two-sets would have a common symbol, since a triangle of pairs admits no fourth distinct pair meeting all three. The only symbols occurring four times are $0,1,2$, and none occurs twice in each of two row triples, as the list shows. The active rows consist of two rows from each of two triples. For a disjoint pair both matchings are possible in each column, so changing just one duplicate proves equality of its two velocity components. For any other row, match it to one of these rows and vary the matched pair in one column. The known equality in the first row gives the duplicate equality in the other. For each active row sum the two signed velocity components, one per active column. The resulting row sums add to zero for every pair of rows. Hence each row sum vanishes. The two active columns have opposite signs, so all four velocity components in an active row agree.

For an unreserved $k$ choose two active rows. In a column whose palette misses the colour of $k$, at least three of the four duplicate pairs use distinct colours. Choose three forming a path of single changes with the ends differing in both entries. Keep the choices in the other column fixed, with distinct colours avoiding the target. Interpolate through $k$ and each of the three resulting sets. If all three blocks had five reserved sites, two consecutive distinct blocks would share exactly three reserved sites and $k$, and their union would have seven reserved sites. This contradicts \eqref{eq:field-local} since one is a neighbour of the other. Nor can the three coincide, since together the sets cover six reserved sites. Hence the first rule supplies a block. For reserved $k$ outside the core use the second rule.

In both cases the signed sum on $T$ is zero, so only the tails contribute to the matching contact inequalities. The tails have mean zero and span the complementary coordinates of the block. Hence all these inequalities are equalities and the velocity vanishes on the complement of $T$ in the block, in particular at $k$. Thus the entire seed velocity is confined to its core.

Conversely, the within-row equalities and this confinement make every seed--background contact derivative zero. This proves necessity and sufficiency of the background restrictions. In particular, the second rule deals with coordinates belonging to other copies and to auxiliary points, even when no ordinary coordinate is involved.

\subsection{The six-dimensional space of fields}\label{app:tables}
Let $D$ be the $9$ by $6$ matrix with three diagonal blocks $[r_0\ r_1]$ in column notation and let $d_j$ denote its columns. Its image is $W$.

Both tables have entries in $\{0,1,-1\}$. The first has $16,3080,1946,6$ rows of weights $5,6,7,8$, respectively, and the second has twelve rows of weight five. Inner products between distinct table rows and between rows and seed positions are at most four. The points represented by the first table have a total of $11\,401$ contacts with the seed points.

For each $X_{ia}$ let $M$ consist of the base rows $m$ with $m X_{ia}=4$, writing positions as columns. Direct multiplication gives $M V_{ia}(d_j)=0$ for every $j$. Thus the six candidate fields satisfy all these contacts with equality. Conversely, a feasible velocity $v$ at this point must satisfy $Mv\le0$ since the masks are fixed. The following reductions determine the possible velocities.

\begin{enumerate}
\item In each active row identify the four components in columns $p,q$ as proved above. In every inequality sum the coefficients of identified coordinates into the first such coordinate, leaving zeros at the others. For each resulting row of the form $\e_s^\transpose-\e_t^\transpose$ draw an arc $s\to t$. Along a directed path the velocity components are nondecreasing. At each seed point, consider the inactive rows separately. For each such row the four entries in columns $p,q$ lie in a single strongly connected component. In each row, active or inactive, the two entries in column $r$ also lie in a common component. Thus the entries in row $j$ are described by a common $w_j$ in $p,q$ and a common $y_j$ in $r$.
\item Sum the original coefficients of $M$ accordingly, obtaining $[F_1\ F_2]$ on $(w,y)$. For each $j$ both signs of $2w_j+y_j$ occur as rows. Hence $y=-2w$. In $F=F_1-2F_2$ both signs of twice the sum on each of the three consecutive triples occur. Therefore $w\in W$. This reduces the velocity to $w\otimes j_a\otimes(1,1)$.
\item For each row $t$ of $F$ with $tD\ne0$ and $-tD$ also a row of $FD$ at this same point, we have $tw=0$. For every such row over all $81$ points, form the row of length $21$
\begin{equation}\label{eq:kill}
             \bigl(t(d_jd_k^\transpose+d_kd_j^\transpose)U_i\bigr)_{0\le j\le k<6}.
\end{equation}
A single minor certifies the rank. Number the base masks starting at zero. For $0\le l<21$, use masks $5006+2l$ and $5007+2l$ at the seed with index $3i+a$ given by entry $l$ of
\[
 (3,6,9,12,12,12,12,12,15,15,15,15,21,21,21,27,27,27,30,30,33).
\]
Both masks make contact there and give opposite rows of $FD$. Form the $21\times21$ matrix $M_*$ from \eqref{eq:kill} using the first mask of each pair and lexicographic column order. The \href{https://github.com/CDM1619/Rigidity-Spherical-Codes/blob/main/constructive/formal/MinorData.lean}{integer matrix} $B_*$ satisfies $B_*M_*=324I_{21}$. Thus $M_*$ is invertible over $\R$ and modulo both $101$ and $1009$.
\end{enumerate}

The two internal equilibrium stresses of the seed still force every internal derivative to vanish. Part (ii) places the velocities in the intrinsic space and makes them transverse, so \eqref{eq:transverse}--\eqref{eq:generalb} apply. Up to a symmetric term the field has the form \eqref{eq:seedV} with scalar factors absorbed in $h$.

Subtract the field in \eqref{eq:seedV} with this value of $h$. The base rows annihilate \eqref{eq:seedV}, so all equalities extracted in (iii) remain valid. The remaining parameter vector is $w=S U_i$ for a common symmetric map $S$ on $W$. The $21$ symmetric tensors in \eqref{eq:kill} form a basis of these maps because the $d_j$ form a basis of $W$. Step (iii) now forces $S=0$. Conversely every field \eqref{eq:seedV} satisfies the base contacts and background restrictions. This describes all the fields before the twelve additional rows are imposed.

One can also recover the six parameters directly from integer identities. At each seed point, steps (i) and (ii) give $48$ equations. For the integer certificates we use four differences per row, the nine equations $2w_j+y_j=0$ and the three equations
\[
       2(w_{3j}+w_{3j+1}+w_{3j+2})=0\qquad (j=0,1,2).
\]
For each equation, both signs of its left-hand side are nonnegative integer combinations of the active base rows, up to integer combinations of the initial within-row equalities and earlier equations in the list. Of the $2\cdot48\cdot81=7\,776$ signed identities, $486$ use the doubled sums displayed above. Division by two takes place only after passing to the equations over $\R$.

The \href{https://github.com/CDM1619/Rigidity-Spherical-Codes/blob/main/constructive/formal/ReduceData.lean}{certificates} are read from the least significant end. Each point has $96$ records of $265$ bits. The first five bits count the terms, each represented by a thirteen-bit index. Indices $0$ through $5047$ select mask rows. The next $96$ indices refer to earlier equations and the last $32$ to initial equalities, in pairs with the positive sign first.

Write $w_{ia}=Dz_{ia}$ and $q_i=D^\transpose U_i$. For $i\sim k$, put $A_a=q_k^\transpose z_{ia}$ and $B_b=q_i^\transpose z_{kb}$. Since $j_a^\transpose r_{a+1}=3$ and $j_a^\transpose r_{a-1}=-3$, the six cross contacts give
\[
                   A_0\le B_1\le A_2\le B_0\le A_1\le B_2\le A_0.
\]
Thus $A_a=B_b$ for $a\ne b$. Order the $486$ unknowns by point and then by column. Form a square matrix $L$ with the $21$ equations $tDz_{ia}=0$ from the mask pairs in (iii), the six coordinate functionals on $z_{00}$, and $459$ of the differences $A_a-B_b$ just obtained.

The ordered list of $459$ pairs is given with the \href{https://github.com/CDM1619/Rigidity-Spherical-Codes/blob/main/constructive/formal/FieldInverse.lean}{integer matrix} $N$. Each pair occupies two seven-bit fields. Each row of $N$ consists of $486$ sixteen-bit fields, again least significant first, with $256$ subtracted from each decoded value. In this order $LN=216I_{486}$. Hence a feasible field is determined by $z_{00}$. For $h=Dc$, the field in \eqref{eq:seedV} has $z_{00}=6c$, and all these fields are feasible. This gives existence and uniqueness of the six coefficients.

\subsection{Selection of a single parameter}
The twelve tests evaluate linear forms in the six parameters using the velocity at a single point. Each $T_k$ touches just $X_{00}$ among the seed points. Put $(a_0,\ldots,a_5)=(0,1,3,4,6,7)$. Multiplying the twelve rows by the six columns $V_{00}(d_j)$ gives
\[
           T_k V_{00}(h)=(-1)^{k+1}12h_{a_{\lfloor k/2\rfloor}}
              \qquad(h\in W).
\]
The five fixed pairs $T_2,\ldots,T_{11}$ force the last five independent components to vanish. The surviving field is therefore
\[
              \frac{x}{12}\,V(h_*),\qquad h_*=(1,0,-1,0,0,0,0,0,0).
\]
Each velocity lies in the span of its copy, since $b_i(h_*)\in W$ and $j_a\in\one^\perp$. To check directly that the resulting intrinsic motion is nonrotational, number the points by $3i+a$. For the unscaled field $V=V(h_*)$, the inner product of points $0$ and $19$ has derivative
\[
            \ip{V_{00}}{X_{61}}+\ip{X_{00}}{V_{61}}=-54 .
\]
Denote the velocities of the endpoints by $u^\pm$ in the free positions of $Y^\pm$. Since $X_{00}(2)=-1$ and $X_{00}(0)=1$, the two remaining contacts give
\[
                           x\le u^+,\qquad u^-\le x .
\]
The endpoints do not contact each other. Among fixed masks, $Y^+$ contacts just base rows $933,4126$, and $Y^-$ contacts just $T_5$. At the applicable free coordinate these fixed entries are zero.

The comparison path gives $u^+\le\cdots\le u^-$. Combining this with the two endpoint inequalities closes the chain, so all its scalars equal $x$.

A relay meets the core in at most one position and hence cannot touch a seed or a fixed mask. It shares exactly four entries with an adjacent endpoint, and at most one core entry and one neighbour entry with any nonadjacent endpoint. The endpoint additions are disjoint from each other. The argument of Section~\ref{sec:construction} applies to the pairs involving $H,Z$ and the relay pairs. Changing the designated sign of $Z$ removes only the corresponding row constraint and preserves the supports, background and comparison paths. The component $u^+$ recovers $x$ rationally.

Use unit weight on relation $A$ within each copy and zero elsewhere. By \eqref{eq:equil}, adding the rotation in \eqref{eq:choose} preserves the stress values computed in \eqref{eq:productstress}. We may therefore evaluate $Q_A$ on the original representative $F_{h_*}$ and then rescale. The contribution of one copy is
\[
                 \frac{48\cdot81}{12^2}\norm{h_*}^2 x^2=54x^2 .
\]
This proves the required positivity. There are $81+5048+12=5141$ points per copy before relays and rows. The $5060$ masks have total core weight $32290$. Each endpoint uses one position already counted as a relay slot. Thus one copy, including its core and both endpoint four-sets but excluding the relay slots, uses
\[
               54+16\cdot5060-32290-2=48722
\]
coordinates. Each of the $b+K$ segments adds forty positions and each row adds $28-2a$ others. This proves the counts and completes the proof of Proposition~\ref{prop:seed}.
\par\medskip

\section[Coordinates and ranks]{Exact coordinates and ranks of the contact systems}\label{app:verification}

\subsection*{The product code}
Let $G_0$ be the \href{https://github.com/CDM1619/PackingStar/blob/main/New\%20generalized\%20kissing\%20configurations/cosine_1:4/12D/12D_81_cosmat.npy}{Gram matrix} of the symmetric $81$-point code published by PackingStar~\cite{PS,PS81}. Let $M$ be the $81\times12$ integer coordinate matrix supplied with the \href{https://github.com/CDM1619/Rigidity-Spherical-Codes/blob/main/constructive/data/seed_M.txt}{data}, with rows ordered as in $G_0$. Put $\Delta=\operatorname{diag}(1,3,\ldots,1,3)$ with six pairs of entries. The identity
\[
                  16G_0=M\Delta M^\transpose
\]
holds entry by entry. Thus $M\Delta^{1/2}/4$ gives exact unit vectors. Let $A_0$ have as its rows the vectors of norm four in \eqref{eq:seedX}. The \href{https://github.com/CDM1619/Rigidity-Spherical-Codes/blob/main/constructive/data/permutation.txt}{permutation} $P$ lists the original row indices, starting at zero, in the order $3i+a$ of Appendix~\ref{app:seed}. The lift arrays use $27a+i$ within each group of $81$ points. Integer multiplication gives
\[
                 P M\Delta M^\transpose P^\transpose = A_0 A_0^\transpose .
\]
Equality of the Gram matrices identifies the two realizations up to an isometry of their spans.

Write $G_1,\ldots,G_7$ for the remaining matrices, numbered by the suffixes of their filenames in the same collection~\cite{PS81}. For all eight matrices $G$, the numbers of entries $-1/2,-1/8,1/4$ in each row are $12,32,36$. Direct multiplication gives $4G^2=27G$ and $AG=9G$, where $A$ is the adjacency matrix of the contacts. Thus each matrix is positive semidefinite of rank twelve, and unit weights on the contacts give equilibrium. All first-order contact inequalities are therefore equalities.

For each of the seven remaining matrices choose twelve columns of $8G$ independent modulo $101$. The corresponding codewords form a basis over $\R$. Using this basis for each velocity gives an integer matrix of the tangency and contact equations after multiplying each equation $\ip{x_i}{v_i}=0$ and $L_{ij}(v)=0$ by eight. Each matrix has a minor of order $906$ with nonzero determinant modulo $101$. For the rows and columns listed in \href{https://github.com/CDM1619/Rigidity-Spherical-Codes/blob/main/constructive/checks/minors.json}{supplementary data} the residues in this order are $98,2,22,34,12,73,70$. The $66$ rotations give the reverse bound on the real rank, since $12\cdot81-66=906$. Thus all seven codes are infinitesimally rigid. The orders of the permutation groups preserving the eight matrices, in the order $G_0,G_1,\ldots,G_7$, are $311040,12,4,2,18,6,8,24$. These orders are the products of the orbit sizes obtained by fixing successive indices and passing to their stabilizers. The distinct orders also distinguish the codes up to isometry.

The equality $16PG_0P^\transpose=A_0A_0^\transpose$ identifies the PackingStar code with the Schläfli product of Section~\ref{sec:product}. This identification is independent of the rounding estimate below. To quantify the rounding error in the original coordinates, write the numerical array as $M\operatorname{diag}(\alpha,\beta,\ldots,\alpha,\beta)$, where
\[
 \alpha=\frac{4503599627370495}{2^{54}},\qquad
 \beta=\frac{975057921444245}{2^{51}} .
\]
In each pair of columns the absolute entries of $M$ are bounded by $2$ and $1$, respectively, with both bounds attained. The \href{https://github.com/CDM1619/Rigidity-Spherical-Codes/blob/main/constructive/formal/Rounding.lean}{rational bounds} on the two errors give the largest absolute coordinate discrepancy
\[
 \max\{2(1/4-\alpha),\sqrt3/4-\beta\}
  =\sqrt3/4-\beta\ \in\ (1.3611,1.3612)\cdot 10^{-16}.
\]

\subsection*{The three contact systems}
For $X,Z,Y$ in that order, write the positions and six velocity fields as
\[
       A D^{1/2}/\sqrt{a},\qquad B_k D^{1/2}/\sqrt{b}\quad (1\le k\le6).
\]
Here $A,B_k$ are integer matrices with one row per point, $D$ is a positive diagonal integer matrix and $(a,b)$ is $(32,192)$, $(36,192)$ or $(144,576)$, respectively. The parameters $h$ of the six fields are the columns of $\operatorname{diag}(1,\sqrt3,1,\sqrt3,1,\sqrt3)$. Their Gram matrix for the quotient norm \eqref{eq:rms} is $\operatorname{diag}(1,3,1,3,1,3)$ in each case.

The first $81$ rows of $Z$ and the first $162$ rows of $Y$ are the upper latitudes in the order of the preceding code. The groups in $Y$ follow the cyclic order of Figure~\ref{fig:hexlift}. In Corollary~\ref{cor:liftpoles} the additional poles have the same position scaling, with zero velocity.

The strictly positive stresses in Table~\ref{tab:chain} force equality in every contact inequality. For the rank calculation write the unknown velocities as rows $w_i D^{1/2}$ and the rows of $A$ as $a_i$. After clearing the common factors, the equations are
\[
 w_i D a_i^\transpose=0,\qquad
 w_i D a_j^\transpose+w_j D a_i^\transpose=0\quad(ij\in E).
\]
By Theorem~\ref{thm:81}, the kernel modulo rotations has dimension six. Since the points span $\R^n$, a skew-symmetric matrix is determined by its action on them. The infinitesimal rotations thus have dimension $\binom n2$, and the rank is $nN-\binom n2-6$. The table gives the dimensions before adjoining any poles.

\nopagebreak
\begin{center}
\begin{tabular}{@{}lrrrr@{}}
\toprule
Code & Components & Rank & Rotations & Quotient dimension\\
\midrule
$X$ & $972$ & $900$ & $66$ & $6$\\
$Z$ & $2\,106$ & $2\,022$ & $78$ & $6$\\
$Y$ & $6\,804$ & $6\,707$ & $91$ & $6$\\
\bottomrule
\end{tabular}
\end{center}
An independent \href{https://github.com/CDM1619/Rigidity-Spherical-Codes/blob/main/constructive/checks/README.md#appendix-b}{calculation over finite fields} gives the same three ranks modulo $101$ and $1009$. The \href{https://github.com/CDM1619/Rigidity-Spherical-Codes/blob/main/constructive/finite/ContactModular.lean}{modular rank certificates} include the component ranks below. The nonzero minors give lower bounds over $\R$. The rotations and six independent velocity fields give the matching upper bounds. For $Y$, regard the first two copies of $X$ as one group and each remaining copy as a separate group. Order the equations by the last group they meet. The first diagonal block of the resulting block lower triangular matrix has rank $2171$ and each of the other four has full column rank $81\cdot14$. Their minors give a nonzero minor of order $2171+4\cdot1134=6707$ over either field.

For $Z$ and the first two copies in $Y$ the calculation also splits under the involution $R$ exchanging the copies. Here $R=-I_{13}$ on $Z$ and $R=\operatorname{diag}(-I_{13},1)$ on the upper latitude of $Y$. The systems with $v_{Rp}=\pm Rv_p$ have ranks $969$ and $1053$ for $Z$, and $1050$ and $1121$ for the upper latitude of $Y$. Their sums are $2022$ and $2171$, respectively.

\section[Sharper cardinalities]{Sharper cardinalities from Steiner systems}\label{app:design}

\begin{proof}[Proof of Corollary~\ref{cor:large}]
The counting argument applies to all three rows of \eqref{eq:param}. Fix the local data of Section~\ref{sec:construction}. Replace the polynomial blocks by a Steiner system $S(k+1,q,n)$, a family of $q$-sets in which each $(k+1)$-set $F$ lies in a unique block $B(F)$. Here admissibility means that $\binom{q-j}{k+1-j}$ divides $\binom{n-j}{k+1-j}$ for $0\le j\le k$. Such systems exist for all sufficiently large admissible $n$ by \cite[Theorem~1.4]{Keevash}. In particular $n\equiv q$ modulo $(k+1)!\prod_{j=0}^k\binom{q-j}{k+1-j}$ suffices by the falling factorial formula. For $q=6$ one can also use the classical projective-line designs of order $5^j+1$ \cite[Theorem~1.6.1]{Bal}.

\emph{Placement.}
For a centre $B$ and a target $u\notin B$, its neighbours are $B(T\cup\{u\})$ for all $k$-subsets $T\subset B$. Place $R$ uniformly at random without replacement. There are $O(n^{k+1})$ blocks and $O(n^{k+2})$ unions of a centre and its neighbours for a given target. Each has bounded size. The expected numbers of blocks containing at least $k+2$ reserved sites and of unions containing at least $k+3$ are both $O_R(n^{-1})$. Hence for all sufficiently large $n$ there is a placement with neither event. Retain all compatible blocks. The proof of Lemma~\ref{lem:field-loss} still bounds losses by $k+1$ per centre and target.

\emph{Rigidity.}
Put the sign words of Section~\ref{sec:sign} on each retained block, using any indexing within each block. To compare the entries $(K_C)_{us}$ from \eqref{eq:cond}, fix distinct $u,s$ and label each $(k-1)$-set $H$ disjoint from them for which $C(H)=B(\{u,s\}\cup H)$ survives by this entry in $C(H)$. Every retained block through $u,s$ occurs. If $H,H'$ differ in one site and $B(\{s\}\cup H\cup H')$ survives, the labels agree. Indeed if the transition block contains $u$ the two blocks coincide, and otherwise \eqref{eq:cond} on the transition block gives both labels.

Connect two labelled sets by replacing one original site in each at a time with the same fresh unreserved site $e$, keeping all previously inserted sites. Each of the two new sets and each transition requires a block through a fixed $k$-set and $e$. For each requirement at most $qr$ choices introduce an additional reserved site, by uniqueness of the block through the fixed set and any such site. Avoid those choices and the finitely many sites already in use. All four blocks then have at most $k$ reserved sites and survive. After $k-1$ steps the sets coincide.

Subtract the resulting common skew matrix, with zero entries on missing pairs. For a retained $B$ and $u\notin B$, at most $k+1$ of its $k$-sets lack a surviving neighbour through $u$. Apply Lemma~\ref{lem:field-recover} to the residual component $v_\sigma(u)$ using \eqref{eq:cond}, first omitting one site of $B$ and then a different one. The two coordinate functions are orthogonal, so this component vanishes.

\emph{Coverage.}
Any set of at most $k$ sites can be completed to a block avoiding all other reserved sites. First enlarge to a $k$-set with unreserved sites and then use the same $qr$ bound. This gives spanning and all matching means. For a reserved external target use the guard of Proposition~\ref{prop:field-frame}, ignoring colours after it has been chosen. For an unreserved target take any $k$-set on the local support. If its block with the target contains $k+1$ reserved sites, replace one of the chosen sites by a support site outside the block. The union bound on reserved sites gives exactly $k$ on the new block as in Section~\ref{sec:coverage}. Hence pinning and the stress calculations are unchanged.

At $q=8$ adjoin also the $2n(n-1)$ roots $\pm2\e_i\pm2\e_j$ for $i<j$. Their mutual inner products for distinct roots are at most four. A sign word contacts a root only by matching both its signed sites. Such contacts with local points thus impose no further constraints on the assigned velocities. To see that the roots are fixed once the background is fixed, take any root and any external site. Complete these three sites to a retained block by the preceding argument. On that block the even words agreeing with the root on its two sites have mean zero and spanning tails on the remaining six sites. Tangency and the matching contacts kill the external component. For signed unit axes $a,b,c$ on distinct coordinates, write $w_{ab}$ for the velocity at $2(a+b)$ and $t_{ab}=\ip{w_{ab}}a$. Tangency gives $t_{ab}=-t_{ba}$. The contacts at the shared signed axis give $t_{ab}+t_{ac}\le0$. The three cyclic inequalities sum to
\[
 (t_{ab}+t_{ac})+(t_{bc}+t_{ba})+(t_{ca}+t_{cb})=0
\]
by antisymmetry. Each inequality is therefore an equality. For fixed $a$ compare three other distinct axes in pairs to get $t_{ab}=0$. Thus the roots are fixed. Extend the stress by zero on their contacts.

\emph{Counting.}
All members of $\cB$ in \eqref{eq:forbidden} now determine blocks, since no transversality condition is imposed. No two determine the same block by the placement bound. Omitted blocks are therefore in bijection with $\cB$.

There are $\binom n{k+1}/\binom q{k+1}$ blocks in all. With $R(n)=2n(n-1)$ at $1/2$ and $R(n)=0$ otherwise, the exact count is
\[
 |X|=a\,\frac{\binom n{k+1}}{\binom q{k+1}}+R(n)
       +\bigl(N_{\rm loc}-a|\cB|\bigr).
\]
The final parenthesis is constant for the fixed local data. At $1/2$ it gives $c_C$, and $128/(5!\binom85)=2/105$.
\end{proof}

For the square cone of Examples~\ref{ex:quarter-square} and~\ref{ex:square}, the count can be made directly on the local supports. Use row order within each variable. At $1/4$ take the ten star positions in increasing order of colour, outgoing then incoming at each point. Set $D=\binom{q+1}{k+1}$. A support with one free site contributes all $(k+1)$-subsets of its enlargement. Thus a whole star or cube contributes $D$. A two-term row contributes $2D-\binom q{k+1}$, since the two enlargements by a single slot overlap in the support of the row point. Its test contributes $\binom q{k+1}-2$ further subsets, excluding one already counted for each slot. Together they contribute $2D-2$.

A path of $m$ relays adds $mD-(m+1)(k+2)$ subsets. To see this, first count all subsets on each enlarged relay support. Consecutive enlargements intersect in $k+2$ sites. At each end the intersection with the corresponding enlarged parent support also has $k+2$ sites. Each such intersection accounts for $k+2$ repeated subsets. Call the coordinates of the cubes or stars, rows and tests, including their slots, \emph{old}. At either end the $k+2$ old sites are the $k$ core sites, the slot and the associated site. Each interior enlargement uses at most $k$ old sites. In particular each intersection of consecutive enlargements contains at most $k$ old sites. Among subsets containing a new site, the only repetitions occur on consecutive relays. Indeed, two steps apart the windows of pairs share at most $k-2$ sites, and the triples of $h$ sites share one. Farther apart the windows are disjoint and so are the triples. These comparisons are unchanged by identifying sites of the two parents, except between enlargements meeting opposite ends. For $q=6,8$ these have no common new site, since $m\ge6$ and the windows use at most three pairs. At $q=16$ the four relays use two consecutive four-sets and three consecutive $h$ sites each, besides private padding. Two steps apart only one $h$ site is shared, since the outgoing and incoming sites of a given star are distinct elements of $S\setminus T_0$. The two end relays have no common new site. This accounts for every repetition, including paths returning to the same support.

The numbers of paths and relays are $(56,660)$, $(20,156)$ and $(23,92)$ for $q=8,6,16$, respectively. Thus with $p_0$ paths and $r_0$ relays we obtain
\[
 |\cB|=3D+4(2D-2)+r_0D-(r_0+p_0)(k+2).
\]
This gives $80\,242$, $5\,133$ and $636\,666$, respectively. In particular $c_C=716-128\cdot80\,242=-10\,270\,260$ at the kissing angle.

\section{Rational coordinates at maximum inner product 1/3}
\label{app:punctured-six}

The six-group construction of Section~\ref{sec:cube-tests} has dimension $6p\equiv2\pmod4$ for odd $p$. To apply the orthogonal change of basis in Proposition~\ref{prop:efficient} we need a multiple of four. We remove two sites in the same group and all blocks through either site. The resulting background in dimension $6p-2$ still spans, is infinitesimally rigid and imposes the same conditions on the local velocities.

\paragraph{The two sites.}
Use the five-colour variant at the end of Section~\ref{sec:coverage} with the six
groups indexed by $I=\{0,1,\ldots,5\}$. Write $R$ for the $r$
reserved sites and $L=\binom r3$. Apply Lemma~\ref{lem:field-local} to the original
colours followed by two more occurrences of colour zero. Write $H$
for the two extra sites and $R^+=R\cup H$. Choose the prime in that
lemma large enough that
\[
 p>\max\{3600,1800L,3(r+2)+2\}.
\]
This choice still gives $p=O((r+1)^4)$. Compatibility depends only on $R$. Retain the compatible blocks disjoint from $H$ and omit the two coordinates in $H$. Each
surviving block carries the usual $32$ even sign words.

Every incompatible block contains at least three sites of $R$.
Since three sites of a block determine it, at most $L$ blocks are
incompatible. Each marked site in $H$ belongs to $p^2$ blocks and
no block contains both. The background thus has
$32(p^3-2p^2-e)$ points, where $0\le e\le L$ counts incompatible
blocks avoiding $H$.

\paragraph{Increments.}
We identify each group index with its residue modulo $p$. For $i\ne0$ and a pair $T\subset I\setminus\{0,i\}$ define the integer $c_{i,T}$ by
\[
 c_{i,T}=120\prod_{a\in T}\frac{-a}{i-a}.
\]
Its residue is $120h_{i,T}(0)$. The following table gives these integers in lexicographic order of
the six pairs in each row. Bold entries specify three pairs
$\mathcal P_i$.
\[
\begin{array}{c|rrrrrr}
i&\multicolumn{6}{c}{c_{i,T}}\\ \hline
1&\mathbf{360}&\mathbf{320}&300&\mathbf{240}&225&200\\
2&-360&-240&-200&\mathbf{720}&\mathbf{600}&\mathbf{400}\\
3&120&\mathbf{-240}&\mathbf{-150}&\mathbf{-960}&-600&1200\\
4&\mathbf{40}&\mathbf{120}&-200&\mathbf{360}&-600&-1800\\
5&\mathbf{20}&\mathbf{45}&120&\mathbf{120}&320&720
\end{array}
\]
The three selected integers in each row are distinct and of one sign. Only the last row has a repetition. Its third and fourth increments are both $120$, and we select the fourth. Since $p>3600$, reduction modulo $p$ introduces no further equalities.

\paragraph{Lost neighbours.}
Fix a surviving centre $B_f$ and a remaining target $(i,y)$
outside it. Put $x=f(i)$ and $\delta=y-x$. Of the ten neighbours
in Section~\ref{sec:field-place}, at most three are lost. We also need a directional
bound. If $i\ne0$ and
\[
 (i,y)\in R\quad\Longrightarrow\quad(i,x)\in R,
\]
at most two neighbours indexed by $\mathcal P_i$ are lost.

To prove both bounds, let $U=U(f,i,y)$ and $m=|U\cap H|$.
By \eqref{eq:field-local} applied to $R^+$, at most $4-m$ sites of $U$ belong to $R$. If $m=2$, no neighbour is incompatible. If $m=1$, at most one is
incompatible, since it must use all three available reserved sites.
For $m=0$, Lemma~\ref{lem:field-loss} gives at most three incompatible neighbours.
Under the directional hypothesis this last bound improves to one.
Indeed, if the target is reserved, the reserved site $(i,x)$
belongs to the centre and to no neighbour, leaving at most three
available sites. If the target is unreserved, two incompatible
neighbours would share at least two reserved sites as well as the
target, which is impossible.

If $i=0$, all neighbours avoid $H$. Otherwise the four pairs
containing zero preserve $f(0)$, and the other six give values
$f(0)+\delta c_{i,T}/120$. For $m>0$ at most $m+1$ neighbours
can meet $H$ by the table, and at most $m$ of the three selected
ones can do so. Adding the two bounds proves both claims.

\paragraph{Connectivity.}
For distinct remaining sites $(i,x),(i,y)$ take $A=\varnothing$ in Section~\ref{sec:field-connected}. If $i=0$, both sides avoid $H$, so apply Lemma~\ref{lem:field-connected} with compatibility alone. Lemma~\ref{lem:field-loss} bounds losses by three at every centre, and $10>3\cdot3$. For $i\ne0$ orient $x,y$ to satisfy the directional hypothesis. Call $f(0)$ the level. Both sides exclude the same two levels. An allowed level is \emph{clean} if all its blocks on both sides are compatible. At most $L$ allowed levels fail this test.

The four pairs containing zero connect every clean level. Once $f(0)$ and $f(i)$ are fixed, $f(j)$ determines the quadratic for any $j\notin\{0,i\}$. A forward step with $\{0,j\}$ and a reverse step with $\{0,k\}$, $k\notin\{0,i,j\}$, translate $f(j)$ by a nonzero constant. Iteration reaches the whole first side, and every vertex on the second has a neighbour on the first.

Every surviving vertex can reach a clean level. At most three of the four steps preserving the level are lost, so we may always return from the second side to the first at the same level. From the first side, take a surviving step in $\mathcal P_i$ and return at the new level. Each such walk adds $\delta c_{i,T}/120$. If the first $L+1$ visits to the first side all missed the clean levels, a level would repeat. Cancelling $\delta/120$ would give a sum of between one and $L$ selected integers divisible by $p$. This is impossible since the summands have one sign and the absolute sum is at most $1800L<p$.

\paragraph{Connecting the clean levels.}
On the allowed levels alone, join $z$ to $z+s$ whenever both are
allowed and
\[
 s\in S=\{0\}\cup\{\pm\delta c_{i,T}/120:T\in\mathcal P_i\}.
\]
The six nonzero shifts are distinct because the three selected integers are distinct, have the same sign and have absolute value at most $1800<p/2$. Give each allowed level the label of its component. If $a=z+s$ and $c=z+t$ are allowed neighbours of
an arbitrary level $z$, choose $u\in S$ so that
\[
 a-u,\qquad z+s+t-u,\qquad c-u
\]
are allowed. Each condition excludes at most two choices.
These choices give the walk $a,a-u,z+s+t-u,c-u,c$, whose successive differences are $-u,t,-s,u$. Thus all allowed neighbours of a forbidden level have the same label. Give the forbidden level that label. To compare adjacent forbidden levels $z$ and $c=z+t$, choose an allowed neighbour $a=z+s$ and again choose $u$ as above. The walk ending at $c-u$ shows that the labels of $z$ and $c$ coincide. The extended labelling is therefore invariant under every shift in $S$. Since a nonzero shift generates the additive group of $\F_p$, the graph of allowed levels is connected.

To lift a simple path between clean levels, fix $j\notin\{0,i\}$ and pair the two sides at each level by the step $\{0,j\}$. The common ordinate at $j$ parametrizes these pairs. Omit a pair if either member is incompatible, excluding at most $L$ pairs in all. The shift $\delta c_{i,T}/120$ lifts to a step with $T$ and a return with $\{0,j\}$, and the opposite shift reverses this walk. Each walk translates the parameter by a fixed amount and is available whenever both endpoint pairs remain. Each level on the simple path occurs only once. At that level the parameter is a fixed translate of its initial value, so each excluded pair rules out at most one initial value. As $p>L$, the path lifts. This proves connectivity.

The finite-field argument proceeds from the \href{https://github.com/CDM1619/Rigidity-Spherical-Codes/blob/main/constructive/angles/ThirdEscape.lean}{short-return bound} to \href{https://github.com/CDM1619/Rigidity-Spherical-Codes/blob/main/constructive/angles/ThirdWalk.lean}{escape to a clean level}. The \href{https://github.com/CDM1619/Rigidity-Spherical-Codes/blob/main/constructive/angles/ThirdBridge.lean}{bridge between clean levels} then gives \href{https://github.com/CDM1619/Rigidity-Spherical-Codes/blob/main/constructive/angles/ThirdConnect.lean}{connectivity of the retained blocks}.

\paragraph{Rigidity and pinning.}
For sites in different groups, the interpolation in Section~\ref{sec:rotation} avoids all additional sites of $R^+$ at a cost of at most $3(r+2)+2$ excluded parameters. For sites in the same group, the bound of three lost neighbours gives \eqref{eq:field-scalar} by Lemma~\ref{lem:field-recover}. Connectivity makes the labels constant, so the argument of Section~\ref{sec:rotation} gives a common rotation on the remaining coordinates.

Complete each remaining singleton or prescribed transversal pair
while avoiding all other sites of $R^+$. As in Section~\ref{sec:coverage} this
gives spanning, the internal contacts and the required pair averages.
For a reserved target use its compatible guard pair. Interpolation
through these three reserved sites avoids $H$ by \eqref{eq:field-local}.
For an unreserved remaining target $u$, choose four support sites
of distinct colours different from the colour of $u$. Interpolate
through $u$ and two of these sites. If this block contains a third
site of $R^+$, choose one of the four support sites outside the
block and replace one of the two prescribed support sites by it.
The two blocks are neighbours sharing $u$ and one reserved site.
Their union contains at most four sites of $R^+$ by \eqref{eq:field-local}, so the
second block contains just its two prescribed marked sites and
survives. The averaging and tail arguments of Section~\ref{sec:coverage} now
give (i)--(iii) of Proposition~\ref{prop:field-frame} in the five-colour variant, with (ii) restricted to transversal pairs.

Each mixed contact avoids every free coordinate of its local endpoint and has matching signs at the two common sites. Along the arcs of Section~\ref{sec:cube-tests} the absolute values there cannot increase. Noncontacts remain strict locally. The same arcs and stresses therefore prove \eqref{eq:joint} and the rigidity criterion for arbitrary $A$ and $B_j$. Two additional comparisons per block suffice to exclude $H$, preserving the polynomial time bounds for the code and the scaled velocity matrix.

\section[First jets]{A computable truncation order for first jets}\label{app:first-jets}

Here we need to preserve only the first jet. The bound must be computable from the equations, independently of the prescribed first derivative. We prove the special case of Greenberg and Artin approximation needed in Corollary~\ref{cor:rational-velocities}, including the computability of the bound. For the general results see \cite[Theorem~3.1]{RondG} and \cite[Theorems~2.1 and~3.11]{Rond}.

\begin{lemma}\label{lem:first-jets}
There is a computable function $L(m)\ge2$ such that for every finite system
$f_\nu(t,y)=0$ of real polynomial equations of total degree at most three in $t,y_1,\ldots,y_m$, a first jet $a+bt$ extends to a real analytic solution near zero if and only if it extends to a solution modulo $t^{L(m)}$.
\end{lemma}

\begin{proof}
Taylor expansion gives the forward implication. For the converse we first isolate the one-variable calculation that will be used to lift the coordinates of a formal solution. We then show how to find a uniform truncation order by a finite search.

Let $A$ and $K$ be integral domains of characteristic zero, with ring maps
\[
 K\longrightarrow A\overset{j}{\longrightarrow} K[[t]]
\]
whose composite is the inclusion of the constants. Fix $T\in A$ with $j(T)=t$. Write $v(a)=\operatorname{ord}_t j(a)$, allowing the value $\infty$. We use the following lifting property. For $P\in A[Z]$, $a\in A$ and integers $0\le e<s$,
\[
 v(P(a))\ge s+e,\qquad v(P'(a))=e
 \quad\Longrightarrow\quad
 \exists b\in A,\qquad P(b)=0,\quad v(b-a)\ge s.
\]
In particular, take $K=\R$, $A$ the ring of real analytic germs at zero, $T(t)=t$ and $j$ the Taylor map. This ring is a domain by isolation of zeros. Write $P(a)=t^{s+e}c$ and $P'(a)=t^e d$, where $d(0)\ne0$. Substituting $a+t^s u$ and dividing by $t^{s+e}$ gives
\[
 c+du+t^{s-e}u^2 Q(t,u)=0
\]
with $Q$ polynomial in $u$ and analytic in $t$. At $t=0$ the equation is affine with nonzero slope. The analytic implicit function theorem supplies the required germ $u$.

\emph{Lifting a finite tuple.}
Consider sequences $(a_n)$ in $A$ for which each coefficient of $j(a_n)$ is eventually constant. Identify sequences that agree eventually and denote the resulting ring by $B$. Taking the eventual coefficients defines a homomorphism
$\pi\colon B\to K[[t]]$. It is onto, since the successive truncations of any series can be evaluated at $T$. Every element with nonzero image is a non-zero-divisor, since its terms are eventually nonzero. The constant sequences from $K[T]$ form a subring on which $\pi$ is injective.

Suppose that $P\in B[Z]$ and $x\in K[[t]]$ satisfy
$\pi(P)(x)=0$ and $\pi(P')(x)\ne0$, where $\pi$ acts on coefficients. Put $e=\operatorname{ord}_t\pi(P')(x)$. Represent $P$ by polynomials $P_n$ and lift $x$ to a sequence $(a_n)$. For each fixed $s>e$, the lifting property applies to $P_n,a_n,e,s$ for all sufficiently large $n$. If $P_n$ has a root, choose a root $b_n$ maximizing the precision $s\in\{0,\ldots,n\}$ for which $j(b_n)\equiv x\bmod t^s$. The condition at $s=0$ is vacuous. If $P_n$ has no root, put $b_n=0$. The attainable orders tend to infinity. Thus $(b_n)$ gives a root of $P$ above $x$.

Let $D\subset B$ be a subring on which $\pi$ is injective. We can enlarge $D$ to include a lift of any given $x\in K[[t]]$ while retaining injectivity. If $x$ is transcendental over $\pi(D)$, any lift works. Otherwise choose a nonzero $P\in D[Z]$ of least degree with $\pi(P)(x)=0$. Its derivative has nonzero image at $x$ by minimality and characteristic zero. Take the root $b$ just constructed. Every $Q\in D[Z]$ with $\pi(Q)(x)=0$ satisfies $Q(b)=0$. Indeed, if $Q\ne0$, then $\deg Q\ge\deg P$. With $p,q$ the leading coefficients of $P,Q$, the polynomial
\[
 pQ-qZ^{\deg Q-\deg P}P
\]
has smaller degree or is zero. Induction gives $pQ(b)=0$, and $p$ is a non-zero-divisor. This proves injectivity on $D[b]$.

Starting with $K[T]$ and adjoining the coordinates in turn, we lift any finite tuple of series while preserving all its polynomial relations over $K[t]$. For any finite list of these relations, a single sufficiently late term of the lifting sequences satisfies them all in $A$ and has the prescribed first jet.

\emph{Finite certificates for the bound.}
Over the reals replace the given equations by $F=\sum_\nu f_\nu^2=0$. We use only two implications. A solution of the system modulo $t^N$ satisfies $F=0$ modulo $t^N$, and an analytic solution of $F=0$ satisfies each original equation pointwise. Write $F$ as a linear combination of the words of length six in $1,T,y_1,\ldots,y_m$, padding with ones. There are $(m+2)^6$ coefficient slots, irrespective of the number of original equations.

We describe a computable list of conditions expressing a counterexample. Use closed terms for elements of $A$, with symbols for the ring operations, $T$, and the maps $c_i$ taking an element to the coefficient of $t^i$ in its image under $j$, viewed in $A$. Introduce symbols for a tuple $a$ and for the coefficients of $F$, applying $c_0$ to the latter. For each polynomial with term coefficients, each argument term and each pair $e<s$, introduce a symbol for a possible root. A root symbol may refer only to terms constructed earlier. Each condition is a finite Boolean combination of equalities of closed terms.
\begin{enumerate}
\item Impose the equality and ring laws, absence of zero divisors, $0\ne1$ and characteristic zero. Impose the coefficient rules for $0,1,T$, sums, negatives and products, using convolution for products. Require $c_0(c_i(u))=c_i(u)$ and $c_k(c_i(u))=0$ for $k>0$.
\item For each lifting test impose its conclusion on the designated root whenever the hypotheses hold. All orders in this test are finite coefficient conditions.
\item Require $c_n(F(T,a))=0$ for every $n$. For every tuple $b$ of terms, forbid $F(T,b)=0$ together with $c_i(b)=c_i(a)$ for $i=0,1$.
\end{enumerate}
Encode finite tuples by iterating a primitive recursive pairing function with primitive recursive projections. At stage $n$, starting with $n=0$, include the coefficient equation of index $n$, one tuple test and a finite group of instances of the other laws, arranged so that every instance occurs. Polynomial evaluation, differentiation and coefficient comparison use only finite sums and products. A finite initial segment can therefore be tested by enumerating truth assignments to the equalities occurring in it.

No assignment satisfies the entire list. Indeed, quotienting the terms by the asserted equalities gives $A$. The elements fixed by $c_0$ form the subring $K$, and $j(u)=\sum_i c_i(u)t^i$ has the required properties. The designated roots give the lifting property for every polynomial over $A$, since every element has a representative term. The tuple $j(a)$ solves the formal equation. The preceding lifting argument gives a solution in $A$ with the same first jet, contradicting the last condition.

By compactness of the product of two-point spaces indexed by the equalities, some finite initial segment is inconsistent. Each condition involves only finitely many equalities, so its satisfaction set is closed. Search for such a segment and take $L(m)$ to be its length plus two. If a polynomial solution modulo $t^{L(m)}$ had no analytic extension of its first jet, interpret its coordinates as analytic germs $a$ and choose the designated roots by the lifting property whenever applicable. For a segment of length $r$, the equation $F(T,a)=0$ is tested only at coefficient indices $0,\ldots,r-1$. The universal laws hold in the germ ring even at higher indices occurring in their instances. The absence of an extension satisfies every tuple test, so the segment would be consistent, a contradiction.
\end{proof}

\section[Exponential backgrounds]{Exponential backgrounds with prescribed contacts}\label{app:cap}

We prove Lemma~\ref{lem:reserve}. The construction has two parts. We first find a large rigid set containing the coordinate roots but avoiding a prescribed family of points. We then choose this family so that contacts with its members leave precisely the required coordinates free. All points in this appendix have squared norm two unless otherwise indicated.

\subsection{The size estimate}

Let $G$ be a symmetric relation on the coordinates. A vector $x$ will be called a \emph{piece} if
\[
 \norm{x}_\infty\le\tfrac12,\qquad \norm{x}_1\le4,\qquad
                  \supp x\times\supp x\subseteq G .
\]
Put $\rho=\sqrt{3/4}$. We use the following form of the size estimate.

\begin{lemma}\label{lem:root-union}
There is an absolute $a>0$ with the following property. For each fixed nonnegative integer $L$ there is a threshold $n_0(L)$. Let $n\ge n_0(L)$ and let $G$ have at most $b$ neighbours per coordinate, where $2b\cdot28^6+2<n$, and let $W$ consist of at most $n^L$ vectors of norm at most $\sqrt2$. There is an infinitesimally rigid kissing set $Y\supseteq D_n$ with $|Y|\ge \capbound$. If $x\in W$ and $y\in Y\setminus D_n$, then $\ip{x}{y}<1$ for a piece $x$, and $\ip{x}{y}\le1$ for a sum $x$ of two pieces.
\end{lemma}

The proof uses two probability estimates. A bound for one spherical cap determines how many frames we may use. A stronger estimate for simultaneous hits lets us remove conflicting supports without destroying rigidity within a frame.

\paragraph{Successive frames.}
Write $D(F)$ for the roots in an orthonormal frame $F$. Each root layer is infinitesimally rigid. Fix the coordinate roots $D_n$ by subtracting an infinitesimal rotation. The velocity of a root $y\in D(F)$ is then $Ky$ for a single skew matrix $K$. To prove rigidity of the union it suffices to deduce $K=0$ from
\[
 Kz=0\quad(z\in D_n\cap D(F)),\qquad
 \ip{x}{Ky}\le0\quad(x\in D_n,\ y\in D(F),\ \ip{x}{y}=1).
\]

Use the Walsh matrix of order four divided by two on each block of four coordinates. Within such a block the two root systems coincide. The shared roots span the block, so $K$ vanishes there. To account for the dimension modulo four we allow one exceptional block of order $\ell\in\{18,25,27\}$. By skew symmetry it remains to determine $K$ on this block alone.

The exceptional block is $W_\ell/4$ with $W_\ell\in\{0,\pm1\}^{\ell\times\ell}$ and $W_\ell W_\ell^\transpose=16I_\ell$. For $\ell=25,27$ we use the matrices of Dula, Goldberger and Strassler listed in~\cite{HM}. For $\ell=18$ take
\[
 W_{18}=\begin{pmatrix}A&B\\-B^\transpose&A^\transpose\end{pmatrix},
 \qquad
 \begin{aligned}
 A_{1,*}&=(1,1,1,1,-1,1,1,-1,0),\\
 B_{1,*}&=(1,1,-1,-1,-1,1,-1,1,0).
 \end{aligned}
\]
Each row of $A$ or $B$ after the first is the cyclic right shift of the preceding row by one place. Every new root outside $D_n$ has entries of magnitude at most $1/2$, whether its axes belong to different blocks or both lie in the exceptional block. Thus the union satisfies the kissing inequalities.

Write $W_\ell=(w_{ip})$ with columns $w_p$, and put $d_{ip}=w_{ip}(KW_\ell)_{ip}$. For $p<q$ and $\varepsilon=\pm1$ let
\[
 T_{pq}^\varepsilon=\{i:w_{ip}\ne0,\ w_{iq}=\varepsilon w_{ip}\}.
\]
For all three matrices a direct count gives $|T_{pq}^\varepsilon|\ge3$ for every column pair and both signs. For distinct $i,j$ in this set the old root $w_{ip}e_i+w_{jp}e_j$ is in contact with $(w_p+\varepsilon w_q)/4$. Hence
\[
 (d_{ip}+d_{iq})+(d_{jp}+d_{jq})\le0 .
\]
Summing over unordered pairs in $T_{pq}^\varepsilon$ and dividing by $|T_{pq}^\varepsilon|-1$ gives $\sum_{i\in T_{pq}^\varepsilon}(d_{ip}+d_{iq})\le0$. Summing these bounds over $p<q$ and both signs counts each supported entry $d_{ip}$ exactly $15$ times, since each row has weight $16$. The total is zero by $\sum_i d_{ip}=w_p^\transpose K w_p=0$. Thus every pair inequality is an equality. Since each sign class has at least three indices, the pair equalities give $d_{ip}+d_{iq}=0$ there. Applying the same argument to the $16$ supported columns in each row gives $d_{ip}=0$ throughout.

It remains to check injectivity of the \href{https://github.com/CDM1619/Rigidity-Spherical-Codes/blob/main/orders/Exploration/RootsLocked.lean}{restriction map}
\[
 K\longmapsto (KW_\ell)|_{\supp W_\ell},\qquad K^\transpose=-K .
\]
In the basis $E_{ab}-E_{ba}$, $a<b$, its entry in row $(i,p)$ and column $(a,b)$ is $\delta_{ia}w_{bp}-\delta_{ib}w_{ap}$. For orders $\ell=18,25,27$ the ranks modulo three are
\href{https://github.com/CDM1619/Rigidity-Spherical-Codes/blob/main/orders/Exploration/Cert18.lean}{$153$},
\href{https://github.com/CDM1619/Rigidity-Spherical-Codes/blob/main/orders/Exploration/Cert25.lean}{$300$} and
\href{https://github.com/CDM1619/Rigidity-Spherical-Codes/blob/main/orders/Exploration/Cert27.lean}{$351$}, respectively. Each is $\binom{\ell}{2}$, so a maximal minor is nonzero over $\R$ as well. This proves $K=0$. Signed permutations preserve the coordinate roots. Rigidity therefore propagates along a tree of these changes of frame, since every common layer spans.

\paragraph{Distribution of the frames.}
We describe first the short portions of the path, where separation is imposed by the choice of coordinates. Put $r_0=\lfloor(\log_2 n)/1000\rfloor$. A block consists of $2r_0+1$ successive changes of frame. In the direction from the new coordinates to the old, its matrix is
\[
                       D' M D H g .
\]
Here $H$ is one of the preceding block matrices with a permutation of axes within each coordinate group, $M$ is the product of the other $2r_0$ changes, $D,D'$ are independent uniform diagonal sign matrices and $g$ is an independent uniform signed permutation in the set $S$ described below. All draws in distinct blocks are independent. Reversing a path takes the inverse of each factor in reverse order.

Choose the coordinate groups before the first change of frame. For a sufficiently large absolute constant $C$, chosen below, take a prime $n/(2C)<p<n/C$ and write
\[
 n=4pr+e,\qquad 4p\le e<8p,\qquad e=4a'+\ell,\quad \ell\in\{0,18,25,27\}.
\]
There are $r$ ordinary groups of size $4p$ and one distinguished group of size $e$. The latter contains all $\ell$ exceptional sites. Each internal change in $H$ and $M$ is a direct sum over these groups. Diagonal signs preserve them as well. Permutations at junctions, including $g$, may mix groups. We stop an internal product at the junction.

We claim that every entry of a \href{https://github.com/CDM1619/Rigidity-Spherical-Codes/blob/main/orders/Exploration/PeakRailBlock.lean}{product of $h$ successive internal changes} has modulus at most $2^{-h}$. Put $q=2r_0+2$. Work in one group at a time, numbering its ordinary sites cyclically modulo $N$, where $N=4p$ in an ordinary group and $N=4a'$ in the distinguished group. Reading from output to input, the Walsh successors of $i$ are $4i+d\bmod N$, $0\le d<4$. The four rows congruent modulo $N/4$ use the four different rows of the normalized Walsh matrix on these same successors. Thus at depth $u$ the ordinary descendants, before any exchanges, form the cyclic interval
\[
 I_u(i)=4^ui+\{0,\ldots,4^u-1\}\pmod N .
\]
Each is reached only once for $u\le q$. In the distinguished group only, on the input side of each step exchange the exceptional sites with the \href{https://github.com/CDM1619/Rigidity-Spherical-Codes/blob/main/orders/Exploration/SpreadMarks.lean}{marked ordinary sites}
\[
    m_j=\left\lfloor\frac{N(Pj+1)}{27P}\right\rfloor ,
    \qquad P=2\cdot4^q,\qquad 0\le j<\ell\le27 .
\]
Thus a route reaching a mark passes through the exceptional matrix at the next step and leaves at a mark. The exceptional entries have modulus at most $1/2$.

Both local moduli satisfy $N\ge4p-27>2n/C-27$. Hence $N\ge27P^2$ for large $n$, since $27P^2=O(n^{8/1000})$. The intervals $I_u(m_j)$, $0\le u\le q$, are pairwise disjoint for distinct pairs $(u,j)$. Indeed their ideal starting points, before rounding the marks, have numerators $4^u(Pj+1)$ modulo $27P$ in units of $N/(27P)$. Reduction modulo $P$ recovers $u$, and cancellation of $4^u$ modulo 27 then recovers $j$. Each interval lies within distance strictly less than $4^q$ of its ideal start, and distinct starts are separated by at least $P$.

This also rules out \href{https://github.com/CDM1619/Rigidity-Spherical-Codes/blob/main/orders/Exploration/SpreadRapidFront.lean}{reconvergence}. For a fixed starting site $i$, the ordinary tree meets at most one mark at any given depth, by the spacing of the marks. After an exceptional step no further mark can be reached by a positive number of ordinary steps, by disjointness from $I_0(m_j)$. If the route encounters $m_k$ after $r$ ordinary steps and has $u$ steps left after the exceptional step, its endpoint lies in some $I_u(m_j)$. These intervals distinguish the exit marks and the times of exit. An ordinary route of the same total length ends in $I_{r+1+u}(i)$. The unrounded mark lies in the half-open interval of length $4^r$ starting at $4^ri$ modulo $N$. Multiplying by $4^{u+1}$ shows that every point of $I_{r+1+u}(i)$ is at cyclic distance less than $4^{r+1+u}\le4^q$ from the ideal start for $(u+1,k)$. This interval therefore misses every $I_u(m_j)$. An exceptional initial site simply starts with an exceptional step. Thus at most one route contributes to each entry, giving the asserted $2^{-h}$ bound.

Write $B_i^\pm(j)$ for the sets reached from coordinate $i$ in at most $j$ steps in the two support relations. Each relation has degree at most $27$. Require that distinct coordinates in a common $B_i^+(4)$ have images under $g$ in no common $B_j^-(4)$, and that
\[
 |g B_i^+(2r_0+2)\cap B_j^-(2r_0+2)|\le3 \quad\text{for all }i,j .
\]
Here $+$ follows an output coordinate back to its possible inputs and $-$ reverses that relation. Here and below $gB$ means the image under the underlying permutation $\sigma$, with the convention $|(gx)_i|=|x_{\sigma(i)}|$. At a junction between blocks, an entry crossing $h$ and $l$ changes is a sum of at most one product for $h,l\le4$, and at most three products in the longer window. Each product is at most $2^{-h-l}$ in absolute value. Thus for $h+l\ge2$ the four entries in a root pairing contribute at most one in total. At distance one the consecutive layers already satisfy the kissing condition.

There is an absolute $\eta>0$ such that, for every signed permutation $u$,
\[
                   |\{g\in S:gu\in S\}|\ge\eta |S|.
\]
Indeed the short restriction forbids an edge of one bounded-degree graph from mapping to an edge of another. Imposing it also on $gu$ at most doubles one degree bound. For two graphs of bounded degree, the expected number of offending edges of a uniform permutation is bounded. At least half the permutations therefore have at most a fixed number of offences. From a permutation with an offence, interchange the image of one offending endpoint with that of any of $n-O(1)$ other vertices so as to remove the offence without creating any. In reverse, choosing an edge and then an offending image determines the interchange up to $O(1)$ choices per edge. Counting these interchanges, inductively on the bounded number of offences, gives a positive lower bound on the fraction with none. For the second restriction put $b_0=28^{2r_0+2}$. A union bound over two balls and four hits costs $O(n^2 b_0^8/n^4)=o(1)$, also for $gu$. This proves the assertion. Averaging over $u$ gives $|S|/|\Gamma|\ge\eta$, where $\Gamma$ is the full signed permutation group.

\paragraph{The two branches at a fork.}
We use $2t+2$ blocks on every edge, with $t$ chosen in the moment estimate below. We stop just before the final input permutation $g$ of the last block. This leaves the root layer unchanged as a set and retains $2t+1$ complete independent blocks. For a connecting edge without terminal positions, $t+1$ blocks would suffice, since we need only $t$ complete blocks. In the common coordinates of the fork, prefix the two outgoing products by signed permutations with underlying permutations $\sigma,\tau$. We \href{https://github.com/CDM1619/Rigidity-Spherical-Codes/blob/main/orders/Exploration/PeakForkChoices.lean}{choose them jointly} before any block draws.

Let $G_\pm$ join distinct sites in a common $B_i^\pm(4)$. Choose $\sigma$ satisfying the two usual restrictions. To choose $\tau$, keep the target graph $G_-$ and target balls $B_j^-(q)$, but enlarge the source neighbourhoods and balls to
\[
 G_+(v)\cup\sigma^{-1}\bigl(G_-(\sigma v)\bigr),
 \qquad
 B_i^+(q)\cup\sigma^{-1}B_i^-(q).
\]
The graph is relabelled at both endpoints, whereas the index $i$ of a ball still refers to its own branch. Degrees and ball sizes at most double, so the switching and four-hit estimates still give a choice. Both children now satisfy the incoming restrictions. Across the fork, the two supports in the common coordinates lie in $\sigma^{-1}B_i^-(q)$ and $\tau^{-1}B_j^-(q)$. Their intersection has size at most three, and at most one in the short window. Thus the same entry bounds apply between siblings. Fix such choices at every fork. All remaining block draws are independent.

\paragraph{A moment bound for long products.}
Set $m=20+2\lfloor\log_2 n\rfloor$ and choose
\[
 R=\left\lceil20736(m+1)^2/\eta\right\rceil,\qquad
 t_0=128n,\qquad t=t_0R .
\]
Thus $t$ counts independent blocks. They comprise $(2r_0+1)t$ changes of frame. For a product $Q$ of at least $t$ blocks and fixed unit vectors $x,y$ we will show
\begin{equation}\label{eq:cap-price}
   \Prob\{|\ip{y}{Qx}|\ge1/2\}\le p_n,\qquad
                       p_n=5\cdot10^7\rho^n/\sqrt n .
\end{equation}
Put $X=\ip{y}{Qx}^2$. The spherical moments are
\[
 b_n(0)=1,\qquad b_n(j+1)=\frac{2j+1}{n+2j}b_n(j).
\]
We first prove $|\EE X^j-b_n(j)|\le 2j\rho^{t_0}$ for $j\ge1$ with $3j\le2n$.

Work in the span of $x^{\otimes k}-y^{\otimes k}$ for unit vectors $x,y$, with $k=2j$. Use the induced tensor action throughout. Let $T$ average $DHg$ on this space, $z=Tv$ and $V=\|v\|^2-\|z\|^2=\EE\|DHgv-z\|^2$. Compare $(g,D)$ and $(gu,DD_0)$ on their common allowed set, for any fixed sign change $D_0$. The sum of their two mean squared deviations on this set is at most $2V/\eta$. Taking $D_0=I$ gives
$\|uv-v\|\le2\sqrt{V/\eta}$.
Taking $u=I$ gives the same bound for a conjugate of $H^{-1}D_0H$ by some allowed $g$. Conjugating once more by an arbitrary signed permutation costs at most twice the first bound. Consequently
\[
                         B_0=6\sqrt{V/\eta}
\]
bounds the displacement under any signed permutation and any simultaneous reflections in disjoint four-coordinate unit normals with entries $\pm1/2$, one per six reserved positions. Indeed these normals can be moved to distinct ordinary Walsh rows, where the reflections are output sign changes. There are enough ordinary blocks since at most $27$ coordinates are exceptional.

For comparison, pair the coordinates uniformly, leaving one uniformly chosen singleton if necessary. On each pair use a reflection with independent uniform direction, and randomize signs. The average $P$ on the above tensor space has norm at most $\rho$. To see this, on the sphere the paired sum of squares is split in the proportions $\cos^2\phi,\sin^2\phi$ with $\phi$ uniform. Couple two transitions by taking the same proportions. For the difference $w$ of the squared-coordinate vectors we have $\sum w_i=0$. Each pair contributes $\frac34(w_i+w_j)^2$ in expectation. Averaging over the pairing gives at most $\frac34\|w\|^2$, including the singleton. The average is self-adjoint. An eigenvector of nonzero eigenvalue gives, by evaluation on pure powers, a polynomial in the squared coordinates, hence a Lipschitz function on the simplex. It is nonconstant for a nonzero vector in our span. Iterating the coupling bounds its oscillation after $q$ steps by $O(\rho^q)$, proving the norm bound.

We give the approximation cost because a loss at each tensor degree would affect the exponential estimate. Divide the pairs into at most four groups, each using at most a third of the pairs, so that within a group four spare positions are available per pair. Round the two entries of each unit normal towards zero on the grid $2^{-m}\mathbb Z$. Fill the missing squared length on the four spare positions by the four-square theorem. The squared error in the normal is at most $4\cdot2^{-m}$, so the error in the reflection is at most $8\cdot2^{-m/2}$ in operator norm. This bound is unchanged for a disjoint union. On tensors it is multiplied by at most $k$ by telescoping, giving at most $1/32$ since $2^m\ge65536(2n)^2$.

For a six-coordinate dyadic unit normal of denominator $2^j$, $j>0$, the number of odd numerators is divisible by four. If there are four, choose their signs so that their signed sum is $2$ modulo four. Reflection in the corresponding four-coordinate normal makes all numerators even. Iterating reduces the normal to a signed coordinate vector. The reductions are simultaneous on disjoint groups of six. Conjugating a sign change back thus costs at most $(2m+1)B_0$ per group. Including signed permutations, every comparison step moves $v$ by at most
\[
                (8m+6)B_0+\|v\|/8 .
\]
Its mean squared displacement is at least $2(1-\rho)\|v\|^2$. Comparing the two bounds gives $\|v\|\le24(m+1)B_0$, whence $V\ge\|v\|^2/R$. The independent factor $D'M$ cannot increase the norm of the average. The adjoint has the same norm. The squared norm after $R$ blocks is therefore at most $(1-1/R)^R\le3/4$ times its original value. Subtracting the spherical average from $x^{\otimes k}$ gives a vector of norm at most two in the indicated span. Pairing after $t_0$ groups with $y^{\otimes k}$ proves the moment estimate.

Here is the polynomial estimate converting the moments to \eqref{eq:cap-price}. Put $k=\lfloor\lfloor(n-2)/2\rfloor/3\rfloor$, $r=1-1/k$. For $s=(\Re z)^2$, $|z|=1$, use
\[
 F(s)=k^{-2}\left|\sum_{j=0}^{k-1}(rz^6)^j\right|^2,\qquad
 P(s)=64(4s)^k F(s).
\]
The real parts of $z^{6j}$ are polynomials in $s$ of degree $3j$, so $\deg P\le4k$. The geometric sum and $r^k\le1/2$ bound $F$ above and below by absolute multiples of
\[
           \bigl(1+4k^2r(1-s)(4s-1)^2\bigr)^{-1}.
\]
In fact $P(s)\ge1$ for $s\ge1/4$, using $(1+u)^k\ge1+ku+\binom{k}{2}u^2$ with $u=4s-1$. The coefficient sum in absolute value is at most $64\cdot4^k 7^{3k}$ by the Chebyshev recurrence in $2s-1$, so the accumulated moment error is $o(\rho^n/\sqrt n)$. To estimate the spherical mean, the density is a constant of order $\sqrt n$ times $s^{-1/2}(1-s)^{(n-3)/2}$. The product $4s(1-s)^3$ has its unique maximum $\rho^6$ at $1/4$. On $[1/8,1/2]$ this bounds the product of $(4s)^k$ and the density by $O(\sqrt n\,\rho^n)$, while the integral of $F$ there is $O(1/k)$. On the complement the exponential saving absorbs the endpoint factors, as is seen by keeping one factor $4s(1-s)^3$ out of the maximum estimate. This proves the required order. For example, on this middle interval the density times $(4s)^k$ is at most $100\sqrt n\,\rho^n$ for large $n$, since $6k+2\le n\le6k+7$ and the normalizing constant is at most $\sqrt n$. Also $F(s)\le4/(1+16k^2(s-1/4)^2)$ there, whose integral is at most $\pi/k$. With the factor $64$ this leaves room for both error terms in \eqref{eq:cap-price}. A \href{https://github.com/CDM1619/Rigidity-Spherical-Codes/blob/main/orders/Exploration/PeakCap.lean}{finite angular average} gives the same bound.

\paragraph{Retaining supports.}
At a terminal position we add points to the root system in its own frame. If one of the new words conflicts with a distant point, we discard all the words on its support. We first give a \href{https://github.com/CDM1619/Rigidity-Spherical-Codes/blob/main/orders/Exploration/OctalStock.lean}{deterministic criterion} for the remaining points to be infinitesimally rigid. The probability of satisfying it will be estimated separately.

\begin{auxlemma}[Local tests for the surviving supports]
In all sufficiently large dimensions there is a fixed part of size $O(n^2)$ containing $D_n$ and a family $\mathcal F$ of $\asymp n^5$ removable supports. Each support carries all even sign patterns on eight entries of magnitude $1/2$. Distinct supports meet in at most four places and the full set is a kissing set. Two lists of subsets of $\mathcal F$ have the following sizes.
\[
\begin{array}{c|cc}
 &\text{size of each subset}&\text{number of subsets}\\ \hline
 \text{first list}&7&O(n^3)\\
 \text{second list}&13&O(n^6).
\end{array}
\]
If every listed subset has a surviving member, the surviving words and the fixed part are infinitesimally rigid. If at least half of $\mathcal F$ survives, they have at least $n^5/K$ points for an absolute $K$.
\end{auxlemma}

\begin{proof}
The root contacts fix the velocity of a word on its own support. To fix its velocity at a missing coordinate we use other words agreeing with it in four positions. We shall show that these contacts carry the vanishing of a velocity component from a fixed word to every word where it is needed.

\smallskip\noindent\emph{Rows and supports.}
The eight rows, numbered from zero, are unions of the same coordinate groups used in the short products. Row zero contains the distinguished group. Each coordinate in row $i$ has a label $(s_i,x_i)\in R\times\mathbb F_p$, where $R$ is a finite commutative ring of bounded order. All labels occur once in each row except row zero, where we use a subset containing $\{0\}\times\mathbb F_p$.

Here are the choices needed for interpolation. Use nodes $a_i$ in $R$ and $b_i$ in $\mathbb F_p$, with pairwise differences units in each case. For either list of nodes $c$, a row $j$ and a four-set $A$ of other rows put
\[
 L_A^c(z)=\prod_{i\in A}\frac{z-c_i}{c_j-c_i}.
\]
For fixed $j$ and $i\ne j$, require the nonzero values $L_A^c(c_i)$ to have pairwise unit differences as $A$ varies. Also require
$(c_j-c_l)^{-1}+(c_j-c_m)^{-1}-(c_j-c_u)^{-1}-(c_j-c_v)^{-1}$
to be a unit when $l,m$ are distinct and neither belongs to $\{u,v\}$, all four indices differing from $j$. These are finitely many nonvanishing conditions after clearing denominators. For the first, a factor present in one numerator and absent from the other distinguishes the two products. For the second, vary $c_l$.

For completeness, the \href{https://github.com/CDM1619/Rigidity-Spherical-Codes/blob/main/orders/Exploration/OctalWidths.lean}{choice of row sizes} works as follows. The possible orders $q$ of $R$ include an arithmetic progression of multiples of four. Indeed, take the product of a sufficiently large fixed field of characteristic two and $\mathbb Z/(1+Dm)\mathbb Z$ for positive integers $m$, with $D$ a common multiple of the nonzero integer values obtained by specializing the finitely many conditions above. Over the field use polynomial avoidance, which works also in characteristic two. Choose $C$ sufficiently large and take $p$ as above by Bertrand's postulate. For the resulting $r$ choose $q$ in the progression with $7q+400\le4r$ and $4r+8\le8q$. Thus $q$ is bounded independently of $n$. Give each row other than zero $q/4$ ordinary groups and row zero all the rest. Every row has at least $400p$ coordinates. The short product is chosen with these group sizes, as in the \href{https://github.com/CDM1619/Rigidity-Spherical-Codes/blob/main/orders/Exploration/PeakPrepare.lean}{joint choice of the frames and the supports}.

A support takes one coordinate in each row, with
\[
 s_i=f(a_i),\qquad x_i=g(b_i)+\chi(s)b_i^5,\qquad
 \deg f,\deg g\le4 .
\]
Here $s=(s_i)$ and the constants $\chi(s)\in\mathbb F_p$ will be chosen below. The supports with the same $s$ form a \emph{sheet}. Five common entries determine first $f$ and then $g$, so distinct supports meet in at most four positions. There are $O(p^5)$ supports and the zero sheet alone supplies $p^5$ before exclusions.

\smallskip\noindent\emph{The fixed words.}
We use a bounded number of partitions of the coordinates into parts of size four or seven. Parts in different partitions meet in at most one coordinate, and each part meets each short-product group at most once. In each partition certain four-element parts, called columns, are prescribed on the same four rows. All other parts lie in single rows. Exclude from $\mathcal F$ every support containing a prescribed column. A remaining support meets the union of two parts in at most four places. Indeed, two columns use just four rows, and a single column contributes at most three places.

On each part take two signed orthonormal bases, meaning the basis vectors and their negatives. On four positions use the half-sign vectors of each parity. On seven cyclically numbered positions use
\[
 \pm(e_i-e_{i+1}-e_{i+2}-e_{i+4})/2
\]
and the family obtained by reversing the indices. For each pair of parts in a partition take all sums of one vector from each, using the same basis number on both parts. This supplies $O(n^2)$ fixed words, including all even words on a pair of four-element parts. Inner products between the two bases on one part are at most $1/2$. Together with the intersection bounds, this gives the kissing condition. A fixed word meets any short-product group at most twice and a removable word at most once.

Subtract the rotation on $D_n$. For any word $w$ the contacts with the roots on pairs in its support give $w_i v_i+w_j v_j\le0$ for its velocity $v$. Their sum is zero by tangency, so $v$ vanishes on the support.

Here is the \href{https://github.com/CDM1619/Rigidity-Spherical-Codes/blob/main/orders/Exploration/OctalAnchors.lean}{pinning argument} for the fixed words. On one part write $U,U'$ for the two signed bases and write $u\sim u'$ when their inner product is $1/2$. Each vector has a neighbour in the other basis, and the sum of its neighbours vanishes outside its support. We use two elementary properties of a field $F$ on $U$ which vanishes on the support of each argument and satisfies
$\ip{F(u)}v+\ip{F(v)}u=0$ for orthogonal $u,v\in U$. Put $M_{uu'}=\ip{F(u)}{u'}$ on the pairs $u\sim u'$. Either of the following conditions forces $F$ to vanish on the part.
\[
 M_{uu'}=l_u+r_{u'}\ \text{for some }l,r,
 \qquad\text{or}\qquad
 \sum_{u\sim u'}M_{uu'}=0\ \text{for every }u'.
\]
For four positions this follows from the support condition. For seven, the \href{https://github.com/CDM1619/Rigidity-Spherical-Codes/blob/main/orders/Exploration/AnchorSevenTest.lean}{two linear tests} can be checked as follows. Use the three entries outside the support at each of the fourteen vectors as unknowns. Form the orthogonality rows above. For the first test append the rows $M_{uu'}-l_u-r_{u'}=0$, eliminating $l,r$ along a spanning forest. For the second append the fourteen column sums instead. In both cases reduction modulo $101$ gives pivots in all $42$ field columns. Reversing indices interchanges the bases.

Take two parts with signed bases $U,U'$ and $W,W'$. Write $F(u,w)$ and $F'(u',w')$ for the velocities at $u+w$ and $u'+w'$. With one summand fixed, take two orthogonal choices of the other summand. The four contact inequalities obtained by varying their signs independently sum to zero, giving the orthogonality equations. For $u\sim u'$ and $w\sim w'$ put
\[
 H=\ip{F(u,w)}{u'}+\ip{F'(u',w')}u,\qquad
 J=\ip{F(u,w)}{w'}+\ip{F'(u',w')}w .
\]
We have $H+J\le0$. Summing over the two neighbour pairs gives zero by the neighbour sums, hence equality throughout. With $w'$ fixed, subtract the equations for two neighbours $w$ of $w'$. The first linear test applies to the difference of the fields on $U$, since the two terms from $J$ depend separately on $u$ and $u'$. Thus $H$ is constant under this change of $w$, and likewise under a change of $w'$ with $w$ fixed. For fixed $u,u'$ it follows from the neighbour sums that $\sum_{w\sim w'} HJ=0$. Since $J=-H$, we get $H=0$. Summing over $u\sim u'$ now gives the second linear test on $U$. Interchanging the parts proves vanishing on both.

For vectors $u,v,z$ of the same basis number on three distinct parts, the contact between $u+v$ and $u+z$ gives
$\ip{V(u+v)}z+\ip{V(u+z)}v\le0$.
Summing over the signs of $v,z$ gives equality in each term. The three cyclic equations force all three pairings to vanish. Varying $z$ proves vanishing on every other part.

\smallskip\noindent\emph{Interpolation and losses.}
Consider a support $(s,x)$ and a missing coordinate $(h,y)$ in row $j$. Retain the four rows in $A$, replace row $j$ by the target and interpolate. With $L_A^c$ now denoting its vector of evaluations and $V_A$ the evaluations at the $b_i$ of $(z-b_j)\prod_{i\in A}(z-b_i)$, the new support is
\[
 s'=s+(h-s_j)L_A^a,\qquad
 x'=x+(y-x_j)L_A^b+(\chi(s')-\chi(s))V_A .
\]
This operation is reversible by interchanging the old and new coordinates at $j$. Require $0\in A$ if $j\ne0$. Thus the other entries always exist, even in the shortened row. The family of neighbours so obtained has size $20$ for $j\ne0$ and $35$ for $j=0$. We refer to it as a fan.

We describe the lists of tests before proving their sufficiency. The neighbourhoods used below are contained in sets of fine labels of the form
\[
              \{\,X+dU+W:(U,W)\in\mathcal L\,\},
\]
where $X$ is the evaluation of a polynomial of degree at most four, $d\in\mathbb F_p$, and $|\mathcal L|$ is bounded independently of $p$. Here and below all possible coarse labels are included. Indeed, start with $X=(g(b_i))$ and $d=y-x_j$. The interpolation formula preserves this affine form under any bounded number of steps using old entries as targets. We include all walks of length at most $100000$, the fans going back to the original coordinates, and single-coordinate changes by $d$. The bound is absolute since there are only boundedly many coarse labels and choices at each step. We use the \href{https://github.com/CDM1619/Rigidity-Spherical-Codes/blob/main/orders/Exploration/OctalReach.lean}{same list of offsets} for all $X,d$.

Each prescribed family of columns has four given rows, fixed coarse labels there and fine labels $v+t u$ on those rows, for $t\in\mathbb F_p$, omitting unavailable columns. There are boundedly many families. The common slope $u$ is the evaluation of a polynomial of degree at most four with no zero entry. Choose it and the separate origins $v$ so that each neighbourhood meets at most one such column specification, even if only the fine entries are compared. On each four-set choose $u$ outside every span of the two restricted differences $U-U'$ and $W-W'$. This is possible since the evaluations on four rows are surjective. Two different parameters of the same family are then impossible. For two distinct families and fixed offsets $(U,W),(U',W')\in\mathcal L$, the eight origin entries in a collision depend affinely on the five coefficients of $X$ and on $d,t,t'$. The affine image has dimension at most seven, since replacing $(X,t,t')$ by $(X+\lambda u,t+\lambda,t'+\lambda)$ leaves both origins unchanged. Avoid also intersections in two positions between columns of different families, which impose a proper linear condition on the origins. These finitely many choices are possible for sufficiently large $p$.

Call a neighbourhood exceptional if it meets a column specification. There are $O(p^6)$ neighbourhoods and only $O(p^3)$ exceptional ones. Indeed, for fixed offsets and a fixed column family, $d$ and $t$ determine four entries of $X$. One further value determines $X$ by interpolation. This also bounds the number of initially excluded supports by $O(p^3)$. In every ordinary neighbourhood list all thirteen-element subsets of the removable supports, and in each exceptional neighbourhood all seven-element subsets. Each neighbourhood has bounded size. Passing these tests therefore allows at most twelve further losses, or six in the presence of a column. The initial exclusions in the latter case all agree on one specified set of four coordinates.

\smallskip\noindent\emph{Contacts with the fixed words.}
Let $q_j=0$ for $j\ne0$ and $q_0=1$. Fix a sheet and a row $j$. Choose an old coordinate in row $j$ and a coordinate to be held fixed in row $q_j$, both present and compatible with the sheet. Choose any other available coordinate in row $j$ as the target, possibly with a different coarse label. We require a surviving support containing the old and fixed coordinates and meeting the union of two columns in four places, with the target in that union. There are $O(p^3)$ requests. We give each request thirteen distinct candidates and add this set to the second list.

Here is the \href{https://github.com/CDM1619/Rigidity-Spherical-Codes/blob/main/orders/Exploration/OctalTicketMany.lean}{construction of the candidates}. Choose four rows containing $j$ and omitting $q_j$, and distinguish another row $i$ among the four. Use a separate partition for each choice of sheet, $j$, target coarse label and one of thirteen copies. If $h=s_j$, use two columns from one family with the sheet labels, through the old and target coordinates respectively. If $h\ne s_j$, use two families. The first has the sheet labels except for a change at $i$. The second has label $h$ at $j$, the sheet label at $i$ and labels distinct from the first family's at the two remaining rows. The two families are disjoint within this partition. The old and target coordinates determine the two column parameters since $u_j\ne0$.

Take the three entries outside row $i$ from the first column, the entry in row $i$ from the second and the prescribed entry in row $q_j$. These five values determine the candidate. It cannot contain a prescribed column. Restoring the first column at $i$ by a single fine-coordinate change puts its fine entries in the same neighbourhood as the candidate. Thus the only possible exclusion would be this first column, which differs at $i$ in either its fine or its coarse label. Candidates from different copies are distinct since otherwise the corresponding first columns would agree on three entries.

Complete each partition within rows, avoiding pairs in the same short-product group or already used together in another partition, including all prescribed columns. At least $398p$ coordinates per row remain, and each coordinate has at most $8p+O(1)$ forbidden partners. Split the remainder into parts of size four and seven, possible since these sizes are coprime. Minimize the number of forbidden pairs within parts. If there is one, swap an endpoint with a coordinate in another part. At most $(6+7)(8p+O(1))+7$ choices are ruled out by the two new sets of partners, so a swap reducing the number exists.

\smallskip\noindent\emph{Recovering one component from the signs.}
Write $S_i$ for the coordinate in row $i$ of a surviving support $S$, and $v_S(\alpha)$ for the velocity of its word with even signs $\alpha$. Let $T$ be a surviving neighbour agreeing on $A$ and write $B=A^c$. For $\alpha,\beta$ agreeing on $A$, the contact inequality is
\[
 \sum_{i\in B}\bigl(\beta_i v_S(\alpha)_{T_i}
                         +\alpha_i v_T(\beta)_{S_i}\bigr)\le0 .
\]
Fix the common signs and average independently over the eight choices on each side. The average vanishes, so every inequality is an equality. The same calculation applies to a fixed pair of four-element columns meeting $S$ in four positions. Index its four remaining coordinates by $B$ in any order. Its velocities vanish, so averaging against $\beta_j$ gives $v_S(\alpha)_{T_j}=0$ for each $j\in B$. This is where the thirteen candidates are used.

For a general neighbour, multiply the equality by $\beta_j$ and average over $\beta$ alone. Since the four remaining signs with prescribed product are pairwise independent, $v_S(\alpha)_{T_j}$ is linear in $(\alpha_i)_{i\in B}$ for fixed common signs. It changes sign when the signs on $B$ are reversed. For the fan with target $T_j$, call the fan sufficient if at least $21$ neighbours survive when $j=0$, or at least $13$ otherwise. We claim that in this case
\[
         v_S(\alpha)_{T_j}=\alpha_j c(\alpha_0),
         \qquad c\text{ constant if }j=0 .
\]
Indeed, multiplying the left side by $\alpha_j$ makes it invariant under every surviving reversal. Expand it in sign characters, identifying complementary index sets on the even cube. Choose each index set to omit $j$. Among the $m=7$ other rows if $j=0$, or the $m=6$ rows other than $0,j$ otherwise, suppose the character involves $r>0$. At most
$\binom{m-r}3+\binom r2(m-r)$ reversals preserve it, since three rows accompany $j$. The maximum is $20$ for $m=7$ and $12$ for $m=6$. Thus the product is constant if $j=0$ and otherwise depends only on $\alpha_0$.

We give the \href{https://github.com/CDM1619/Rigidity-Spherical-Codes/blob/main/orders/Exploration/OctalStripTally.lean}{loss count} that permits this argument even at an insufficient fan. Work with fine labels if $h=s_j$ and coarse labels otherwise. In either projection a fan consists of distinct vectors $z+\delta L_A$, with $z$ the initial vector and $\delta\ne0$ the change at the pivot. Two different members agree off $j$ only in rows common to their two four-sets, by the unit conditions. A prescribed column thus removes at most four members. If it removes more than one, its rows must contain $j$ and the other three must belong to both four-sets. Each fan loses at most $\max(12,6+4)=12$ members. This suffices when $j=0$.

Suppose $j\ne0$. Choose a surviving neighbour $T$ indexed by $A$ and, for $i\notin A$, consider the return fan at $T$ with target $S_i$. Both fans occur in one neighbourhood. In counting losses we may mark their projections, including the entire projected column in the exceptional case. This can only increase the counts. Their projected intersection has at most three members. For $i=j$ it is empty. Otherwise the four-set of a common member in the first fan must contain $i$ and share at least three rows with $A$, since the member agrees with $T$ on four rows including at most one pivot $j$. Thus it replaces one row of $A\setminus\{0\}$ by $i$. Without a column, the two loss counts sum to at most $12+3=15$. With a column, if at most one fan has more than one column hit, the sum is at most $6+3+4+1$. If both have repeated hits, the column rows contain $0,i,j$ and one further row $l$. Indeed a repeated hit forces row zero into the column, since otherwise the other three rows together with zero determine the four-set uniquely. For a common member the column entries in rows $0,i,j$ are then forced, and the entry at $l$ is the common original entry of $S,T$. Only the replacement of $l$ can miss the column. Counting losses outside the projected column separately gives at most $6+1+4+4=15$.

Consequently, if the first fan loses at least eight members, every return fan at $T$ loses at most seven. All four reverse components therefore have the asserted sign form. Substitution in the contact equality and averaging against $\beta_j$ gives the same form at $S$, with opposite coefficient. Once all components have this form, the same averaging works on every surviving edge. For $j=0$ the mixed averages vanish since $\beta_i$ has mean zero even conditional on $\beta_0$ for $i\ne0$ in $B$. Thus vanishing at the target for all signs is equivalent at the two ends of an edge, with old and target coordinates exchanged.

\smallskip\noindent\emph{Propagation in one sheet.}
It remains to reach a candidate of the kind already fixed. Keep the two possible entries of row $j$ and the entry in row $q_j$ fixed, interchanging the two entries at $j$ on each step. When $h=s_j$, the steps on fine labels are alternately $dL_A^b$ and $-dL_A^b$, where $d=y-x_j\ne0$. For this argument use only four-sets containing $q_j$. Without losses, pairs of steps generate every change of degree at most four vanishing at $j,q_j$. Indeed, choose three further interpolation rows. To change one of the three alone, choose $A,B$ containing $q_j$ and the other two rows, with just $A$ containing the row to be changed. Repeat the pair, using that the field is prime.

We now show that the same propagation works after deletion. Write $a,b,c$ for step vectors indexed by $A,B,C$ at a common vertex $s$ of this graph, with $a,b$ distinct. Two surviving neighbours $s+a,s+b$ can be joined through
\[
             s+a-c,\quad s+a+b-c,\quad s+b-c .
\]
There are twenty choices of $c$ even with $q_j$ fixed. At most four choices need be discarded to make the triples disjoint. Indeed, the middle vertices have the other pivot value. If $a-c=b-c'$ and $c\ne a$, equality in the rows of $A$ forces $A\cap C=A\cap B$ by the distinct interpolation ratios. There are at most three such $C$, since only three rows lie outside $A\cup\{j\}$. Ordinary losses rule out at most twelve further triples. In an exceptional neighbourhood the column rules out at most eight triples. If it contains the pivot, it can hit only the middle family or the two outer families, with at most four hits per family. Otherwise it hits each family at most once. Thus even in this case there are at most $6+8$ further exclusions.

At each surviving vertex record whether the component towards the other pivot entry vanishes for all signs. Every missing vertex has a surviving neighbour, and by the detour all its surviving neighbours give the same answer. Assign that answer to the missing vertex. For an edge from $s$ to $s+a$ with both ends missing, take a surviving $s+b$ and the same three surviving intermediate vertices. The displayed detour connects $s+b$ to $s+a-c$, a surviving neighbour of $s+a$. The assignment is therefore consistent across every edge. This proves \href{https://github.com/CDM1619/Rigidity-Spherical-Codes/blob/main/orders/Exploration/OctalStripConnect.lean}{connectivity after deletion} in the required fibre.

\smallskip\noindent\emph{Propagation between sheets.}
For $h\ne s_j$ a pair of steps may change the sheet. We explain the purpose of the fifth-degree term. Fix three rows $I$ containing $q_j$ and omitting $j$, and take three distinct four-sets $A,B,C$ extending $I$ and omitting $j$. The six successive choices $A,B,C,A,B,C$ restore the coarse labels. The terms in $y-x_j$ cancel and the fine labels change by a multiple of the evaluations of
\[
                      (z-b_j)\prod_{i\in I}(z-b_i).
\]
Indeed the change has degree at most four and vanishes at these four nodes. We choose $\chi$ so that the multiple is nonzero. As in the preceding paragraph, three choices of $I$ then suffice to adjust three interpolation values independently.

We detail the finite avoidance argument needed when some of the six-step walks are interrupted. For a fixed $j,q_j$, use the following \href{https://github.com/CDM1619/Rigidity-Spherical-Codes/blob/main/orders/Exploration/OctalFleetData.lean}{ten walks} and their reverses. Temporarily renumber $j,q_j$ as $7,6$. In the first line $uv$ denotes $I=\{6,u,v\}$, and in the second line the three digits give the respective extra rows in $A,B,C$.
\[
\begin{array}{c|cccccccccc}
 I&01&04&03&05&35&45&34&12&25&24\\
 A,B,C&243&132&412&132&021&021&501&304&103&305
\end{array}
\]
In particular, the twenty initial four-sets are distinct. From any starting support consider the first $400$ repetitions in each direction, excluding the start. In the following count we use the nonzero shifts justified in the next paragraph. A single deleted support spoils at most one of these twenty walks. To see this, for fixed $I$ write the coarse interpolation factor with extra row $l$ as
\[
 \left(\prod_{i\in I}\frac{z-a_i}{a_j-a_i}\right)
      \left(1+\frac{z-a_j}{a_j-a_l}\right).
\]
In one circuit the six coarse vertices before returning are distinct. At steps two and four the rows unchanged from the start are precisely $I\cup\{j\}$, at step three precisely $I$ by the reciprocal condition, and at steps one and five they are $A,C$. Thus different pairs can coincide only at returns, where their nonzero shifts have different zero sets. Opposite walks in one pair pass through the same coarse vertices in reverse order, with fine labels differing at a common vertex by a nonzero multiple of the shift, of absolute multiplier at most $800<p$.

We record the \href{https://github.com/CDM1619/Rigidity-Spherical-Codes/blob/main/orders/Exploration/OctalTwistRun.lean}{genericity conditions} on $\chi$ explicitly. At a row outside $I\cup\{j\}$ call a visit moving, except at the very first step if the row is in $A$. For walks from different reverse pairs, two moving visits in the same row cannot both take its initial value, and three from distinct pairs cannot take a common value. These choices are simultaneous for all starts. Indeed, at repetition $r$ starting from zero, an offset in that row is affine in $d=y-x_j$ and linear in the $\chi$'s. At the first coarse neighbour the coefficient of $\chi$ is
\[
 (r+1)(V_A-V_B)\quad\text{after steps two through six},\qquad
 r(V_A-V_B)+V_A\quad\text{after step one}.
\]
At the row in question this is nonzero for a moving visit. Indeed, $V_A-V_B$ there has the nonzero factor $b_l-b_m$ from the distinct extra rows $l,m$. At step one the corresponding factor is $(r+1)(b_i-b_l)-r(b_i-b_m)$, where $i$ is the row in question. For $r>0$ avoid these finitely many nonzero linear polynomials when choosing the fine nodes. Thus the shift in a complete circuit has a nonzero coefficient at the first neighbour. We exclude its vanishing. The first coarse neighbour of a walk occurs in no other reverse pair. Thus the two simultaneous equalities in either forbidden coincidence are independent in the corresponding first-neighbour parameters before $d$ is eliminated. Allowing one free $d$ still leaves a proper subspace to avoid. There are boundedly many choices of coarse data and step indices. Polynomial avoidance followed by linear avoidance over $\mathbb F_p$ proves the assertion. These choices precede the choice of column origins.

Project the fine labels to two distinct rows $l,m$ outside $j,q_j$, chosen in the excluded column if present. At most two walks have zero projected shift. Among the others a column spoils at most nine walks. If either prescribed value differs from the starting value, at most two pairs can hit it by the three-visit condition. Otherwise at most five initial four-sets contain both rows, and in each row at most one reverse pair can return to the starting value at a moving visit. Thus at least one direction survives, since $2+\max(12,6+9)<20$. This argument also starts at a missing vertex, providing a surviving representative one circuit away.

For clarity we give the \href{https://github.com/CDM1619/Rigidity-Spherical-Codes/blob/main/orders/Exploration/OctalSafeSide.lean}{detour argument} that turns this local choice into connectivity. Consider two surviving ends of a walk of length at most $18$ formed by whole circuits, allowing missing intermediate vertices. Both ends have the same coarse data and pivot values. Use the same neighbourhood for both, projecting all losses and the possible column to at most $13$ forbidden pairs. Choose surviving directions $u,w$ at the two ends as above. Choose a third circuit whose shift $v$ is linearly independent of each of $u,w$ in projection. The projected directions include both coordinate axes and a direction with both entries nonzero, by choosing $I$ to contain just one or neither of $l,m$.

Translate the original walk by $kv$. Choose $0\le k<3000$ so that the translated walk and both translated lines of repeated $u,w$ circuits avoid the forbidden pairs. For each of the seven vertices of a circuit and each forbidden pair, transversality rules out at most one $k$ for the entire line. Each vertex of the original walk also rules out at most one $k$ per pair. Hence at most $(7+7+19)\cdot13$ choices are lost. At the first end choose $0\le i<400$ so that the line of $v$ circuits translated by $iu$ is clear, losing at most $7\cdot13$ choices. Travel $i$ circuits along $u$, then $k$ along $v$, and return along the translated $u$ circuits. Do the same at the other end with $w$. All these translations preserve the interpolation rule since their shifts vanish at $j,q_j$. Even the full detour uses fewer than $18+4\cdot6(400+3000)<100000$ steps, so it stays in the stipulated neighbourhood.

Finally take the unrestricted sequence of circuits adjusting the three interpolation values. At each missing junction choose a surviving representative one circuit away, keeping the two original ends. Consecutive representatives are separated by at most three circuits, so the detour applies at each junction. We have thereby reached the prescribed surviving candidate in the original sheet, with the old, target and held entries unchanged. Its component vanishes by the fixed-column contact. Propagating this equality back proves that every component vanishes. The size assertion follows from $|\mathcal F|\asymp p^5$ and $p\asymp n$.
\end{proof}

\paragraph{Losses at a terminal position.}
The leaves of the binary tree below are partitioned into $J=2^{d_0+1}$ groups. For a given terminal position the group containing its leaf is the home group. The remaining $J-1$ groups are the opposing groups. We first count the losses caused by the opposing groups. For every subfamily $Z$ of at most $40^3$ supports and every $0\le j\le13$ we claim that the probability of at least $j$ losses in $Z$ is at most
\begin{equation}\label{eq:local-loss}
              (D/\sqrt n)^j+D/(\sqrt n)^{13}.
\end{equation}
Here $D=\lceil\beta n^{1/26}\rceil$, where $\beta>0$ can be made arbitrarily small by decreasing the constant in \eqref{eq:balance} below. Enlarge $K$ to bound the sizes of the fixed part and the full set by $Kn^2$ and $Kn^5$, respectively. The exponent $1/26$ comes from the tests of size thirteen. Their leading contribution to the union bound is $O(n^6(D/\sqrt n)^{13})=O(D^{13}/\sqrt n)$, whereas the tests of size seven contribute only $O(D^7/\sqrt n)$ to the leading terms.

\paragraph{Two losses from one opposing subtree.}
We give the \href{https://github.com/CDM1619/Rigidity-Spherical-Codes/blob/main/orders/Exploration/PeakDouble.lean}{joint estimate} needed for \eqref{eq:local-loss}. Normalize both source words and both targets to unit length. The terminal path has $2t+2$ blocks, numbered from zero. The $t$ positions are $r_0$ changes inside blocks $t+1,\ldots,2t$. Expose the short part of the tested position first. There remain a uniform allowed permutation at the preceding junction and at least $t$ independent blocks. A fixed orthogonal factor between them can be absorbed into the long product. Write the two images as $Qgx,Qgy$. In this argument the targets $a,b$ can be arbitrary fixed unit vectors, including coincident ones.

Let $\delta=4\cdot2^{-r_0}$. The short product estimate gives $\|y\|_\infty\le\delta$. We also need a finite average $z=\EE_\tau\tau y$ over signed involutions fixing $x$, with $\|z\|^2\le3/4$. Write $x=Ux_0$, $y=Uy_0$ for the common internal product of length $r_0$. Each nonzero input entry has modulus $1/\sqrt8$. The removable support of $x_0$ meets each group in at most one site. In an ordinary group every nonzero entry of $x$ therefore comes from a single route of $r_0$ Walsh steps and has \href{https://github.com/CDM1619/Rigidity-Spherical-Codes/blob/main/orders/Exploration/PeakMainPanel.lean}{modulus $2^{-r_0}/\sqrt8$}.

On the union $A$ of the ordinary groups, conjugate by signs making these entries positive. Number their positions cyclically and average the reflections $i\mapsto j-i$ over all $j$. Independently average signs where $x$ vanishes in $A$, acting identically on the distinguished group. On $A$ this gives orthogonal projection onto the line through $x|_A$. Since $U$ preserves $A$, its squared norm is
\[
 \frac{|\ip{x_0|_A}{y_0|_A}|^2}{\|x_0|_A\|^2}
 \le \sum_{i\in A\cap\supp x_0}|(y_0)_i|^2\le 4/8.
\]
Indeed the original supports have at most four sites in common. On the distinguished group $y_0$ uses at most two sites, so the squared norm there is at most $2/8$ and is unchanged by $U$. The two contributions sum to at most $3/4$.

To estimate the effect of the restriction to $S$, first let $g$ be uniform on $\Gamma$. For any nonnegative function $f$ of the first image, any unit vector $v$ and any real $\lambda$ we have
\[
 \EE_g f(gx)\exp(\lambda\ip{v}{g(y-z)})
 \le \exp(4\lambda^2\delta^2)\,\EE_g f(gx).
\]
Indeed convexity reduces the claim to $y-\tau y$. Independently on each orbit of $\tau$, precompose $g$ with the identity or with the restriction of $\tau$, with equal probabilities. This preserves $gx$ and gives independent signs on the orbit contributions. If these contributions before randomizing signs are $c_i$, then $\sum c_i^2\le8\delta^2$ by Cauchy--Schwarz on sets of size at most two. Use $\cosh u\le\exp(u^2/2)$ and the invariance of uniform measure.

A simultaneous hit means $\ip{a}{Qgx}\ge1/2$ and $\ip{b}{Qgy}\ge1/2$. Either $\ip{b}{Qgz}\ge31/64$, or $\ip{Q^{\mathsf T}b}{g(y-z)}\ge1/64$. In the first case the squared threshold after normalizing $z$ is at least $3/10$ (the case $z=0$ is empty). For $3/10\le s\le1$ the preceding polynomial majorizes the indicator with the smaller multiplier
\[
       \mathbf 1_{\{s\ge3/10\}}\le
       4(1+36k^2)(5/6)^k P(s).
\]
In the second case fix $Q$, use the first hit as $f$ and set $\lambda=1/(512\delta^2)$. The bound just proved gives the factor $\exp(-1/(65536\delta^2))$ times the probability of the first hit. Averaging over $Q$ and restricting $g$ back to $S$ therefore costs at most
\[
 q_n=\eta^{-1}\left[4(1+36k^2)(5/6)^k+
              \exp\bigl(-1/(65536\delta^2)\bigr)\right]p_n
 \le p_n/n^{100}
\]
for sufficiently large $n$. The same argument applies to an inverse permutation, since its allowed set has the same density.

\paragraph{From pairs to small families.}
Let $M_0=2^{m_0}$ be the number of leaves per group and let $s_0$ bound the number of root points on a connecting path. We use $J$ as an upper bound for the number of opposing groups. Put
\[
 A_0=40^3,\qquad B(w)=2M_0s_0+M_0tw,\qquad \mathcal B=256B(Kn^5).
\]
A group's targets are strictly below its entrance edge. They include fewer than $2M_0$ edges below its root and the terminal positions there. The entrance paths themselves belong to the upper connecting tree. Thus $B(w)$ counts possible targets when each terminal position contributes at most $w$ points. The factor $256$ allows all signs on the tested support. Only groups other than the home group may receive marks.

Test conflicts on the full potential sets before any deletions. Choose $j$ lost supports in $Z$ and assign an opposing group to each. For distinct groups expose the tree strictly above the entrance edges and the tested position in its home group. Conditional on these data, the opposing groups are independent. For each target one may fix the draws below its entrance, leaving the long product on that entrance edge unexposed. Sum over the words, targets and assignments to get at most $(A_0J\mathcal Bp_n)^j$. For a repeated group retain just one pair of distinct lost supports with that mark. This time fix the opposing group and the path to the home leaf, leaving the tested terminal path random. The two-target bound gives at most $A_0^2J(\mathcal B)^2q_n$ after summation. These two estimates apply to distant conflicts. Conflicts within the tested group and along its connecting paths are charged separately below.

Choose $\theta$ in \eqref{eq:balance} with
$2\theta\cdot5\cdot10^7 A_0\,256(K+2)\le\beta$.
Then $B(Kn^5)\le(K+2)M_0tn^5$ gives $A_0J\mathcal Bp_n\le D/\sqrt n$. Since $A_0 \mathcal Bn^6\le n^{100}$ for the parameters below, the repeated-group bound is at most $D/(\sqrt n)^{13}$. This proves \eqref{eq:local-loss}.

\begin{proof}[Proof of Lemma~\ref{lem:root-union}]
Write $x=n^{1/26}$. Choose $n^7\le M_0=2^{m_0}\le2n^7$. Begin with one stem edge at depth zero. Each edge has two children up to depth $H_0=d_0+1+m_0$. The $J=2^{d_0+1}$ edges at depth $d_0+1$ are the entrances to groups with $M_0$ leaves each. Each edge at depth $H_0$ is a terminal path carrying the $t$ positions specified above. Since $t=O_\eta(n\log^2 n)$, we have $t^{20}\le n^{21}$ for sufficiently large $n$. The bound
$s_0=(2t+3)(2r_0+2)4n^2\le x^{83}$
counts root points, with repetitions allowed, even on a terminal path. Take $d_0$ so that
\begin{equation}\label{eq:balance}
 \theta x\le 2^{d_0+1}2^{m_0}tn^5\rho^n\le2\theta x .
\end{equation}
Such an integer exists for each sufficiently large $n$, and $d_0+1+m_0\le n$. At a given position the probability of failing a local test is at most
\[
 O\bigl(n^3(D/\sqrt n)^7+n^6(D/\sqrt n)^{13}
                         +n^6D/(\sqrt n)^{13}\bigr)
            =O\bigl((D+1)^{13}/\sqrt n\bigr).
\]
Applying \eqref{eq:local-loss} with $j=1$ to each singleton and summing,
we find that the expected fraction of lost supports is at most
$2D/\sqrt n$. By Markov's inequality, the probability of losing more
than half is at most $4D/\sqrt n$. This is absorbed in the same
$O((D+1)^{13}/\sqrt n)$ bound.

\paragraph{Probability of discarding a position.}
Put $\epsilon_n=(2n+1)\exp(-4^{r_0}/8)$.
For clarity, the \href{https://github.com/CDM1619/Rigidity-Spherical-Codes/blob/main/orders/Exploration/PeakQuotas.lean}{bounds for a specified position} are as follows, with $C$ an absolute constant.
\begin{center}\small
\begin{tabular}{@{}llr@{}}
\toprule
Event & Upper bound & Allowance\\ \midrule
Failed test or low retention & $C(D+1)^{13}/\sqrt n$ & $1/16$\\
Conflicting root layers & $6(H_0+1)s_0^2\epsilon_n+4JM_0s_0^2p_n$ & $1/8$\\
Local and connecting conflicts & $(1+t)n^{-100}+Kn^5(2Js_0+B(Kn^5))p_n$ & $3/16$\\
Conflict of fixed parts & $JKn^2B(Kn^2)p_n$ & $1/16$\\
\bottomrule
\end{tabular}
\end{center}
Here is the counting behind the last three rows. For a comparison across a full block, normalize the vectors to have norm at most one. The middle matrix $M$ has entries of modulus at most $2^{-2r_0}$. For independent signs the exponential moment of $\sum_i\pm c_i$ is bounded by $\exp(\lambda^2\sum_i c_i^2/2)$ at parameter $\lambda$. Applying this first to each coordinate of $MDy$ uses $\sum_i c_i^2\le 2^{-4r_0}$. The probability that any coordinate exceeds $2^{-r_0}$ in modulus is at most $2n\exp(-4^{r_0}/2)$. On the complementary event, the final signs $D'$ give $\sum_i c_i^2\le2^{-2r_0}$ for the scalar product. The conditional probability of reaching $1/2$ is at most $\exp(-4^{r_0}/8)$. Their sum is at most $\epsilon_n$. For each use of this estimate we first fix the factors outside the intervening block and its input permutation, leaving $D,D'$ independent. When the block is traversed backwards we interchange the two vectors.

Charge a pair of conflicting edges to the deeper edge, or to both in case of a tie. To retain a specified position it suffices to avoid charges on its ancestral path. At depth $h$ only the edge itself, its parent and its sibling require a local estimate. The \href{https://github.com/CDM1619/Rigidity-Spherical-Codes/blob/main/orders/Exploration/PeakAdjacent.lean}{adjacent} and \href{https://github.com/CDM1619/Rigidity-Spherical-Codes/blob/main/orders/Exploration/PeakSibling.lean}{sibling} estimates use the short intersection bounds at the junction. Away from the junction one can cross a full block from either end, at cost at most $2s_0^2\epsilon_n$ per case. For every other edge of depth at most $h$, expose the draw on the parent edge last. That edge separates the two paths and supplies $t$ independent blocks. The cost per pair of points is at most $p_n$. There are at most $2^{h+1}$ candidate edges at depths through $h$, and
\[
    \sum_{h=0}^{H_0}2^{h+1}<4\cdot2^{H_0}=4JM_0 .
\]
This gives the second row.

For the third row, consider an added word at a terminal position. Only added words count towards the surviving mass, so repeated roots cause no loss. A signed permutation at a block boundary merely relabels the coordinate roots. Starting there, an axis stays in its group up to the next junction, since both an internal change and its transpose are direct sums over the groups. At any positive internal distance its entries have modulus at most $1/2$. The word has entries of modulus at most $1/2$ and uses at most two sites of that group. Thus its pairing with the axis has modulus at most $1/2$, also at distance zero. A root is a signed sum of two axes, giving the required bound one.

For comparisons on either side of this block write $M=AB$, with $r_0$ changes in each factor. Cancel the common part of the path and normalize both vectors. The word has image $D'Ax$. For a vector $y$ from an earlier block the pairing is $\ip y{D'Ax}$. For a later block it is
\[
 \ip{D'MDHgy}{D'Ax}=\ip{Hgy}{DB^\transpose x}.
\]
In the first case condition on all draws except $D'$ and in the second on all draws except $D$. The \href{https://github.com/CDM1619/Rigidity-Spherical-Codes/blob/main/orders/Exploration/PeakSites.lean}{short-product bound} gives $\|Ax\|_\infty,\|B^\transpose x\|_\infty\le\delta=4\cdot2^{-r_0}$. The opposite unit vector is fixed, so the squared coefficients of the remaining sign sum add to at most $\delta^2$. The probability of reaching $1/2$ is at most $\exp(-1/(8\delta^2))$. Summing over the polynomially many comparisons with the root path or with any one other position costs at most $n^{-100}$ in each case.

The upper tree, including all group entrances, has $1+2+\cdots+J=2J-1$ connecting edges. Together with the home group these contribute at most $2Js_0+B(Kn^5)$ other targets per point. Between groups, conflicts of removable supports have already been charged to \eqref{eq:local-loss}. This leaves only the fixed parts, with at most $Kn^2$ points at the specified position and $B(Kn^2)$ per group.

Since $x^{13}=\sqrt n$, the term $n^6(D/\sqrt n)^{13}$ is of constant order for fixed $\beta$. Choose $0<\beta\le1$ with $C(3\beta)^{13}\le1/16$, then choose $\theta$ as above. For large $n$, $D+1\le3\beta x$. The remaining rows tend to zero. For example $JM_0s_0^2p_n=O(x s_0^2/(tn^5\sqrt n))=o(1)$ by $t\ge128n$ and $s_0\le x^{83}$. The terms with $J$ in the last two rows are respectively $O(x s_0/(M_0t\sqrt n))$ and $O(x(s_0+tn^2)/(tn^3\sqrt n))$. The total, including the local tests, is at most $1/2$.

Finally protect the prescribed set $W$. At the initial junction pack $G$ against the relation of sharing an input within three steps. Its degree is at most $28^6$, so the same switching argument applies when $2b\,28^6+2<n$. During those steps each new axis meets a piece in at most one site and its pairing with the piece has modulus at most $1/4$. For the rest of the first block use $\|x\|_1\le4$ and the entry bound $2^{-4}$ for a piece $x$. A root uses two axes, so the bounds are $1/2$ for a piece and $1$ for a sum of two. Beyond this block use the two sign estimates on the first edge, then the long product on that edge for subsequent comparisons. The additional probability is bounded by
\[
 n^L s_0\epsilon_n+
 n^L(H_0s_0+Kn^5)p_n\le 1/4
\]
for sufficiently large $n$. Only the initial packing used $b$. Once $2b\cdot28^6+2<n$, all subsequent estimates hold uniformly in $G$ and $b$, and the threshold depends only on $L$.

By averaging, one choice retains at least a quarter of the positions. Take the surviving families and the root layers connecting them to $D_n$. The conflict tests ensure compatibility and disjointness of the counted families. The common layers force all infinitesimal rotations to agree. The size is at least $2^{d_0+1}2^{m_0}tn^5/(4K)$, which proves the claim by \eqref{eq:balance}.
\end{proof}
\subsection{A finite family of coordinate partitions}

Let $U=\bigcup_i(S_i\cup F_i)$ and work first on a sufficiently large fixed set of $m$ coordinates containing $U$, with $4\mid m$. By condition~(i), all words with a given key $T$ have the same support and free set, say $S(T)$ and $F(T)$. For each distinct key $T$ make a single partition into groups of four, starting with $T$ and a group $\{s\}\cup E_{T,s}$ for each $s\in U\setminus T$. Use pairwise disjoint triples $E_{T,s}$ outside $U$. Call a group other than $T$ exceptional if it meets $S(T)\cup F(T)$. For each pair $B,C$ of exceptional groups of this partition, start another partition by splitting $B\cup C$ into two groups which take two sites from each and contain one site of $U$ each.

Complete the partitions so that groups in distinct partitions intersect in at most two sites and any two unions of two groups are equal or meet in at most four sites. Here are details of the completion. Let $W_0$ be the fixed set of sites used so far. In each partition put the remaining sites of $W_0$ in separate groups with new disjoint triples, private across all partitions. Group the remaining sites in fours, never using two members of a group already formed in another partition. This last step is possible since the forbidden pairs have bounded degree. In a partition minimizing their number, a site in a forbidden pair could be exchanged with a site in a group avoiding all the neighbours of the first group.

To verify the intersection bounds, first consider the prescribed groups before completion. Within a split the two new groups have the same union as the original pair. Two different splits of the same partition share at most one original group. For distinct keys even the original triples are disjoint, and the keys meet in at most two sites. These facts give the asserted bounds on the prescribed groups and their pair unions. A prescribed group contained in another prescribed pair union can occur across partitions only for the two descriptions of a split, in which case the complementary group is prescribed as well. Thus a pair with one new group meets a prescribed pair union in at most four sites. For two pairs each containing one new group, the only possible excess would require two sites in common between the prescribed groups and a further intersection in each of the other three comparisons. The two new groups would then meet $W_0$ in different sites and have disjoint private triples. If one pair has two new groups, all four comparisons have size at most one.

For each pair of groups take all words of even sign parity on their union, with entries of magnitude $1/2$. The only omissions are on $T\cup B$ with $B$ exceptional. There omit every word whose restriction to $T$ agrees with that of any local word with support $S(T)$. For either choice of parity on a group the half-words of that parity span its four coordinates and are closed under negation. On every pair, given two half-words $x,y$ of equal parity, at least one of $\pm x\pm y$ remains, since the forbidden restrictions on $T$ cannot contain both signs of a half-word.

The resulting auxiliary words satisfy the kissing inequalities by parity and the intersection bound. A pair not using a key meets $U$ in at most two sites. A pair using $T$ meets $S_j\cup F_j$ in at most four unless $(S_j,F_j)=(S(T),F(T))$ and the other group is exceptional. In that case there are at most five matches of positions and at least one sign disagreement on $T$. Thus every contact with $p_j$ is zero on $F_j$.

\paragraph{Fixing the auxiliary words.}
Subtract the rotation of the coordinate roots. At a word $w$ the matching roots give $w_i v_i+w_j v_j\le0$ on every pair of its eight positions, where $v$ is its velocity. Their sum is zero by tangency, so every $v_i$ there is zero.

For three distinct groups take half-words $x,y,z$ of the same parity. Suppose the sides joining the first group to the other two are complete. Put
\[
   a=\ip{v(x+y)}{z},\qquad b=\ip{v(x+z)}{y}.
\]
The four inequalities $a+b\le0$ obtained by independently negating $y,z$ sum to zero. If $y+z$ is present, put $c=\ip{v(y+z)}{x}$. Then $a+b=0$, $a+c\le0$, $b+c\le0$. Replacing $x$ by $-x$ gives $-c\le0$, so $a=b=c=0$. The four equalities transfer $a=b=0$ to all the sign choices as soon as one choice on the third side is present. Spanning by half-words now kills the components in the third group.

This proves fixation on the first $m$ coordinates for complete partitions, in particular for each split. If two sides of a triangle are incomplete, its third side joins two exceptional groups. All its words have already been fixed in these coordinates by the split of their union. Contact with both signs on the third group then gives the same vanishing for each retained word on either incomplete side. This proves the assertion for every partition.

\paragraph{When the number of keys grows.}
For a fixed list the preceding construction is sufficient. If the list grows with the dimension, reserving a triple for every site of $U$ at every key would be too costly. Only sites used by the words belonging to that key need such triples.

\phantomsection\label{app:uniform-placement}
\begin{auxlemma}[Uniform placement]
Suppose the hypotheses of Lemma~\ref{lem:reserve} hold for at most $j$ words on $s$ sites, with $|F_i|\le2$. Put
\[
\begin{aligned}
 R(s,j)&=96s+1\,997\,776j+2143,\\
 D_*(s,j)&=2(s+488\,976j)28^6+4827 .
\end{aligned}
\]
For $n\ge R(s,j)$ the placement and pinning conclusions hold with a spanning infinitesimally rigid background containing $D_n$ and having at most $17n^3$ points. If also $n\ge D_*(s,j)$ and $n\ge n_0(22)$, one may instead require the size bound in \eqref{eq:cap-size}.
\end{auxlemma}

\begin{proof}
Set $k=2j$, $r=s+30k$, $H=122k$ and $\Delta=64+r+164H$. Let $b$ be the least multiple of $16$ greater than $b_0=16r+8\Delta$. Use $m=4b$ sites for the partitions and $t=n-m$ for the complementary frames. The identity
\[
 R(s,j)=4(b_0+1)+64+2\cdot27(2H\cdot27)+27
\]
leaves $t\ge2\cdot27(2H\cdot27)+27$.

Take a set $R_0$ of $r$ sites containing the $s$ local sites. There are at most $k$ keys. For each key $T$ prescribe $T$ and the groups $\{x\}\cup E_{T,x}$ only for $x\in (S(T)\cup F(T))\setminus T$. Since $|S(T)|=8$, $|F(T)|\le2$ and $|T|=4$, at most six triples per key are needed. Choose them disjointly in $R_0\setminus U$. The original partition thus has at most $4+4\cdot6=28$ prescribed sites. Each additional partition splits one pair of exceptional groups as above and prescribes only eight sites. In particular the bounds $1+11^2$ partitions per key and $40$ prescribed sites per partition suffice.

\href{https://github.com/CDM1619/Rigidity-Spherical-Codes/blob/main/orders/Exploration/SlimComplete.lean}{Complete the partitions} successively. For the current prescribed union $X$, mark all of $R_0$ and every earlier group meeting $X$. The marked set $Z$ has size at most $r+160H$. In each new group forbid pairs in $Z$ and pairs previously grouped together. We may also forbid pairs congruent modulo $m/64$, taking the first $r$ sites for $R_0$. Including the site itself, each site has at most $\Delta$ forbidden neighbours. Among the unfilled sites form groups of four minimizing the number of forbidden pairs. There are at least $b-10>4\Delta$ groups. Given a bad pair, exchange one endpoint with a site in a group avoiding all forbidden neighbours of the first group. This strictly decreases the number of bad pairs.

Every new group meets $R_0$ and each group of any other partition in at most one site. For pair unions the only case needing a further check is that of a prescribed and a new group on each side. To exceed four intersections both cross intersections would have to be nonempty and the new groups would have to meet. But the earlier new group then meets $X$ and lies in $Z$, while the later new group already uses a site of $Z$ in the earlier prescribed group. The two earlier groups are disjoint, a contradiction. The argument for prescribed pairs, including complementary groups in a split, is unchanged. The omissions and the triangle argument therefore still apply. For any site among the first $m$ outside $S_i\cup F_i$, the only way its group in the partition of a key of $i$ can meet $S_i\cup F_i$ is through a private triple. The triples for the two keys are disjoint, so one of the two keys always works.

Use the complementary frames described below. To choose their block partitions successively, forbid pairs in earlier blocks. The degree is at most $2H\cdot27$. For an endpoint $u$ of a forbidden pair in a current block $A$, exclude $A$ itself, all neighbours of $A$, and every block meeting a neighbour of $u$. These exclude at most $27+2\cdot27(2H\cdot27)$ sites. In fact the bound is strict, since fewer than $2H$ frames precede the current one. Exchanging $u$ with any remaining site reduces the number of forbidden pairs and preserves all block sizes.

Per partition there are at most $128\binom{m/4}{2}\le4m^2$ words on pairs of groups, $4t^2$ roots of the two frames and $(m/4)16\cdot2t=8mt$ mixed words. Including $D_n$ gives at most $2n^2+4Hn^2\le17n^3$, since $H\le n$. The fixation proof below uses only the intersection and sign properties just established.

For the larger background make $G$ complete on the local sites, on each group of four and on each complementary block, taking the union of these relations. Its degree is at most $s+4H+54H\le s+2004H$. Thus $n\ge D_*(s,j)$ gives the strict degree inequality of Lemma~\ref{lem:root-union}. The local and auxiliary words are pieces or sums of two pieces, and their number is at most $17n^3+j\le n^{22}$. The lemma now applies with a single threshold for all these lists.
\end{proof}

\subsection{The remaining coordinates}

On the orthogonal complement choose a frame for each partition and each parity. The frames may be chosen so that the absolute inner product of axes from distinct frames is at most $1/4$, each axis has maximum entry at most $1/2$ in absolute value and $\ell_1$ norm at most four, and each root layer is rigidly joined to the coordinate roots in the complement. Indeed use the block matrices described above and permute the coordinates so that blocks of different frames have at most one position in common. The same exchange argument works with block sizes bounded by $27$ and a fixed number of frames.

For each frame add its roots and all $x+a$ with $x$ a half-word on any group of its partition of the specified parity and $a$ a signed axis of the frame. Within a frame distinct half-words on the same group have nonpositive inner product. Across frames the half-words contribute at most $3/4$ and the axes at most $1/4$. Two rotated roots from different frames contribute at most $4\cdot1/4$. Inner products with a coordinate root use at most two entries, or follow from compatibility of the root layers. These bounds and the support calculation above verify the kissing inequalities.

The projected velocities of the rotated roots on the complement vanish by the frame construction. For $x+a$, the matching coordinate roots give $\ip{v(x+a)}{x}\le0$, hence $\ip{v(x+a)}{a}\ge0$. Compare $a\pm x$ with $a\pm b$ for another axis $b$ of the frame. Summing the four inequalities cancels the cross terms and forces the nonnegative radial terms to vanish. As before the matching roots fix the components on the group of $x$. The triangle calculation with $a,x,b$ now applies, since $x\pm b$ are present. It kills the component of $v(x+a)$ along $b$ and that of $v(a+b)$ along $x$. Finally the triangle with $a,x,y$ for a half-word $y$ on another group kills the other components of $v(x+a)$. All the new points are fixed. Contact of $x+y$ with $x\pm a$ then fixes its components on the complement as well.

\begin{proof}[Proof of Lemma~\ref{lem:reserve}]
Take $G$ complete on the first $m$ coordinates and on each block of each complementary frame, with no further pairs. It has bounded degree. Use as $W$ the local and auxiliary words, including the added rotated roots and mixed words. Each local word is a piece, and each auxiliary point is a sum of at most two pieces. Apply Lemma~\ref{lem:root-union} and adjoin the auxiliary points to $Y$, identifying coincidences. Their fixation relative to the coordinate roots proves infinitesimal rigidity of the union $B$.

At $p_i$ the roots kill the components on $S_i$. For a site of the first $m$ outside $S_i\cup F_i$, choose one of its two keys such that the group containing the site misses $S_i\cup F_i$. This is possible by the disjointness of the private triples. All completions of the matching restriction on this key by half-words of the required parity on that group are contacts. Both signs are available and the half-words span. The contacts with $x\pm a$ for the matching half-word $x$ similarly fix the entire complementary space. None of these contacts, nor any other contact with $B$, uses a free coordinate. This proves both directions of the assertion.
\end{proof}

For a smaller realization use $D_n$ alone in place of $Y$. The finite partitions and frames contribute $O(n^2)$ points for a fixed local construction. In particular the resulting configuration, including its local points, has at most $18n^3$ points for all sufficiently large $n$.

\section[Local estimates for higher orders]{Local estimates for higher orders of motion}\label{app:local}

\subsection{Balanced layers}

We describe the local calculations behind Sections~\ref{sec:higher} and~\ref{sec:actual}. The signed coordinate tables for the different comparisons and their complete incidence checks are included with the formal proofs. As in Appendix~\ref{app:cap} we use squared norm two. If the excess is at most $e$, the motion of the background after alignment is $O(e)$ by Proposition~\ref{prop:small-orders}. We can therefore keep the background fixed in estimates, increasing $e$ by a constant factor. Conversely in constructing an arc we keep it fixed exactly.

The basic comparison uses five layers $S,P,Q,R,T$, each consisting of four points with two indices in $\{-1,1\}$. Consecutive layers have contacts when the second index of one agrees with the first index of the next. A pattern exhibiting the balance is
\[
\begin{array}{ll}
 S_{fa}=aA-c+fU, & P_{ab}=aA+b_0+bB,\\
 Q_{bc'}=b_0+bB+c+c'C,& R_{c'd}=c+c'C+dD,\\
 T_{dv}=dD-b_0+vV .
\end{array}
\]
Here $A,D$ are supported on four sites each, $B,C,U,V$ on three each, and $b_0,c$ on single sites, all disjoint, with nonzero entries $1/2$. For example, use the successive intervals of coordinates
\[
 \begin{array}{c|cccccccc}
       &A&b_0&B&c&C&D&U&V\\ \hline
       &1\!:\!4&5&6\!:\!8&9&10\!:\!12&13\!:\!16&17\!:\!19&20\!:\!22 .
 \end{array}
\]
Here $i\!:\!j$ includes both endpoints. Let each sign vary independently in each layer. Two rows in consecutive layers are in contact precisely when their shared sign agrees. For instance, $\ip{P_{ab}}{Q_{\beta c'}}=(1+3b\beta)/4$. In order from left to right the four inner products for unequal signs are $-1,-1/2,-1/2,-1$. Within a layer distinct rows have inner product at most $1/2$. The pairs of layers $SQ,SR,PT,QT$ give $-1/4$, and $ST,PR$ give zero. This accounts for every pair and leaves eight contacts at each of the four interfaces.

For three consecutive layers $L,M,N'$ one has
\begin{equation}\label{eq:balance-five}
       \sum_i L_{ij}+\sum_l N'_{kl}=2M_{jk}.
\end{equation}
In particular all four matching contacts have the same weight at an interior vertex.

Write $[u,v]=\frac12\sum_{ijk}\ip{u_{ij}}{v_{jk}}$ and $|u|^2=\sum_{ij}\norm{u_{ij}}^2$ for arrays on these layers. If the three inner displacement arrays are $u,v,w$ and the outer two have maximum displacement $z$, summing the $32$ contact inequalities with weight $1/2$ gives
\begin{equation}\label{eq:energy-five}
       [u,v]+[v,w]-\tfrac12(|u|^2+|v|^2+|w|^2)\le16(e+z).
\end{equation}
Indeed the terms linear in each interior displacement reduce by \eqref{eq:balance-five} to its pairing with the old point, hence to minus half its squared length. The two end contributions pair the end displacements with the new neighbouring points and are bounded in absolute value by $8\sqrt2 z$ in total.

For constant arrays $xz_0,xz_0,yz_0$ on a common unit axis the left side is $4xy-2y^2$. A component $w_0$ in the middle array on a perpendicular axis subtracts $2w_0^2$. This permits comparison of a product with a square. The following identity is useful when the input scales are very different:
\begin{equation}\label{eq:gap-five}
    [u,v]-\tfrac12(|u|^2+|v|^2)
           =-\tfrac14\sum_{ijk}\norm{u_{ij}-v_{jk}}^2.
\end{equation}

\subsection{Ordered levels}

Number the levels consecutively, ending at $l$. A level may occur in several comparisons. Join the occurrences by cycles as in Section~\ref{sec:local}, using six intervening points on each path. The seven inequalities on the primary components are successive comparisons, each with coefficients $1/2,-1/2$. On a cycle these force agreement. A further comparison from each level to its predecessor makes the common scalars nonincreasing. The last primary component is fixed. A transverse component on the middle layer, when used, is compared in both signs with the primary component of an intermediate level. This gives the following estimates for the suffix maxima $U_i$, with $U_l\lesssim e$.
\begin{equation}\label{eq:compare-list}
\begin{array}{lll}
 U_i^2\lesssim e+U_j & (i<j),& a_j\le 2a_i,\\
 U_iU_j\lesssim e+U_k & (i<j<k),& a_k\le a_i+a_j,\\
 U_iU_j\lesssim e+U_b^2 &(i<b<j<l),&2a_b\le a_i+a_j .
\end{array}
\end{equation}
The right column is the condition on a strictly increasing sequence of positive integral weights for the trial motion. For either mixed comparison include a square comparison from some $i'\le i$ to $j'\ge j$. Consequently
\[
             a_j\le a_{j'}\le2a_{i'}\le2a_i .
\]
This condition is additional in both mixed cases. For instance, weights $2,5,7$ pass the sum test but fail the covering-square test. We impose only the comparisons required in a given application and their covering squares.

\paragraph{Rows in the comparison systems.}
In the \href{https://github.com/CDM1619/Rigidity-Spherical-Codes/blob/main/orders/Comparisons.md}{signed tables} both rows and sites start at zero. Thus the first site of $A$ in the example above has index $0$. Parents $0$ through $19$ occur in groups of four in the order $P,Q,R,S,T$, sharing sites as in the displayed pattern. Extra parents test transverse components. A clamp has just two parents, at $i$ and $j$, with one inequality from $j$ to $i$.

The table gives the primary levels on the three inner layers, then the common level of the outer layers and the levels of any extra parents. Level $l$ is stationary. A split layer has separate radial corrections on two halves. The last column counts contacts between parents. The row names link to the finite checks.
\begin{center}
\small
\setlength{\tabcolsep}{4pt}
\begin{tabular}{@{}llllr@{}}
\toprule
Comparison&$P,Q,R$&$S,T$, extra&Split&Contacts\\
\midrule
\href{https://github.com/CDM1619/Rigidity-Spherical-Codes/blob/main/orders/Exploration/PowerCert.lean}{Square}&$i,i,i$&$j$, none&none&32\\
\href{https://github.com/CDM1619/Rigidity-Spherical-Codes/blob/main/orders/Exploration/PowerCert.lean}{Product}&$i,i,j$&$k$, $l$&$P,Q$&36\\
\href{https://github.com/CDM1619/Rigidity-Spherical-Codes/blob/main/orders/Exploration/PowerCert.lean}{Clamp}&\multicolumn{2}{l}{parents $0,1$ at $i,j$}&none&1\\
\href{https://github.com/CDM1619/Rigidity-Spherical-Codes/blob/main/orders/Exploration/RationalGateCert.lean}{Product versus square}&$i,i,j$&$l$, $b$&$P,Q$&48\\
\href{https://github.com/CDM1619/Rigidity-Spherical-Codes/blob/main/orders/Exploration/MixCert.lean}{Two products}&$u,u,v$&$l$, $u',v'$&$P,Q$ fixed half&72\\
\bottomrule
\end{tabular}
\end{center}
For the first four comparisons parent $h$ has row $7h$, with its six relay rows in slots $1,\ldots,6$. The two central slots $3,4$ join successive occurrences of one level. On $P,Q,R$ the primary axis is $e_{22}$. In a square the additional axes on $P,R$ are $-e_8,-e_4$, respectively, at level $j$. The product retains the latter at level $k$ and has two extra parents. For a product bounded by a square the additional axis is $e_{23}$ on $Q$, controlled by the four parents at level $b$. In both ordinary splits $f$ is the signed part on sites $0$ through $3$ for $P$ and $8$ through $11$ for $Q$. The projection for a square retains the suffix from $i$ with cut $j$. For either mixed test we retain the suffixes from $i$ and $j$ separately and cut the first at $k$ or $b$, respectively. Clamps within a retained suffix preserve its ordering.

For the two inequalities in \eqref{eq:mixed-product} the last line uses $(u,u',v,v')=(1,a,b,c)$ and $(a,1,c,b)$, respectively. The first eight extra parents are at $u'$ and the last four at $v'$. On $P,Q$ the projected displacement is $s_u e_{22}+s_{u'}e_{23}$, while on $R$ the primary component is $-s_v e_{23}$ and the transverse component is $s_{v'}e_{22}$. Thus for a common projection the mixed term is $s_u s_{v'}-s_{u'}s_v$. In the first orientation we retain the full system and the suffix from $b$, and in the second only the full system. The estimates below explain the different choices.

We explain why the constant in each lower estimate is uniform over nearby perturbations. Linearize on a suffix beginning at $i$, retaining background contacts and comparisons internal to the suffix. If the displacement has maximum $U_i$, every linearized inequality has error $O(e+U_i^2)$. Requiring the part from level $b$ onwards to vanish adds $O(U_b)$ to that error. For this fixed polyhedral system the distance to the solution cone is bounded by a constant times the maximum error. One proof projects to a nearest solution, expresses the difference by linearly independent active normals with nonnegative coefficients and takes the maximum of the finitely many inverse bounds.

On the linearized cone the primary component at the first level controls all components on the suffix. In detail, contacts with the background remove all but the designated axes. The cycles identify primary components. The two extra inequalities at an adjusted occurrence bound the second component in terms of the later components, and the last level has no free primary component. Thus a limiting displacement normalized on this suffix has strictly positive initial scalar when $e=o(U_i)$. If the output suffix vanishes, the first two interior arrays agree on their common axis. In the comparison with a square on the right, agreement holds when the suffix starting at $b$ vanishes. These facts use only the contact derivatives on the designated axes.

In the square comparison, if $e+U_j=o(U_i^2)$, divide \eqref{eq:energy-five} by $U_i^2$ and take a convergent subsequence. The limit on the left is $2x^2>0$, a contradiction. For the two mixed comparisons put $r=U_i$, $s=U_j$. If the proposed bound fails, along a sequence with $rs>0$ the right side of the corresponding inequality in \eqref{eq:compare-list} is $o(rs)$. The covering square gives $r^2\lesssim e+s$. Since $e=o(rs)=o(s)$, it follows that $r^4/(rs)=r(r^2/s)=O(r)$. The projection estimate and \eqref{eq:gap-five} bound the squared mismatch by
\[
       O\big((r^2+e+U_{\rm cut})^2\big)=o(rs),
\]
where the cut is $k$ in the second line and $b$ in the third. Normalize the two suffixes separately by $r,s$ and take limits with $s/r\to\lambda$. On the first suffix the middle array has scalar $x>0$ and on the second the right array has scalar $y>0$. Monotonicity gives $\lambda y\le x$. After division by $rs$ the remaining expression in \eqref{eq:energy-five} tends to $4xy-2\lambda y^2>0$. The end layers move by $O(U_k)$ in the second line and $O(e)$ in the third. This proves both bounds.

\paragraph{Analytic trials.}
A point with a single radial factor is moved to
$\sqrt{1-(x^2+w^2)/2}\,p+xa+wb$ along its designated orthogonal axes. For the comparisons in \eqref{eq:compare-list}, on a split support we use
\[
       \sqrt{1-x^2}\,(p-f)+\sqrt{1-w^2}\,f+xa+wb ,
\]
where $f,p-f$ are orthogonal unit vectors. Missing components are set to zero. These formulas preserve the norm and do not increase any contact with the background, since at a contact the free axes are absent and the matching parts of the support have nonnegative pairings. In the ordinary product comparison let $x,y$ be the input amplitudes and $z$ the output amplitude. The two inner products at the $P,Q$ and $Q,R$ interfaces are respectively
\[
 1,\qquad r_R+xy-\tfrac12 r_Q z,\qquad
 r_R=\sqrt{1-(y^2+z^2)/2},\quad r_Q=\sqrt{1-x^2}.
\]
Here $r_Q$ multiplies $p-f$ on $Q$, while the coefficient of $f$ is one. With $x=t^i/4$, $y=t^j/4$, $z=t^{i+j}/4$ the second expression is at most one for small $t$. At a stationary output the excess is $O(t^{i+j})$.

For the comparisons in \eqref{eq:compare-list} with general weights one may take the amplitude at $i<l$ to be
\[
                       4^{-(a_i^2+a_l^2+2)}t^{a_i}.
\]
These factors allow room in the comparison even when two orders agree. In particular $2a_b\le a_i+a_j$ with $a_i<a_b<a_j$ gives $2a_b^2<a_i^2+a_j^2$. Thus the product of the input amplitudes is at most a quarter of the square of the intermediate amplitude for $0<t\le1$. Write a normalized row as $rp+(s-r)f+xa+wb$, with $f=0$ in the unsplit case. Form the matrix $D=(2p,a,b,2f)$ and put $c=(r/2,x,w,(s-r)/2)^{\mathsf T}$. For a pair of rows, contact means that the first columns of $D,D'$ have inner product four. The deformed inner product is
\[
                 \ip{Dc}{D'c'}=c^{\mathsf T}(D^{\mathsf T}D')c' .
\]
The \href{https://github.com/CDM1619/Rigidity-Spherical-Codes/blob/main/orders/contacts.tsv}{integer pairings} give respectively $172,190,15,216$ contacts for the first four local tables, including relays, before the paths are joined. Subtracting the number of contacts between parents leaves seven contacts per parent in each case. For the square this gives $172-32=140=7\cdot20$. Substituting the radial factors gives the \href{https://github.com/CDM1619/Rigidity-Spherical-Codes/blob/main/orders/Exploration/RationalArcScalar.lean}{scalar bounds} for the parent and adjacent relay pairs. Under the stated weight inequalities the excess is $O(t^{a_l})$.

To see why these checks suffice after joining the cycles, separate the $32$ common sites of each comparison from the twelve private sites of each path. The two ends use disjoint halves of the latter set. Each central row uses only the twelve sites of its path, with identical signed pattern for every type. When a path joins different parents, its two halves are assigned to the outgoing and incoming ends, respectively. This leaves the pairings between noncentral rows in a comparison unchanged. Noncentral rows in distinct comparisons have disjoint supports. Pairs involving a central row are disjoint off that path, and on it the \href{https://github.com/CDM1619/Rigidity-Spherical-Codes/blob/main/orders/Exploration/RationalGatePacket.lean}{two end tests} give only the consecutive comparisons. The first moving level has a nonzero coefficient at order $a_1$ against the fixed spanning background.

\subsection{Restricting the orders of optimal arcs}

Here are the scalar conditions used for a tail $S_{g,T}$ in Theorem~\ref{thm:opt-orders}. Write $m=\alpha g>3g$. Use levels of coarse weights $g,g+1,\ldots,m$ with the comparisons in \eqref{eq:compare-list} allowed by these weights and the covering square. Subdivide the intervals into $T$ steps, indexing the coarse levels by $1+jT$ for $0\le j\le m-g$. Put $x=U_1$ and $y=U_{T+1}$. For $T=1$ only the coarse levels are needed. For $T>1$ put $z=U_2$. The estimates for the subdivided comparisons are
\begin{align}
 x^m&\lesssim e^g,\label{eq:coarselow}\\
 y^g&\asymp x^{g+1},&
 x^{gT+1}&\lesssim z^{gT},&
 z^{2gT}&\lesssim x^{2gT+1}.\label{eq:subdivision}
\end{align}
The bounds involving $z$ are used only for $T>1$. The second line assumes $e^g\le A x^m$ for fixed $A>0$, $x>0$ small. We specify the subdivisions since rounding all the coarse weights independently need not give the required arc.

Apply the third inequality in \eqref{eq:compare-list}, with the square at the intermediate level, to consecutive triples on the first subdivided interval and on the interval ending at $g+\min(g,m-3g)$. Add a square from $2$ to $gT+2$. For $m\ge4g$ use the same inequality across $gT+1$, and for $m<4g$ compare the product at $(m-3g)T,gT+2$ with the terminal level. For $g=1$ also compare the product at $j,gT+2$ with the square at $j+1$ for $2\le j\le T$. For odd $g>1$, $m=3g+1$, the two integral levels on either side of the half-integral midpoint must be used in a mixed comparison. Replacing this comparison by a square would lose the last unit in the order.

\paragraph{A comparison of two products.}
We spell out the extra estimate needed for the odd midpoint and for genuine motions. For $1<a\le b<c<l$, assume $x=U_1$ and $x^2\lesssim e+U_c$. One orientation of the five layers gives the first inequality below. Reversing the order of the inputs gives the second.
\begin{equation}\label{eq:mixed-product}
         xU_c\lesssim e+U_aU_b,\qquad
         U_aU_b\lesssim e+xU_c .
\end{equation}
For the comparisons between two products in \eqref{eq:mixed-product},
the four nonzero coordinates of $f$ remain fixed. On a split support
we therefore use
\[
       f+\sqrt{1-x^2-w^2}\,(p-f)+xa+wb .
\]
Here $f$ and $p-f$ are orthogonal unit vectors, and the two transverse
axes are orthonormal and perpendicular to both halves.
For example, \href{https://github.com/CDM1619/Rigidity-Spherical-Codes/blob/main/orders/Joint/SplitContact.lean}{rows $0$ and $20$} of the two-product table have a common moving half, mutually
orthogonal fixed halves and the same transverse displacement $xa+wb$
orthogonal to all three halves. Their inner product remains
$1-x^2-w^2+x^2+w^2=1$. The two-factor formula for
\eqref{eq:compare-list} would instead give $1+w^2$ for this pair.

Here parent $h$ has row $5h$ and four neighbouring relays in slots $1$ through $4$. The two central rows of each path are already present in the cycles. Of the $204$ contacts among the $160$ new rows, $72$ join parents and $128$ are consecutive pairs on the two ends of the paths. The remaining four pairs are
\[
 (101,119),\quad (104,116),\quad (121,139),\quad (124,136).
\]
In each, the two primary axes are opposite and perpendicular to both base rows. With radial factors $r,s\in[0,1]$ and nonnegative amplitudes $x,y$ the inner product is $rs-xy\le1$. These are the additional relay contacts in the \href{https://github.com/CDM1619/Rigidity-Spherical-Codes/blob/main/orders/Exploration/MixCheck.lean}{signed comparison table}. For its other contacts the same matrix expansion, now with coefficient one on the fixed half of a split row, gives the \href{https://github.com/CDM1619/Rigidity-Spherical-Codes/blob/main/orders/Exploration/MixArcScalar.lean}{two-product inequalities}.

Distinct copies use distinct attachment positions on the cycles and disjoint new coordinates. For a new row and an old row only the twelve sites of the attachment can contribute. Against a noncentral old row the two restrictions depend only on the five new and seven old slots. The \href{https://github.com/CDM1619/Rigidity-Spherical-Codes/blob/main/orders/Exploration/MixAcross.lean}{signed products} are strictly below four in doubled coordinates. Against either central row equality gives the ordinary comparison along the path. This exhausts contacts at an attachment. The common point used to join several families is treated separately below.

We use $U_i$ for the original levels, without counting these added layers. Their displacement is $O(x+e)$. The two outer layers are tied to the last level. The contact derivatives of the first orientation identify the two middle input arrays with the same vector $(s_1,s_a)$ in two orthogonal directions and the remaining inner array with $(s_c,-s_b)$. Here $s_i$ are the ordered scalars of the projected displacements. The last array only needs the suffix beginning at $b$. For the reverse orientation the corresponding vectors are $(s_a,s_1)$ and $(s_b,-s_c)$. The signed supports and these linear identities are checked in the supplement.

Suppose the first inequality fails along a sequence with $e+U_aU_b=o(xU_c)$. Then $U_c\gtrsim x^2$, $U_b^2=o(xU_c)$ and $U_b=o(x)$. Project the first two arrays using the whole system, with error $O(e+x^2)$, and the last using the suffix from $b$, with error $O(e+U_b^2)$. Write $s_i$ and $s'_i$ for the respective scalars. The projected mixed product is $s_1s'_c-s_as'_b$. We have $s_1\gtrsim x$ and $s'_c\gtrsim U_c$, since the ordered scalar bounds the norm on its suffix and the corresponding errors are $o(x)$ and $o(U_c)$. The subtracted term is $O((U_a+x^2+e)(U_b+e))=o(xU_c)$. The product errors are $O(x^2U_b+xU_b^2+e)=o(xU_c)$, as are the squared mismatch in \eqref{eq:gap-five} and the squared norm of the last array. This contradicts \eqref{eq:energy-five}.

For the reverse inequality use just the full projection. The error in the quadratic form is $O(e+x^3)=O(e+xU_c)$. After division by four, the remaining terms on the left are
\[
       s_as_b-s_1s_c-\tfrac12(s_b^2+s_c^2)
             \ \ge\ \tfrac12s_as_b-\tfrac32s_1s_c ,
\]
by $0\le s_c\le s_b\le s_a\le s_1$. The scalar and suffix bounds give $U_aU_b\lesssim s_as_b+e+x^3$ and $s_1s_c\lesssim xU_c+e+x^3$, as required. For the odd midpoint in the preceding construction take the coarse weights of $a,b,c$ to be $\lfloor3g/2\rfloor,\lceil3g/2\rceil,2g$ and use only the first orientation.

\paragraph{The coarse levels.}
We give the argument for \eqref{eq:coarselow} and the estimate for $y$. Write $V_i=U_{1+(i-g)T}$ for $g\le i\le m$. We may assume $e\le A' x^{m/g}$ since otherwise the lower bound for $e$ already holds. Thus $V_g=x$ and $V_{2g}\gtrsim x^2$. The coarse comparisons imply
\begin{equation}\label{eq:combine-weights}
 \prod_{\nu=1}^s V_{i_\nu}\lesssim e
 \quad\text{if}\quad g\le i_\nu\le2g,\quad\sum_{\nu=1}^s i_\nu=m .
\end{equation}
Indeed combine the two least weights, replacing them by their sum. At every step the largest weight is at most twice the least, so the required square or product comparison is available. The final level is stationary. Another consequence used below is that whenever $e=o(V_i^2)$ at the interior indices of an interval in $[g,2g]$, the logarithms lie above their chord up to a bounded error, by \eqref{eq:interp-orders}. This applies equally to $W_i=V_i/x^{i/g}$.

First let $m\ge4g$. Every interior $V_i$ on $[g,2g]$ satisfies $V_i/x^2\to\infty$. Otherwise on a subsequence $V_i=O(x^2)$, and $V_{i-1}V_{i+1}\lesssim e+V_i^2$, with $V_{i+1}\gtrsim x^2$, propagates the same upper bound back to $V_g$, a contradiction. The chord estimate gives $W_i\gtrsim1$ throughout. Write $m=kg+r$ with $0\le r<g$. Combining $g+r$ with $k-1$ copies of $g$ proves $e\gtrsim x^{m/g}$. In any decomposition in \eqref{eq:combine-weights}, every factor $W_{i_\nu}$ is now bounded above. In particular $W_{2g}\lesssim1$ by combining $2g,g+r$ and $k-3$ copies of $g$. For $g>1$, if $r=0$ use $g+1,2g-1$ and $k-3$ copies of $g$. If $r>0$ use the upper bound at $g+r$ and the chord from $g+1$ to $2g$. Either way $W_{g+1}\asymp1$.

Now let $m=3g+r$, $0<r<g$. Set $q=\lfloor3g/2\rfloor$, $p=\lceil3g/2\rceil$. We claim that $W_i\gtrsim1$ on $[g,p]$. For even $g$, $V_q^2\gtrsim x^3$ by the midpoint comparison of $g,2g$, and the claim follows by interpolation. For odd $g$ and $r=1$ the extra mixed comparison gives $V_qV_p\gtrsim x^3$. In particular $e=o(V_q^2)$, so the chord from $g$ to $p$ gives $W_q\gtrsim W_p^{(q-g)/(p-g)}$. Together with $W_qW_p\gtrsim1$ this bounds $W_q$ below. Also $x^2V_{g+1}\lesssim e$ by \eqref{eq:combine-weights}. Thus $W_{g+1}\lesssim1$, and the chord from $g$ to $q$ bounds $W_q$ above. Hence $W_p\gtrsim1$.

For odd $g$ and $r\ge2$, first use $V_q^2\gtrsim x^3$ to obtain $V_{g+1}\gtrsim x^{1+1/(g-1)}$. Since $r/g>1/(g-1)$, the comparison at the midpoint of $g+1,2g$ gives $V_p^2\gtrsim V_{g+1}x^2$. Consequently $W_p^2\gtrsim W_{g+1}\gtrsim W_p^{1/(p-g)}$ by the chord from $g$ to $p$, proving the claim.

Put $i=\lfloor r/2\rfloor$, $j=\lceil r/2\rceil$. Applying \eqref{eq:combine-weights} to $g,g+i,g+j$ gives $e\gtrsim x^{m/g}$ and $W_{g+j}\lesssim1$. If $g+j<p$, the chord from $g+1$ to $p$ gives $W_{g+1}\lesssim1$. If $g+j=p$ then $g$ is even and $i=j-1$. Use $g+i$ in place of $g+j$ when $i>0$, and $g+1=p$ otherwise. Finally $W_{g+l}\gtrsim1$ for $p<g+l\le g+r$ by induction, using the midpoint of $2l,2g$. Here $g\le2l<g+l$ and $2(g+l)<m$.

\paragraph{The subdivisions.}
Suppose $T>1$ and write $s=\min(g,m-3g)$. On the first subdivided interval and on the one ending at coarse weight $g+s$ the chord estimate again applies. The interior error is negligible by the endpoint bounds just proved, using the same backwards propagation if $2(g+s)=m$. In particular
\[
          z\gtrsim x^{1+1/(gT)},\qquad
          U_{sT}\gtrsim x^{(g+s)/g-1/(gT)}.
\]
For $m\ge4g$ we have $U_{sT}U_{gT+2}\lesssim e+V_{2g}^2\lesssim x^4$. For $m<4g$ this product is $O(e)$. In both cases $U_{gT+2}\lesssim x^{2+1/(gT)}$. The square from level $2$ to $gT+2$ gives the remaining bound on $z$ in \eqref{eq:subdivision}.

\paragraph{Realizing and reading an order.}
For the upper trials take any integer $a\ge T$. Give the coarse levels weights $(g+j)a$. Within an interval the increments consist of $T-(a\bmod T)$ copies of $\lfloor a/T\rfloor$ followed by $a\bmod T$ copies of $\lfloor a/T\rfloor+1$. Reverse these increments on the interval immediately following $2g$. The two increments meeting at $2g$ then agree. These assignments give initial order $ga$ and error $O(t^{ma})$.

Conversely on an optimal arc with initial order $h$, $x\asymp t^h$. By \eqref{eq:subdivision} the order of $y$ is $h+h/g$, so $h=ga$ with $a$ a positive integer. This proves $a\ge T$ if $T=1$. When $T>1$, \eqref{eq:subdivision} also gives
\[
                 \frac{a}{2T}\le\operatorname{ord} z-h\le\frac aT .
\]
The middle quantity is a positive integer, which forces $a\ge T$.

To check the obstruction at three, suppose $e=O(t^4)$ and $x\asymp t$. For $i\ge2$ with $3i<m$, the square at $i$ and the comparison of $i,2i$ with the square at $i+1$ give $V_i^3\lesssim e+V_{i+1}^2$. Thus $V_i\asymp t$ forces $V_{i+1}\asymp t$ by integrality of the orders. At the first index with $3i\ge m$, if $2i\ge m$ the terminal square gives $V_i^2\lesssim e$. Otherwise $V_i^2\lesssim e+V_{2i}$ and $V_iV_{2i}\lesssim e$. In either case $V_i^3\lesssim e$, a contradiction. This starts at $i=g$ when $g\ge2$. If $g=1$ then $T>1$ since the tail excludes one. We have $V_2\gtrsim t^2$, so interpolation on the first subdivided interval gives $z\gtrsim t^{1+1/T}$, hence $z\asymp t$. Now $U_{T+2}\gtrsim t^2$ by the square at $2$. The additional comparisons $U_jU_{T+2}\lesssim e+U_{j+1}^2$ successively give $U_{j+1}\asymp t$ for $2\le j\le T$, allowing the preceding argument to start at $V_2$.

\subsection{Genuine motions and a common additional point}

To allow an actual motion one needs comparisons of products in both directions. Applying both comparisons in \eqref{eq:mixed-product} to the two nearest halves of $j\ge2$ gives
\[
       xX_j\lesssim e+X_{\lfloor j/2\rfloor}X_{\lceil j/2\rceil},
       \qquad
       X_{\lfloor j/2\rfloor}X_{\lceil j/2\rceil}\lesssim e+xX_j .
\]
Here $X_0=x=U_1$. Use the sets $I_b$ of Section~\ref{sec:integer} in increasing order, including both entries of each pair even at an exact division. After level one place the levels $Z_j$ for $j\in I_T$ if $T>1$, followed by $X_j$ for $j\in I_g$. Each letter denotes the suffix maximum starting at the indicated level. In particular
\[
 w=1+|I_g|+\mathbf 1_{\{T>1\}}|I_T|,\qquad X_g=U_w .
\]
The fixed last level $l$ lies strictly beyond $w$. Include the square comparison from $1$ to $w$. We consider $gT>1$, since the set of orders in question omits one.

\paragraph{The terminal estimate.}
We claim that $X_g\asymp x^2$ when $x>0$ and $e=o(x^3)$. For instance, when $g=2$ and $T=1$, the product identity $xX_2=X_1^2$ holds with $X_1=X_2=x$, so it cannot give the upper bound. The following contacts give the upper bound. Let $p_j$ be the primary scalar on an ordinary relay of level $j$ in the linearized system. Add five rows with scalars $s_0,\ldots,s_4$, two rows $a_i,b_i$ and a row with two components $(u_i,v_i)$ for each $0\le i<4$, a row with scalar $\tau$ and a fixed row. In these variables the added contact inequalities, multiplied by two, are
\[
\begin{gathered}
 p_w\le\tau,\qquad \tau\le0,\qquad 0\le s_4,\qquad s_0\le p_1,\\
 s_{i+1}\le u_i+v_i,\qquad u_i\le a_i\le s_i,\qquad
 v_i\le b_i\le s_i\qquad(0\le i<4).
\end{gathered}
\]
In particular, the contacts giving $\tau\le0$ and $0\le s_4$ join the terminal and fixed rows, respectively, to the row of $s_4$. The \href{https://github.com/CDM1619/Rigidity-Spherical-Codes/blob/main/orders/Exploration/AmpCert.lean}{signed coordinates} give these contacts as follows. For $A\le B$ the two base points have inner product one, and the transverse displacements pair with the opposite base points to give $A/2$ and $-B/2$. The transverse spaces of the pair are orthogonal. The two \href{https://github.com/CDM1619/Rigidity-Spherical-Codes/blob/main/orders/Exploration/AmpCross.lean}{connections to ordinary rows} use separate relays at levels $w$ and $1$. All other pairs involving the new rows outside the background have strict slack.

On the linearized cone the primary scalars are nonnegative and nonincreasing. Since $p_w\le0$, the whole ordinary suffix from $w$ vanishes by the suffix argument above. If all ordinary rows vanish, the displayed inequalities give $0\le s_4\le16s_0\le0$ and then all the added components vanish, working backwards. The rows comparing two products are also determined at zero by their ordinary inputs. Thus on this cone the maximum norm of the full field is bounded by a constant times that on the ordinary rows, by compactness of the unit section.

Let $u$ denote the full aligned displacement. Projection onto the linearized cone, with residual $O(\|u\|^2+e)$, gives
\[
 X_g\lesssim\|u\|^2+e,\qquad
 \|u\|\lesssim x+\|u\|^2+e .
\]
Absorbing the quadratic term gives $\|u\|\lesssim x$ in the stated regime. The square comparison gives $x^2\lesssim X_g+e$. Together these bounds prove the claim.

\paragraph{Orders forced by the comparisons.}
Divide the product inequalities by $x^2$ and induct on the retained indices. This gives
\[
 X_j/x\lesssim (X_1/x)^j+e/x^2,\qquad
 (X_1/x)^j\lesssim X_j/x+e/x^2 ,
\]
since all the normalized quantities are bounded by one. Hence $X_1^g\asymp x^{g+1}$. The case $g=1$ is immediate from the terminal estimate.

For $T>1$ apply the same two comparisons to the retained indices of the $Z$-chain, starting from $Z_0=x$. The order of the levels gives $X_1\le Z_T$. At the junction impose the additional comparison $Z_T^2\lesssim e+xX_1$. Since $X_1\gtrsim x^2$, the error $e/x^2=o(x)$ is negligible compared with $Z_T/x$. Thus $(Z_1/x)^T\asymp Z_T/x$. The two bounds on $Z_T$ give $\operatorname{ord}X_1=h+h/g$ and
\[
      h+h/(2gT)\le\operatorname{ord}Z_1\le h+h/(gT)
\]
on an analytic trial with $x\asymp t^h$ and $e=O(t^{3h+1})$. This forces $h\in S_{g,T}$. Conversely set $h=ga$, $a\ge T$. Give $X_j$ order $h+ja$ and $Z_j$ order $h+j\lfloor a/T\rfloor$. Within each chain the exponents add exactly in the product identities. At the junction $T\lfloor a/T\rfloor\le a\le2T\lfloor a/T\rfloor$. Write $b$ for the initial amplitude on the arc. For $T>1$ take
\[
 b=2^{-(8Tg+7)}t^h,\qquad
 X_j^{\rm arc}=b\,2^{-8Tj}t^{ja},\qquad
 Z_j^{\rm arc}=b\,2^{-6j}t^{j\lfloor a/T\rfloor}.
\]
For $T=1$ one can take $b=2^{-(g+7)}t^h$ and $X_j^{\rm arc}=b\,2^{-j}t^{ja}$. These are assigned scalar amplitudes, as distinct from suffix norms. In the two orientations of \eqref{eq:mixed-product} use the fixed half described above. In every comparison within a chain the two products agree exactly. At the junction, $6T<8T<12T$ supplies the required inequalities even when the orders tie. In both cases $X_g^{\rm arc}=128b^2$.

\paragraph{Feasibility of the extra contacts.}
Assign $s_i=a_i=b_i=u_i=v_i=2^i b$ for $i<4$, $s_4=16b$ and $\tau=128b^2$. Use the single radial factor $\rho=\sqrt{1-\|\xi\|^2/2}$ for transverse displacement $\xi$. For a contact $A\le B$ with radial factors $\rho,\rho'$ the inner product is
\[
 \rho\rho'+\tfrac12 A\rho'-\tfrac12 B\rho .
\]
If $0\le A\le B$ and $A\le1$, this is at most $\rho+(1-\rho)A/2\le1$. Only the contact from $\tau$ to $s_4$ needs a different estimate. Its inner product is at most
\[
 (1+64b^2)\sqrt{1-128b^2}\le (1+64b^2)(1-64b^2)\le1 .
\]
Thus the contacts forcing the upper bound at first order permit the required quadratic terminal displacement.

\paragraph{The common point.}
Use a third ordinary relay, at level two, in each family. It is distinct from the first two relays even if $w=2$. One \href{https://github.com/CDM1619/Rigidity-Spherical-Codes/blob/main/orders/Exploration/AmpPinProbe.lean}{additional point}, fixed by the background, meets just this relay among the local rows of each family. The pairing with its primary direction is $1/2$, giving $p_2\le0$. Write $C_*$ for its eight sites. We identify these sites, with the same signs and keys for the extra point, in all copies and choose disjoint coordinates elsewhere. Each key of a local row meets $C_*$ in at most two sites. Thus no such key is contained in the enlarged support of a different family, and keys from different families intersect in at most two sites, as required by Lemma~\ref{lem:reserve}. Project now on the smaller system consisting of this point and the ordinary suffix from level two, keeping the background constraints. Its linearized cone is zero. If $v$ is the maximum displacement in this system, the residual bound is $v\lesssim v^2+e$ and hence $U_2\le v\lesssim e$. Using the whole system here would leave an unwanted term of order $x^2$. As $w\ge2$, the square comparison gives $x^2\lesssim U_w+e\lesssim e$ in each family. Deleting the point removes only its incident contacts and leaves the terminal estimate intact.

The \href{https://github.com/CDM1619/Rigidity-Spherical-Codes/blob/main/orders/Joint/TerminalContacts.lean}{terminal table} numbers its nineteen local rows $0$ through $18$, the six adjoining relays $19$ through $24$, and the common point $25$. Its only contact with those relays is $(21,25)$. The \href{https://github.com/CDM1619/Rigidity-Spherical-Codes/blob/main/orders/Exploration/SharedSpec.lean}{shared sites} also determine which contacts remain between two families. Each local row uses at most four sites of $C_*$, and only the designated relay can use four. Since each nonzero entry has modulus $1/2$, a \href{https://github.com/CDM1619/Rigidity-Spherical-Codes/blob/main/orders/Exploration/SharedMeet.lean}{cross contact} requires the same four sites with identical signs. In the separate site numbering of the \href{https://github.com/CDM1619/Rigidity-Spherical-Codes/blob/main/orders/Exploration/PortSockets.lean}{coordinate table} the relays have entry $+1/2$ at $203,205,207,211$, giving inner product $4(1/2)^2=1$, and their free axis is $208$. In particular, even though the free axes can coincide, each misses the other relay's base support. For the \href{https://github.com/CDM1619/Rigidity-Spherical-Codes/blob/main/orders/Exploration/SharedPath.lean}{extension} of a motion of one family we therefore have
\[
  \langle \rho(t)u+z(t),v\rangle
   =\rho(t)\langle u,v\rangle=\rho(t)\le1 ,
\]
where $u,v$ are the two initial rows and $z(t)$ is the free displacement. This is why a single family can move while the others remain fixed.

\section[Finite tests and lifting]{Degree bounds and lifting of one-sided jets}\label{app:lift}

Appendix~\ref{app:first-jets} fixes the first jet. Here the first change of the Gram matrix may occur at any order $h$. We need a single bound on the depth of the test that grows at most linearly with $h$.

\subsection{The graph of the minimum}

\begin{lemma}\label{lem:eliminate-size}
Let $X$ be a spanning spherical code with $s(X)=1/2$, and let
$b,B,\sigma$ be as in \eqref{eq:orders-bounds}. For all sufficiently small $r>0$ the graph of $\delta_X$ lies in the union of the zero sets of finitely many nonzero polynomials in $r,y$ of degree at most $B$ in each variable. There are real analytic germs $Y(t),z(t)$ through $X,0$ which, for small $t>0$, satisfy
\[
      r_X(Y(t))=t^\sigma,\qquad
      \max\{0,s(Y(t))-1/2\}=z(t)^2=\delta_X(t^\sigma).
\]
\end{lemma}
\begin{proof}
Represent configurations by matrices with columns indexed by the labels. Work in the affine slice through $X$ perpendicular to all $KX$, $K^\transpose=-K$. Since $X$ spans, the slice has dimension $b-1$. For $Y$ in this slice near $X$, $YX^\transpose$ is symmetric positive definite, so the trace inequality shows that the identity realizes the distance to the orbit. Conversely every nearby orbit has an aligned representative in the slice.

Write $w^2=N^{-1}\sum_i\norm{y_i-x_i}^2$ on the slice, and $a_+=\max(a,0)$. In the $b$ variables $u$ consisting of the slice coordinates and one further variable $z$, set
\[
\begin{aligned}
 F_r(u)={}&(w^2-r^2)^2+\sum_i(\norm{y_i}^2-1)^2+(z^2-1)_+^2\\
 &+\sum_{i<j}(\ip{y_i}{y_j}-1/2-z^2)_+^2.
\end{aligned}
\]
For small $r>0$ its zeros form a nonempty compact set on which the minimum of $z^2$ is $\delta_X(r)$. Minimize
\[
             F_r(u)+\varepsilon z^2+\varepsilon^2\sum_{i=1}^b u_i^6
\]
for positive $\varepsilon$. For fixed $r$ comparison with a minimizing zero shows that the minimizers stay bounded as $\varepsilon\downarrow0$, and each limit point minimizes $z^2$ on the zero set.

The positive-part squares are continuously differentiable. At a minimizer choose the active quartic piece $F$ of $F_r$. The stationary equations read
\[
  6\varepsilon^2 u_i^5=-\partial_i F-\varepsilon\partial_i(z^2).
\]
Each replacement of a fifth power lowers total degree in $u$ by at least two and introduces at most two powers of $r$. Put $L=B+1$. For $y$ any one coordinate or $z^2$, reduce the $L^3$ expressions
\[
       \varepsilon^{2L}r^i\varepsilon^j y^\ell
                    \qquad(0\le i,j,\ell<L).
\]
Each monomial needs at most $L$ replacements, so no negative powers of $\varepsilon$ remain. The resulting expressions have degree less than $4L$ in $r$, less than $3L$ in $\varepsilon$ and less than five in each $u_i$. Since $12L^2 5^b<L^3$, a nontrivial real linear combination vanishes. Removing the common power of $\varepsilon$ from the corresponding polynomial in $r,\varepsilon,y$ and setting $\varepsilon=0$ gives a nonzero polynomial in $r,y$ of the stated degrees. For each $r$ pass to a convergent sequence of minimizers using a single active piece. This gives simultaneous equations for all the coordinates of one minimizing tuple and for the minimum itself. Only finitely many pieces occur.

For each coordinate apply the convergent Newton--Puiseux theorem to these finitely many equations. After the substitution $r=t^\sigma$ every bounded real branch near zero is analytic in $t$, since each ramification index is at most $B$. Discard isolated exceptional radii by shrinking the interval. There are finitely many candidate tuples. Each equation and sign condition is eventually constant in truth value on each tuple. The same holds for all pairwise comparisons of the slack variables squared. Thus one tuple realizes the minimum for every sufficiently small $t>0$. Its limit is $(X,0)$ by the radius constraint and continuity at $X$.
\end{proof}

\subsection{Leading terms and projection}\label{app:germ-projection}

We give details of the projection argument used in Section~\ref{sec:actual}. It is related to leading-term elimination over henselian fields~\cite{Flenner} and to linear approximation over discrete valuation rings~\cite{Greenberg}. We use real analytic germs at zero, ordered by their signs for positive time. For a nonzero germ $f$ write $\lambda(f)=(a,c)$ if $f=t^a(c+O(t))$, $c\ne0$, and assign a separate symbol to zero. In particular a weak sign condition allows the zero symbol.

Fix the real coefficients of a finite list of polynomials in analytic germs. After quantifying some of the germs, simultaneous leading terms are described by finitely many alternatives. Each combines integer linear conditions and congruences on orders with real polynomial conditions on leading coefficients. Only the leading terms of finitely many polynomials in the remaining germs are needed.

The order of elimination matters. A real parameter occurring inside a polynomial in an unevaluated germ is held fixed throughout germ elimination. Once the remaining readings are of polynomials in $t$ with real parameters alone, their orders and leading coefficients are obtained by testing successive coefficients for zero. Only then do we project the real conditions by real quantifier elimination and the integer conditions by Presburger elimination. In particular the assertion does not eliminate a real constant inside a test such as $\exists a\in\mathbb R,\ X(t)-a=O(t^2)$ while $X$ is still a free germ.

\begin{auxlemma}[Expansion at a nearest centre]
Let $\mathcal F$ be a finite family of nonzero polynomials in one variable over the ring of real analytic germs at zero. Take as centres zero and the analytic roots of the members of $\mathcal F$ and all their nonzero derivatives. If $y$ is not a centre and $c$ maximizes $a=\operatorname{ord}(y-c)$, the lowest-weight terms at $c$ determine the leading term of each $F(y)$ without cancellation.
\end{auxlemma}
\begin{proof}
There are finitely many centres, since the coefficient ring is an integral domain. Write $b=\operatorname{lc}(y-c)$ and $F(Y)=\sum_j A_j(Y-c)^j$. Let $m$ be the minimum of $\operatorname{ord}A_j+ja$ over nonzero coefficients. The initial polynomial is
\[
        H(Z)=\sum_{\operatorname{ord} A_j+ja=m}
                          \operatorname{lc}(A_j) Z^j .
\]
If $H(b)\ne0$, then $\lambda(F(y))=(m,H(b))$. Otherwise let $e$ be the multiplicity of $b$. The analytic function $t^{-m}F(c+t^aZ)$ specializes to $H(Z)$ at $t=0$. Its $(e-1)$st derivative in $Z$ has a simple root there at $b$. The implicit function theorem gives a root $Z(t)$ with $Z(0)=b$, so $c+t^a Z(t)$ is a centre from $F^{(e-1)}$ at order strictly greater than $a$ from $y$. This contradicts maximality. Conversely, any specified noncancelling expansion is realized by $c+bt^a$.
\end{proof}

\begin{auxlemma}[Elimination of a centre]
For a fixed list of polynomials in $Y$ of degree at most $d$, the possible simultaneous leading terms at an analytic germ $y$ are determined by finitely many leading terms of polynomials in their coefficients, with the order and real conditions described above. The same holds if one of the polynomials is required to vanish at $y$.
\end{auxlemma}
\begin{proof}
Induct on $d$, separating the cases in which coefficients vanish, including identically zero rows. The assertion for constants is immediate. By the preceding lemma it suffices to evaluate at centres, including the Taylor coefficients needed for expansion there. At zero this is direct. At a root of a polynomial $P$ of positive degree less than $d$, reduce every required polynomial modulo $P$ after multiplying by a power of its leading coefficient. At the root these remainders give the original leading terms by subtracting the order of the multiplier and dividing by its leading coefficient, with zero remainders treated separately. Apply induction to the remainders together with the equation $P=0$.

It remains to evaluate at a root of a degree-$d$ row $G$. Reduce all other rows of degree $d$ modulo $G$ in the same way. We now need $G(y)=0$ with prescribed readings of rows of degree less than $d$. Form a smaller list of centres from zero, these lower-degree rows, the positive derivatives of $G$ and all their nonzero derivatives. At any of these centres, values and Taylor coefficients, including those of $G$, are covered by the preceding reduction. This already decides the case in which $y$ is such a centre.

Otherwise choose a nearest centre from this smaller list. All lower-degree readings are noncancelling. The initial polynomial for $G$ must vanish at $b$ and the root must be simple, since multiplicity at least two would give a closer centre from a positive derivative of $G$. Conversely, a simple root lifts by the implicit function theorem, and the lift preserves every prescribed lower-degree reading by noncancellation. Thus testing for a centre of degree $d$ requires only tests at centres of strictly smaller degree. The weights involve integer linear expressions and their ties are finite choices. The noncancellation and simple-root conditions involve real polynomial equalities and inequalities after clearing nonzero denominators.
\end{proof}

Apply the second lemma one variable at a time, treating the other germs as coefficients. The alternatives are closed under Boolean operations, so universal quantifiers are handled by complementation. This proves the projection assertion.

\subsection{Uniform precision and algebraic lifts}\label{app:uniform-lifts}

Fix a list of equations and weak inequalities polynomial in time, the unknown coordinates and real parameters. We prove the lifting bound for this \href{https://github.com/CDM1619/Rigidity-Spherical-Codes/blob/main/orders/Exploration/OrderClockSystem.lean}{time-dependent system}, allowing all three kinds of variables in the same polynomial. An approximate solution of depth $k$ has every equation of order greater than $k$ and every inequality either satisfied or violated only at order greater than $k$. For fixed $h$ there is a depth sufficient to lift through $h$, uniformly in the parameters.

Indeed, otherwise take a sequence of failures with depth tending to infinity and pass to a nonprincipal ultrafilter. In the product of the rings of real analytic germs modulo the ultrafilter, taking all fixed Taylor coefficients gives a surjection onto $K[[t]]$, where $K$ is the corresponding ultrapower of $\R$. Surjectivity follows by taking growing truncations. The coefficient field and the time variable lift identically. The finite-tuple argument of Appendix~\ref{app:first-jets} applies with eventual agreement replaced by agreement on a set in the ultrafilter. More explicitly, a polynomial having a simple formal root has finite derivative order $e$. For each $s>e$, the approximation inequalities of that appendix hold on a set in the ultrafilter. At index $i$ take the largest successful precision at most $i$, using zero if none succeeds. This supplies a root with the prescribed image. Adjoining the finitely many coordinates successively therefore gives lifts on whose generated ring the coefficient map is injective.

Apply the construction to the formal image of the approximate solutions. Equations with zero image become exact equations. For each weak inequality with zero image the same is true. Every other inequality has a sign decided by a fixed finite coefficient, and so retains its permitted sign. The lifts agree through $h$ with the given germs on a set in the ultrafilter. This contradicts failure.

Now the set of pairs $(h,k)$ for which some approximate solution has no exact lift through $h$ is semilinear. Indeed agreement through $h$ means that coordinate differences have order greater than $h$ or vanish. Apply the projection argument to the quantified germs, using complementation for the assertion that no lift exists. Here all solution germs have been quantified before the real parameters, so the remaining readings reduce to tests on the real coefficients as above. For semilinearity it suffices to retain the integer factors of those products whose real factor is nonempty. This step requires no effective test for arbitrary real predicates. Each vertical fibre is bounded by the preceding paragraph. In a linear component no period can have zero first coordinate and positive second coordinate. Comparing their slopes and the finitely many initial points gives an upper bound $Ch-1$ on the bad depths for $h\ge1$.

For $k\ge Ch$ we use only the approximation to depth $Ch$ to obtain an exact lift through $h$. The subsequent degree bound is therefore independent of $k$. Impose the given prefix by treating each Taylor polynomial of degree at most $h$ as one input germ. The number of variables and the degrees in them are independent of $h$. Recover witnesses in reverse elimination order. Suppose the coefficients so far are algebraic germs of bounded degree in value and degree $O(h)$ in time. For a fixed polynomial combination $u$ of these inputs, take the norm of $Y-u$ from their joint field over $\mathbb R(t)$. For a root of a nonzero polynomial $P(Y)$ over that field use the norm of $P(Y)$ itself. Both norms are nonzero, since each embedding acts on all coefficients together. To see the degree bound, at each place the pole orders of an input are bounded, in the valuation of the base, by the largest pole order of the coefficients of its monic equation. This follows by comparing the leading power with the lower powers. The sum of these bounds, including infinity, is $O(h)$ by the input degree bounds. Fixed polynomial operations and the bounded number of embeddings multiply this estimate by at most a constant. Clearing common finite poles thus gives degree $O(h)$ in $t$ and bounded degree in $Y$. The order of a nonzero such germ is $O(h)$, by comparing two terms of least weight in its equation after removing powers of the value variable. The integer choices in one recovery step can be taken of size $O(h)$ as well. The possible choices and the input orders form a finite union of linear sets. Discard periods projecting to zero on all prescribed indices. The remaining multiplicities are bounded by the sum of those indices. The real coefficient conditions are separate. Thus the monomial $bt^a$ in a recovery step also has degree $O(h)$. Centres and simple-root lifts satisfy bounded-degree equations of the indicated kind. Induction gives $\deg_Y P\le E$ and $\deg_t P\le Eh$ with the same $E$ for every coordinate.

\clearpage
\section*{Data and formal proofs}\markboth{Data and formal proofs}{}\pdfbookmark[1]{Data and formal proofs}{dataproofs}
The \href{https://github.com/CDM1619/Rigidity-Spherical-Codes/blob/main/INDEX.md}{proof index} and \href{https://github.com/CDM1619/Rigidity-Spherical-Codes/blob/main/DEPENDENCIES.md}{theorem guide} give the Lean~4 declarations and their mathematical hypotheses.
The repository also contains the
\href{https://github.com/CDM1619/Rigidity-Spherical-Codes/tree/main/constructive/configurations}{three configurations and their velocity fields},
the finite certificates, \href{https://github.com/CDM1619/Rigidity-Spherical-Codes/blob/main/SHA256SUMS}{source checksums} and
\href{https://github.com/CDM1619/Rigidity-Spherical-Codes/tree/main/verification}{verification records}.
The main results have been formally verified in Lean~4, subject to the external hypotheses specified below.
\par\noindent\url{https://github.com/CDM1619/Rigidity-Spherical-Codes}

The sharper count in Corollary~\ref{cor:large} uses the design existence theorem~\cite{Keevash} through Appendix~\ref{app:design}. The polynomial constructions do not require it. Proposition~\ref{prop:alg} uses semialgebraic projection over $\Q$~\cite{BPR}, and Example~\ref{ex:pi} also uses the transcendence of $\pi$~\cite{Lindemann}. Corollary~\ref{cor:rational-velocities} uses effective real quantifier elimination~\cite{BPR}. The separate \href{https://github.com/CDM1619/Rigidity-Spherical-Codes/blob/main/constructive/uniform/EndJets.lean}{first-jet bound} in Lemma~\ref{lem:first-jets} requires neither projection nor an approximation theorem. The undecidability implication in Remark~\ref{rem:fixed-motion} also assumes the arithmetic hypothesis stated there. Theorem~\ref{thm:81} uses none of these hypotheses.

In Appendix~\ref{app:verification}, Lean verifies the ranks, the rigidity of the seven variants, their minors modulo $101$ and all eight symmetry group orders. Some proofs take a different route in Lean. For Lemma~\ref{lem:onecopy} the matrix $A$ of a \href{https://github.com/CDM1619/Rigidity-Spherical-Codes/blob/main/constructive/formal/FrameRank.lean}{subsystem of 888 equations} in 972 unknowns admits an explicit certificate $AB=1728I_{888}$. This gives rank $888$ and nullity $84$, the dimension already accounted for by \eqref{eq:onecopy}. The \href{https://github.com/CDM1619/Rigidity-Spherical-Codes/blob/main/constructive/formal/PolynomialConnected.lean}{formal connectivity argument} for Lemma~\ref{lem:field-connected} uses the nodes $0,\ldots,q-1$ in the prime field and the loss bound at all centres. A separate \href{https://github.com/CDM1619/Rigidity-Spherical-Codes/blob/main/constructive/sites/ArbitrarySites.lean}{proof by walks} covers the arbitrary distinct nodes used here. The upper bound in Theorem~\ref{thm:complexity} is proved in Lean by a separation estimate in place of the closure test. For infinitesimal rigidity the formal reduction ends with linear feasibility.

The Lean proof of Lemma~\ref{lem:check} uses the fixed-length variant described at the end of Section~\ref{sec:local}. At $s=1/3$ and $1/2$ this gives $8$ and $18$ internal relays per path, respectively, hence $9$ and $19$ comparisons. Example~\ref{ex:square} and the corresponding counts in Appendix~\ref{app:design} use the shorter paths from the proof of the lemma. The \href{https://github.com/CDM1619/Rigidity-Spherical-Codes/blob/main/constructive/uniform/LocalGeometry.lean}{Lean proof} of the example derives all contact inequalities from the signed coordinates and proves rigidity.

The \href{https://github.com/CDM1619/Rigidity-Spherical-Codes/tree/main/constructive/uniform}{realization and complexity proofs} cover all three maximum inner products, including the joint output of the rational coordinates and velocity matrix in Proposition~\ref{prop:efficient}. The \href{https://github.com/CDM1619/Rigidity-Spherical-Codes/tree/main/orders}{proofs for kissing configurations} include the exponential size bound, the higher-order results and the estimates in Appendices~\ref{app:cap}--\ref{app:lift}.

\section*{Acknowledgements}\pdfbookmark[1]{Acknowledgements}{acknowledgements}
We are grateful to all our coauthors on the PackingStar paper~\mbox{\cite{PS}} for their contributions to the discovery of the 81-point spherical code that inspired this work.

\section*{Use of AI models}\pdfbookmark[1]{Use of artificial intelligence}{aiuse}
We discovered the 81-point spherical code using PackingStar \cite{PS}
and subsequently found that it answers a question posed by
Cohn, Jiao, Kumar and Torquato \cite{CJKT}. This discovery led us to
investigate the broader relationship between rigidity and
infinitesimal rigidity of spherical codes.
We developed the mathematical proofs and formalized them in Lean~4 with the assistance of OpenAI's GPT-6 Astra, GPT-6.2 Astra
and GPT-6.3 Astra. We also
used these models to draft the manuscript.
We take full responsibility for all results in this paper.

\clearpage
\pdfbookmark[1]{References}{bibliography}
\renewcommand{\refname}{References}

\end{document}